\documentclass[a4paper]{article}
\usepackage[T1]{fontenc}
\usepackage[margin=24mm,bottom=25mm]{geometry}
\usepackage{amsmath,amsthm,amssymb,graphicx}
\usepackage{float}
\usepackage{fancyvrb,upquote,xcolor}
\usepackage{hyperref}
\hypersetup{colorlinks,linkcolor=blue,anchorcolor=blue,citecolor=blue,urlcolor=blue,breaklinks=true}

\newtheorem{theorem}{Theorem}[section]
\newtheorem{lemma}[theorem]{Lemma}
\newtheorem{proposition}[theorem]{Proposition}
\theoremstyle{remark}
\newtheorem*{remark}{Remark}
\numberwithin{equation}{section}

\title{Ground states of a Hamiltonian system\\with logarithmic nonlinearities}
\author{Qing Guo\textsuperscript{1}\qquad Yixing Pu\textsuperscript{2}}
\date{}
\hypersetup{pdftitle={Ground states of a Hamiltonian system with logarithmic nonlinearities},
  pdfauthor={Qing Guo and Yixing Pu}}

\makeatletter
\renewcommand{\@maketitle}{%
  \begingroup
  \centering
  {\LARGE\bfseries \@title\par}
  \vspace{1.1em}
  {\large \@author\par}
  \vspace{0.8em}
  {\small
    \textsuperscript{1}College of Science, Minzu University of China, Beijing 100081, China\par
    \vspace{0.35em}
    \textsuperscript{2}School of Mathematics and Statistics, and\\
    Key Laboratory of Nonlinear Analysis \& Applications (Ministry of Education),\\
    Central China Normal University, Wuhan 430079, China\par
    \vspace{0.55em}
    \textsuperscript{1}\href{mailto:guoqing0117@163.com}{\texttt{guoqing0117@163.com}}%
    \qquad
    \textsuperscript{2}\href{mailto:ypu@ccnu.edu.cn}{\texttt{ypu@ccnu.edu.cn}}\par}
  \endgroup
  \vspace{0.65em}}
\makeatother

\begin{document}
\newcommand{\WLlink}[2]{\hyperref[wl:#1]{#2}}
\allowdisplaybreaks
\maketitle

\begin{abstract}
We study ground states of the Hamiltonian system
\[
 \begin{cases}
 -\Delta u+u=|v|^{p-1}v\log v^2 & \text{in }\mathbb{R}^N,\\
 -\Delta v+v=|u|^{q-1}u\log u^2 & \text{in }\mathbb{R}^N,
 \end{cases}
\]
where $N\ge1$ and $0<p\le q$.
For $N=1$ we give sufficient conditions for the existence of a
ground state when $pq>1$ and a necessary and sufficient condition
when $pq\le1$. For $N\ge2$ and $pq>1$ we obtain sufficient conditions
on $p$ and $q$ for the nonexistence of ground states.
For $N=1$ we also establish nondegeneracy and uniqueness under
suitable assumptions on $p$ and $q$, and determine which pairs
$1\le p\le q$ admit a positive ground state.
\end{abstract}

\setlength{\abovedisplayskip}{8.75pt plus 2pt minus 5pt}
\setlength{\belowdisplayskip}{\abovedisplayskip}

\section{Introduction}\label{sec:intro}

We consider the system
\begin{equation}\label{eq:main}
 \begin{cases}
 -\Delta u + u = f_p(v) &\text{in }\mathbb{R}^N,\\
 -\Delta v + v = f_q(u) &\text{in }\mathbb{R}^N,\\
 (u, v) \in H^1(\mathbb{R}^N)^2, & (u, v) \not\equiv (0, 0),
 \end{cases}
\end{equation}
where \(N \ge 1\),
\(p, q > 0\) and
\(f_r(t) = |t|^{r - 1}t\log t^2\)
for \(r > 0\).
Without loss of generality,
we assume \(p \le q\).

The nonlinearity \(f_p\) in \eqref{eq:main} arises in the study of tumor growth.
Maru\v{s}i\'c~\cite{Marusic} considered the generalized Gompertz law of
Maru\v{s}i\'c and Bajzer~\cite{MB} for the volume \(u(t) > 0\) of a tumor
spheroid. After rescaling time and volume, this law takes the form
\[
 u'(t) = -f_p(u(t)).
\]
Since \(f_p\) changes sign at \(1\), \(u\) increases to \(1\) if \(u(0) < 1\) and decreases
to \(1\) if \(u(0) > 1\).

The system \eqref{eq:main} itself arises when we look for standing waves
\((\psi, \varphi) = e^{it}(u, v)\) with real profiles \(u, v\) in the coupled
Schr\"odinger system
\[
 \begin{cases}
 i\partial_t\psi + \Delta\psi + f_p(\varphi) = 0,\\
 i\partial_t\varphi + \Delta\varphi + f_q(\psi) = 0.
 \end{cases}
\]
When \(p = q\), the choices \(\psi = \varphi\) and \(\psi = -\varphi\) give scalar
equations with opposite signs of the nonlinear term.
For \(p = q = 1\) and \(\psi = \varphi\) we recover the logarithmic Schr\"odinger
equation of Bia{\l}ynicki-Birula and Mycielski~\cite{BM76}
\[
 i\partial_t\varphi + \Delta\varphi + f_1(\varphi) = 0.
\]
For \(p = q = 3\) and \(\psi = -\varphi\) we obtain
\[
 i\partial_t\varphi + \Delta\varphi - f_3(\varphi) = 0.
\]
For \(N = 2\) this is, up to rescaling, the effective Gross--Pitaevskii
equation derived by Petrov and Astrakharchik~\cite{PA} for self-bound
droplets in a Bose--Bose mixture. The logarithm accounts for attraction
at low densities and repulsion at high densities.

We are interested in standing waves of least action at a fixed frequency,
without assuming \(u = v\) or \(u = -v\). The quantity
\(\operatorname{Re}\int_{\mathbb{R}^N}\psi\overline{\varphi}\,dx\)
is conserved for smooth, rapidly decaying solutions of the coupled
system. For standing waves this quantity reduces to the term
\(\int_{\mathbb{R}^N}uv\,dx\) in the action.

Let \(F_r(t) = \int_0^t f_r(s)\,ds\) for \(r > 0\).
By a solution of \eqref{eq:main} we mean a real-valued weak solution, with test
functions in \(C_c^\infty(\mathbb{R}^N)\), such that
\(F_q(u), F_p(v) \in L^1(\mathbb{R}^N)\). The action is given by
\[
 J(u, v) = \int_{\mathbb{R}^N}
 \big(\nabla u \cdot \nabla v + uv - F_q(u) - F_p(v)\big)\,dx.
\]
Varying \(v\) and \(u\) gives the first and second equations of \eqref{eq:main},
respectively. The quadratic part is positive on pairs \((w, w)\) and negative on
pairs \((-w, w)\) for \(w \ne 0\). We set
\begin{equation}\label{eq:action}
 \mathcal{J}_N(p, q) = \inf\{J(u, v)\mid (u, v)\text{ is a solution of }\eqref{eq:main}\}.
\end{equation}
A solution attaining this infimum is called a ground state.

For \(p = q\), the two choices of signs above lead to
\begin{equation}\label{eq:scalar-log}
 -\Delta w + w = f_p(w)\,\text{ in }\mathbb{R}^N
\end{equation}
for \((u, v) = (w, w)\) and to
\begin{equation*}\tag{\ref*{eq:scalar-log}\('\)}\label{eq:opposite}
 -\Delta z + z = -f_p(z)\,\text{ in }\mathbb{R}^N
\end{equation*}
for \((u, v) = (-z, z)\). When \(p = 1\), the Gaussian
\(w(x) = e^{\frac{N + 1 - |x|^2}{2}}\) solves \eqref{eq:scalar-log}.
The corresponding standing wave is the Gausson studied by
Bia{\l}ynicki-Birula and Mycielski~\cite{BM}. For \(N \ge 3\), d'Avenia,
Montefusco and Squassina~\cite{DMS} proved that \(w\) is nondegenerate
and that every positive solution of \eqref{eq:scalar-log} decaying at
infinity is a translate of \(w\). When \(N \ge 3\) and
\(1 < p < \frac{N + 2}{N - 2}\), the existence of a positive ground state of
\eqref{eq:scalar-log} follows from Berestycki and Lions~\cite{BL},
since \(f_p(t)/t \to 0\) as \(t \to 0\), \(f_p\) has subcritical growth
at infinity and \(2F_p(t) > t^2\) for \(t\) large enough.

Since \(F_p\) is even, \(J(w, w)\) is twice the action of \(w\) for
\eqref{eq:scalar-log}, while \(J(-z, z)\) is minus twice the action of \(z\) for
\eqref{eq:opposite}. Thus, if \(w\) is a ground state of \eqref{eq:scalar-log}, the
pair \((w, w)\) minimizes \(J\) among solutions with equal components.
Does it also minimize \(J\) among all solutions of \eqref{eq:main}?

For comparison, omitting the logarithms in \eqref{eq:scalar-log} and
\eqref{eq:main} gives the Lane--Emden equation and system with positive mass
\begin{equation}\label{eq:scalar-power}
 -\Delta w + w = |w|^{p - 1}w \,\text{ in }\mathbb{R}^N
\end{equation}
and
\begin{equation}\label{eq:system-power}
 -\Delta u + u = |v|^{p - 1}v,\, -\Delta v + v = |u|^{q - 1}u
 \,\text{ in }\mathbb{R}^N,
\end{equation}
respectively. For \(p = q\) the subcritical range is \(p > 1\) for \(N = 1, 2\) and
\(1 < p < \frac{N + 2}{N - 2}\) for \(N \ge 3\).
In this range Weinstein~\cite{W} obtained a positive ground state of
\eqref{eq:scalar-power}. By the symmetry result of Gidas, Ni and
Nirenberg~\cite{GNN} and the uniqueness result of Kwong~\cite{K}, the
positive \(H^1\) solution is unique up to translations. Chang, Gustafson,
Nakanishi and Tsai~\cite{CGNT} gave a direct proof of its nondegeneracy.

For general \(p, q\) the subcritical condition for \eqref{eq:system-power} is
\begin{equation}\label{eq:subcritical}
 p, q > 0,\, \frac{N - 2}{N} < \frac{1}{p + 1} + \frac{1}{q + 1} < 1.
\end{equation}
As recalled by Bonheure, Moreira dos Santos and Tavares~\cite{BMT},
under \eqref{eq:subcritical} the system \eqref{eq:system-power} has a
ground state and the components of every ground state have the same sign.
For \(p, q > 1\) in this range, An, Chern and Shi~\cite{ACS} proved
uniqueness of the positive \(H^1\) solution for \(N = 1\), and Cassani and
Romani~\cite{CR} proved uniqueness and nondegeneracy for \(N \ge 2\).
When \(p < 1\) the coefficient \(pv^{p - 1}\) in the linearized system is
singular at zero. Moreover, \eqref{eq:subcritical} allows arbitrarily
large \(q\) if \(N \ge 3\) and \((N - 2)p \le 2\), so that
\(H^1(\mathbb{R}^N)\) need not be contained in \(L^{q + 1}(\mathbb{R}^N)\).
Recently, the authors~\cite{GP} proved that for all \(N \ge 1\) and
throughout \eqref{eq:subcritical} the positive finite-energy solution
of \eqref{eq:system-power} is unique up to a common translation and is a
ground state. The translation derivatives span the kernel of the
linearized system.

If \(p = q\) and \eqref{eq:subcritical} holds, testing the difference of
the equations in \eqref{eq:system-power} with \(u - v\) gives
\[
 \|u - v\|_{H^1(\mathbb{R}^N)}^2
  = -\int_{\mathbb{R}^N}\big(|u|^{p - 1}u - |v|^{p - 1}v\big)(u - v)\,dx \le 0.
\]
Thus \(u = v\) for every \(H^1\) solution of \eqref{eq:system-power}, and \((w, w)\) is
a ground state of \eqref{eq:system-power} if and only if \(w\) is a ground state of
\eqref{eq:scalar-power}.

In \eqref{eq:main}, \(f_p\) decreases on \((0, T_p)\), where
\(T_r = e^{-1/r}\) for \(r > 0\). Hence
\((f_p(u) - f_p(v))(u - v) < 0\) for \(0 < u < v < T_p\),
and the same argument fails. In fact, equality of the exponents no
longer forces \(u = v\). Consider, for instance, \(N = 1\) and
\(p = q > 1\). For every such \(p\) the positive
ground state \(w\) of \eqref{eq:scalar-log} gives a positive solution
\((w, w)\) of the system. For \(p\) close enough to \(1\), however, the
system also has a solution \((-z, z)\) with \(z > 0\), and it is this
pair that minimizes \(J\). For \(p\) large enough, \((w, w)\) is a
ground state. When \(p < q\), a component of a ground state may itself
change sign.

\begin{figure}[H]
  \centering
  \includegraphics[width=\linewidth]{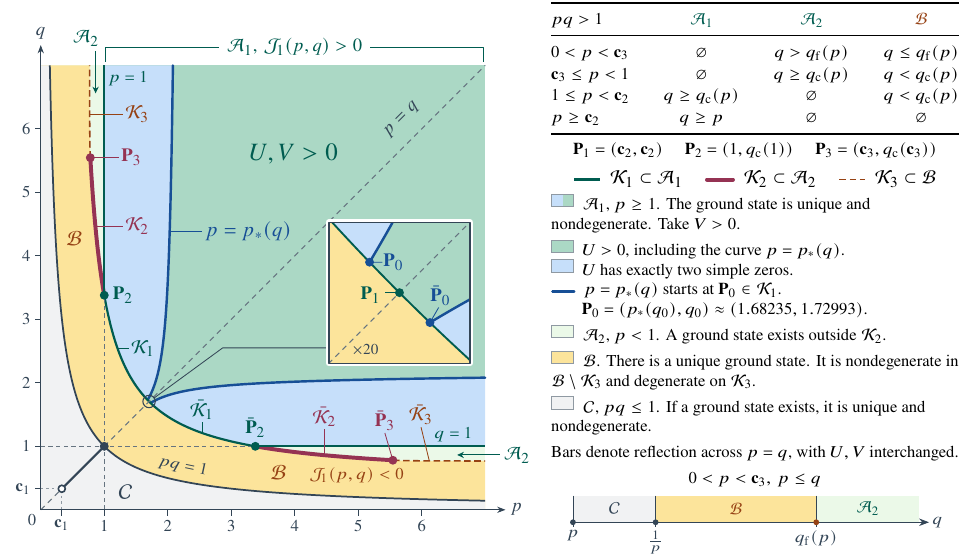}
  \caption{Ground states for $N=1$ and $0<p\le q$.
  We compute $p_*(q)$ numerically and show $\mathcal K_3$ schematically.}
  \label{fig:exponents}
\end{figure}

Figure~\ref{fig:exponents} gives our results on existence, nondegeneracy and
uniqueness of ground states for \(N = 1\).
Even within the range \(pq > 1\), which is precisely the subcritical range for
\eqref{eq:system-power} on the line, the least action \(\mathcal{J}_1(p, q)\) can
have either sign.

Consider first the segment of the diagonal from \((1, 1)\) to \(\mathbf{P}_1\) in
Figure~\ref{fig:exponents}. To see why its interior lies in the region
\(\mathcal{B}\) of negative least action, set \(W(u, v) = uv - F_q(u) - F_p(v)\).
For \(N = 1\), multiplying the equations in \eqref{eq:main} by \(v'\) and \(u'\),
respectively, and using the decay of \(u, v, u', v'\) at infinity, we obtain
\begin{equation}\label{eq:first}
 u'v' = W(u, v),\, J(u, v) = 2\int_{\mathbb{R}} u'v'\,dx.
\end{equation}
In particular, whenever both \((w, w)\) and \((-z, z)\) exist,
\[
 J(-z, z) = -2\int_{\mathbb{R}}|z'|^2\,dx < 0
  < 2\int_{\mathbb{R}}|w'|^2\,dx = J(w, w).
\]
This rules out \((w, w)\) as a ground state.

To locate \(\mathbf P_1\), we first determine when \((-z, z)\) exists.
For the scalar equations \eqref{eq:scalar-log} and \eqref{eq:opposite},
\eqref{eq:first} gives
\[
 (w')^2=w^2-2F_p(w),\qquad (z')^2=z^2+2F_p(z).
\]
The maximum of a positive decaying solution must be a simple zero
of the corresponding right hand side, since a double zero would
take infinite time to reach. For \(p > 1\), \(s^2 - 2F_p(s)\) has exactly
one positive zero, which is simple. Moreover, any zero of \(w\)
would give \(w' = 0\) and hence \(w\equiv0\) by uniqueness for the
initial value problem. Thus separation of variables gives, up to
translation and sign, a unique nontrivial solution \(w\).
For \(p > 1\) the second equation admits a positive decaying solution \(z\)
precisely when
\[
 \max_{s>0}\frac{-2F_p(s)}{s^2}=\frac{4e^{-2/(1+p)}}{p^2-1}>1 .
\]
When the maximum equals \(1\), the two positive zeros coincide.
This occurs at \(p = \mathbf c_2 > 1\). Similarly, \(s^2 - 2F_p(s)\) has
a positive double zero at \(p = \mathbf c_1 \in (0, 1)\). These two
exponents are the positive roots of
\[
               |p^2-1|e^{2/(1+p)}=4 .
\]
For \(\mathbf c_1 < p < 1\) the solution \(w\) reaches zero in finite time
and extends by zero to a solution with compact support. For
\(1 < p < \mathbf c_2\) both scalar solutions exist and \(J(-z, z) < 0\),
so the open segment from \((1, 1)\) to \(\mathbf P_1 = (\mathbf c_2, \mathbf c_2)\)
lies in \(\mathcal B\). As \(p \to \mathbf c_2^{-}\), the maximum \(z(0)\)
tends to the double zero \(a\) of \(s^2 + 2F_{\mathbf c_2}(s)\). Since
\(a = -f_{\mathbf c_2}(a)\), the centered solutions \((-z, z)\) converge
on compact intervals to the constant pair \((-a, a)\).

To follow the boundary of \(\mathcal{B}\) away from \(\mathbf{P}_1\),
we have to determine the sign of the integral in \eqref{eq:first}
when \(p < q\). Neither scalar reduction is then available, and \(u'v'\)
may change sign. Near the origin the sign of \(W\) depends on which
side of the hyperbola \(pq = 1\) we consider. In
\(\mathcal{C} = \{(p, q): 0 < p \le q, \,pq \le 1\}\) the origin is a
strict local minimum of \(W\). Indeed, \(|uv| \le |u|^{q + 1} + |v|^{p + 1}\)
if \(|u|, |v| < 1\) and \(-F_r(t)/t^{r + 1} \to \infty\) as \(t \to 0^{+}\)
for every \(r > 0\). Thus \(u'v' > 0\) whenever \(|u| + |v|\) is small and
nonzero. For \(pq > 1\), however, \(W(-a, b) < 0\) for small \(a, b > 0\)
satisfying \(a^{q + 1} = b^{p + 1}\). In this range we prove in
Section~\ref{sec:small} that every solution of \eqref{eq:main} for \(N = 1\) satisfies
\begin{equation}\label{eq:smallmax}
 J(u, v) < 0\, \Longleftrightarrow \,
 \min\{\|u\|_\infty, \|v\|_\infty\} \le 1
 \, \Longleftrightarrow \, uv < 0\,\text{ on }\mathbb{R}.
\end{equation}
Consequently, for \(0 < p \le q\) and \(pq > 1\), we have
\(\mathcal{J}_1(p, q) < 0\) if and only if \eqref{eq:main} has a solution
with \(u < 0 < v\) on \(\mathbb{R}\). We denote by \(\mathcal{B}\) the set of
such \((p, q)\) and by \(\mathcal{A}\) its complement in
\(\{(p, q):0 < p \le q,\ pq > 1\}\).

The behavior of \((-z, z)\) near \(\mathbf{P}_1\) suggests considering constant
solutions also for \(p < q\). Fix \(p\) and let \(q\) increase along solutions for which
\(-u\) and \(v\) are positive, even and decreasing on \((0, \infty)\).
If \((u, v)\) converges on compact intervals to a constant \((-a, b)\), \(a, b > 0\), we
obtain from \eqref{eq:main} and \eqref{eq:first} that
\begin{equation}\label{eq:constant}
 W(-a, b) = 0,\, a = -f_p(b),\, b = -f_q(a).
\end{equation}
For each \(0 < p \le \mathbf{c}_2\) there is exactly one
\(q = q_{\mathrm{c}}(p) \ge p\) with \(pq > 1\) for which \eqref{eq:constant} holds
with \(0 < a < 1\) and \(0 < b < T_p\). The function \(q_{\mathrm{c}}\) is strictly
decreasing and \(q_{\mathrm{c}}(\mathbf{c}_2) = \mathbf{c}_2\).

Which part of this curve belongs to the boundary of \(\mathcal{B}\)?
Let us compare \(a\) in \eqref{eq:constant} with the maximum point \(T_q\) of \(-f_q\)
on \((0, 1)\). There is a unique point
\(\mathbf{P}_3 = (\mathbf{c}_3, q_{\mathrm{c}}(\mathbf{c}_3))\),
\(0 < \mathbf{c}_3 < 1\), where \(a = T_q\).
The boundary follows \(q = q_{\mathrm{c}}(p)\) from \(\mathbf{P}_1\) to \(\mathbf{P}_3\)
(see Figure~\ref{fig:exponents}). On this arc \(a \le T_q\).
For fixed \(\mathbf{c}_3 \le p < \mathbf{c}_2\) the even solutions converge to
\((-a, b)\) on compact intervals as \(q \to q_{\mathrm{c}}(p)^{-}\).
At \(q = q_{\mathrm{c}}(p)\) there is no decaying solution with \(u < 0 < v\).

For \(0 < p < \mathbf{c}_3\) we have \(a > T_q\) at \(q = q_{\mathrm{c}}(p)\).
Now \(-f_q\) is decreasing near \(a\), and we show that no trajectory with \(-u, v\)
increasing can join \((0, 0)\) to \((-a, b)\).
The even solutions can be continued up to a largest exponent
\(q_{\mathrm{f}}(p) > q_{\mathrm{c}}(p)\).
At this point the curve turns back and the solution still decays at infinity and
has negative action.

The estimate \(f_p'(t) = O(|\log t|)\) as \(t \to 0^{+}\), used in our proofs of
nondegeneracy and uniqueness, holds precisely for \(p \ge 1\).
We set \(\mathcal{A}_1 = \mathcal{A} \cap \{p \ge 1\}\) and
\(\mathcal{A}_2 = \mathcal{A} \cap \{p < 1\}\).
The common boundary of \(\mathcal{A}\) and \(\mathcal{B}\) meets the line \(p = 1\) at
\(\mathbf{P}_2\) and consists of the three arcs
\[
 \begin{aligned}
  \mathcal{K}_1&= \{(p, q_{\mathrm{c}}(p)):1 \le p \le \mathbf{c}_2\}, &
  \mathcal{K}_2&= \{(p, q_{\mathrm{c}}(p)):\mathbf{c}_3 \le p < 1\}, &
  \mathcal{K}_3&= \{(p, q_{\mathrm{f}}(p)):0 < p < \mathbf{c}_3\}.
 \end{aligned}
\]
Notice that \(\mathcal{K}_1 \cup \mathcal{K}_2 \subset \mathcal{A}\) and
\(\mathcal{K}_3 \subset \mathcal{B}\).

\medskip
\noindent\textbf{Existence of ground states.}\enspace
We first study the existence of ground states for \(N = 1\).

\begin{theorem}\label{thm:exist}
Let $N=1$ and $0<p\le q$. Outside $\mathcal K_2$ the existence of a
solution of \eqref{eq:main} implies the existence of a ground state.

\smallskip\noindent
\textup{(i)} Let $(p,q)\in\mathcal A$. A ground state exists if $(p,q)\notin\mathcal K_2$.
Whenever a ground state $(U,V)$ exists, $\mathcal J_1(p,q)>0$.
Suppose first that $(p,q)\in\mathcal A_1$. We may take $V>0$.
There is a unique $C^1$ curve
$p=p_*(q)$, $q\ge q_0$, with $\mathbf P_0=(p_*(q_0),q_0)\in\mathcal K_1$
and $p_*'(q)>0$, such that $U$ has exactly two simple zeros if
$q\ge q_0$ and $p<p_*(q)$, and $U>0$ otherwise. We have
$\mathbf c_2<q_0<q_{\mathrm c}(\frac{3}{2})$ and
$\frac{3}{2}<p_*(q)<q$.
If $(p,q)\in\mathcal A_2$ and $(u,v)$ solves \eqref{eq:main},
then at least one of the components changes sign.

\smallskip\noindent
\textup{(ii)} In $\mathcal B$ there is a ground state $(U,V)$ and
$\mathcal J_1(p,q)<0$. We may take $U<0<V$ with $-U$ and $V$ even
and strictly decreasing on $(0,\infty)$.

\smallskip\noindent
\textup{(iii)} In $\mathcal C$ a ground state exists if and only if
the equations in \eqref{eq:main} have a solution $(u,v)\in H^1((-\infty,0])^2$
with $(u,v,u',v')(0)\ne0$ and
\[
       (u,v)(0)=(0,0)\,\text{ or }\, (u',v')(0)=(0,0).
\]
In this case $\mathcal J_1(p,q)>0$. If $p<q$, both components of every
ground state change sign. If $p=q\le1$, a ground state exists if and
only if $p>\mathbf c_1$. We may then take $U=V\ge0$, with compact support
for $p<1$ and $U=V=e^{1-\frac{x^2}{2}}$ for $p=1$.
\end{theorem}

For instance, let \(0 < p < \mathbf{c}_3\) and vary \(q\) (see the lower right panel
of Figure~\ref{fig:exponents}). For \(p < q \le \frac{1}{p}\), both components of a
ground state, if it exists, change sign.
For \(q > \frac{1}{p}\), there is always a ground state.
Its components have opposite signs on \(\mathbb{R}\) if \(q \le q_{\mathrm{f}}(p)\),
whereas for \(q > q_{\mathrm{f}}(p)\) at least one component of every solution
changes sign. Recall that for \eqref{eq:system-power} the components of a ground
state have the same sign for all \(q > \frac{1}{p}\).

In \(\mathcal A_1\) take the ground state \((U, V)\) even with \(V > 0\).
For \(p > 1\) we have \(U > 0\) if and only if
\(\lim_{r \to \infty}\frac{U(r)}{V(r)} \ge 0\).
The limit vanishes precisely when \(q \ge q_0\) and \(p = p_*(q)\).
For fixed \(q > q_0\) the two zeros of \(U\) tend to \(-\infty\) and \(+\infty\),
respectively, as \(p \to p_*(q)^{-}\) (see Section~\ref{sec:threshold}).

\begin{remark}
On \(\mathcal{K}_2\) we have \(W(-a, b) = W(0, 0) = 0\).
Thus \eqref{eq:first} does not prevent a minimizing sequence from staying close to
\((-a, b)\) on arbitrarily long intervals.
On \(\mathcal{K}_1\) the same difficulty occurs, but it suffices to minimize over
the solutions for which \(\{|v| > 1\}\) is an interval.
Taking \(\max v > 1\), we have by \eqref{eq:tight} that \(u \ge -a + \delta\) for some
\(\delta > 0\) independent of the solution in the sequence.
This excludes \((-a, b)\) as a limit. The existence on \(\mathcal{K}_2\) remains open.
\end{remark}

For \((p, q) \in \mathcal{C}\) the trajectory on each connected component of
\(\{(u, v, u', v') \ne 0\}\) is unique up to translation and a simultaneous change
of sign. By reflection we find that on each such interval \(u\) and \(v\)
are both odd or both even with respect to the same point.
Conversely, the two conditions at \(0\) in Theorem~\ref{thm:exist}\,\textup{(iii)}
allow us to extend \((u, v)\) by odd and even reflection, respectively.
When \(p = q = 1\), every solution is a translate of the Gaussian in \textup{(iii)}
or of its negative.

We next consider the case \(N \ge 2\). Is \(\mathcal{J}_N(p, q)\) still finite for
\((p, q) \in \mathcal{B}\)? Even for radial solutions, in place of the first
identity in \eqref{eq:first} we have
\[
 \frac{d}{dr}\big(u'v' - W(u, v)\big) = -\frac{2(N - 1)}{r}\,u'v',\quad r > 0,
\]
where the right hand side may change sign.
Our minimax argument for \(-J\) in the radial case requires \(W(f_p(t), t) > 0\) for
some \(0 < t < T_p\). By Lemma~\ref{lm:qcurve} this is equivalent in \(\mathcal{B}\)
to \(q < q_{\mathrm{c}}(p)\). Thus, for \(p < \mathbf{c}_3\) we have to exclude the
part \(q_{\mathrm{c}}(p) \le q \le q_{\mathrm{f}}(p)\) of \(\mathcal{B}\).
Put
\begin{equation}\label{eq:Y}
 \widetilde{\mathcal{B}} := \{(p, q) \in \mathcal{B}:q < q_{\mathrm{c}}(p)\}
  = \left\{(p, q):0 < p \le q,\ p < \mathbf{c}_2,\ \frac{1}{p} < q < q_{\mathrm{c}}(p)\right\}.
\end{equation}

\begin{theorem}\label{thm:higher}
Let $N\ge2$ and $(p,q)\in\widetilde{\mathcal B}$. Then there are radial solutions
$(u_k,v_k)$ of \eqref{eq:main} such that
$\|v_k\|_\infty\le\frac{2}{eq}$ and $J(u_k,v_k)\to-\infty$.
Consequently $\mathcal J_N(p,q)=-\infty$ and there is no ground state.
\end{theorem}

\begin{remark}
For every \((p, q) \in \widetilde{\mathcal{B}}\) the two theorems give
\[
 -\infty < \mathcal{J}_1(p, q) < 0,\qquad
 \mathcal{J}_N(p, q) = -\infty\quad\text{for every }N \ge 2.
\]
In particular, let \(N \ge 3\) and
\(1 < p = q < \min\{\mathbf{c}_2, \frac{N + 2}{N - 2}\}\).
For these same exponents both the scalar logarithmic equation
\eqref{eq:scalar-log} and the pure power system \eqref{eq:system-power} have
positive ground states. The scalar ground state \(w\) still yields a positive
solution \((w, w)\) of \eqref{eq:main}, although the action of \eqref{eq:main} is
unbounded from below even among radial solutions.

Observe also that if \(N \ge 8\) and \(1 \le p \le q\), assumption
\eqref{eq:subcritical} alone implies the nonexistence of a ground state.
In fact, \(\frac{N - 2}{N} \ge \frac{3}{4}\), while by \eqref{eq:tangent}
\[
 \frac{1}{p + 1} + \frac{1}{q + 1} \le \frac{2}{1 + \mathbf{c}_2}
  < \frac{3}{4}\quad\text{for }(p, q) \in \mathcal{A}_1.
\]
Thus \((p, q) \in \mathcal{B}\) and, as \(p \ge 1\),
\((p, q) \in \widetilde{\mathcal{B}}\). The conclusion follows from
Theorem~\ref{thm:higher}.
\end{remark}

\medskip
\noindent\textbf{Nondegeneracy and uniqueness.}\enspace
Let \(N = 1\). For a ground state \((U, V)\) we denote by \(\ker L_{U, V}\) the set of
all \((\phi, \psi) \in H^1(\mathbb{R})^2\) satisfying in the sense of distributions
\[
 -\phi'' + \phi = f_p'(V)\psi,\, -\psi'' + \psi = f_q'(U)\phi.
\]
We require \(f_p'(V)\psi, f_q'(U)\phi \in L^1_{\rm loc}(\mathbb{R})\) and set these
products equal to zero on \(\{V = 0\}\) and \(\{U = 0\}\), respectively.
For \(pq < 1\) we also require \(\phi = \psi = 0\) on every open interval where
\(U = V = 0\). The ground state is nondegenerate if
\(\ker L_{U, V} = \mathbb{R}(U', V')\).

\begin{theorem}\label{thm:kernel}
Let $N=1$. For every ground state $(U,V)$,
$\mathbb{R}(U',V')\subseteq\ker L_{U,V}$ and $\dim\ker L_{U,V}\le2$.
For $(p,q)\in\mathcal A_1\cup\mathcal B\cup\mathcal C$, $(U,V)$
is nondegenerate if and only if $(p,q)\notin\mathcal K_3$.
Moreover, $\ker L_{U,V}\subset H^2(\mathbb{R})^2$ for $(p,q)\in\mathcal A_1\cup\mathcal B$.
On $\mathcal K_3$, with $U,V$ even as in Theorem~\ref{thm:exist}\,\textup{(ii)},
$\ker L_{U,V}$ is spanned by $(U',V')$ and $(\phi,\psi)$, where
$(\phi,\psi)\ne(0,0)$ and both $\phi$ and $\psi$ are even.
\end{theorem}

To see how the even solution of the linearized system arises, fix
\(0 < p < \mathbf c_3\) and use \(s = -U(0)\) to parametrize the even
solutions near the turning point. We prove that \(q = q(s)\) satisfies
\(q'(s) = 0\) and \(q''(s) < 0\) at \(q(s) = q_{\mathrm f}(p)\). Differentiation
with respect to \(s\) then gives an even element of the kernel with
\(\partial_s U(0) = -1\), independent of \((U', V')\). The function
\(q_{\mathrm f}\) is real analytic and \(q_{\mathrm f}(p) \to q_{\mathrm c}(\mathbf c_3)\)
as \(p \to \mathbf c_3^{-}\).

Can two distinct solutions attain the same least action? For
\(p < \mathbf c_3\) and \(q\) just below \(q_{\mathrm f}(p)\), two distinct
solutions with \(u < 0 < v\) coexist. To distinguish them we compare their
actions by varying the value of \(-u\) at the first critical point
of \(v\) encountered from \(-\infty\). For \(pq < 1\) multiplicity has a
different origin. Every ground state has compact support, and the sum
of two translates with disjoint supports is again a solution. Its
action is twice the positive minimum. We count ground states up to
translations and a simultaneous change of sign.

\begin{theorem}\label{thm:unique}
Let $N=1$ and $(p,q)\in\mathcal A_1\cup\mathcal B\cup\mathcal C$.
Then \eqref{eq:main} has at most one ground state.
\end{theorem}

On \(\mathcal{K}_3\) the ground state is thus unique and degenerate.
For \(1 \le p \le q\) there is a unique nondegenerate ground state for
\(N = 1\), including on the curve \(p = p_*(q)\).
We can now settle the question raised for \eqref{eq:scalar-log}.
If \(p = q > 1\) and \((U, V)\) is a ground state, so is \((V, U)\).
By Theorem~\ref{thm:unique}, \((V, U) = \pm (U, V)(\cdot - h)\) for some
\(h \in \mathbb{R}\). Applying this equality twice gives
\((U, V)(x) = (U, V)(x - 2h)\), so decay forces \(h = 0\).
By Theorem~\ref{thm:exist} and \eqref{eq:first},
\[
 U = -V\quad\text{if }1 < p < \mathbf{c}_2,\qquad
 U = V\quad\text{if }p \ge \mathbf{c}_2.
\]
At \(p = q = 1\) the two components of the Gaussian ground state are
equal. This equality is lost as soon as the common exponent increases
from \(1\) and is recovered at \(\mathbf{P}_1\). Thus for \(p = q > 1\)
the positive ground state \(w\) of \eqref{eq:scalar-log} gives a ground
state \((w, w)\) of \eqref{eq:main} if and only if \(p \ge \mathbf{c}_2\).
Here the reduction to a scalar equation follows from uniqueness of the
ground state, whereas for \eqref{eq:system-power} it holds for every
solution by monotonicity.

After the preliminaries in Section~\ref{sec:preliminaries}, we prove
the results for \(N = 1\) together in each region of Figure~\ref{fig:exponents}.
Section~\ref{sec:low} treats \(pq \le 1\). For \(pq > 1\) we prove
\eqref{eq:smallmax} in Section~\ref{sec:small}. In Section~\ref{sec:negative}
we compare the actions of solutions with opposite signs and determine
the boundary of \(\mathcal B\). Section~\ref{sec:positive} treats existence
in \(\mathcal A \setminus \mathcal K_2\). Section~\ref{sec:minimax} is devoted
to the proof of Theorem~\ref{thm:higher} for \(N \ge 2\).

The comparison of actions in Section~\ref{sec:orderproof} allows us to restrict
minimization in \(\mathcal A_1\) to solutions for which \(\{|v| > 1\}\) is an interval.
In Section~\ref{sec:comparison} we prove that every such solution is nondegenerate
and deduce uniqueness by continuation from \(p = q\).
In Section~\ref{sec:threshold} we determine \(p_*(q)\) by differentiating
\eqref{eq:main}. When \(U > 0\), we use the linearized system and
\eqref{eq:positive-test} to show that the partial derivatives of
\(\lim_{r \to \infty}\frac{U(r)}{V(r)}\) with respect to \(p\) and \(q\) are
positive and negative, respectively.
Appendix~\ref{sec:arith} gives the computer-assisted verification of
the comparison inequalities used in Section~\ref{sec:comparison}.

\section{Preliminaries}\label{sec:preliminaries}

\subsection{The initial value problem}\label{sec:ivp}
Let \(N = 1\). We call a pair \((u, v)\) satisfying the equations in
\eqref{eq:main} on an interval a trajectory. For a trajectory in
\(H^1(\mathbb{R})^2\), both components are of class \(C^2\) and tend to
zero at infinity, together with their first derivatives, since
\(u'', v''\) are bounded. As \(u'v' - W(u, v)\) is constant, we obtain
\(F_q(u) + F_p(v) = uv - u'v' \in L^1(\mathbb{R})\).
Both terms on the left are nonpositive near infinity, so each is
integrable. This proves \eqref{eq:first}.

We shall use uniqueness for the initial value problem at any point where
\((u, v, u', v') \ne 0\), both for trajectories with \(u'v' = W(u, v)\)
and for the linearized system with locally integrable right hand sides.
We need only consider a zero of \(u\) or \(v\). For bounded \(w, z\)
with \(z \ne 0\) we have
\[
 |f_r(w) - f_r(z)| \le C\big(1 + |z|^{r - 1}(1 + |\log|z||)\big)|w - z|
\]
by the mean value theorem if \(|w - z| \le |z|/2\) and by estimating
the terms separately otherwise. The coefficient is locally integrable
at a simple zero. Hence Gronwall's inequality gives uniqueness unless
one component and its derivative vanish at the initial point.

Suppose \(u(0) = u'(0) = 0\). Let \((\phi, \psi)\) be the difference of
two trajectories or a solution of the linearized system, with
\((\phi, \psi, \phi', \psi')(0) = 0\) in either case. Integrating the second
equation, we obtain
\[
 |\psi(t)| \le C\int_0^t(t - s)
 \big(1 + |u(s)|^{q - 1}(1 + |\log |u(s)||)\big)|\phi(s)|\,ds
                     \qquad(0 < t\ll 1).
\]
If \(v(0) \ne 0\), then \(F_p(v(0)) = 0\) by the first integral, whence
\(u''(0) = -f_p(v(0)) \ne 0\). Thus \(|u(t)| \ge ct^2\), while
\(|\phi(t)| \le Ct^2\sup_{[0, t]}|\psi|\) by the first equation.
If \(v(0) = 0\), then \(v'(0) \ne 0\). In this case
\(u(t) = -\int_0^t\sinh(t - s)f_p(v(s))\,ds, \,u'(t) \ne 0 \qquad(0 < t\ll 1)\),
and the simple zero of \(v\) gives
\[
 c t^{p + 2}|\log t| \le |u(t)| \le C t^{p + 2}|\log t|,
 \qquad |\phi(t)| \le Ct^{p + 1}(1 + |\log t|)\sup_{[0,t]}|\psi|.
\]
Since \(p + 1 + (p + 2)(q - 1) = (p + 2)q - 1 > -1\), in both cases
substitution in the estimate for \(\psi\) gives
\(\sup_{[0, t]}|\psi| \le o(1)\sup_{[0, t]}|\psi|\) as \(t \to 0^{+}\).
The proof for \(t < 0\) or \(v(0) = v'(0) = 0\) is the same.

Put \(g_r = -f_r\), \(G_r = -F_r\), \(b_r = g_r(T_r)\) and \(h_r = e^{1/(1 + r)}\). Then
\begin{equation}\label{eq:primitive}
 F_r(t) = \frac{tf_r(t)}{1 + r} - \frac{2|t|^{1 + r}}{(1 + r)^2},
 \qquad b_r = \frac{2}{er},\qquad F_r(h_r) = 0.
\end{equation}
For \(t > 0\), \(F_r(t)\) increases with \(r\) from \(F_0(t) = 2t(\log t - 1)\), since
\(\partial_r f_r(t) = 2t^r\log^2t\). Also \(g_r\) increases from \(0\) to \(b_r\) on \([0, T_r]\).

With \(X = -u\), \(Y = v\) and \(D(x, y) = W(-x, y) = G_q(x) + G_p(y) - xy\),
\eqref{eq:main} and \eqref{eq:first} become
\begin{equation}\label{eq:opp}
   -X'' + X = g_p(Y),\quad -Y'' + Y = g_q(X),\quad
   X'Y' = -D(X, Y),\quad J = -2\int_{\mathbb{R}} X'Y'\,dt.
\end{equation}

\subsection{Constant solutions}\label{sec:curves}
Let \(Z_r\) be the inverse of \(g_r\) on \([0, T_r]\) and
\(K_r(x) = \int_0^x Z_r(s)\,ds\) for \(0 \le x \le b_r\).
Since \(D_y(x, y) = g_p(y) - x\), we obtain by integration by parts
\begin{equation}\label{eq:minpot}
 H(x) := \min_{0 \le y \le T_p}D(x, y) = D(x, Z_p(x)) = G_q(x) - K_p(x),
 \quad 0 \le x \le b_p.
\end{equation}
Thus \(H' = g_q - Z_p\) and \eqref{eq:constant} with \(0 < b < T_p\) is equivalent to
\(0 < a < b_p\), \(b = Z_p(a)\) and \(H(a) = H'(a) = 0\).
For \(j = p, q\) put \(\bar{g}_j(s) = g_j(\min\{s, T_j\})\), \(s \ge 0\), and let
\(\widehat{H}(x) = \int_0^x\bar{g}_q(s)\,ds - K_p(x)\).

\begin{lemma}\label{lm:qcurve}
Suppose \(0 < p \le q\) and \(pq > 1\). Then \(\max H > 0\) if and only if
\(p < \mathbf{c}_2\) and \(q < q_{\mathrm{c}}(p)\).
At \(q = q_{\mathrm{c}}(p)\) the only positive zero of \(H\) is \(a\), where \((a, b)\)
satisfies \eqref{eq:constant} with \(0 < a < 1\), \(0 < b < T_p\).
We have \(H''(a) < 0\), \(q_{\mathrm{c}}' < 0\) and
\[
   a \le T_{q_{\mathrm{c}}(p)}\ \Longleftrightarrow \ p \ge \mathbf{c}_3,\qquad
   a = T_{q_{\mathrm{c}}(p)}\ \Longleftrightarrow \ p = \mathbf{c}_3.
\]
For \(p \ge \mathbf{c}_3\) the same criterion holds for \(\max\widehat{H} > 0\).
For \(0 < p < \mathbf{c}_3\) we have \(\max\widehat{H} > 0\) if and only if
\(q < \widehat{q}_{\mathrm{c}}(p)\), where \(\widehat{q}_{\mathrm{c}}(p) > q_{\mathrm{c}}(p)\).
\end{lemma}

\begin{proof}
Since \(H\) is decreasing for \(1 < x \le b_p\), it suffices to consider the maximum
of \(G_q(x)/K_p(x)\) for \(0 < x \le \min(1, b_p)\).
The quotient tends to zero as \(x \to 0^{+}\), locally uniformly in \(pq > 1\), since
\[
 c(x/|\log x|)^{1/p} \le Z_p(x) \le C(x/|\log x|)^{1/p}
 \quad(0 < x\ll1).
\]
In particular \(H < 0\) near \(0\). For fixed \(p\) the maximum is continuous and
strictly decreasing in \(q > 1/p\). It tends to infinity as \(q \to (1/p)^{+}\),
since \(G_{1/p}/K_p\) is unbounded near zero, and to zero as \(q \to \infty\),
by comparison near zero with a fixed \(q_1 > 1/p\). For fixed \(q\) it decreases
strictly with \(p\), since \(Z_p\) increases and \(b_p\) decreases.

To exclude a maximum equal to \(1\) at the right endpoint, we first prove that
\(b_q \ge T_p\) implies
\begin{equation}\label{eq:Tpositive}
                     T_q \le b_p,\qquad G_q(T_q) > K_p(T_q).
\end{equation}
Suppose first that \(p \ge 2/e\). Since \(p \le q \le 2e^{1/p - 1}\), \(p < 3/2\) and
\(q < 3\). If \(p \le 1\), then \(b_p \ge 2/e > e^{-1/3} > T_q\).
If \(p > 1\), we have
\(\log(b_p/T_q) - \log(b_q/T_p) = \int_p^q (s - 1)s^{-2}ds \ge 0\).
Moreover,
\[
 \frac{G_q(T_q)}{T_q b_q} = \frac{2q + 1}{(q + 1)^2} \ge \frac{7}{16} >
 \frac{9}{25} \ge \frac{K_p(b_p)}{b_p b_q} \ge \frac{K_p(T_q)}{T_q b_q},
\]
where we have used \(K_p(b_p)/b_p = T_p p^2/(1 + p)^2\) and the convexity of \(K_p\).
For \(1/2 \le p < 2/e\), we have \(b_p > 1\) and \(q \le 2e < 6\), and it suffices to
use \((2q + 1)/(q + 1)^2 > 1/4 > p^2/(1 + p)^2\) in the preceding inequalities.
Finally, if \(p < 1/2\), then \(g_p(T_p^2) = 4/(pe^2) > 1\) and \(q > 2\).
Hence \(K_p(T_q)/T_q < T_p^2 \le b_q^2 < G_q(T_q)/T_q\), proving
\eqref{eq:Tpositive}.

If the maximum is \(1\), then \(b_q < T_p\) by \eqref{eq:Tpositive}.
Thus \(H' < 0\) at \(\min(1, b_p)\) and \(H(a) = H'(a) = 0\) at some interior
point \(a\). To prove uniqueness, note that
\[
 \frac{d\log(g_q(x)/Z_p(x))}{d\log x}
  = q - \frac{1}{|\log x|} - \frac{1}{p - 1/|\log Z_p(x)|}
\]
is strictly decreasing in \((0, \min(1, b_p))\).
Thus \(g_q/Z_p\) crosses \(1\) at most twice.
Since \(H < 0\) near \(0\), any positive zero \(a\) of \(H\) with \(H'(a) = 0\) is the
unique interior maximum and \(H''(a) < 0\).
Conversely, such a zero gives \(\max G_q/K_p = 1\).

At \(p = q = \mathbf{c}_2\) we have \(a = b = e^{-2/(\mathbf{c}_2^2 - 1)}\).
Thus \(\max(G_q/K_p) = 1\) has a unique solution \(q = q_{\mathrm{c}}(p) \ge p\)
precisely for \(0 < p \le \mathbf{c}_2\).
As \(H''(a) < 0\) and \(\partial_q H(a) < 0\), \(q_{\mathrm{c}}\) is real analytic by
the implicit function theorem. Since \(D_x(a, b) = D_y(a, b) = 0\), differentiating
\(D(a, b) = 0\) gives \(q_{\mathrm{c}}' = -\frac{\partial_p D}{\partial_q D} < 0\).

The maximum of \((\widehat{H} + K_p)/K_p\) on \((0, b_p]\) has the same
monotonicity and limits. The
logarithmic derivative of \(\bar{g}_q/Z_p\) is given by the above formula
with \(q - 1/|\log x|\) replaced by zero when \(x > T_q\). Hence the set
where \(\widehat{H}' = \bar{g}_q - Z_p > 0\) is an interval if nonempty.
At \(q = q_{\mathrm{c}}(p)\) we have \(b_q < T_p\),
hence \(\widehat{H}'(b_p) < 0\). If \(a \le T_q\), then \(a\) is still a local maximum
and \(\max\widehat{H} = 0\). If \(a > T_q\), then \(\widehat{H}(a) > H(a) = 0\).
For \(p > \mathbf{c}_2\) we compare with \(p = q = \mathbf{c}_2\).

It remains to determine when \(a = T_q\). Put \(t = -\log b\), \(s = -\log a\)
and \(\tau = 1/q\). If \(p = 1\), then \(s = t - \log(2t)\) and
\(q = (t + \log(2s))/s\). As \(t\) increases from \(55/34\) to \(13/8\),
\(D(e^{-s}, e^{-t})\) changes sign from positive to negative, while \(q\)
increases and \(27/8 < q < 7/2\). Thus \(27/8 < q_{\mathrm{c}}(1) < 7/2\) and
\(a < T_{q_{\mathrm{c}}(1)}\).

If \(a = T_q\), then \(b = b_q < T_p\) and \(g_p(b_q) = T_q\). With
\(\ell = 1 + \log(q/2)\) we get \(p = (\log(2\ell) + \tau)/\ell\) and
\begin{equation}\label{eq:Eroot}
 \log(2\ell) + \tau - 1 + \frac{1}{1 + \ell + \log(2\ell) + \tau}
                             -\ell(2\tau + \tau^2) = 0.
\end{equation}
We claim that \(q > 5\) whenever \(a \ge T_q\). Indeed \(s \le \tau\),
\(t > 1/p > 1/2\) and \(pt = \log(2t) + s\). By \eqref{eq:primitive} and \(D(a, b) = 0\),
\[
 (1 + \tau)^2t \le (1 + p)t - 1 + \frac{1}{1 + (1 + p)t}
 < t + \log(2t) + \tau - 1 + \frac{1}{t + 2}.
\]
If \(\tau \ge 1/5\), then \(\log(2t) + 1/(t + 2) > (2\tau + \tau^2)t + 1 - \tau
\ge 11t/25 + 4/5\), contrary to the upper bound given by the tangent at \(t = 2\)
to the concave function on the left. Thus \(\ell > 3/2\) and \(p < 1\) at an intersection.
The derivative of the left-hand side of \eqref{eq:Eroot} with respect to \(\log q\)
is
\[
 \ell^{-1} + (2\ell - 3)\tau + (2\ell - 1)\tau^2
       -\frac{1 + \ell^{-1} - \tau}{(1 + \ell + \log(2\ell) + \tau)^2} > 0.
\]
The left-hand side of \eqref{eq:Eroot} changes sign between \(q = 277/50\) and
\(111/20\), giving \(39/50 < \mathbf{c}_3 < 79/100\).
Since \(\partial_p g_p(b_q) \ne 0\) and the root of \eqref{eq:Eroot} is simple,
the gradients of \(D(T_q, b_q)\) and \(g_p(b_q) - T_q\) in \(p, q\) are linearly
independent. At the intersection, along \(q = q_{\mathrm{c}}(p)\), the derivative
of \(D(T_q, b_q)\) vanishes since \(D_x = D_y = 0\). Thus
\((a - T_q)' = (g_p(b_q) - T_q)' \ne 0\), where we used \(g_q'(T_q) = 0\).
\end{proof}

For \((p, q) \in \mathcal{A}_1\) we have
\begin{equation}\label{eq:tangent}
 \frac{1}{p + 1} + \frac{1}{q + 1} \le \frac{2}{\mathbf{c}_2 + 1} < \frac{37}{50}.
\end{equation}
Indeed \(63/37 < \mathbf{c}_2 < 12/7\) by
\((\mathbf{c}_2^2 - 1)e^{2/(1 + \mathbf{c}_2)} = 4\).
For \(p \ge \mathbf{c}_2\) we use \(q \ge p\). If \(1 \le p < \mathbf{c}_2\), then
\(q \ge q_{\mathrm{c}}(p)\) by Section~\ref{sec:negative}, so it suffices to take
\(q = q_{\mathrm{c}}(p)\). Put \(T = -(1 + p)\log b\), \(Z = -(1 + q)\log a\).
We have \(a > b\), since otherwise \(b = g_q(a) \le g_q(b) < g_p(b) = a\).
Thus \(T - Z = \log(\log b/\log a) > 0\) by \eqref{eq:constant}.
Also \(TZ > (1 + 1/p)(1 + 1/q) > 2\) since \(b < T_p\), \(a \le T_q\),
\(p < 7/4\) and \(q < 7/2\). By \eqref{eq:constant} and \eqref{eq:primitive},
\((1 + p)^2\partial_p D(a, b) = -ab(T + 2 + 2/T)\), and similarly for \(q\).
Hence
\[
 (1 + p)^2\frac{d}{dp}\left(\frac{1}{1 + p} + \frac{1}{1 + q}\right)
 = \frac{(T - Z)(1 - 2/(TZ))}{Z + 2 + 2/Z} > 0.
\]
Now \eqref{eq:tangent} follows from \(q_{\mathrm{c}}(\mathbf{c}_2) = \mathbf{c}_2\).

\subsection{Decay and comparison}\label{sec:radtest}

Let \(N \ge 1\) and \(pq > 1\). To estimate the decay of \(X, Y\), choose
\begin{equation}\label{eq:alphabeta}
 0 < \alpha < \min(1, p),\qquad 1 < \beta < q,\qquad 1/\alpha < d < \beta.
\end{equation}
Near zero \(|g_p(Y)| \le C|Y|^\alpha\) and \(|g_q(X)| \le C|X|^\beta\).
By Kato's inequality,
\[
 (-\Delta + 1)(|X|^d + |Y|) \le -(d - 1)|X|^d + Cd|X|^{d - 1}|Y|^\alpha + C|X|^\beta.
\]
By Young's inequality the middle term is bounded by
\(\frac{d - 1}{2}|X|^d + C|Y|^{\alpha d}\).
Since \(\alpha d > 1\) and \(\beta > d\), we get
\begin{equation}\label{eq:smalltail}
  (-\Delta + 1/2)(|X|^d + |Y|) \le 0
         \quad\text{where } |X| + |Y| \le \delta
\end{equation}
for \(\delta > 0\) small enough. If \(|X| + |Y| \le \delta\) on \(1 \le a < r < b\),
comparison with a multiple of \(e^{-\mu(r - a)} + e^{-\mu(b - r)}\) for \(\mu > 0\)
small gives exponential decay from the two endpoints.
On \(r > a\) we let \(b \to \infty\). The same conclusion holds for the first
derivatives by interior estimates on unit balls, possibly with a smaller exponent.

When \(N = 1\) we also need the leading term of \(v\). Put \(r = |t|\) at
either end where \(u, v \to 0\). Given \(0 < \mu < \min(1, p)\), choose
\(\alpha > \max(\mu, 1/q)\) and \(d < 1/\mu\) in \eqref{eq:alphabeta}.
With \(\delta\) small enough, we may replace \(1/2\) by \((\mu d)^2\) in
\eqref{eq:smalltail}. Comparison with \(Ce^{-\mu d r}\) gives
\(|u|^d+|v| = O(e^{-\mu d r})\). Using \(\alpha d > 1\) in the equations
and integrating the resulting bounds for \(u'', v''\), we obtain
\begin{equation}\label{eq:exp}
 \sum_{i = 0}^2(|u^{(i)}| + |v^{(i)}|) = O(e^{-\mu r}).
\end{equation}
Choose \(\mu > 1/q\), so \(f_q(u) = O(e^{-(1 + c)r})\) for some \(c > 0\). Since
\[
 (e^r v)_r=e^r(v+v_r)=e^{2r}\int_r^\infty e^{-s}f_q(u(s))\,ds=O(e^{-cr}),
\]
we obtain, with \(A\) depending on the end,
\begin{equation}\label{eq:leading}
       (v, v_r) = Ae^{-r}(1, -1) + O(e^{-(1 + c)r}).
\end{equation}
The estimates are locally uniform in the exponents for bounded families
tending uniformly to zero. If \(p > 1\), the proof of \eqref{eq:leading}
applies to \(u\) as well, with a possibly different coefficient.
If \(p = 1\), by \eqref{eq:leading},
\[
 f_1(v)=(-2Ar+O(1))e^{-r},\qquad
 (e^r u)_r=e^{2r}\int_r^\infty e^{-s}f_1(v(s))\,ds=-Ar+O(1).
\]
This holds also when \(A = 0\). It follows that
\begin{equation}\label{eq:resonance}
             e^r(u, u_r) = \tfrac{1}{2} Ar^2(-1, 1) + O(1 + r).
\end{equation}

\begin{lemma}\label{lm:radmax}
Let \(h\) be continuous and odd, with \(th(t) \ge 0\).
Any bounded classical radial solution of
\[
       -\Delta X + X = h(Y),\qquad -\Delta Y + Y = g_q(X)
\]
satisfies \(\|Y\|_\infty \le b_q\). For \(N = 1\) the bound holds without any symmetry
assumption.
\end{lemma}
\begin{proof}
Suppose \(B = \|Y\|_\infty > b_q\). Without loss of generality, we assume
\(Y(r_0) = -B\). If \(|Y|\) does not attain its supremum,
we take a limit of translates in the radial variable to obtain a bounded
solution on \(\mathbb{R}\) attaining it. At the minimum point of \(Y\),
\(g_q(X(r_0)) \le - B < -b_q, \,x_0 := X(r_0) > 1, \,f_q(x_0) \ge B\).
Choose the direction of increasing \(X\), outwards if \(X'(r_0) = 0\). When \(N = 1\) we take \(r_0 = 0\) and \(r\) to be the distance
in this direction. As long as \(Y \le 0\) and \(X \ge x_0\),
\(\Delta X \ge x_0, \,\Delta Y = Y + f_q(X) \ge - B + f_q(x_0) \ge 0\).
Thus both components increase strictly until \(Y = 0\). Indeed, if \(Y\)
remained negative, integration of \((r^{N - 1}X')' \ge x_0r^{N - 1}\) would
contradict boundedness in the outward direction and regularity at the
origin in the inward direction.

We compare the values of \(X\) on the two sides of this zero of \(Y\).
Take \(s = r^2\) in the outward direction and \(s = -r^2\) in the inward
direction, so that in either case \(s\) increases and, with \(\nu = N/2\),
\[
 4(|s|^\nu X_s)'=|s|^{\nu-1}(X-h(Y)),\qquad
 4(|s|^\nu Y_s)'=|s|^{\nu-1}(Y+f_q(X)).
\]
Writing \(Y(s_\pm(t)) = \pm t\), we claim that
\begin{equation}\label{eq:twosides}
             X(s_+(t))>X(s_-(t))\qquad(0<t\le B).
\end{equation}
This holds near \(t = 0\) since \(X_s > 0\) at the zero of \(Y\). As long as
\eqref{eq:twosides} holds, \(X(s_+) > x_0\), so \(\Delta Y \ge B\) after
the zero. Hence \(Y\) continues to increase and in the inward direction
cannot reach \(r = 0\) by regularity.

Suppose equality first holds at \(t = t_*\le B\). We show that
\(Y_s(s_+) \ge Y_s(s_-)\) for \(0 < t < t_*\). If \(s < 0\), this follows
from \(Y_{ss} > 0\). If \(s > 0\), integrating from \(r_0^2\) to \(s_-\)
and using the increase of \(Y + f_q(X)\) there gives
\(4\nu Y_s(s_-) \le (Y + f_q(X))(s_-)\).
By \eqref{eq:twosides} at smaller values of \(t\), \(X(s) \ge X(s_-)\)
on \([s_-, s_+]\). Hence on this interval
\[
 4\big(s^\nu(Y_s-Y_s(s_-))\big)'
       =s^{\nu-1}\big(Y+f_q(X)-4\nu Y_s(s_-)\big)\ge0,
\]
as required.

Put \(l = s_-(t_*)\), \(m = s_+(t_*)\). Integrating the equation for \(X\)
twice and using \(\lim_{s \to l^{+}}|s|^\nu X_s \ge 0\), we have
\[
 4(X(m)-X(l))\ge\int_l^m\omega(s)(X-h(Y))\,ds,\qquad
 \omega(s)=|s|^{\nu-1}\int_s^m|v|^{-\nu}\,dv
          =\left|\int_1^{m/s}v^{-\nu}\,dv\right|.
\]
Since \(\omega\) is decreasing in both cases and \(h\) is odd, the
change of variables \(t = |Y(s)|\) gives
\[
 \int_l^m\omega(s)h(Y(s))\,ds=\int_0^{t_*}h(t)
 \left(\frac{\omega(s_+)}{Y_s(s_+)}-\frac{\omega(s_-)}{Y_s(s_-)}\right)dt\le0 .
\]
When \(t_* = B\) we take the limit from the left.
Thus \(X(m) > X(l)\) since \(X > 0\) on \([l, m]\), a contradiction.
It follows that \(Y\) reaches \(B\) with positive derivative, again
a contradiction.
\end{proof}

For \(N = 1\) and \(pq > 1\) the uniqueness in Section~\ref{sec:ivp}
holds also at zero initial data for the nonlinear system. In fact, if
\(X, Y, X', Y'\) vanish at some point, then integrating twice from this
point and using \eqref{eq:alphabeta} gives
\(\max |X| \le C(\max |Y|)^\alpha \le C(\max |X|)^{\alpha\beta}\)
on a small interval. As \(\alpha\beta > 1\), the solution vanishes
identically. For a nontrivial solution \((u, v)\), defining
\(\ker L_{u, v}\) as for ground states, we have
\begin{equation}\label{eq:kdim}
   (u', v') \in \ker L_{u, v},\qquad \dim\ker L_{u, v} \le 2.
\end{equation}
By \eqref{eq:exp}, \((u', v') \in H^1(\mathbb{R})^2\). If \(v(t_0) = 0\),
then \(v'(t) \ne 0\) for \(0 < |t - t_0|\) small enough by
Section~\ref{sec:ivp}. A change of variables on either side of \(t_0\)
gives \(f_p'(v)v' \in L^1_{\rm loc}\) since \(f_p' \in L^1_{\rm loc}\).
Similarly \(f_q'(u)u' \in L^1_{\rm loc}\), and differentiation of
\eqref{eq:main} proves the first assertion.

For \((\phi, \psi), (\eta, \xi) \in \ker L_{u, v}\) the linearized equations give
\[
                \phi\xi' + \psi\eta' - \phi'\xi - \psi'\eta = 0,
\]
since the left hand side is constant and integrable. Thus the image of
\((\phi, \psi) \mapsto (\phi, \psi, \phi', \psi')(t_0)\) is orthogonal to
itself with respect to a nondegenerate alternating form on \(\mathbb{R}^4\).
Its dimension is at most two, and the map is injective by uniqueness.
Taking \(t_0\) in the interior gives the same dimension bound for
\(H^1\) solutions of the linearized system on either half-line.

\section{Ground states for \texorpdfstring{$N=1$}{N=1}}\label{sec:ground}
Throughout this section \(N = 1\). By \eqref{eq:first} the behavior of
\(u, v\) near a common zero depends on the sign of \(W\) near \((0, 0)\).
We begin with the case where the origin is a strict local minimum of \(W\).

\subsection{The case \texorpdfstring{$pq\le1$}{pq at most one}}\label{sec:low}
Let \(I\) be a component of \(\{(u, v, u', v') \ne 0\}\). We prove that
the restriction of \((u, v)\) to \(I\) is unique up to translation and
a simultaneous change of sign.

\subsubsection{Trajectories leaving the origin}
When \(0 < |u| + |v|\) is small enough, \(u'v' = W(u, v) > 0\).
Thus between two successive zeros of \((u, v)\) the trajectory must
leave a fixed neighborhood of the origin, since otherwise both
components would be strictly monotone. Near the left endpoint of \(I\)
we may assume
\(u, v, u', v' > 0\). As \((u, v)\) tends to zero at both endpoints
of \(I\), it must leave this neighborhood on \(I\). By decay and
boundedness of the derivatives there are only finitely many such intervals.

To compare the trajectories at the same value of \(u\), we first
estimate \(v, u', v'\) in terms of \(u\).
Set
\[
 n = \frac{1 + q}{1 + p},\qquad d = 1 - np = n - q \ge 0,\qquad
 m = \max(u, v^{1/n}),\qquad l = -\log u.
\]
For \(m\) small, we have \(cm^{1 + q}|\log m| \le W \le Cm^{1 + q}|\log m|\), with
\(c, C > 0\). Multiplying
\[
 0 < u'' \le Cm^{1 - d}|\log m|,\qquad 0 < v'' \le Cm^{n - d}|\log m|
\]
by \(u', v'\) respectively and integrating, we obtain
\(u' \le Cm^{1 - d/2}\sqrt{|\log m|}\) and \(v' \le Cm^{n - d/2}\sqrt{|\log m|}\).
Hence \(m\) takes at least \(c a^{d/2}/\sqrt{|\log a|}\) units of time to increase
from \(a/2\) to \(a\). If \(u = a/2\) at \(m = a/2\), then \(v'' \ge ca^{n - d}|\log a|\)
throughout this interval, so \(v \ge ca^n\) at \(m = a\).
Similarly, if \(v^{1/n} = a/2\) at \(m = a/2\), then \(u \ge ca\) at \(m = a\).
Using \(u'v' = W\) for the lower bounds on the derivatives, we get
\begin{equation}\label{eq:lowbounds}
       c \le \frac{v}{u^n},\quad
       \frac{u'}{u^{1 - d/2}\sqrt{l}},\quad
       \frac{v'}{u^{n - d/2}\sqrt{l}} \le C,
\end{equation}
where both bounds hold for each quotient.
Integrating the bounds for \(u'\), we see that for \(d > 0\) the distance to
the left endpoint is between positive multiples of \(u^{d/2}/\sqrt{l}\).
For \(d = 0\) the endpoint is \(-\infty\) and \(ct^2 \le l \le Ct^2\) there.
By reflection the solution has compact support if \(pq < 1\) and a single
interval if \(pq = 1\).

Taking \(s = \log u = -l\) as independent variable, we put
\[
 \theta=\log\frac{u^{1+q}}{v^{1+p}},\qquad
 z=\frac{uv'}{nvu'},\qquad \chi=\frac{vW_v}{W}.
\]
By \eqref{eq:lowbounds}, \(\theta, \log z\) are bounded as \(s \to -\infty\).
Since \(u'' = W_v, \,v'' = W_u\) and \(u'v' = W\), we have
\begin{equation}\label{eq:lowode}
 \dot\theta=(1+q)(1-z),\qquad
 \frac{\dot z}{z}=-n(1+\chi)(z-1)+H(\theta,l),\qquad
 H(\theta,l)=1-n+\frac{uW_u-nvW_v}{W},
\end{equation}
where a dot denotes differentiation in \(s\). By \eqref{eq:primitive},
\[
 \frac{(W,uW_u,vW_v)}{2lv^{1+p}}
   =\left(\frac{n^2+e^\theta}{1+q},e^\theta,n\right)+o(1),
       \qquad s\to-\infty,
\]
uniformly for bounded \(\theta\), since \(u/v^p\) is bounded.
Thus for any \(s_i \to -\infty\), a subsequence of \((\theta, z)(s_i + \cdot)\)
converges in \(C^1_{\rm loc}(\mathbb{R})\) to a solution of \eqref{eq:lowode}
with \(\chi, H\) replaced by
\[
 \chi_\infty(\theta)=\frac{n(1+q)}{n^2+e^\theta},\qquad
 H_\infty(\theta)=1-n+(1+q)\frac{e^\theta-n^2}{e^\theta+n^2}.
\]
Let \(\theta_0\) be the unique zero of the increasing function \(H_\infty\).
Along the limiting solution,
\[
 \frac{d}{ds}\left[(1+q)(z-1-\log z)+\int_{\theta_0}^\theta H_\infty(y)\,dy\right]
        =-(1+q)n(1+\chi_\infty)(z-1)^2 .
\]
The expression in brackets is nonnegative, bounded and nonincreasing.
On any limit of translates towards \(-\infty\) it is constant, so
\(z = 1\) and \(H_\infty(\theta) = 0\). Its limit at \(-\infty\) is therefore
zero, and the limiting solution is identically \((\theta_0, 1)\).
Since \(s_i\) was arbitrary, \((\theta, z) \to (\theta_0, 1)\) as \(s \to -\infty\).

We can now compare \(u'\) and \(v\) as functions of \(u\). By \eqref{eq:first},
\[
 \frac{d}{ds}\binom{\log((u')^2)}{\log v}
  =\frac{u}{(u')^2}\binom{2(u-f_p(v))}{W/v}
  =nz\binom{2\chi}{1}.
\]
At fixed \(u\) the Jacobian of the right hand side with respect to
\(\log((u')^2), \log v\) is
\[
 \begin{pmatrix}
  -2nz\chi&-2uvf_p'(v)/(u')^2\\
  -nz&nz(\chi-1)
 \end{pmatrix}
 \longrightarrow B_*:=\begin{pmatrix} -a&ap\\-n&a/2-n\end{pmatrix},
 \qquad a=2-d.
\]
In fact \(2n\chi_\infty(\theta_0) = 2 + q - n = a\) by \(H_\infty(\theta_0) = 0\),
while \(u/f_p(v) \to 0\) and \(vf_p'(v)/f_p(v) \to p\).
For two trajectories at the same \(u\) we have \(v_1/v_2 \to 1\) and
\(u_1'/u_2' \to 1\), since \(v = u^ne^{-\theta/(1 + p)}\) and \((u')^2 = uW/(nvz)\).
The same limit for the Jacobian holds between the two trajectories.
By the mean value theorem, \(Z = (2\log(u_1'/u_2'), \log(v_1/v_2))^{\mathsf T}\)
satisfies
\begin{equation}\label{eq:lowmat}
                 \dot Z=(B_*+o(1))Z,\qquad s\to-\infty .
\end{equation}

Both eigenvalues of \(B_*\) have negative real parts. Any bounded
solution of \eqref{eq:lowmat} must vanish, since the variation of
constants formula gives
\[
 |Z(s)|\le\int_{-\infty}^s Ce^{-c(s-t)}\,|\dot Z(t)-B_*Z(t)|\,dt
       \le o(1)\sup_{t\le s}|Z(t)|\qquad (s\to-\infty).
\]
Thus the trajectories have the same \(u'\) and \(v\) at the same \(u\).
By Section~\ref{sec:ivp} they coincide up to translation on the whole
interval. Applying this to the reflected solution, we see that on \(I\),
\(u\) and \(v\) are both even or both odd with respect to the same point.
Conversely, the data in Theorem~\ref{thm:exist}\,\textup{(iii)} give a solution by odd or
even reflection, respectively.

If \(p = q\), then \((v, u)\) is a translate of \((u, v)\) on each interval.
A nonzero translation would give a period of twice its length for the
solution extended by zero. Hence \(u = v\). For \(p < 1\),
\[
   (u')^2 = u^2 - 2F_p(u),\qquad
   \max_{s > 0}\frac{2F_p(s)}{s^2} = \frac{4e^{-2/(1 + p)}}{1 - p^2}.
\]
The maximum occurs at \(\log s = 2/(1 - p^2)\).
At \(p = \mathbf{c}_1\) the first positive zero of \(s^2 - 2F_p(s)\) is double and
takes infinite time to reach. A return to zero is possible exactly for
\(p > \mathbf{c}_1\). Indeed integration of \((s^2 - 2F_p(s))^{-1/2}\) from zero to
the first positive zero then gives a finite time, and reflection and extension by
zero give a \(C^2\) solution. At \(p = 1\) integration gives \(u = v = e^{1 - t^2/2}\).
This also classifies all solutions at \((1, 1)\).

\subsubsection{The linearized system near an endpoint}\label{sec:lowkernel}
Let \((\phi, \psi) \in \ker L_{u, v}\). By the linearized equations
\(v'\phi' + u'\psi' - W_u\phi - W_v\psi\) is constant and equal to zero.
Indeed, at a finite left endpoint of the first interval we have
\(\phi = \psi = \phi' = \psi' = 0\) by continuity from the left.
At \(-\infty\) we take a sequence along which \(\phi', \psi'\) are bounded.

Keeping \(u\) fixed as in the uniqueness proof, we obtain the variation of
\((\log((u')^2), \log v)\),
\[
 X=\frac{2}{u'}\left(\phi'-\frac{u''}{u'}\phi\right),\qquad
 Y=\frac{1}{v}\left(\psi-\frac{v'}{u'}\phi\right).
\]
Again \(Z = (X, Y)^{\mathsf{T}}\) satisfies \eqref{eq:lowmat}. To control
its growth as \(s \to -\infty\), we estimate \(\phi/u\).
Since \(uu''/(u')^2 = nz\chi \to a/2\),
\[
 \frac{d}{ds}\frac{\phi}{u}=\frac{X}{2}
       +\left(-\frac{d}{2}+o(1)\right)\frac{\phi}{u},
 \qquad \frac{\phi}{u}=O(e^{-as/2}).
\]
The estimate follows from \eqref{eq:lowbounds} and boundedness of \(\phi\),
using \(\phi(t) = O(t - t_0)\) at a finite endpoint \(t_0\).

We claim that \(e^{as/2}Z\) is bounded. Otherwise take \(s_i \to -\infty\)
with \(e^{as_i/2}|Z(s_i)|\to\infty\). By \eqref{eq:lowmat}, up to a subsequence,
\[
 \frac{Z(s_i+\cdot)}{|Z(s_i)|}\to Z_*,
 \qquad \dot Z_*=B_*Z_*,\quad |Z_*(0)|=1,
 \qquad \frac{(\phi/u)(s_i+\cdot)}{|Z(s_i)|}\to0
\]
uniformly on \([0, 1]\). Integrating the equation for \(\phi/u\) shows
that \(Z_* = (0, Y_*)^{\mathsf{T}}\), whence \(apY_* = 0\), a contradiction.

If \((p, q) \ne (1, 1)\), then \(B_*+\frac{a}{2}I\) has trace
\(\frac{a}{2} - n < 0\) and determinant \(\frac{aq}{2} > 0\).
Applying the argument following \eqref{eq:lowmat} to \(e^{as/2}Z\)
gives \(X = Y = 0\). Thus \(\phi/u'\) is constant and
\(\psi = v'\phi/u'\) near the left endpoint. By uniqueness \((\phi, \psi)\)
is a multiple of \((u', v')\) on the whole interval.

Conversely, the restriction of \((u', v')\) to this interval, extended by
zero, belongs to the kernel. Indeed \(u', v', u'', v''\) vanish at finite
endpoints and monotonicity gives local integrability of the right hand
sides. At interior zeros we use Section~\ref{sec:ivp} and at infinity
\eqref{eq:lowbounds} and the equations. Subtracting this multiple
of \((u', v')\) on the first interval and repeating the argument on each
successive interval, we obtain one independent element of the kernel
for each interval.

It remains to consider \(p = q = 1\). Putting \(U = e^{1 - t^2/2}\), \(z = \phi + \psi\)
and \(w = \phi - \psi\), we have
\[
      -z'' + (t^2 - 3)z = 0,\qquad -w'' + (5 - t^2)w = 0.
\]
The Wronskian of \(z\) and \(U'\) is constant and integrable, so \(z\) is a multiple of
\(U'\). Integrating \((ww')' = (w')^2 + (5 - t^2)w^2\) up to a sequence tending to
infinity along which \(ww' \to 0\) gives \(tw \in L^2(0, \infty)\).
Thus \((w')^2 + (t^2 - 5)w^2\) is nonnegative and integrable on
\((\sqrt{5}, \infty)\). Since its derivative is \(2tw^2\), it vanishes there.
Hence \(w = 0\) by uniqueness.

\subsubsection{Comparison of the components}\label{sec:loworder}
Suppose \(p < q\) and \(pq \le 1\). Restrict the solution to one component
of \(\{(u, v, u', v') \ne 0\}\) and extend it by zero at finite endpoints.
We may assume \(u, v > 0\) near the left endpoint. We shall prove that \(v\)
attains its first maximum before \(u\).
We first show that \(\theta > \theta_* := 2\log n\) up to \(u = 1\).
Since \(H_\infty(\theta_*) = 1 - n < 0\), we have \(\theta_0 > \theta_*\) and
\[
 \mathcal{E}:=(1+q)(z-1-\log z)+\int_{\theta_*}^\theta H(y,l)\,dy
       \longrightarrow\int_{\theta_*}^{\theta_0}H_\infty(y)\,dy<0
              \quad\text{as }s\to-\infty .
\]
For \(\theta \ge \theta_*\) and \(l \ge 0\) we claim that \(H_l > 0\).
Indeed, let \(A = 1/(1 + p), \,\delta = n - 1\) and
\(D_0 = u/(2v^p) = \frac{1}{2}e^{-dl + (1 - A)\theta}\). By \eqref{eq:primitive},
\[
 \frac{W}{2v^{1+p}}=D_0+\frac{n^2+e^\theta}{1+q}
           \left(l+\frac{1}{1+q}\right)+A^2\theta,\qquad
 H=-\delta+\frac{(e^\theta-n^2)l-nA\theta-\delta D_0}{W/(2v^{1+p})}.
\]
Since \((n^2 + e^\theta)/(1 + q) \ge 2Ae^{\theta/2} > dD_0\), the denominator
in the expression for \(H\) increases with \(l\) and \(W/(2lv^{1 + p})\) decreases
for \(l > 0\). As \(e^\theta \ge n^2\) and \(D_0\) is nonincreasing, this gives \(H_l > 0\).
By \eqref{eq:lowode},
\[
 \dot{\mathcal{E}}=-(1+q)n(1+\chi)(z-1)^2
                  -\int_{\theta_*}^\theta H_l(y,l)\,dy<0
\]
as long as \(\theta > \theta_*\). At \(\theta = \theta_*\) we would have
\(\mathcal{E} \ge 0\). Hence \(\theta > \theta_*\) and
\(k = \log(u/v) = \delta l + A\theta > 0\).

We next show that \(u' > v'\) up to \(u = 1\). For \(l \ge 1\) we have
\(H > -2\delta\), since
\[
 e^\theta-n^2+\delta\,\frac{n^2+e^\theta}{1+q}
      \ge n^2(\theta-\theta_*)+2nA\delta>nA\theta
\]
by \(\delta > \log n\). Thus \(\mathcal{E} < 0\) gives
\(\log z \le 2\sqrt{\delta(\theta - \theta_*)/(1 + q)}\).
Consequently,
\[
 \log(u'/v') = k - \log n - \log z
  \ge \delta - \delta/n + (2A - 1)\log n > 0.
\]
Suppose next that \(u' = v'\) for the first time when \(0 \le l \le 1\).
At this point \(e^k = nz < q + 2\). Indeed, by
\((\log z)^{\displaystyle \cdot} = 1 - nz + (uW_u - nzvW_v)/W\) and
\(uW_u/W < q + 1\), \(nz\) cannot reach \(q + 2\) from below.
Hence \(r = pk < p\log(2 + 1/p) \le \log3\).
On the other hand,
\[
 \frac{(u - v)''}{2u^p}
  = \tfrac{1}{2}(1 - e^{-k})e^{-(1 - p)l} + e^{-r}(l + k) - le^{-(q - p)l}
  \ge e^{-r}\left[k - (1 - p/2)(e^r - 1)\right] > 0,
\]
where we have used \(e^{-(1 - p)l} \ge p\), \(e^r - 1 < 2r\) and \(2p - p^2 \le 1\).
This contradicts the choice of the point.
Since \(u'' \ge u\) for \(0 < v < u \le 1\), \(u\) reaches \(1\).

As long as \(u \ge 1\) and \(0 < v < u\), we have \((u - v)'' \ge u - v\).
Thus \(v'\) vanishes first, with \((v, u) = (x, y)\), \(y > 1\) and \(x < f_q(y)\).
Indeed, if \(x = f_q(y)\), we would have \(v'' = 0\) and \(v''' = -f_q'(y)u' < 0\),
contrary to \(v' > 0\) on the left. Thus \(v'' < 0\) until \(u'\) vanishes or \(v\)
returns to zero. Let \(U\) be the value of \(u\) at the first zero of \(u'\).

Suppose that \(v > 0\) up to this point. Since \(u'' \le 0\) there,
\(f_p(v) \ge U > 1\), whence \(v > 1\).
Let \(u = u_1\) when \(v\) first reaches \(1\). Until then \(u' > v' > 0\)
and \(f_p(v) < 0\), so \(\int_0^{u_1} f_p(v(u))\,du < F_p(1)\).
For \(u_1 \le u \le U\) we have \(1 \le v < u\) and hence \(f_p(v) < f_p(u)\).
Multiplying the first equation by \(u'\) and integrating gives
\begin{equation}\label{eq:firstpeak}
            U^2/2 = \int_0^U f_p(v(u))\,du < F_p(U).
\end{equation}

\subsubsection{The action and the zeros of the components}
Let \(a_j = 1/(1 + j)\), \(\mu = (a_p + a_q - 1)/(a_p^2 + a_q^2)\) and
\(\theta_j = a_j - \mu a_j^2\). Multiplying the equations by \(v, u\), respectively,
and using \(\theta_p + \theta_q = 1\), we obtain
\begin{equation}\label{eq:lowweight}
 J = \sum_{(j, z) = (q, u), (p, v)}\int(\theta_j z f_j(z) - F_j(z))\,dt
    = 2\sum_{(j, z) = (q, u), (p, v)}a_j^2\int |z|^{1 + j}(1 - \mu\log|z|)\,dt.
\end{equation}
Also \(W > 0\) for \(uv \le 0\), \(0 < \max(|u|, |v|) \le 1\).
Indeed \(G_q \ge G_{1/p}\) and Young's inequality with \(a = a_p > 1/2\) gives
\[
 G_p(v) + G_q(u) \ge 2a^2|v|^{1/a} + 2(1 - a)^2|u|^{1/(1 - a)}
        \ge (2a)^a(2 - 2a)^{1 - a}|uv|,
\]
where \((2a)^a(2 - 2a)^{1 - a} > 1\).

To apply \eqref{eq:lowweight} we need upper bounds for \(|u|, |v|\).
Suppose \(A, B > 1\), \(f_q(A) > B\), \(f_p(B) > A\) and \(W < 0\) on the boundary of
\([-A, A] \times [-B, B]\). If \(u = A\) is reached first, \eqref{eq:first} gives
\(u' > 0 > v'\). These signs persist until \(v = -B\), since \(W_u < 0\) for \(u \ge A\),
\(|v| \le B\). Thereafter \(u'' > 0 > v''\), contrary to decay.
The other cases follow by symmetry. Thus \(|u| < A\) and \(|v| < B\).

Suppose first \(q \ge 2\), so \(p \le 1/2\).
Taking \(A = e\) and \(B = e^{5/2}\), we have
\[
 W(e, v) \le 2e^{e/2} - 4e^3/9 < 0,\qquad
 W(u, B) \le eB + 2/9 - 3B < 0\quad (|u| \le e).
\]
Here we used \(F_p \ge F_0\), \(F_q \ge F_2\) and
\(\max_{s \ge 0}(es - F_0(s)) = 2e^{e/2}\).
Since \(f_q(e) > B\) and \(f_p(B) > e\), we get \(|u| < e\), \(|v| < B\).
Writing \(b = a_q \le 1/3\), we have \(0 \le \mu < b\) since
\(b(a^2 + b^2) - (a + b - 1) = (1 - a)(1 - b(1 + a)) + b^3 > 0\).
Thus \(J > 0\) by \eqref{eq:lowweight}.

If \(v \ge 0\), it cannot vanish while \(u > 0\), since then \(u = h_q\) by
\eqref{eq:first} and \(v'' < 0\). But \eqref{eq:firstpeak} is impossible as
\(1 < U < e\) and
\[
     2F_p(U)/U^2 \le 2F_{1/2}(U)/U^2
             = \tfrac{8}{3} U^{-1/2}(\log U - 2/3) < 1.
\]
Hence \(v\) changes sign. If \(u \ge 0\), at a negative minimum of \(v\) we have
\(0 < -v \le g_q(u) \le b_q < 1\), \(0 < u < 1\), contrary to \(W = 0\).

Now let \(q < 2\). We show that \eqref{eq:firstpeak} holds.
Suppose \(v\) first returns to zero at \(u = b\) before or at the first zero of \(u'\).
Then \(u' > 0\) there since \(u'' = b\). Afterwards \(X = -v\) increases by
\(X'' = X + f_q(u) > 0\) until \(u = U > b\).
Here \(U \le g_p(X)\), so \(0 < X < 1\) and \eqref{eq:first} gives
\[
     F_q(U) = G_p(X) - UX \le \max_{s > 0}(-F_0(s) - Us) = 2e^{-U/2}.
\]
At the first maximum \((v, u) = (x, y)\) of \(v\), if \(1 \le x \le 2\), we have
\(F_q(y) = xy - F_p(x) > x^2 - F_1(x) = x^2(3/2 - \log x) \ge 3/2\).
If \(x > 2\), then \(F_q(y) > F_p(x)\) and \(F_q(y) > xy/2\).
Both contradict the preceding bound since \(U > y > x\) and \(y > 1\).

Thus \(x < 1\) and \(u'' \ge u\) up to \(u = b\).
Let \(t(s)\) be the inverse of \(u\). Integrating the equation for \(v\) and using
\eqref{eq:lowbounds}, we get
\[
       0 = v(t(b)) = \int_0^b\sinh(t(b) - t(s))\,t'(s)g_q(s)\,ds.
\]
As \(t'\) decreases and \(\sinh h/h\) increases for \(h > 0\), the kernel divided by
\(b - s\) decreases in \(s\). Since \(g_q\) changes sign at \(1\), comparison of this
quotient with its value at \(s = 1\) gives, with \(m = 1 + q\), \(H = 1/m + 1/(m + 1)\)
and \(a = e^H\),
\[
 0 > \int_0^b(b - s)g_q(s)\,ds
         = \frac{2b^{m + 1}}{m(m + 1)}(H - \log b).
\]
Thus \(b > a\), whereas \(m < 3\) gives
\(F_q(a) = 2e^{2 - 1/(m + 1)}/(m(m + 1)) \ge e^{7/4}/6 > 2e^{-a/2}\), a
contradiction. By \eqref{eq:firstpeak} and the diagonal calculation,
\(p > \mathbf{c}_1\).

Now put \(l_* = 2/(1 - \mathbf{c}_1^2)\) and \(A_* = e^{l_*}\).
Since \(f_{\mathbf{c}_1}(A_*) = A_*\) and \(2F_{\mathbf{c}_1}(A_*) = A_*^2\), the
maximum of \(A_*s - F_{\mathbf{c}_1}(s)\) is \(A_*^2/2\).
Thus \(W < 0\) on the boundary of \([-A_*, A_*]^2\) and \(f_j(A_*) > A_*\) for
\(j > \mathbf{c}_1\). We get \(|u|, |v| < A_*\).
Moreover \(0 \le \mu < 1/l_*\) since \(a_j - a_j^2/l_* < 1/2\) for \(j > \mathbf{c}_1\).
Each integrand in \eqref{eq:lowweight} is therefore positive wherever the
component is nonzero.

If both components are nonnegative, they are positive inside the interval.
Indeed at a zero of just one component its second derivative is negative, and at a
common zero all four data vanish. At any critical point of either component,
\(uv = F_q(u) + F_p(v)\), so \(u < f_p(v)\) or \(v < f_q(u)\) by \eqref{eq:lowweight}.
If \(u \ge f_p(v)\) and \(v < f_q(u)\), choose the direction with \(u' \ge 0\) and
\(v' \le 0\). Then \(u'' \ge 0\), \(v'' < 0\) persist until \(v\) vanishes with negative
derivative, a contradiction. The other case is identical.
Hence both inequalities are strict, and each component has just one critical
point. By reflection these points coincide, contrary to the order proved in
Section~\ref{sec:loworder}.

To exclude a change of sign of just one component, we first derive \(q < 3p/2\).
Let \(A\) be the smaller positive root of \(2F_p(A) = A^2\) and let \(f_p(x(t)) = t\),
\(x(t) > 1\). We have \(A < U\) and \(f_p(t) > t\) on \([A, U]\).
Indeed this holds at the endpoints by the choice of \(A\) and \(f_p(v) \ge U\) at
\(u = U\), and \(f_p(t)/t\) has just one maximum on \(t > 1\).
Thus \(x(t) < t < f_q(t)\) there, so
\[
 M(t) = \max_{s \ge 0}W(t, s) = tx(t) - F_p(x(t)) - F_q(t)
 \quad\text{satisfies}\quad M(A) > M(U) \ge 0.
\]
Since \(4a_p^2e^{-2(1 - p)a_p} \le 1\), we have \(l = \log A \ge 2a_p\), giving
\(f_p(A)/A = (1 + p)l/(2(l - a_p)) \le 1 + p\).
Also \(\partial_j\log F_j(A) = l - a_j + a_j^2/(l - a_j) \ge 2a_j\) for \(j \ge p\),
so \(F_q(A) \ge n^2 A^2/2\). Hence
\[
 \frac{n^2 - 1}{2} < \frac{1}{A^2}\int_{x(A)}^A(f_p(s) - A)\,ds
  \le \int_0^1((1 + p)t^p - 1)_+\,dt
  = p(1 + p)^{-1 - 1/p} \le \frac{p}{2(1 + p)}.
\]
Here \(f_p(At) \le t^p f_p(A)\) for \(0 < t < 1\) and \(2^p \le 1 + p\).
It follows that \(1 + q < \sqrt{(1 + p)(1 + 2p)} \le 1 + 3p/2\).

Write the component changing sign as \(-X\) and the other as \(Y \ge 0\).
Choose the origin at a positive maximum of \(X\) and the direction so that
\(Y'(0) \ge 0\). Then
\[
 X'' = X - g_i(Y),\qquad Y'' = Y + f_j(X),\qquad \{i, j\} = \{p, q\}.
\]
For \(x = X(0)\), \(y = Y(0)\) we have \(x \le g_i(y) \le 2/(ei)\), so \(0 < y < 1\) and
\(x > 1\) by \(W = 0\) and Young's inequality.
Thus \(i < 2/e\) and
\[
 G_j(x) = xy - G_i(y) \le yg_i(y) - G_i(y)
        \le \frac{2i e^{-1 - 1/i}}{(1 + i)^2} < \frac{1}{20}.
\]
But \(j < 3i/2 \le 3/(ex) < 9/(8x)\). If \(x \le 7/4\), put \(d = x/(x + 9/8)\).
Since \([x(d - \log x)]' = -(1 - d)^2 - \log x \le 0\),
\[
 G_j(x) \ge \frac{16}{17}x(d - \log x)
  \ge \frac{16}{17}\frac{7}{4}\left(\frac{14}{23} - \log\frac{7}{4}\right) > \frac{1}{20}.
\]
Here we used \(\log(7/4) < 4/7\). Thus \(x > 7/4\).

As \(i, j \ge p > \mathbf{c}_1 > 33/100\), we have \(b_i < 9/4\).
Set \(Z(t) = 9/4 - \cosh(t)/2\) and choose \(T > 0\) by \(Z(T)^2 - Z'(T)^2 = 1\), that
is, \(\cosh T = 23/12\). On \([0, T]\), \(X'' \ge X - b_i\) gives \(X > Z > 1\),
\(X' \ge Z'\) and \(Y'' > Y\). For \(1 \le s \le 7/4\),
\(f_j(s) \ge 4s^{1/4}(s - 1)/(s + 1) \ge 5(s - 1)/3\).
Hence \(Y'' - Y \ge 5(Z - 1)/3\) and
\[
 Y(T) > \frac{5}{3}\left[\frac{5}{4}(\cosh T - 1) - \frac{1}{4}T\sinh T\right]
        = \frac{5}{144}(55 - \sqrt{385}\,T) > 1
\]
since \(T < 13/10\). Now \(X(T) > 1\), \(Y(T) > 1\) and \(Y'(T) > 0\).
As long as \(X, Y > 1\), we have \(X'' \ge X\) and \(Y'' \ge Y\).
In particular, \(X(T + s) > Z(T)\cosh s + Z'(T)\sinh s \ge 1\).
It follows that \(X, Y > 1\) for all \(s \ge 0\), which contradicts the decay at
infinity. This proves that both components change sign.

We can now prove Theorems~\ref{thm:exist}, \ref{thm:kernel} and~\ref{thm:unique}
for \(pq \le 1\). When \(pq < 1\), every solution is obtained by joining
finitely many translates of the same trajectory, allowing a change of
sign and intervals on which both components vanish. By \eqref{eq:lowweight}
and the computation for \(p = q\), each translate contributes the same
positive action. Hence for a ground state \(\{(u, v, u', v') \ne 0\}\)
is an interval. When \(pq = 1\) it is an interval for every solution.
In either case uniqueness follows from \eqref{eq:lowmat} and we have
\(\ker L_{U, V} = \mathbb{R}(U', V')\) by Section~\ref{sec:lowkernel}.

\subsection{The sign of the action for \texorpdfstring{$pq>1$}{pq greater than one}}\label{sec:small}
Let \(pq > 1\) and put \(X = -u\), \(Y = v\). By \eqref{eq:opp},
\(\frac{1}{2} J = \int_{\mathbb{R}}D(X, Y)\,dt\), where \(D\) changes sign even near
\((0, 0)\). To prove \eqref{eq:smallmax} we first find a rectangle in which every
solution has \(J < 0\). For solutions leaving the rectangle, we add a derivative to
the integrand and compare the integrals inside and outside.

\subsubsection{Bounds for the components}\label{sec:box}
In this section we write \(T = T_q\) and \(b = b_q\).
If \(X, Y > 0\), then \(Y \le b < 1\) since \(-Y'' + Y = g_q(X) \le b\).
We also have \(|Y| \le b\) whenever \(|X| \le 1\) or \(|Y| \le 1\).
In the first case \(|g_q(X)| \le b\). In the second we apply Lemma~\ref{lm:radmax}
with \(h = g_p\) on \([-1, 1]\) and \(h = 0\) elsewhere.

\begin{lemma}\label{lem:cap}
For \(p, q \ge 1\), \(pq > 1\), one has \(D(x, y) > 0\) if \(0 < x \le b_p\) and
\(T_p \le y \le b_q\), or if \(0 < y \le b_q\) and \(T_q \le x \le b_p\).
For \(0 < p \le 1 < q\) the same inequality holds when \(T_p \le y \le b_q\),
\(0 \le x \le 1\).
\end{lemma}
\begin{proof}
For the first assertion take \(T_j \le y \le b_i\) and \(0 < x \le b_j\), where
\(i, j \ge 1\). Set \(c = 1 - \log2\), \(r = 1/j\), \(Q = 2/(ey)\) and
\(s = c - \log r = -\log b_j\). Then \(c \le r \le 1\), \(i \le Q \le e^{r - c}\).
As \(G_i(x) \ge G_Q(x)\) and \(g_Q \le b_Q = y\), it suffices to prove
\[
 E_j(-\log y) + E_Q(s) > 1,\qquad
 E_j(t) = \frac{G_j(e^{-t})}{b_je^{-t}}
        = \frac{e^{1 - z}}{1 + j}\left(z + \frac{j}{1 + j}\right),\quad z = jt.
\]
For \(c \le z \le 1\) the numerator is at least \(1 + j/(1 + j)\) by comparison at the
endpoints. Hence \(E_j(-\log y) \ge 1 - (1 + r)^{-2}\).
Both \(e^{r - c}(c - \log r)\) and \((1 + e^{r - c})/(1 + r)^2\) decrease on \([c, 1]\).
Thus \(c \le Qs \le c - \log c < 3/2\) and
\((1 + Q)/(1 + r)^2 \le 2/(1 + c)^2 < 2/\sqrt{e}\).
Since \(e^{1 - z}(z + 1/2) \ge 2/\sqrt{e}\) on \([c, 3/2]\), the claim follows.

For the last assertion let \(\ell = -\log y\), \(a = \max(1, \ell)\) and
\(r = e^{1 - a}/2\). Here \(1/q \ge r\) and \(p \le 1/a\).
If \(D(x, y) \le 0\), then
\[
 \frac{3a}{2e} \le \frac{G_{1/a}(y)}{y} \le \frac{G_p(y)}{y}
     \le x - \frac{G_q(x)}{b} \le 1 - \frac{G_q(1)}{b}
     \le 1 - \frac{er}{(1 + r)^2}.
\]
The first inequality follows by substitution if \(\ell \ge 1\), and from
\(e^{-\ell}(\ell + 1/2) \ge 3/(2e)\) for \(c \le \ell \le 1\) otherwise.
But the first quantity exceeds the last at \(a = 1\) and has larger derivative,
since \(er(1 - r)/(1 + r)^3 \le e/(6\sqrt{3})\).
\end{proof}

We shall use the identity
\begin{equation}\label{eq:convolution}
 -J = \iint_{\mathbb{R}^2}\frac{e^{-|t - s|}}{2}
    (Y(t) - Y(s))(g_p(Y(t)) - g_p(Y(s)))\,dt\,ds,
\end{equation}
which follows from \(-J = 2\int Y(g_p(Y) - X)\) and
\(X = (e^{-|\cdot|}/2)*g_p(Y)\).
In particular \(J < 0\) if \(|Y| \le T_p\).

First let \(p \le 1\). In addition to \(H\) from \eqref{eq:minpot}, use the minimum in
the other variable
\[
    E(y) = G_p(y) - K_q(y) = D(Z_q(y), y),\qquad 0 \le y \le b.
\]
In view of \eqref{eq:convolution} we look for a rectangle of the form
\begin{equation}\label{eq:box}
             |Y| \le r,\qquad |X| \le h,\qquad r \le T_p,\quad r \le b.
\end{equation}
Here and below \(\widehat{H} > 0\) somewhere is understood on \((0, b_p]\).
If \(\bar{g}_p(b) > T\), let \(a = Z_p(T) < \min(b, T_p)\).
Our choices are
\begin{equation}\label{eq:choice}
\begin{array}{clcc}
 &&r&h\\
 \mathrm{(a)}&\bar{g}_p(b) > T,\quad E(a) \ge 0&a&T\\
 \mathrm{(b)}&\bar{g}_p(b) \le T\ \text{or}\ \widehat{H} \le 0
       &b&1\\
 \mathrm{(c)}&\bar{g}_p(b) > T,\quad E(a) < 0,\quad \max\widehat{H} > 0
       &\text{first positive zero of }E&h_q.
\end{array}
\end{equation}
The last possibility is precisely
\begin{equation}\label{eq:band}
            0 < p < \mathbf{c}_3,\qquad q_A(p) < q < \widehat{q}_{\mathrm{c}}(p),\qquad
            q_{\mathrm{c}}(\mathbf{c}_3) < q_A(p) < q_{\mathrm{c}}(p).
\end{equation}
Here \(q_A\) is determined by \(E(a) = 0\). We give the details since the inequality
\(q > 11/2\) in this case will enter the proof of nondegeneracy.

For fixed \(p\), \(\bar{g}_p(b)/T\) decreases from a value greater than one at
\(q = 1/p\) to zero. At equality \(b < T_p\) by \eqref{eq:Tpositive} and its proof, so
\(p = (\log(2\ell) + 1/q)/\ell\), \(\ell = 1 + \log(q/2)\).
Write \(q_B(p)\) for this value of \(q\). It exceeds two, since at \(q = 2\) we have
\(\bar{g}_p(b) \ge 2/e > T_2\), and decreases strictly with \(p\).
At \(q = q_B\), \(E(b) = D(T, b)\) has the sign of \(p - \mathbf{c}_3\).
Indeed a zero gives precisely \eqref{eq:Eroot}, and substitution gives the
negative of the sign of its left-hand side.

At \(q = 1/p\), \(E(a) > 0\) since \(g_p(y)/Z_q(y)\) decreases and exceeds one at \(a\).
At every zero of \(E(a)\) in \(1/p < q < q_B\), its derivatives in both \(p\) and \(q\)
are strictly negative. To verify this put
\begin{gather*}
 x = Z_q(a),\quad s = -\log x,\quad l = -\log a,\quad A_j = 1/(1 + j),\\
 R = \frac{G_q(x)}{G_p(a)},\quad c = p - 1/l,\quad
 P = q - \frac{1}{s + A_q},\quad B = p - \frac{1}{l + A_p}.
\end{gather*}
Then \(PR = 1\), \(a(T - x)/G_p(a) = B - R\).
Differentiation gives
\begin{align*}
 -\frac{q^2c}{G_p(a)}\partial_q[E(a)]&= R(1 + cC) - (B - c),\\
 -\frac{c}{l G_p(a)}\partial_p[E(a)]&= R - (B - c)(1 - c(l + 2A_p)),\\
 C&= q^2(s + A_q + A_q^2/(s + A_q)) - P > q.
\end{align*}
To verify the last inequality, notice that
\(C/q = z - A_q + (1 + (qA_q)^2)/(z + qA_q)\) is increasing for \(z = qs \ge 1\) and
is greater than \(1\) at \(z = 1\). If \(pl \ge 2\), the desired signs follow from
\(cl \ge 1\), \(l(B - c) < 1\) and \(Rq > 1\).
If \(pl < 2\), then \(2le^{-pl} = T\) gives \(1 < l < e^2/2 < 15/4\).
In this case
\[
 Pa < \frac{2z^2e^{-z}}{1 + z} \le z^{3/2}e^{-z} < \frac{1}{2},\qquad
 R > 2e^{-l} > \frac{1}{l(l + 2)} > B - c.
\]
Indeed \(\log(l(l + 2)) - l\) is concave and exceeds \(-\log2\) at \(1\) and \(15/4\).
Thus both derivatives are negative.

Consequently \(E(a) = 0\) has exactly one root \(q_A\) in \((1/p, q_B)\) if
\(p < \mathbf{c}_3\), and none if \(p \ge \mathbf{c}_3\).
For \(p = \mathbf{c}_3\) we have used the fact that the left derivative at \(q_B\) is
still negative, since \(T - Z_q(a) \to 0\).
Moreover \(q_A\) decreases strictly to \(q_{\mathrm{c}}(\mathbf{c}_3)\) as
\(p \to \mathbf{c}_3^{-}\). At \(q = q_{\mathrm{c}}(p)\), \(p < \mathbf{c}_3\), we have
\(|u| > T\) for the constant solution in Lemma~\ref{lm:qcurve}.
Hence \(\bar{g}_p(b) > T\) and \(E(a) < D(T, a) = H(T) < 0\), which gives
\(q_A < q_{\mathrm{c}}(p)\).

We next compare \(\widehat{q}_{\mathrm{c}}\) and \(q_B\) for \(p < \mathbf{c}_3\).
If \(b < T_p\) and \(\bar{g}_p(b) > T\), then \(\widehat{H}' = b - Z_p\) on \([T, b_p]\).
Thus the maximum there is \(\widehat{H}(g_p(b)) = E(b)\).
At \(q = q_B\) this maximum is attained at \(T\) and is negative.
Also \(\widehat{H} \le 0\) on \((0, T)\), since \(g_q(T) = Z_p(T)\) and the logarithmic
derivative of \(g_q/Z_p\) with respect to \(\log x\) is decreasing.
We conclude that \(\widehat{q}_{\mathrm{c}} < q_B\).

In case \textup{(a)} we have \(H(T) = D(T, a) > E(a) \ge 0\).
In case \textup{(c)}, \(E(a) < 0\) and \(E' > 0\) on \([a, \min(b, T_p))\).
If \(b \ge T_p\), then \(E(T_p) > 0\) by Lemma~\ref{lem:cap}.
If \(b < T_p\), then \(\widehat{H}'(T) > 0\).
By the monotonicity of the logarithmic derivative of \(g_q/Z_p\), \(\widehat{H}\) has
no local maximum in \((0, T)\). Its positive maximum is therefore
\(\widehat{H}(g_p(b)) = E(b)\). Similarly, since \(E' = g_p - Z_q\) and \(E'(a) > 0\),
\(E\) has no local maximum in \((0, a)\). Thus \(E < 0\) on \((0, a]\).
This justifies \eqref{eq:choice} and proves \eqref{eq:band}.
In particular, in case \textup{(c)} we have
\begin{equation}\label{eq:radius}
 a < r < \min(b, T_p),\quad \gamma = Z_q(r) < T < g_p(r),\qquad
            G_p(y)/y \le G_p(r)/r < \gamma\quad(0 < y \le r).
\end{equation}

Let \(\eta\) be the inverse of \(g_q\) on \([T, 1]\).
We claim that in all three cases
\begin{equation}\label{eq:outsidebox}
 D(x, y) > 0\quad (r < y \le b,\ 0 \le x \le \eta(y)).
\end{equation}
Indeed \(r = b\) in \textup{(b)}. In \textup{(a)} and \textup{(c)} the minimum in
\(x\) is \(E(y)\), increasing from \(E(r) \ge 0\) up to \(\min(b, T_p)\).
For \(y \ge T_p\) apply Lemma~\ref{lem:cap}.
In \textup{(a)} we have in addition \(D(x, y) > 0\) if \(0 \le y \le r\) and
\(T \le x \le \eta(y)\), since \(D(T, y) \ge D(T, a) > 0\).

For \(p > 1\) we need only two rectangles.
If \(T \le b_p\) take \textup{(a)} with \(h = T\) and \(r = \min(b, T_p)\).
Otherwise take \textup{(b)} with \(h = 1\) and \(r = b < T_p\) by
\eqref{eq:Tpositive}. In \textup{(a)}, Lemma~\ref{lem:cap} gives
\eqref{eq:outsidebox} for \(x \le b_p\) as well as \(D(x, y) > 0\) for
\(T \le x \le b_p\), \(0 \le y \le r\). For \(b_p < x \le \eta(y)\) it suffices to
observe that \(D_x = g_q(x) - y \ge 0\). In particular, in both cases denoted by
\textup{(a)}, \(D(T, y) > 0\) for \(0 \le y \le r\).

\subsubsection{The action outside the rectangle}
On any interval between two successive intersections with the boundary of
\eqref{eq:box} on which the trajectory stays outside the rectangle, we claim that
\begin{equation}\label{eq:seven}
                    \max |Y| > h_q,\qquad \max|Y| > 7/5\ \text{if }p \le 1.
\end{equation}
Indeed, if \(|Y| \le r\) then \(|X|\) has an interior maximum greater than \(h\).
We may take \(X = x > h\) at this point. Then \(x \le g_p(y)\) and \(D(x, y) = 0\), with
\(0 < y = Y \le r\). This is impossible if \(g_p(r) \le T\).
In \textup{(a)} with \(p > 1\) we have \(x \le b_p\), contrary to Lemma~\ref{lem:cap}.
In \textup{(b)} with \(g_p(b) > T\), even a local maximum \(x \ge T\) would give
\[
       0 = D(x, y) \le D(x, b) \le D(T, b) = \widehat{H}(g_p(b)) \le 0.
\]
Equality forces \(x = T, y = b\). The inequality \(Y'' \ge Y - b\) locally would then
imply \(Y = b\), \(X = T\), contradicting \(g_p(b) > T\).
In \textup{(c)}, \(x \ge h\) would imply \(D(x, y) < 0\) by \eqref{eq:radius}.
Thus the maximum \(M\) of \(|Y|\) must exceed \(r\).

Suppose \(M \le h_q\), or \(p \le 1\) and \(M \le 7/5\). Without loss
of generality, we assume \(Y = M\) at a maximum. Then \(g_q(X) \ge M\), so
\eqref{eq:outsidebox} and \(D(X, M) = 0\) give \(X = -z\) with \(z > 1\).
We claim that \(f_p(t) < z\) on \([1, M]\) if \(M > 1\). For \(M \le h_q\),
\[
 f_p(t)\le f_q(t)\le \frac{2e^{1-2/(q+1)}}{q+1}t<t
                 \quad(1\le t\le h_q),
\]
whence \(z > M\) since \(f_q(z) \ge M\). For \(p \le 1\) and \(M \le 7/5\),
\(f_p(t) \le f_1(7/5) < 1\). In either case
\[
 F_q(z)=Mz+G_p(M)>G_p(\min(M,1)),
\]
so \(z > h_q \ge h\). At an interior maximum of \(|X|\), take \(X \ge z\)
by symmetry. Since \(g_p(Y) \ge X \ge z\), the same bound on \(f_p\)
excludes \(Y \le - 1\). Hence \(0 < Y < 1\) and
\(F_q(X) = G_p(Y) - XY \le G_p(\min(M, 1))\), a contradiction.

For a bounded solution on \(\mathbb R\) satisfying the first integral
with \(|Y|\le b\), we can apply this argument to limits of translates
along which \(|Y|\) and \(|X|\) approach their suprema. Thus the
solution stays in \eqref{eq:box} and \(\sup|Y| < T_p\), equality for
\(r = T_p\) being excluded by Lemma~\ref{lem:cap}.

In view of \eqref{eq:seven}, we want a lower bound for the action in
terms of \(|Y|\) and \(|Y'|\) where \(|Y| > b\). To eliminate \(X'\)
when \(XY > 0\), we subtract a derivative from \(D = -X'Y'\).
Let \(\theta\) be the inverse of \(f_q\) on \([1, \infty)\) and set
\(\mathcal{D} = D - [C(Y, -X)Y']'\), where for \(y \ge 0\)
\[
 C(y, z) =
 \begin{cases}
  (z - \theta(y))_++\min(z + \eta(y), 0), &0 \le y < b,\\
  (z - \theta(y))/2, &y > b,\ z \ge 0,\\
  z - \theta(y)/2, &y > b,\ z < 0,
 \end{cases}
 \qquad C(-y, -z) = -C(y, z).
\]
We integrate on the intervals where \(Y' \ne 0\), since \(D = 0\) elsewhere.
On each such interval \(C(Y, -X)Y'\) vanishes at the endpoints.
At a crossing of \(|Y| = b\), in either direction, the jump of
\(C(Y, -X)Y'\) is nonpositive. As the two definitions of \(C\) agree
at \(y = 0\) and \(\eta\) is absolutely continuous up to \(b\), we obtain
\(J/2 \ge \int\mathcal D\,dt\), taking the ordinary derivative away from
the jumps.

Write \(y = Y \ge 0\), \(z = -X\). For \(y < b\), \(\mathcal{D} = D\) on
\(-\eta(y) \le z \le \theta(y)\). For \(z < -\eta(y)\) or \(z > \theta(y)\) it equals,
respectively,
\[
  (z + \eta)(f_q(z) - y) - \eta'(Y')^2\quad\text{or}\quad
  (z - \theta)(f_q(z) - y) + \theta'(Y')^2,
\]
and in both cases is nonnegative. Also, \(D \ge G_p(y) \ge 0\) for
\(0 \le z \le \theta(y)\). Hence by \eqref{eq:outsidebox}, \(\mathcal{D} < 0\) is
possible only in \eqref{eq:box}, with \(XY > 0\), \(X'Y' > 0\) and
\(|X| \le \eta(|Y|)\).

For \(y > b\), \(z < 0\),
\[
 2\mathcal{D} = (2z - \theta)(f_q(z) - y) + \theta'(Y')^2
                           \ge y - b + \theta'(Y')^2.
\]
For \(z \ge 0\), with \(W(z, y) = D(-z, y)\),
\begin{align*}
 2\mathcal{D} - \theta'(Y')^2
 &= W(z, y) + (z - \theta)(f_q(z) - y)\\
 &\ge \begin{cases}
 W(\theta(y), y), &z \ge 1,\\
 G_p(y) + y\theta(y), &0 \le z \le 1.
 \end{cases}
\end{align*}
The first inequality follows by differentiation with respect to \(z\) and the second
one from \(G_q(z) + (z - \theta)f_q(z) \ge 0\).
To prove \(W(\theta(y), y) \ge 0\) along the solution, let \(M = \|Y\|_\infty > b\)
and assume \(Y = M\) at a maximum. Then \(f_q(z) \ge M\) and \(W(z, M) = 0\), whence
\(z \ge \theta(M)\) and \(W(\theta(M), M) \ge 0\).
For \(y = \lambda M\), \(0 < \lambda < 1\), putting
\(z = \lambda^{(1 + p)/(1 + q)}\theta(M)\) and using
\(F_j(\mu t) \le \mu^{1 + j}F_j(t)\) for \(0 < \mu < 1\), we obtain
\(W(\theta(y), y) \ge W(z, y) > 0\).

Let \(0 \le z \le 1\). If \(f_p(y) \le z\), then \(G_p(y) + y\theta(y) > 0\) by
\eqref{eq:primitive}. If \(f_p(y) > z\), then \((z - \theta)(f_q(z) - y) \ge 0\) and
\(W(z, y) > 0\). Indeed, if \(W(z, y) \le 0\), we could take \(Y' \ge 0\), \(z' \le 0\) in
one direction. Then \(Y'' > 0\) and \(z'' < 0\) would persist, contrary to decay.
Finally \(b \le y \le h_q\) gives \(G_p(y) \ge 0\) and
\(W(\theta(y), y) \ge W(1, y) \ge y\). Thus
\begin{align}
 \mathcal{D}&\ge \tfrac{1}{2}\theta'(|Y|)(Y')^2 &&(|Y| > b), \nonumber\\
 \mathcal{D}&\ge \sqrt{\theta'(|Y|)(|Y| - b)}\,|Y'|
                                    &&(b < |Y| < h_q). \label{eq:cutcost}
\end{align}
On each interval outside \eqref{eq:box}, \(|Y|\) goes from \(b\) to
\(h_q\) and back by \eqref{eq:seven}. By \eqref{eq:cutcost} the integral
of \(\mathcal{D}\) over this interval is at least \(2A_q\), where
\begin{equation}\label{eq:Aq}
 A_q = \int_b^{h_q}\sqrt{\theta'(y)(y - b)}\,dy
  \ge \frac{2(h_q - b)^{3/2}}{3\sqrt{3q}} > K,\qquad
 K = \begin{cases}
 rT &\text{in \textup{(a)}},\\
 2/(e(q + 1))&\text{in \textup{(b)}},\\
 r&\text{in \textup{(c)}}.
 \end{cases}
\end{equation}
Indeed \(f_q'(\theta(h_q)) \le f_q'(\theta(\sqrt{e})) \le 3q\).
Writing \(w = q\log\theta(\sqrt{e})\), the last quotient by \(q\) equals
\(\sqrt{e}\big(1 + \frac{1}{w}\big)e^{-\frac{\sqrt{e}}{2}e^{-w}}\), decreasing in
\(w\) since \((w + w^2)e^{-w} < 2/\sqrt{e}\).
Here \(2we^w = q\sqrt{e}\) and at \(q = 1\) the quotient is three.
In \textup{(a)} and \textup{(b)} we have \(K \le 2/(e(q + 1))\) since
\(bT \le 2/(e(q + 1))\). The function \(h_q - b\) is concave in \(1/q\).
For \(q \ge 4/3\) its endpoint values exceed \(49/50\), so use
\((q + 1)/\sqrt{q} \ge 2\). For \(1 < q < 4/3\) we are in \textup{(a)} and
\(K \le T_pT_q \le e^{-3/2}\) while \(h_q - b > 9/10\).
In \textup{(c)} use \(r < b\) and \(q > 11/2\).

\subsubsection{The action inside the rectangle}
Let \(I\) be an interval on which \eqref{eq:box} holds.
With \(K\) as in \eqref{eq:Aq}, we prove that
\begin{equation}\label{eq:lossinside}
                         \int_I\mathcal{D}\,dt \ge -K.
\end{equation}
We have seen that \(\mathcal D < 0\) only where \(XY > 0\) and \(X'Y' > 0\).
On an interval where \(X, Y, X', Y' > 0\) and \(X \le 1\), we have
\begin{equation}\label{eq:gain}
       0<X'Y'\le XY,\qquad 2X'Y'\le2\sqrt{XX'YY'}\le(XY)'
\end{equation}
by \eqref{eq:opp}, since \(G_q(X), G_p(Y) \ge 0\). Hence the integral of
\(X'Y'\) is at most \(K/2\) if \(XY \le K\) at the right endpoint. We
shall show that it suffices to apply this estimate once in each
direction.

Consider first cases \textup{(a)} and \textup{(b)}. Between two points
of \(I\) where \(\mathcal D < 0\), we may assume \(X, Y > 0\).
Indeed, where \(XY \le 0\) and \((X, Y) \ne (0, 0)\), we have \(D > 0\), so in
one direction both \(|X|\) and \(|Y|\) increase up to exit. At a common
zero exactly one derivative vanishes by \eqref{eq:opp} and
Section~\ref{sec:radtest}. Integrating the equation for this component
twice gives \(XY < 0\) on either side. The part where \(X < T\) is an
interval. Indeed, a local maximum \(X \ge T\) is excluded in
\textup{(a)} by \(X \le T\) and \(D(T, Y) > 0\), and in \textup{(b)} with
\(g_p(b) > T\) by the proof of \eqref{eq:seven}. In the remaining case
\(r = b \le T_p\) and \(g_p(b) \le T\), so \(X'' \ge X - T\). Such a maximum
would give \(X \equiv T\) locally, which is impossible by uniqueness.

On this interval both \(g_p, g_q\) are increasing. Suppose \(X, Y\)
increase together on two disjoint maximal intervals, allowing isolated
stationary points. Between them each component must have a maximum
followed by a minimum. In fact, if \(X'\) changes sign first, then
while \(X\) decreases and \(Y\) increases, \(X''\) decreases and \(Y''\)
increases. Hence \(X'\) cannot change sign again before \(Y'\) does.
At both maxima \(X \le g_p(Y)\), \(Y \le g_q(X)\), and at both minima
the inequalities are reversed. The same holds if \(Y'\) changes
sign first or both derivatives vanish together.

At a maximum of \(Y\) and the following minimum, write
\((x_i, y_i) = (X, Y)\), \(i = 1, 2\), respectively. Since \(x_1 < T\),
\[
 \widehat H'(g_p(y_1))=\bar g_q(g_p(y_1))-y_1
   \ge g_q(x_1)-y_1\ge0.
\]
Equality throughout would give \(X'' = Y'' = 0\) and either \(Y''' \ne 0\)
or a constant solution, so \(\widehat H'(g_p(y_1)) > 0\).
At the minimum \(g_p(y_2) \le x_2 < T\) and \(g_q(x_2) \le y_2\), hence
\(\widehat H'(g_p(y_2)) \le 0\). As \(y_2 < y_1\) and
\(\{\widehat H' > 0\}\) is an interval by the proof of Lemma~\ref{lm:qcurve},
\(\widehat H\) is nonincreasing up to \(g_p(y_2)\).
Since \(H < 0\) near zero, we obtain the contradiction
\[
  0=D(x_2,y_2)\le D(g_p(y_2),y_2)=H(g_p(y_2))<0.
\]
Reversing \(t\) proves the assertion for simultaneous decrease.

In \textup{(b)} suppose \(X \ge T\) and \(X' > 0\).
Then \(\mathcal{D} < 0\) requires \(Y' > 0\) and \(Y \le g_q(X)\).
If \(Y'\) changes from nonpositive to positive, then \(Y \ge g_q(X)\) at the change
and \(Y - g_q(X)\) increases thereafter. Thus \(\mathcal{D} < 0\) is possible only on
the first interval where \(Y' > 0\). At a crossing of \(T\) from below this interval
joins the one where \(X', Y' > 0\) and \(X < T\).
Indeed, \(X' = 0\) at the crossing is excluded by \(X'' \ge X - T\) if \(g_p(b) \le T\),
and by \(D(T, Z_p(T)) < 0\) otherwise. Hence \eqref{eq:gain} need be used only once
in each direction. At the points where \(\mathcal{D} < 0\) we have \(XY \le K\), since
\(Xg_q(X) \le 2/(e(q + 1))\) for \(X > T\). Adding the two bounds \(K/2\) gives
\eqref{eq:lossinside}.

In \textup{(c)}, \(g_p(r) > T\) and we need the following lemma.

\begin{lemma}\label{lm:crossT}
In case \textup{(c)}, suppose \(X = T\), \(X' \ge 0\), \(0 < Y \le r\), \(Y' \le 0\) and
\(g_p(Y) \le T\). Then \(X\) increases strictly until the trajectory leaves
\(0 < Y \le r\), \(0 < X < h\), in finite time.
\end{lemma}

We prove Lemma~\ref{lm:crossT} at the end of this section.
Consider a local minimum \(X = x \in (0, T]\) in the rectangle. Since
\(D(x, y) = 0\) and \(g_p(y) \le x\), we have \(0 < y = Y \le a\).
We claim that \(y < g_q(x)\). Otherwise \(H'(g_p(y)) \le 0\), whereas
\(H'(g_p(a)) = b - a > 0\). As above this would give
\(0 = D(x, y) \le H(g_p(y)) < 0\). In the direction in which \(Y' \le 0\)
initially, \(Y\) decreases and \(X\) increases up to exit or until
\(X = T\), where Lemma~\ref{lm:crossT} applies. Thus in this direction
there is no further negative contribution to \(\mathcal D\).
A zero of \(X\) has the same consequence by choosing signs and direction so that
\(Y \le 0\), \(Y' \le 0\) and \(X' \ge 0\). In fact in \(Y < 0 < X\) we have \(D > 0\),
\(X'' > 0\) and \(Y' < 0 < X'\) up to exit. The same applies if \(Y\) vanishes before
exit. While \(X \ge T\) increases, a change from \(Y' \le 0\) to \(Y' > 0\) implies
\(\mathcal{D} \ge 0\) thereafter as in \textup{(b)}.
In particular, \(\mathcal{D} \ge 0\) up to exit if initially \(X = \gamma\),
\(X' \ge 0\), \(Y' \le 0\) and \(g_p(Y) \le \gamma\).

On the smallest interval containing \(\{t \in I:\mathcal{D}(t) < 0\}\) we may
therefore assume \(X > 0\) in the interior.
The part where \(X \ge \gamma\) is an interval, with \(X\) monotone on either side.
If \(X < \gamma\) throughout, then \(X\) is monotone or first increases and then
decreases. Where \(X < \gamma\) and \(X\) is increasing, \(P = Y'\) satisfies
\(P'' \le P\). Thus \(P\) can be positive on at most one interval.

Where \(X \ge \gamma\), we extend \(\eta\) to \(y < 0\) by taking the inverse of \(g_q\)
on \([T, \infty)\). We have
\begin{equation}\label{eq:interior}
 -X'Y'+[(X - \eta(Y))Y']'
       = (X - \eta(Y))(Y - g_q(X)) - \eta'(Y)(Y')^2 \ge 0
\end{equation}
since \(g_q \ge r\) on \([\gamma, T]\). Integrating between two zeros of \(Y'\) in this
interval, we obtain \(\int\mathcal{D}\,dt \ge 0\).

On the remaining parts where \(Y' > 0\), \(V = X'\) satisfies \(V'' \le V\), also in the
sense of distributions across \(Y = 0\) by monotonicity of \(g_p\).
Thus \(V\) is positive on at most one interval on each such part.
At an interior crossing of \(\gamma\) from below, \(V = 0\) would give a strict
extremum, since neither root of \(D(\gamma, y) = 0\) equals \(Z_p(\gamma)\).
Thus \(V > 0\).
If \(Y' \le 0\), then \(D(\gamma, Y) \ge 0\). At or below the smaller root
\(\mathcal{D} \ge 0\) up to exit as shown above. At \(Y = r\) we would have
\(Y' = Y'' = 0\) and \(Y''' = -g_q'(\gamma)V < 0\), impossible at a maximum.
Thus \(Y' > 0\) and the two intervals of increase join.
We integrate \eqref{eq:gain} up to the supremum of the points where
\(\mathcal{D} < 0\), using \(X \le \eta(Y) \le 1\) and \(XY \le r\) at these points.
Applying the same argument from the other end, we obtain \eqref{eq:lossinside}.

By \eqref{eq:seven}, decay and boundedness of the derivatives, the trajectory
leaves the rectangle only finitely many times. If it leaves \(m \ge 1\) times,
\eqref{eq:Aq} and \eqref{eq:lossinside} give
\begin{equation}\label{eq:energycost}
               J/2 \ge 2m A_q - (m + 1)K \ge 2m(A_q - K) > 0.
\end{equation}
If the trajectory stays in the rectangle, \eqref{eq:convolution} gives \(J < 0\).
Also \(XY > 0\) throughout, by the argument for \(XY \le 0\) in \textup{(a)} and
\textup{(b)} and the discussion of zeros in \textup{(c)}.
Conversely, \(XY > 0\) or \(\min(\|X\|_\infty, \|Y\|_\infty) \le 1\) gives \(|Y| \le b\)
as observed at the beginning of Section~\ref{sec:box}.
Thus the trajectory stays in \eqref{eq:box} by \eqref{eq:seven}.
This proves \eqref{eq:smallmax}.

For later use, in case \textup{(c)} take \(X, Y > 0\).
Then \(\{X > T\}\) is empty or an interval.
In the latter case, starting at either end and going up to \(X = T\), we have
\begin{equation}\label{eq:outsmall}
 X' > 0,\qquad Y' \le 0\ \Longrightarrow \ g_p(Y) > X.
\end{equation}
Indeed, the argument at a minimum of \(X\) excludes even a stationary point with
\(X'' \ge 0\) at these values of \(X\). Once \(P = Y'\) becomes nonpositive, \(P'' \le P\)
implies \(P' < 0\) up to \(X = T\). If \(g_p(Y) \le X\), we could apply
Lemma~\ref{lm:crossT} at \(X = T\), a contradiction.

\subsubsection{Proof of Lemma~\ref{lm:crossT}}\label{sec:cross}
We estimate the variation of \((X')^2\) as a function of \(X\).
Recall from \eqref{eq:band} and \eqref{eq:radius} that \(p < 1\), \(q > 11/2\) and
\(g_p\) is increasing and concave on \([0, r]\).
Suppose that at \(t = 0\),
\[
 X = T,\quad X' \ge 0,\quad Y = k \in (0, r],\quad Y' \le 0,\quad g_p(k) \le T.
\]
We show that \(X\) increases until the trajectory leaves \(0 < Y \le r\), \(0 < X < h\),
and that this takes finite time. Put
\[
 \begin{gathered}
 \Delta = T/q,\quad \rho = k/b,\quad s = 1 - \rho,\qquad
 B = \frac{T - g_p(k)}{\Delta},\quad G = \frac{g_p(r) - T}{\Delta},\\
 H_1 = \frac{h - T}{\Delta},\qquad K_1 = \frac{b g_p'(k)}{\Delta}.
 \end{gathered}
\]
Let \(z \in (0, 8/5)\) be the positive root of \(F(z) = \rho z\) for
\(F(v) = (2 - v)e^v - 2\). It is unique since \(F'(v) = (1 - v)e^v\) decreases.
For \(X = T + \Delta v\), \(0 < v \le z\), and \(0 < Y \le k\) we have
\begin{equation}\label{eq:secant}
 D(X, Y) \ge D(X, k) > b\Delta(F(v) - \rho v)
                          \ge b\Delta s v(1 - v^2/z^2).
\end{equation}
Indeed \(D(T, k) \ge 0\), \(g_q(T + \Delta v) = b F'(q\log(1 + v/q)) > bF'(v)\) and
\(1 - F(v)/v = \sum_{j \ge 2}(j - 1)v^j/(j + 1)!\).
Since \(Y''(0) = k - b < 0\) and \(X'' \ge X - T + B\Delta\) while \(Y \le k\), we have
\(Y' < 0 < X'\) initially, even if \(X'(0) = Y'(0) = 0\).
By \eqref{eq:secant} the signs persist up to \(z\) unless an exit occurs.

Let \(P(v) = (X'/\Delta)^2\), \(P_z = P(z)\).
Then
\[
 P' = \frac{2(X - g_p(Y))}{\Delta},\qquad
 \frac{dY}{dv} = -\frac{D(X, Y)}{\Delta P},\qquad
 P'' = 2 + \frac{2g_p'(Y)D(X, Y)}{\Delta^2P}.
\]
By concavity of \(g_p\) and convexity of \(P\),
\[
 P_z \ge P(0) + 2Bz + z^2+
     2K_1s\int_0^z\frac{(z - v)v(1 - v^2/z^2)}{P(v)}\,dv.
\]
If \(P(0) = 0\), we integrate first from \(\varepsilon > 0\) and let
\(\varepsilon \to 0^{+}\), using \(P'(0+) = 2B\).
Put \(\lambda = P(0)/P_z\). By convexity,
\(P_z/P(zt) \ge 1/(\lambda + (1 - \lambda)t) \ge 4(1 - \lambda)(1 - t)\).
Substituting \(v = zt\), using \(\int_0^1 4t(1 - t)^2(1 - t^2)\,dt = 4/15\) and
dividing by \(1 - \lambda\), we get
\begin{equation}\label{eq:speed}
            P_z(P_z - 2Bz - z^2) \ge 8K_1s z^3/15.
\end{equation}
If the conclusion is false, let \(z < d \le H_1\) be the value of \(v\) at the first
zero of \(X'\) or its limit if \(X\) remains increasing and bounded.
In the latter case \(X' \to 0\). To estimate \(P_z\) from above we note that on
\([z, d]\),
\begin{equation}\label{eq:speedchord}
                  Y \le a + (r - a)\frac{v - z}{d - z},\qquad a = Z_p(T).
\end{equation}
In fact \(Y \le k \le a\) up to the first minimum of \(Y\).
After this minimum \(Y\) is a convex function of \(X\), since
\[
     (X'Y'' - Y'X'')' = g_p'(Y)(Y')^2 - g_q'(X)(X')^2 > 0.
\]
It remains to estimate the average of \(g_p\) on \([a, r]\).
We claim that it does not exceed \(T + \tfrac{4}{5}(g_p(r) - T)\).
Let \(w(t) = g_p(r) - g_p(re^{-t})\), \(l = -\log r\) and \(\lambda = \log(r/a)\).
Since \(w'(t) = 2r^pe^{-pt}(pl - 1 + pt)\) and \(pl > 1\), \(w(\sqrt{t})\) is concave.
By \eqref{eq:radius}, \(\mu(r) := G_p(r)/r < \gamma < T\).
Hence, by Jensen's inequality,
\[
 w(\lambda) < \int_0^\infty w(t)e^{-t}\,dt \le w(\sqrt{2}).
\]
In particular \(\lambda < 3/2\). By the same concavity,
\(w(\lambda s) \ge s^2w(\lambda)\) for \(0 \le s \le 1\).
The average of \(s^2\) on \([0, 1]\) with weight \(e^{-\lambda s}\) decreases with
\(\lambda\) and is greater than \(1/5\) at \(\lambda = 3/2\).
Making the change of variable \(y = re^{-\lambda s}\) in the average of \(g_p\) proves
the claim. Integrating \(P'\) from \(z\) to \(d\) and using \eqref{eq:speedchord}, we
obtain
\begin{equation}\label{eq:loss}
                 P_z \le \tfrac{8}{5} G(d - z) - d^2 + z^2.
\end{equation}

Put \(A = 1/(1 + p)\), \(\mu(y) = G_p(y)/y\),
\(\delta = g_p(r)/\mu(r) - 1 = p - 1/(l + A)\) and \(\tau = G_q(T)/(b\Delta) < 2\).
Since \(x - G_q(x)/g_q(x)\) increases up to \(T\), \(\mu(r) \le T - \tau\Delta\), while
\(D(T, k) \ge 0\) gives \(\mu(k) \ge T - \tau\Delta/\rho\).
Also \(\delta < 1/2\), since \(l > 2\), \(pl < \log(2l) + 2/11\) and
\(\log(2l) \le \log4 + (l - 2)/2\). Using \(g_p(k)/\mu(k) \ge 1 + \delta\) we get
\[
              G < q\delta,\qquad G \le (1 + \delta)\tau s/\rho < 3s/\rho.
\]
We also have \(\rho K_1 \ge G - B/2\). Indeed for \(j = p - 1/|\log k|\) we have
\(\rho K_1 = j(q - B)\), which suffices if \(j \ge \delta\).
Otherwise \(\log(r/k) < A\) and logarithmic differentiation gives
\((q + G)/(q - B) \le e^{jA} \le 1 + j\), proving the bound.

It follows from \eqref{eq:speed} that
\[
 P_z \ge z^2/2 + Bz + \sqrt{8K_1 s z^3/15}
       \ge z^2/2 + \sqrt{8/45}\,G z^{3/2}.
\]
For the last step use \(\sqrt{(1 - B/(2G))_+} \ge 1 - B/G\).
On the other hand \(P_z \ge z^2\) and \eqref{eq:loss} imply \(4G/5 \ge 2z\).
Hence \(z > 1\), since for \(z \le 1\) the series in \eqref{eq:secant} gives
\(s \le (3 - e)z^2 < z^2/3\). As \(d \le H_1 \le 2 + 6/(5q)\) by logarithmic
differentiation, \eqref{eq:loss} gives \(P_z \le \tfrac{8}{5} G(2 - z) - 3 + z^2\),
using \(G < q/2\). We conclude that
\[
 \Psi(z) := \sqrt{8/45}\,z^{3/2}+
 \frac{3 - z^2/2}{3}\left(\frac{1}{s} - 1\right) - \frac{8}{5}(2 - z) \le 0.
\]
To see that this is impossible, write \(s = z^2\int_0^1 t(1 - t)e^{zt}\,dt\).
On \([1, 8/5]\) we have \((\log s)' \ge 2/z\) and \((\log s)'' \le -2/z^2 + 1/4 < 0\),
since the variance on \([0, 1]\) is at most \(1/4\).
Thus \((1/s)'' > 0\) and \(-z(1/s)' \ge 2/s\), whence \(\Psi'' > 0\).
Substituting \(3.955 < e^{11/8} < 3.956\) in \(s = 1 - F(z)/z\) and its derivative
gives \(\Psi(11/8) > 1/30\) and \(|\Psi'(11/8)| < 1/50\).
Hence the tangent at \(11/8\) is positive throughout the interval, a contradiction.

\subsection{Ground states in \texorpdfstring{$\mathcal B$}{B}}\label{sec:negative}
By \eqref{eq:smallmax} it suffices to minimize \(J\) among positive
solutions of \eqref{eq:opp}. We call a solution decreasing if \(X, Y\)
are even and \(X', Y' < 0\) on \((0, \infty)\). Outside \eqref{eq:band}
we shall prove uniqueness up to translation. For the exponents in \eqref{eq:band}
we have to compare the actions of different positive solutions.

\subsubsection{Comparison where both nonlinearities are increasing}
Suppose first that \((p, q)\) lies outside \eqref{eq:band}. Since
\(Y \le b\), the proof of \eqref{eq:seven} gives
\begin{equation}\label{eq:caprange}
                        X \le T,\qquad Y < T_p.
\end{equation}
In case \textup{(b)} with \(g_p(b) > T\), even a local maximum
of \(X\) greater than or equal to \(T\) was excluded. By the same argument
at the two suprema, \eqref{eq:caprange} holds for bounded positive solutions
of the equations in \eqref{eq:opp} with \(X'Y' = -D(X, Y)\) and \(\sup Y \le b\).

For two such solutions the differences \(w = X_1 - X_2\), \(z = Y_2 - Y_1\) satisfy
\begin{equation}\label{eq:growth}
             w'' = w + A z,\qquad z'' = z + B w,\qquad A, B \ge 0,
\end{equation}
where \(A, B\) are the difference quotients of \(g_p, g_q\), respectively.
With nonnegative initial data \(w(0), z(0),\allowbreak w'(0), z'(0)\), we have
\(w, z \ge 0\) and \((w + z)'' \ge w + z\) on \([0, \infty)\). Boundedness
then gives \(w = z = 0\). We shall also use the following consequence of
\eqref{eq:growth} on an interval. If the initial data are nonnegative
and not all zero, and \(A, B > 0\) on \((0, t)\), then \(w, z > 0\) and
\begin{equation}\label{eq:growing}
                 w' > w\tanh t,\qquad z' > z\tanh t\qquad(t > 0)
\end{equation}
by \((w'\cosh t - w\sinh t)' = Az\cosh t\) and the corresponding
identity for \(z\).

Comparing a solution with its reflection about a zero of \(X'\), say
\(t = 0\), we may take \(w(0) = z(0) = w'(0) = 0\) and \(z'(0) = 2|Y'(0)|\).
Hence \(X, Y\) are even about any critical point of either component,
and there can be only one such point since two would give a period.

Let \(x = X(0)\), \(y = Y(0)\). By the first integral and convolution
with \(e^{-|t|}/2\),
\(D(x, y) = 0, \,x < g_p(y), \,y < g_q(x)\).
In particular \(Z_p(x) < y < g_q(x)\), so \(H(x) < 0 < H'(x)\) by
\eqref{eq:minpot}. To show that \(\widehat{H}\) takes positive values, we use
\(K_p(g_p(y)) = yg_p(y) - G_p(y)\), which gives
\begin{equation}\label{eq:ctr}
 \widehat{H}(g_p(y)) = D(x, y) + \int_x^{g_p(y)}(\bar{g}_q(s) - y)\,ds,
 \quad 0 \le x \le T,\quad 0 \le y \le T_p.
\end{equation}
Since \(\bar{g}_q(s) \ge g_q(x) > y\) on \([x, g_p(y)]\), it follows that
\(\widehat{H}(g_p(y)) > 0\).

Conversely, suppose \(\max\widehat{H} > 0\). By the proof of
Lemma~\ref{lm:qcurve}, \(\{\widehat{H}' > 0\}\) is an interval containing
the first positive zero \(\beta\) of \(\widehat{H}\). We claim that
\(\beta < T\). We need only consider \(T < b_p\). If \(\bar{g}_p(b) \le T\),
then \(\widehat{H}' = b - Z_p \le 0\) on \([T, b_p]\). If \(\bar{g}_p(b) > T\),
then \(H(T) = D(T, Z_p(T)) > 0\) by Lemma~\ref{lem:cap} for \(p \ge 1\)
and by case \textup{(a)} of \eqref{eq:choice} for \(p < 1\), since
\eqref{eq:band} is excluded. Thus in either case \(\beta < T\), and
\(H(x) < 0 < H'(x)\) at a center implies \(x < \beta\).

For \(0 < x < \beta\) the minimum of \(D(x, \cdot)\) on \([0, T_p]\) is
\(H(x) < 0\). If \(b \ge T_p\), then \(D(x, T_p) > 0\) by Lemma~\ref{lem:cap}.
If \(b < T_p\), then \(D(x, b) \ge D(\beta, b) > 0\), since
\(Z_p(\beta) < g_q(\beta) < b\). By strict convexity there is a unique
\(R(x)\) with \(D(x, R(x)) = 0\) and \(Z_p(x) < R(x) < \min(b, T_p)\).
We have
\[
 R'(x) = \frac{R(x) - g_q(x)}{g_p(R(x)) - x},\qquad
 R(\beta) = Z_p(\beta) < g_q(\beta).
\]
Near zero \(g_q(x) < Z_p(x) < R(x)\) since \(pq > 1\). At any zero of
\(g_q - R\) we have \(R' = 0\) and \(g_q' > 0\). Hence \(g_q - R\) vanishes
exactly once, say at \(\alpha\), and \(R\) decreases on \((\alpha, \beta)\).
Every decreasing solution therefore satisfies
\((X(0), Y(0)) = (x, R(x)), \,\alpha < x < \beta\).
For \(x_1 > x_2\) in this interval we would have \(w(0) = x_1 - x_2 > 0\)
and \(z(0) = R(x_2) - R(x_1) > 0\) in \eqref{eq:growth}, proving uniqueness.

Conversely, start at \((x, R(x))\), \(\alpha < x < \beta\), with \(X'(0) = Y'(0) = 0\).
Then \(X'', Y'' < 0\) at zero. Until the first zero of \(X'Y'\) we have
\(D \le 0\), so neither component can vanish alone. At a common zero
\(t_1\), one derivative, say \(X'\), would vanish by
\eqref{eq:opp}, giving
\(X(t) = -\int_t^{t_1}\sinh(s - t)g_p(Y(s))\,ds < 0, \,0 < t < t_1\).
If \(X', Y'\) first vanish together at \((x_1, y_1)\), then
\(x_1 \ge g_p(y_1)\), \(y_1 \ge g_q(x_1)\). By \eqref{eq:ctr},
\[
     \widehat{H}(g_p(y_1)) = \int_{g_p(y_1)}^{x_1}(y_1 - g_q(s))\,ds \ge 0,
\]
contrary to \(0 < g_p(y_1) \le x_1 < x < \beta\).

If \(X'\) vanishes first, then \(X'' > 0\) there, since \(X'' = 0\)
would give \(X''' = -g_p'(Y)Y' > 0\), contrary to \(X' < 0\) on the left.
The analogous assertion holds for \(Y'\). Hence the sets of \(x\) for
which \(X'\) or \(Y'\) vanishes first are disjoint and open.
At \(x = \alpha\),
\[
 X''(0) < 0,\quad Y''(0) = Y'''(0) = 0,\quad
 Y^{(4)}(0) = -g_q'(\alpha)X''(0) > 0.
\]
By continuity \(Y'\) vanishes first near \(\alpha\) and similarly \(X'\)
vanishes first near \(\beta\). By connectedness, for some
\(x \in (\alpha, \beta)\) both derivatives remain negative on \((0, \infty)\).
A positive constant limit would give a zero of \(H\) in \((0, \beta)\).
Hence \((X, Y) \to (0, 0)\) at infinity and even reflection gives the
desired solution by \eqref{eq:smalltail}.

Let \((w, z)\) belong to the kernel in the variables \((X, Y)\).
The identity in the proof of \eqref{eq:kdim} with \((X', Y')\) gives
\(Y''(0)w(0) + X''(0)z(0) = 0\). Subtracting a multiple of \((X', Y')\)
we may assume \(w'(0) = 0\). Since \(X''(0), Y''(0) < 0\), we can choose
the sign so that \(w(0) \ge 0\), \(z(0) \le 0\) and, by reflection, take
\(z'(0) \le 0\). Now \eqref{eq:growth} applied to \((w, -z)\) gives \(w = z = 0\).
Moreover \((X', Y') \in H^2\) by \eqref{eq:smalltail} for \(p > 1\) and by the
estimates below for \(p \le 1\).

Fix \(\mathbf{c}_3 \le p < \mathbf{c}_2\) and let \(q \to q_{\mathrm{c}}(p)^{-}\).
Since \(pq > 1\) at the limit, \(\widehat{H} < 0\) on a fixed interval
\((0, \delta)\) by the proof of Lemma~\ref{lm:qcurve}. Thus
\(\widehat{H}(g_p(y)) > 0\) implies \(g_p(y) \to a\), the only positive
zero of \(\widehat{H}\) at \(q = q_{\mathrm{c}}(p)\). Hence \(y \to Z_p(a)\)
and \(x \to a\) since \(y < g_q(x)\), \(x \le T\) and \(a \le T_{q_{\mathrm{c}}(p)}\).
The centered solutions converge in \(C^2\) on compact intervals to the
constant solution in \eqref{eq:constant}. For \(p < \mathbf{c}_3\) we have
\(X(0) < T\), \(Y(0) < T_p\) at \(q = q_A(p)\), where we start the continuation
in Section~\ref{sec:last}.

\subsubsection{Symmetry of positive solutions}\label{sec:tails}
In \eqref{eq:band}, \(X\) may exceed \(T\). Since \(g_q\) is decreasing
on \((T, \infty)\), we first compare the two parts of the solution on
which \(X \le T\), starting from the two ends of the line. We shall then
use reflection on the interval where \(X > T\).

Let \(p \le 1 < pq\) and suppose
that \((X, Y) \to (0, 0)\) as \(t \to -\infty\). By \eqref{eq:leading},
\(Y, Y' = Ae^t + O(e^{(1 + c)t})\). If \(A \ne 0\), we may assume \(A > 0\).
Since \(g_p(Y) \sim 2A^p|t|e^{pt}\), integration of \(-X'' + X = g_p(Y)\)
when \(p < 1\) and \eqref{eq:resonance} when \(p = 1\) give
\begin{equation}\label{eq:lead}
 X \sim \begin{cases}
     2A^p|t|e^{pt}/(1 - p^2), &p < 1,\\
     At^2 e^t/2, &p = 1,
       \end{cases}
 \qquad X'/X \to p,\qquad Y'/Y \to 1.
\end{equation}
In particular, if \(X, Y > 0\) near \(-\infty\), then \(A > 0\). Indeed,
\(-Y'' + Y = g_q(X) > 0\) on \((-\infty, t_0]\) for some \(t_0\), whence
\(A \ge e^{-t_0}Y(t_0) > 0\) by comparison with \(e^{t - t_0}Y(t_0)\).
It also follows from \eqref{eq:opp} and \eqref{eq:lead} that
\((X', Y') \in H^2((-\infty, t_0])^2\).

We now assume \(p < 1 < pq\). We show that the solutions satisfying
\eqref{eq:lead} near \(-\infty\) form a two-dimensional real analytic
manifold, with \(l = X(t_0)\) and \(d = Y(t_0)\) as parameters if \(t_0\) is
sufficiently negative. By \eqref{eq:lead}, \(l = O(d^p(1+|\log d|))\).
In terms of \(\tau = t - t_0\), the equations on \((-\infty, 0]\) become
\begin{equation}\label{eq:KD}
 X = l e^\tau + K_{\mathrm{D}} g_p(Y),\qquad
 Y = d e^\tau + K_{\mathrm{D}} g_q(X),\qquad
 K_{\mathrm{D}}(\tau, \sigma) = \tfrac{1}{2}(e^{-|\tau - \sigma|} - e^{\tau + \sigma}).
\end{equation}
Given \(Y\) with \(\sup_{\tau \le 0}e^{-\tau}|Y - de^\tau|\le d/2\),
we have \(|g_p(Y)|+de^\tau |g_p'(Y)|\le C d^p(1+|\log d|+|\tau|)e^{p\tau}\).
Using \(p < 1\) in the first equation and \(pq > 1\) in the second, we obtain
successively
\[
 \begin{aligned}
 |X|+|X'|&\le C d^p(1+|\log d|)(1+|\tau|)e^{p\tau},\\
 |K_{\mathrm{D}}g_q(X)|+|(K_{\mathrm{D}}g_q(X))'|
       &\le C d^{pq}(1+|\log d|)^{q+1}e^\tau.
 \end{aligned}
\]
The same estimates hold for the derivatives with respect to \(Y/d\) in
the above weighted norm. Since \(d^{pq - 1}(1+|\log d|)^{q + 1} \to 0\)
as \(d \to 0^{+}\), substitution of the first equation in the second
gives a contraction in \(Y/d\).

To prove analytic dependence on \(l, d, p, q\), write
\(Y = e^\tau\widetilde{Y}\), \(X = (1+|\tau|)e^{p\tau}\widetilde{X}\).
By \eqref{eq:lead}, \(\widetilde{X}, \widetilde{Y}\) are bounded above
and away from zero, so their logarithms are analytic in a complex
neighborhood in the supremum norm. In the first integral of \eqref{eq:KD}
the factor \(e^{p(\sigma - \tau)-|\tau - \sigma|}\) decays exponentially
in \(|\tau - \sigma|\) since \(p < 1\). In the second we use \(pq > 1\).
The analytic implicit function theorem now applies. By \eqref{eq:leading}, the coefficient
of \(e^t\) in \(Y\) is continuous under local convergence provided
\(X, Y \to 0\) uniformly at \(-\infty\).

Write \(P = Y'\), \(V = X'\). The variations \((w, z)\) of \((Y, X)\) satisfy
\begin{equation}\label{eq:var}
    -w'' + w = g_q'(X)z,\qquad -z'' + z = g_p'(Y)w.
\end{equation}
The derivatives with respect to \(l, d\) belong to \(H^2((-\infty, t_0])^2\)
by \eqref{eq:KD} and \eqref{eq:var}, since \(w = O(e^t)\) and
\(z = O((1+|t|)e^{pt})\). Their values at \(t_0\) are \((0, 1)\) and
\((1, 0)\), respectively. Hence by \eqref{eq:kdim} they span the space
of \(H^1\) solutions of \eqref{eq:var} on this half-line.

Let \(1/q < \mu < p\). Since \(z = O(e^{\mu t})\) and
\(g_q'(X) = O(e^{(q - 1)\mu t})\), we have \(w'' - w = O(e^{q\mu t})\).
Thus \(e^{-t}w\) has a finite limit at \(-\infty\). As \(P \sim Ae^t\),
we may subtract a multiple of \((P, V)\) so that \(w = o(e^t)\). It follows that
\begin{equation}\label{eq:free}
 w(t)=-\int_{-\infty}^t\sinh(t-s)g_q'(X(s))z(s)\,ds .
\end{equation}
Suppose \(z(t_1) = 0\) and put \(M = \sup_{t \le t_1}e^{-\mu t}|z(t)|\).
By \eqref{eq:free} and \(g_p'(Y) = O(e^{(\mu - 1)t})\),
\[
 |w(t)|\le CMe^{q\mu t},\qquad
 |-z''+z|\le CMe^{(q\mu-1)t_1}e^{\mu t}\qquad(t\le t_1).
\]
Comparison with a multiple of \(e^{\mu t}\) gives
\((1 - \mu^2)M \le Ce^{(q\mu - 1)t_1}M\). Since \(q\mu > 1\), this implies
\(M = 0\) if \(t_1\) is sufficiently negative. Thus unless \(w = z = 0\)
we may assume \(z < 0\) near \(-\infty\), and we obtain
\begin{equation}\label{eq:tailorder}
               w,w'>0,\qquad z'<z<0
\end{equation}
as long as \(0 < X < T\) and \(0 < Y < T_p\). Indeed, while \(z < 0\), \eqref{eq:free} gives \(w, w' > 0\)
and \((e^t(z' - z))' = -e^tg_p'(Y)w < 0\). In particular \(e^{-t}z\) is
decreasing and negative, so \(z = O(e^t)\) at \(-\infty\).

If \((X_i, Y_i)\), \(i = 1, 2\), are distinct solutions with \(Y_i \sim e^t\)
as \(t \to -\infty\), then \(w = Y_1 - Y_2 = o(e^t)\), \(z = X_1 - X_2 = O(e^{\mu t})\).
The difference quotients of \(g_p, g_q\) satisfy the same estimates as
\(g_p'(Y), g_q'(X)\) by \eqref{eq:lead}. Hence \eqref{eq:tailorder} holds
up to a change of sign as long as \(0 < X_i < T\) and \(0 < Y_i < T_p\).

We return to \eqref{eq:band}. For a positive solution of \eqref{eq:opp} put
\[
              A=g_q(X)-Y=-P',\qquad B=g_p(Y)-X=-V'.
\]
We shall prove that, up to translation, \(X, Y\) are even. Moreover, unless
the solution is decreasing up to translation, at the first zero of \(PV\)
starting from \(-\infty\) we have
\begin{equation}\label{eq:firststop}
                P = 0,\qquad V > 0,\qquad A > 0,\qquad B > 0.
\end{equation}
When \(X \le T\), we have already proved that the solution is decreasing
up to translation. Suppose now that \(\{X > T\} \ne \emptyset\). This set is
an interval. We compare the solution on the two sides of this interval,
taking \(t\) increasing from each end towards the interval.
We first observe that \(V > 0\) and \(V' < V\) up to \(X = T\).
If \(P \le 0\), this follows from \eqref{eq:outsmall}.
For \(P > 0\), \(Y\) has been increasing up to this point and
\[
               X - V = \int_{-\infty}^t e^{s - t}g_p(Y(s))\,ds < g_p(Y(t)).
\]

Denote the two restrictions by \((X_i, Y_i)\), translating each so that
\(Y_i \sim e^t\) at \(-\infty\).
If they are distinct we may assume by \eqref{eq:tailorder} that
\(Y_1 > Y_2\), \(P_1 > P_2\) and \(V_2 - V_1 > X_2 - X_1 > 0\) up to \(X_2 = T\).
We need to compare \(V_1, V_2\) at equal values of \(X\). Let
\(X_i(t_i) = x\), \(0 < x \le T\). Since \(t_1 > t_2\) and \(V_1' < X_1'\),
\(V_1(t_1) - V_1(t_2) < x - X_1(t_2) < V_2(t_2) - V_1(t_2)\).
Taking \(x = X\) as independent variable, we obtain \(V_1(x) < V_2(x)\).

We have \(Y_1(x) > Y_2(x)\) for small \(x\). Suppose \(Y_1(T) < Y_2(T)\)
and let \(x_0\) be the last point where \(Y_1 = Y_2\). By \eqref{eq:opp},
\[
       \frac{dY_i}{dx}=-\frac{D(x,Y_i)}{V_i^2},\qquad
       \frac{dP_i}{dx}=\frac{Y_i-g_q(x)}{V_i}.
\]
At \(x_0\), \(\frac{d}{dx}(Y_1 - Y_2) \le 0\) and \(V_1 < V_2\), so the
first equality gives \(D \ge 0\), hence \(P_1 \le P_2 \le 0\).
By the argument following \eqref{eq:outsmall}, \(P_2' < 0\) from this
point on. Since \(Y_1 < Y_2 < g_q(x)\) on \((x_0, T]\), the second equality
gives \(\frac{d}{dx}(P_1 - P_2) < 0\) there and \(P_1(T) < P_2(T)\).

To compare \(P_1(T)\) and \(P_2(T)\) from inside \(\{X > T\}\), reflect
the solution about the midpoint \(t_0\) of this interval. The solution
and its reflection now reach \(T\) at the same time. Their differences
\(w = Y_1 - Y_2\), \(z = X_1 - X_2\) satisfy
\[
 w'' = w + \alpha z,\qquad z'' = z - \beta w,\qquad \alpha, \beta > 0,
\]
with \(w(t_0) = z(t_0) = 0\). To the left of \(t_0\) in this interval,
all such solutions satisfy
\begin{equation}\label{eq:riccati}
        w' = -a_0w - b_0z,\qquad z' = c_0w - a_0z,\qquad a_0, b_0, c_0 > 0.
\end{equation}
To see this, let \((w, z)\) be any nonzero solution vanishing at \(t_0\).
Then
\(w'z - z'w = -\int_t^{t_0}(\alpha z^2 + \beta w^2)\,ds < 0\).
Thus \((w(t), z(t))\) determines the solution uniquely. Taking in turn
\((w(t), z(t)) = (0, 1), (1, 0)\), we get \(b_0, c_0 > 0\) in \eqref{eq:riccati}.
The diagonal entries are equal since
\(w_1'z_2 + z_1'w_2 - w_1z_2' - z_1w_2'\) is constant and vanishes at \(t_0\).
Finally, \(a_0' = a_0^2 - b_0c_0 - 1\) and \(a_0\sim1/(t_0 - t)\) as
\(t \to t_0^{-}\), so \(a_0 > 0\).

At the left endpoint we have \(z = 0\) and \(z' = V_1(T) - V_2(T) < 0\).
It follows from \eqref{eq:riccati} that
\(Y_1(T) - Y_2(T) = w < 0, \,P_1(T) - P_2(T) = w' = -a_0w > 0\),
contrary to \(P_1(T) < P_2(T)\) when \(Y_1(T) < Y_2(T)\). This proves symmetry.

We may now apply \eqref{eq:riccati} to \((P, V)\), with
\(\alpha = -g_q'(X)\) and \(\beta = g_p'(Y)\). Since
\(PV' - VP' = c_0P^2 + b_0V^2 > 0\), \(V\) cannot vanish first while \(P > 0\).
At the first zero of \(P\) with \(V > 0\), we have
\(P' = -b_0V < 0\) and \(V' = -a_0V < 0\).
On the outer interval the same conclusion follows from \eqref{eq:outsmall}
and \(P'' = P - g_q'(X)V\), since \(Y < b\) at \(X = T\).
Two common zeros of \(P, V\) would imply periodicity. This proves
\eqref{eq:firststop}.

\subsubsection{Comparison of the actions}\label{sec:arc}
Let \(t_0\) be the first zero of \(P = Y'\) starting from \(-\infty\).
By \eqref{eq:opp} and \eqref{eq:firststop}, \(X', Y' > 0\) on
\((-\infty, t_0)\) and \(D(X(t_0), Y(t_0)) = 0\). To compare the actions we vary
\(x = X(t_0)\). For which values of \(x\) can \(Y(t_0)\) be the larger root
\(R(x)\) of \(D(x, \cdot) = 0\)?

For \(q \le q_{\mathrm{c}}(p)\) let \(c\) be the first positive zero of
\(H\). For \(q > q_{\mathrm{c}}(p)\) we have \(H < 0\) on \((0, b_p]\)
and instead take \(c\) where \(R\) meets \(g_q\) to the right of \(T\).
Indeed \(\bar{g}_p(b) > T\) by \eqref{eq:choice}, so \(g_q(T) > Z_p(T)\).
There is a unique \(\xi \in (T, \min(1, b_p))\) with \(g_q(\xi) = Z_p(\xi)\).
For \(T < x < \xi\) with \(g_q(x) \le T_p\) we have
\[
       \frac{d}{dx}D(x, g_q(x)) = g_q'(x)(g_p(g_q(x)) - x) < 0 .
\]
At the left endpoint \(D(x, g_q(x)) > 0\) by Lemma~\ref{lem:cap} if
\(b \ge T_p\) and by \(D(T, b) = \widehat{H}(g_p(b)) > 0\) if \(b < T_p\).
Since \(D(\xi, g_q(\xi)) = H(\xi) < 0\), there is exactly one zero \(c\)
in this interval.

For either choice of \(c\), strict convexity of \(D(x, \cdot)\) gives a unique
\(R(x)\) such that
\begin{equation}\label{eq:Rarc}
          D(x, R(x)) = 0,\quad Z_p(x) < R(x) < \min(b, T_p),\quad 0 < x < c.
\end{equation}
Indeed the minimum \(H(x)\) is negative on \((0, c)\). If \(b \ge T_p\) we have \(D(x, T_p) > 0\)
by Lemma~\ref{lem:cap}. If \(b < T_p\), then
\(D(x, b) > D(c, b) \ge D(c, R(c)) = 0\), where we set \(R(c) = Z_p(c) \le g_q(c)\)
for \(q \le q_{\mathrm{c}}(p)\) and \(R(c) = g_q(c) > Z_p(c)\) otherwise.

The smaller root is less than \(g_q(x)\). We need only consider
\(g_q(x) < Z_p(x)\), in which case \(x < T\) since \(g_q(c) \ge Z_p(c)\).
Taking \(y = g_q(x)\) in \eqref{eq:ctr}, we have \(g_p(y) < x\), so
\[
 D(x, y) = H(g_p(y)) - \int_{g_p(y)}^x(y - g_q(s))\,ds < 0 .
\]
On \eqref{eq:Rarc} put \(A = g_q(x) - R(x)\), \(B = g_p(R(x)) - x\)
and \(k = A/B\). Recall from \eqref{eq:radius} that
\(D(\gamma, r) = 0\) and \(\gamma < T < g_p(r)\).
Hence \(H(\gamma) < 0 < H'(\gamma)\), so \(\gamma < c\) and
\(R(\gamma) = r = g_q(\gamma)\). As \(R' = -k\), at every zero of \(A\)
below \(T\) we have \(A' = g_q' > 0\). Thus \(A < 0\) on \((0, \gamma)\)
and \(A > 0\) on \((\gamma, \min(T, c))\).

For \(T \le x < c\) we have \(A > 0\) by \eqref{eq:Rarc} if \(g_q(x) \ge \min(b, T_p)\).
Otherwise \(g_q > Z_p\) on \([x, c)\) since \(g_q(c) \ge Z_p(c)\).
The derivative of \(D(s, g_q(s))\) computed above gives
\(D(x, g_q(x)) > D(c, g_q(c)) \ge 0\), whence \(g_q(x) > R(x)\).
At \(x = c\) the two roots coincide and \(B = 0\) if \(q \le q_{\mathrm{c}}(p)\).
If \(q > q_{\mathrm{c}}(p)\), then \(R(c) = g_q(c)\), \(A(c) = 0\) and \(B(c) > 0\).

As long as \(P, V > 0\), \(D < 0\). Thus for \(q \le q_{\mathrm{c}}(p)\) an increasing
solution starting from zero cannot cross \(x = c\).
For \(q > q_{\mathrm{c}}(p)\), at a point with \(A \ge 0\), \(B > 0\) and \(D = 0\), we
have \(g_q(x) \ge Y > Z_p(x)\). Hence \(x < \xi\), and \(x > c\) is impossible since
\(D(x, g_q(x)) < 0\) for \(c < x < \xi\). In particular, at the first zero in
\eqref{eq:firststop} we have \(\gamma < x < c\).

At the center of a decreasing solution, \(B > 0\) by the convolution formula for
\(X\), \(A \ge 0\) and \(x < 1\). If \(A = 0\), then \(P''' = g_q'(x)B\) there, excluding
\(x < T\). For \(x = T\) we have \(Y < b\). Thus the center belongs to the same arc,
possibly with \(x = c\) when \(q > q_{\mathrm{c}}(p)\).

For every \(0 < x < c\) we now prove that there exists
a unique solution of \eqref{eq:opp} on \((-\infty, 0]\) such that
\begin{equation}\label{eq:rise}
 (X,Y)(-\infty)=(0,0),\quad P,V>0\quad(t<0),\qquad (X,Y)(0)=(x,R(x)).
\end{equation}
By \eqref{eq:opp}, \(P(0)V(0) = 0\).

For uniqueness take \(s = X\) as independent variable. By \eqref{eq:opp},
\[
     V^2\frac{dY}{ds}=-D(s,Y),\qquad
     \frac{dV^2}{ds}=2(s-g_p(Y)).
\]
If there are two solutions, we may assume \(Y_1 > Y_2\) and \(V_1 < V_2\) at
some small \(s_0 > 0\) by the comparison at equal values of \(X\) in
Section~\ref{sec:tails}. Since \(Y_i < T_p\), \(V_2^2 - V_1^2\) increases
as long as \(Y_1 > Y_2\). Hence
\[
 V_2^2\frac{d}{ds}(Y_1-Y_2)>D(s,Y_2)-D(s,Y_1)\ge-b_p(Y_1-Y_2)
\]
by \(D(s, Y_1) < 0\) and \(D_y \le b_p\). As \(V_2^2 \ge (V_2^2 - V_1^2)(s_0) > 0\),
integration gives \(Y_1(x) > Y_2(x)\), contrary to \eqref{eq:rise}.

For the existence of a solution, let first \(x\) be small. Since
\(R(x) \sim (1 + p)^{1/p}Z_p(x)\) as \(x \to 0^{+}\) by \eqref{eq:Rarc},
we may take \(l = x\) and \(d = R(x)\) in \eqref{eq:KD}. Indeed,
\(x = O(d^p|\log d|)\). The estimates following \eqref{eq:KD} give
\(Y, Y' = de^t(1 + o(1))\) uniformly on \((-\infty, 0]\), whence \(P(0) > 0\)
and \(V(0) = 0\). By \(-V'' + V = g_p'(Y)P > 0\) we get \(V > 0\) on
\((-\infty, 0)\).

Let \(x_i \to x \in (0, c)\) and suppose that \eqref{eq:rise} holds at \(x_i\).
The solutions and their second derivatives are uniformly bounded.
Passing to a subsequence we obtain a nondecreasing solution with
\((X, Y)(0) = (x, R(x))\). Its limit at \(-\infty\) is zero since \(H < 0\)
on \((0, c)\) excludes a positive constant limit. By \eqref{eq:opp}
and uniqueness for zero data, both components are positive.
At an interior zero of \(V\), \(V' = 0\) would give \(Y = Z_p(X)\), hence
\(0 = D(X, Y) = H(X) < 0\). At an interior zero of \(P\), \(P' = 0\) gives
\(Y = g_q(X)\), so \(X = \gamma\) by the comparison of the two roots of
\(D(X, \cdot) = 0\). But then \(P'' = -g_q'(\gamma)V < 0\), contrary to \(P \ge 0\).
Thus \eqref{eq:rise} holds at \(x\). By monotonicity the convergence to zero
at \(-\infty\) is uniform, so the coefficients in \eqref{eq:leading} also
converge.

To continue in \(x\), we use the variation \((P, V)\) given by translation
and an independent variation \((w, z)\) as in \eqref{eq:tailorder}. Put
\(W_1 = Vw - Pz\) and \(U = V'z - Vz'\).
Differentiating \(PV + D(X, Y) = 0\) along the variation gives
\(Vw' + Pz' = P'z + V'w\). Hence by \eqref{eq:var},
\begin{equation}\label{eq:arcvar}
      \left(\frac{W_1}{V^2}\right)'=\frac{2P}{V^3}U,\qquad
      U'=g_p'(Y)W_1 .
\end{equation}
Near \(-\infty\), \(W_1 > 0\) by \eqref{eq:tailorder}, so \(U > 0\) since
\(U(-\infty) = 0\). Thus \(W_1, U > 0\) on \((-\infty, 0)\) and \(U(0) > 0\).

If \(V(0) = 0\), then \(V'(0) = -B < 0\) and \(z(0) = -U(0)/B < 0\).
The implicit function theorem on the manifold in Section~\ref{sec:tails}
allows us to prescribe \(X(0) = x, \,V(0) = 0\) for nearby \(x\).
Since \(D_y = B > 0\), the first integral gives \(Y(0) = R(x)\).
If \(P(0) = 0 < V(0)\), then \(A = -P'(0) > 0\). Indeed, \(A = 0\) would give
\(x = \gamma\) and \(P''(0) = -g_q'(\gamma)V(0) < 0\), contrary to \(P > 0\)
on the left. Now \(w(0) = W_1(0)/V(0) > 0\) by \eqref{eq:arcvar}, so we can
prescribe \(Y(0) = R(x), \,P(0) = 0\), and \(D_x = A > 0\) gives \(X(0) = x\).
This proves \eqref{eq:rise} for nearby \(x\) if only one derivative
vanishes at zero.

It remains to consider \(P(0) = V(0) = 0\). In this case \(A, B > 0\), since
\(x = \gamma\) would imply \(P'''(0) = g_q'(\gamma)B > 0\).
For nearby data prescribe \(X(0) = x\), \(V(0) = 0\) and set
\(m_0(p, q, x) = P(0)\). If \(m_0 \ge 0\), we have \eqref{eq:rise}.
To deal with \(m_0 < 0\), let \(t_1\) be the zero of \(P\) near zero.
As \(P'(0) = -A\) and \(V'(0) = -B\), Taylor's formula gives
\[
  t_1=\frac{m_0}{A}+O(m_0^2),\qquad
  \widetilde x=X(t_1)=x+O(m_0^2),\qquad
  V(t_1)=-\frac{m_0}{k}+O(m_0^2).
\]
Thus if \(m_0 < 0\), then \(t_1 < 0\), \(V(t_1) > 0\) and translation gives
\eqref{eq:rise} with \(x\) replaced by \(\widetilde x\).
The map \(x \mapsto \widetilde x\) is analytic near \(m_0 = 0\) and has derivative
one there. Since
\(m_0(p, q, \widetilde x) = m_0(p, q, x) + O(m_0^2)\), its local inverse preserves
the sign of \(m_0\). This proves existence for all nearby \(x\), as well
as for nearby exponents.

For the solution of \eqref{eq:rise} put
\[
 I(x) = \int_{-\infty}^0(PV - D)\,dt = 2\int_{-\infty}^0PV\,dt,
 \qquad M(x) = P(0) - kV(0).
\]
Then
\begin{equation}\label{eq:idx}
        I'(x) = M(x),\qquad M(\gamma) > 0,\qquad
        M = 0\ \Longleftrightarrow \ P(0) = V(0) = 0\quad(\gamma < x < c).
\end{equation}
Indeed, integration by parts gives
\(\delta I = V(0)\,\delta Y(0) + P(0)\,\delta X(0)\), and \(R' = -k\).
When \(P(0) = V(0) = 0\), the one-sided derivatives agree by the expansion
\(M = m_0 + O(m_0^2)\) obtained above. Also \(P(0) > 0\) at \(x = \gamma\),
and \(k > 0\) on \((\gamma, c)\).

Suppose a positive solution is not decreasing up to translation.
At the first zero of \(P\) we have \(\gamma < x < c\) and \(M(x) < 0\) by
\eqref{eq:firststop}. Let \(x_0\) be the last zero of \(M\) in \((\gamma, x)\).
Then \(I(x) - I(x_0) = \int_{x_0}^x M(s)\,ds < 0\). Between this first zero
of \(P\) and its reflection, \(X \ge \gamma\) by \eqref{eq:outsmall}
and the connectedness of \(\{X > T\}\). The integral of \(-X'Y'\)
between these two points is positive by \eqref{eq:interior}.
Hence \(J > -2I(x) > -2I(x_0)\). The last value is the action of the
decreasing solution obtained by even reflection in \eqref{eq:rise}
at \(x_0\).

\subsubsection{Continuation and stationary points}\label{sec:cont}
Fix \(p\). We shall prove that near any decreasing solution in
\eqref{eq:band} the equation \(m_0(p, q, x) = 0\) determines \(q\) as a
function of \(x = X(0)\). With \(A, B\) evaluated at the center, we have
\(B > 0\), so we may prescribe \(X(0) = x\) and \(V(0) = 0\) even when
\(A = 0\). Differentiating at fixed \(q\) and
using \(D(x, Y(0)) = 0\), we obtain the solution
\[
      (w,z)=-B(Y_x,X_x),\qquad (w,z)(0)=(A,-B),\quad z'(0)=0
\]
of \eqref{eq:var}. Since \(U(0) = B^2 > 0\), the argument following
\eqref{eq:arcvar} gives \(U, W_1 > 0\) on \((-\infty, 0)\). Moreover
\[
 (Pw'-P'w)'=g_q'(X)W_1,\qquad
 (Pw'-P'w)(-\infty)=0,\qquad (Pw'-P'w)(0)=A^2 .
\]
Since \(g_q'(X)\) changes sign at most once, from positive to negative,
we have \(Pw' - P'w > 0\) on \((-\infty, 0)\). Recalling \(U = V'z - Vz'\), we get
\begin{equation}\label{eq:ratios}
                 (w/P)' > 0,\qquad (z/V)' < 0.
\end{equation}
By \eqref{eq:free}--\eqref{eq:tailorder}, after subtracting a multiple
of \((P, V)\) we have \(w = o(e^t)\) and \(z = O(e^t) = o(V)\) at \(-\infty\).
Thus \(w/P, z/V\) have the same finite limit there. If the limit were
nonnegative, \eqref{eq:ratios} would give \(w > 0\), and
\(-z'' + z = g_p'(Y)w > 0\) with \(z'(0) = 0\) would give \(z > 0\), contrary to
\(z(0) = -B\). Hence the limit is negative and \(z < 0\).

Differentiating \eqref{eq:opp} in \(q\) at fixed \(x\) and testing the
equations for \(Y_q, X_q\) with \(z, w\), respectively, we obtain
\begin{equation}\label{eq:mder}
 B(m_0)_q=\int_{-\infty}^0 z\,\partial_q g_q(X)\,dt>0,\qquad
 B(m_0)_x=-w'(0).
\end{equation}
Here the boundary term is \(-z(0)(m_0)_q\), \(\partial_q g_q(X) = -2X^q\log^2 X\)
and \(w = -BY_x\). By the implicit function theorem we have a real analytic
function \(q = \Lambda(p, x)\) with
\(\Lambda_x = -(m_0)_x/(m_0)_q = w'(0)/(B(m_0)_q)\).

In the variables \((Y, X)\) the kernel restricted to \((-\infty, 0]\)
is contained in the span of \((P, V)\) and \((w, z)\) by
Section~\ref{sec:tails}. Since \(z(0) = -B \ne 0\), the odd solutions are
multiples of \((P, V)\). Since \(V'(0) = -B\) and \(z'(0) = 0\), a nonzero
even solution exists if and only if \(w'(0) = 0\), i.e. \(\Lambda_x = 0\).

For \(A = 0\) we have \(x = c > T\) and
\[
 P'''(0)=Bg_q'(x)<0,\qquad w(0)=0,\qquad w''(0)=Bg_q'(x)<0.
\]
If \(w'(0) \ge 0\), then \(w(t)/P(t) \to -\infty\) as \(t \to 0^{-}\),
contrary to \eqref{eq:ratios}. Hence \(\Lambda_x < 0\).

When \(A = 0\) we have \(x = c\), \(q > q_{\mathrm{c}}(p)\) and \(H < 0\) on \((0, c]\). The
compactness and uniqueness
arguments in Section~\ref{sec:arc} therefore apply at \(c\) as well.
Thus the solutions of \eqref{eq:rise} converge to the decreasing solution
as \(x \to c^{-}\). Since \((m_0)_x > 0\) at \(c\), we have \(M < 0\) just to its
left, for \(V(0) = 0\) would give \(P(0) = m_0 < 0\). Hence even reflection at
a preceding zero of \(M\) gives a solution of smaller action.
The same holds at any interior zero with \(\Lambda_x < 0\) by
\eqref{eq:idx} and \eqref{eq:mder}.

\begin{lemma}\label{lm:cubic}
At any decreasing solution in \eqref{eq:band}, \(\Lambda_x = 0\) implies
\(\Lambda_{xx} < 0\).
\end{lemma}
\begin{proof}
Suppose \(\Lambda_x = 0\). Then \(A, B > 0\) and \(x > T\) by nondegeneracy
under \eqref{eq:caprange}. By \eqref{eq:mder}, \(w'(0) = z'(0) = 0\).
At the stationary point we still have \((Y_x, X_x) = -(w, z)/B\)
along \(q = \Lambda(p, x)\). Differentiating twice in \(x\), testing with
\((z, w)\) and integrating by parts as in \eqref{eq:mder}, we obtain
\[
 B^3(m_0)_q\Lambda_{xx}+\mathcal I=0,\qquad
 \mathcal I=\int\big(g_p''(Y)w^3+g_q''(X)z^3\big)\,dt .
\]
All integrals in this proof are over \((-\infty, 0)\) unless otherwise
specified. Differentiation near \(-\infty\) is justified by
\eqref{eq:KD} and the integrals converge since \(w = O(Y)\), \(z = O(X)\).

By \eqref{eq:mder} it remains to prove \(\mathcal I > 0\). The difficulty
is that \(g_q''(X)\) changes sign. Let \(-l\) be its zero, i.e.
\(X(-l) = e^{-1/q - 1/(q - 1)}\). By \eqref{eq:ratios} we can write
\[
 C=-\lim_{t\to-\infty}\frac{w}{P}=-\lim_{t\to-\infty}\frac{z}{V}>0,
 \qquad D_1=-\frac{z(-l)}{V(-l)}>C,\qquad S=C+D_1 .
\]
Then \(z + D_1V\) has the sign of \(g_q''(X)\), while \(z + CV < 0\) and
\(w + CP > 0\). In order to have \(g_q''(X)F(z, V) \ge 0\), we take
\[
       F(r,s)=(r+Cs)(r+D_1s)(r-Ss).
\]
The choice of \(S\) eliminates the term in \(r^2s\). To evaluate the
remaining terms, substitute \((\phi, \psi) = (P, V) + \lambda(w, z)\) in
\[
 \big(g_q'(X)\psi^2+g_p'(Y)\phi^2-2\phi\psi+2\phi'\psi'\big)'
      =g_q''(X)V\psi^2+g_p''(Y)P\phi^2.
\]
After integration the constant and linear terms in \(\lambda\) on
the left are \(2AB\) and zero, respectively. Hence
\[
 \mathcal I=2ABCD_1S+\int\big(g_q''(X)F(z,V)+g_p''(Y)F(w,P)\big)\,dt .
\]
Since \(g_p''(Y) < 0\) and \(F(w, P)\) is positive only for \(w > SP\),
where \(F(w, P) \le (w + CP)w^2\), we obtain
\begin{equation}\label{eq:cubicrest}
 \mathcal I\ge2ABCD_1S-
           \int_{\{w>SP\}}|g_p''(Y)|(w+CP)w^2\,dt .
\end{equation}

To estimate the last integral, put \(H_0 = -z - CV > 0\). Then
\(H_0'' - H_0 = g_p'(Y)(w + CP) > 0\) and \(H_0(0) = B\), \(H_0'(0) = BC\). Thus
\begin{equation}\label{eq:cubicmass}
   \int e^t g_p'(Y)(w+CP)\,dt=B(C-1),\qquad D_1>C>1.
\end{equation}
For \(\rho = -t\) we have \(V(-\rho) \le B\sinh\rho\) and
\(H_0(-\rho) \ge B(\cosh\rho - C\sinh\rho)\). Since
\(H_0(-l) = (D_1 - C)V(-l)\), we get \(D_1 \ge \coth l\).
On \([-l, 0]\) we have \(g_q(X) > g_q(x)/2\), since its value at the inflection point
divided by \(b\) is \((2 + 1/(q - 1))e^{-1 - 1/(q - 1)} > 1/2\).
Writing \(y = Y(0) = \int e^t g_q(X)\,dt\), we obtain
\begin{equation}\label{eq:centeracc}
              A/y < 2/(1 - e^{-l}) - 1 \le 2\coth l \le 2D_1.
\end{equation}
We next show that
\begin{equation}\label{eq:wgtw}
    \frac{e^{-t}w^2}{Y}\le\frac{A^2}{y}\left(\frac S{S-1}\right)^2
                      \qquad\text{on }\{w>SP\}.
\end{equation}
Where \(X \ge T\), we have \(P(-\rho) \ge A\sinh\rho\) and
\(w(-\rho) \le A\cosh\rho\), since \(g_q'(X) \le 0\) and \(z < 0\).
Hence \(w > SP\) implies \(\coth\rho > S\), so \(e^\rho w(-\rho) \le AS/(S - 1)\).
Since \(w/P\) increases strictly from \(-C\) to \(+\infty\), \(w\)
has just one zero. If it occurs before \(X = T\), then from this zero to
\(X = T\) we have \(w'' \ge w\), so \(w' > w\) and \(e^{-t}w\) increases.
Hence the bound extends to all of \(\{w > SP\}\). Now \eqref{eq:wgtw} follows from \(Y(t) \ge ye^t\).

Finally put \(\ell = -\log y > 2\) since \(y \le b_q\) and \(q > 11/2\).
We claim that
\begin{equation}\label{eq:zetabound}
   Y|g_p''(Y)|/g_p'(Y) < 4\qquad (0 < Y \le y).
\end{equation}
Indeed \(p\ell > 7/6\). Otherwise \(1/(1 + p) > 5/8\), so
\(G_p(y)/y = 2e^{-p\ell}(\ell + 1/(1 + p))/(1 + p) > (105/32)e^{-7/6} > 1\), whereas
\(D(x, y) = 0\) gives \(G_p(y)/y < x < 1\). The quotient in \eqref{eq:zetabound}
equals \(1 - p + p/(p|\log Y| - 1)\), which is at most
\(1 + (\tfrac{1}{p\ell - 1} - (p\ell - 1))/\ell < 4\).

By \eqref{eq:cubicmass}, \eqref{eq:wgtw} and \eqref{eq:zetabound} the
integral in \eqref{eq:cubicrest} is at most \(4B(C - 1)A^2S^2/(y(S - 1)^2)\).
Dividing by \(2ABCD_1S\) and using \eqref{eq:centeracc} gives
\[
 \frac{2(C - 1)S}{CD_1(S - 1)^2}\frac{A}{y}
  < \frac{4(C - 1)S}{C(S - 1)^2} \le \frac{4(S - 2)}{(S - 1)^2} \le 1.
\]
The last two inequalities use \(2C < S\) and \((S - 3)^2 \ge 0\).
Thus \(\mathcal{I} > 0\) and \(\Lambda_{xx} < 0\) by \eqref{eq:mder}.
\end{proof}

\subsubsection{The largest exponent \texorpdfstring{$q_{\mathrm f}(p)$}{qf(p)}}\label{sec:last}
Fix \(0 < p < \mathbf c_3\). Starting with the unique decreasing solution
at \(q = q_A(p)\), we shall follow the curve \(q = \Lambda(p, x)\) as
\(x = X(0)\) increases. We first prove that the decreasing solutions
are compact for \(q_A(p) \le q \le \widehat q_{\mathrm c}(p)\).

At the center \(X(0) < 1\), \(Y(0) \le b\) by \(Y(0) \le g_q(X(0))\).
Moreover \(X(0), Y(0) \ge c_1 > 0\) by \eqref{eq:smalltail} and the
convolution formulas. Translate the increasing part of each solution
so that \(X(0) = \delta\), with \(\delta \in (0, c_1)\) small. For \(t \le 0\),
\(Y\) is small as well, since \(Y < T_p\) and \(G_p(Y)/Y \le X \le \delta\)
by \eqref{eq:opp}. Hence any local limit tends to zero at \(-\infty\)
by \eqref{eq:smalltail}.

If the centers tend to \(+\infty\) along a subsequence, we obtain a
nondecreasing solution joining zero to a positive constant
\((a_*, b_*)\) with \(D(a_*, b_*) = 0\). By Lemma~\ref{lm:qcurve} this is
possible only at \(q = q_{\mathrm c}(p)\), with \(a_* > T\).
Since \(g_p'(b_*) > 0 > g_q'(a_*)\), for large \(t\) we have
\[
 -(a_*-X)''+a_*-X\ge0,\qquad
 -(b_*-Y)''+b_*-Y\le-\sigma(a_*-X)
\]
for some \(\sigma > 0\). By monotonicity and uniqueness both differences
are positive. The first inequality gives \(a_*-X \ge C e^{-t}\) for
some \(C > 0\). Substitution in the second gives
\(b_*-Y \le (C' - \sigma Ct/2)e^{-t}\), a contradiction.

Thus the centers remain bounded. The limit is even about its center,
decays at both ends and is positive by \eqref{eq:opp} and uniqueness
for zero data. On the left of the center \(P, V \ge 0\). If either vanished there, we
would have \(P' < 0\) at the first zero of \(PV\) by \eqref{eq:firststop},
since a second center of symmetry is impossible. At the endpoints of the range of \(q\)
we use \eqref{eq:caprange} and reflection. This proves compactness.

At \(q = q_A(p)\) we have \(X < T\) and \(A, B > 0\) at the center.
The construction in Section~\ref{sec:cont} therefore applies here
as well. Since \(z < 0\) and \(w(0) = A > 0\),
\[
 w'(0)-w(0)=-\int_{-\infty}^0e^t g_q'(X)z\,dt>0,
\]
so \(\Lambda_x > 0\) by \eqref{eq:mder}. Continue this solution with
\(\Lambda_x > 0\) as \(x\) increases. Since \(x < 1\) and no solution exists
at \(\widehat q_{\mathrm c}(p)\), compactness gives a limiting decreasing
solution in \eqref{eq:band}. The limit is unique since \(x, q\) determine
both \(X(0) = x\) and \(Y(0) = R(x)\). We cannot have \(A = 0\) at the limit, since
then \(\Lambda_x < 0\) by Section~\ref{sec:cont}. As long as \(A > 0\), the
nearby solutions on the curve are decreasing by \eqref{eq:rise}.
Hence \(\Lambda_x = 0\) at the endpoint. By Lemma~\ref{lm:cubic} this
is a strict local maximum. Denote the value of \(q\) there by
\(q_{\mathrm f}(p)\).

Beyond the maximum, \(q\) decreases with \(x\). There can be no second
stationary point before \(A = 0\), since every stationary point is a
strict local maximum. Nor can we return to \(q_A(p)\), where the only
solution has \(\Lambda_x > 0\). Hence by compactness this part of the
curve ends at \(A = 0\), where \(q > q_{\mathrm c}(p)\). In particular
\[
                 q_{\mathrm c}(p)<q_{\mathrm f}(p)<\widehat q_{\mathrm c}(p).
\]

Conversely, every decreasing solution with \(\Lambda_x \ge 0\) is on the
first part of this curve, including the maximum. Indeed, decreasing
\(x\) we have \(\Lambda_x > 0\) by Lemma~\ref{lm:cubic}, even if we start
at a stationary point. By the same compactness we must reach \(q_A(p)\),
since neither a stationary point nor a point with \(A = 0\) can be
approached in this way. The assertion follows from uniqueness at
\(q_A(p)\) and the implicit function theorem.

It remains to compare the actions. For fixed \(q\) in \eqref{eq:band},
every positive solution either gives a zero of \(M\) in
\((\gamma, c)\) or has larger action than the solution at such a zero
by Sections~\ref{sec:arc} and~\ref{sec:cont}. At each
such zero we have, by \eqref{eq:idx} and \eqref{eq:mder},
\[
             M'=(m_0)_x=-(m_0)_q\Lambda_x,\qquad (m_0)_q>0.
\]
Since \(M(\gamma) > 0\), the first zero corresponds to \(\Lambda_x \ge 0\).
Consequently \(q \le q_{\mathrm f}(p)\) and \(M' > 0\) at every subsequent
zero. If \(q < q_{\mathrm f}(p)\), then \(M' < 0\) at the first zero and
there is at most one more zero. Between the two zeros, if both
exist, \(I' = M < 0\), so the action \(-2I\) is smaller at the first.
By the comparisons in Sections~\ref{sec:arc} and~\ref{sec:cont}, the
first zero therefore gives the unique ground state up to translation
and sign.

At the first zero for \(q = q_{\mathrm f}(p)\) we have
\((m_0)_x = 0\) and \((m_0)_{xx} = -(m_0)_q\Lambda_{xx} > 0\). Thus
\(M = m_0 + O(m_0^2) > 0\) immediately to its right, so there is no further
zero. In particular \(M \ge 0\) on \((\gamma, c)\), which also excludes
solutions with \(A = 0\) and positive solutions which are not decreasing
up to translation. At this exponent \(w'(0) = z'(0) = 0\), so even
reflection of \((-z, w)\) gives the second element of the kernel at
\((-X, Y)\). For \(q_A(p) < q < q_{\mathrm f}(p)\) the ground state is
nondegenerate since \(\Lambda_x > 0\).

Finally \(\Lambda_x = 0\) determines \(x\) analytically in \(p\) by
Lemma~\ref{lm:cubic}. Since the stationary point is unique and
\(A, B > 0\) there, \(q_{\mathrm f}\) is real analytic.
Since \(q_{\mathrm{c}}(p)\) and \(\widehat{q}_{\mathrm{c}}(p)\) both tend to
\(q_{\mathrm{c}}(\mathbf{c}_3)\) as \(p \to \mathbf{c}_3^{-}\), so does
\(q_{\mathrm{f}}(p)\). This proves Theorems~\ref{thm:exist}, \ref{thm:kernel}
and~\ref{thm:unique} in \(\mathcal{B}\).

\subsection{Ground states in \texorpdfstring{$\mathcal A$}{A}}\label{sec:positive}
Let \((p, q) \in \mathcal{A}\). By \eqref{eq:smallmax} and
Section~\ref{sec:negative}, \(\|u\|_\infty, \|v\|_\infty > 1\) for every solution,
and \eqref{eq:energycost} bounds \(J\) away from zero.
Let \(n = n(u, v)\) be the number of components of \(\{|v| > 1\}\).
We call \((U, V)\) normalized if \(n = 1\) and \(V(0) = \max V > 1\).

Off \(\mathcal{K}_1 \cup \mathcal{K}_2\) we shall prove compactness of
minimizing sequences up to translations and construct an even normalized
solution by degree theory. On \(\mathcal{K}_1\) it suffices to prove compactness
for normalized solutions, since in Section~\ref{sec:orderproof} we prove
that an even normalized solution has smaller action than any solution
with \(n \ge 2\).

\subsubsection{Maximum points}
\begin{lemma}\label{lm:peak}
If \(v = x \ge 1\) and \(v' = 0\), then for \(y = u\) we have
\begin{equation}\label{eq:high}
   x, y > 1,\qquad f_q(y) > x,\qquad f_p(x) > y,\qquad
                         F_p(x) + F_q(y) = xy.
\end{equation}
Thus all zeros of \(|v| - 1\) are simple. On each component of \(\{|v| > 1\}\) the
function \(|v|\) has exactly one critical point, where \((|v|)'' < 0\).

If \((p, q) \in \mathcal{A}_1\), then \(\|v\|_\infty < 3\).
Both \(\Omega = \{\max(|v|, |u|) > 1\}\) and \(\{uv > 0\}\) have \(n\) components.
On each component \(I = (a, b)\) of \(\Omega\) we may take \(v, u > -1\).
The sets \(\{v > 1\} \cap I\) and \(\{u > 1\} \cap I\) are intervals with nonempty
intersection, each with a unique maximum point of the corresponding function.
At \(a\) both derivatives are positive and at \(b\) both are negative.
\end{lemma}
\begin{proof}
The equality in \eqref{eq:high} follows from \eqref{eq:first}.
Take the direction in which \(u' \le 0\). If \(y \le 0\), then \(v'' \ge v - b_q > 0\)
and \(u'' \le 0\) persist, contrary to decay.
Suppose \(y > 0\) and \(f_q(y) \le x\). We must have \(f_p(x) > y\), since otherwise
\eqref{eq:primitive} gives
\[
     xy = F_p(x) + F_q(y) < \left(\frac{1}{p + 1} + \frac{1}{q + 1}\right)xy < xy.
\]
Thus \(v'' \ge 0\), \(u'' < 0\) as long as \(v \ge x\), \(u \le y\), since \(f_q(t) \le x\)
for \(t \le y\). Again \(v\) cannot tend to zero.
Hence \(f_q(y) > x\) and \(y > 1\).

Suppose \(f_p(x) \le y\) and take the direction in which \(u' \ge 0\).
As \(f_p(t) \le y\) on \([0, x]\), \(v\) decreases to zero with \(v'' < 0\) and \(u\)
increases. At the first subsequent maximum \(M\) of \(u\) we still have \(v, v' < 0\),
so \eqref{eq:first} gives
\[
     F_q(M) = Mv + G_p(v) \le G_p(1) < y - F_p(1) \le xy - F_p(x) = F_q(y).
\]
This contradicts \(M \ge y > 1\) and proves \eqref{eq:high}.
Applying it also to \((-u, -v)\) gives the assertions for \(|v|\).
In particular \(n\) is finite.

Let \((p, q) \in \mathcal{A}_1\). To bound \(x\), we use \(F_p, F_q \ge F_1\)
in \eqref{eq:high}. By \(xy \le x^2/3 + 3y^2/4\),
\[
 x^2\left(\log x - \frac{5}{6}\right)
 \le y^2\left(\frac{5}{4} - \log y\right)
 \le \frac{e^{3/2}}{2} < 9\left(\log 3 - \frac{5}{6}\right),
\]
which gives \(x < 3\).

Since \(b_p, b_q < 1\), the proof of \eqref{eq:high} applies to either
component. We first exclude \(v \ge 1\), \(u \le - 1\). Where \(v \ge 1\)
and \(u < 0\), \(v'' > 0\) and \(u'' < 0\), so \(v'u' > 0\). Otherwise
\(v\) would keep increasing and \(u\) decreasing in one direction.
But if \(u \le - 1\), then by \eqref{eq:first},
\(v'u' \le - 1 + \frac{2}{(p + 1)^2} + \frac{2}{(q + 1)^2} < 0\).
Thus on each component of \(\Omega\) we may take \(v, u > -1\).

Let \(I\) be a component of \(\{v > 1\}\). By \eqref{eq:high}, \(u > 1\)
at the maximum of \(v\) in \(I\). At a local minimum of \(u\) in \(I\) with
\(u \le 1\) we would have \(0 < f_p(v) \le u\), \(f_q(u) \le v\) and
\(W(u, v) = 0\), contrary to \eqref{eq:primitive}. Hence \(I\) meets
exactly one component of \(\{u > 1\}\), and conversely. This proves the
assertions for \(\Omega\), including the signs of the derivatives at the
endpoints by \eqref{eq:first}.

On each component of \(\Omega\) the set where both functions are positive
is an interval by the same argument at a local minimum. Conversely, where
\(0 < u, v \le 1\) we have \(u'', v'' > 0\) and \(u'v' > 0\). Hence
\(u, v\) reach \(\Omega\) in the direction in which they increase and
cannot return to it while both remain positive. This gives the assertion
for \(\{uv > 0\}\). At a common zero, say \(t = 0\), we have \(uv > 0\) on
both sides. By \eqref{eq:first} and uniqueness exactly one derivative
vanishes and \(u, v\) are odd. For instance, if \(v'(0) = 0\) and \(u'(0) > 0\), then
\(v(t) = \int_0^t \sinh(t - s)g_q(u(s))\,ds > 0\) for small \(t > 0\).
\end{proof}

\subsubsection{Compactness off the curve of constant solutions}\label{sec:twice}
Let \((p, q) \in \mathcal{A} \setminus (\mathcal{K}_1 \cup \mathcal{K}_2)\).
We first show that any bounded trajectory on \(\mathbb{R}\) satisfying
\(u'v' = W(u, v), \,|v| \le 1\)
is identically zero. This will give a uniform estimate away from the
components of \(\{|v| > 1\}\).

Put \(X = -u\), \(Y = v\). Applying Lemma~\ref{lm:radmax} with \(h = g_p\) on
\([-1, 1]\) and \(h = 0\) elsewhere, we get \(|Y|\le b_q\). By the proof
of \eqref{eq:seven} the trajectory stays in \eqref{eq:box} with
\(\sup|Y| < T_p\), so \(\sup|X| < b_p\) by convolution.
Extending \(Z_p\) by oddness, we multiply the first equation of
\eqref{eq:opp} by \(Y - Z_p(X)\) and integrate by parts to obtain
\begin{align}
 \int_a^d X'Y'\,dt+[X'(Z_p(X) - Y)]_a^d
 &= \int_a^d(g_p(Y) - X)(Y - Z_p(X))\,dt
        +\int_a^d X'\,dZ_p(X) \ge 0.\label{eq:localpositive}
\end{align}
In the last integral we approximate \(Z_p\) uniformly by smooth
increasing functions. This integral is positive on any interval where
\(XX' \ne 0\). On the other hand \eqref{eq:lossinside} gives
\[
            \int_a^d X'Y'\,dt\le K-[C(Y,-X)Y']_a^d,
\]
where we put \(C(Y, -X)Y' = 0\) at \(|Y| = b_q\) since \(Y' = 0\) there.
Hence both nonnegative integrals on the right of \eqref{eq:localpositive}
are bounded independently of \(a, d\).

Let \(|t_i|\to\infty\). Passing to a subsequence, we may assume that
\((X, Y)(\,\cdot + t_i)\) converges in \(C^2_{\rm loc}(\mathbb{R})^2\).
On each fixed interval the two integrals in \eqref{eq:localpositive}
for the translates tend to zero. Thus the limit satisfies \(XX' = 0\)
and \(g_p(Y) = X\), and is constant. By Lemma~\ref{lm:qcurve} it is zero.
Consequently \(X, Y \to 0\) at infinity and \eqref{eq:smalltail} gives
finite energy. But every nonzero solution satisfies \(\|v\|_\infty > 1\),
proving the assertion.

We now let the exponents converge to a point of
\(\mathcal{A} \setminus (\mathcal{K}_1 \cup \mathcal{K}_2)\).
At \(l = \|v\|_\infty > 1\), it follows from \eqref{eq:high} that
\[
  F_p(l)\le\max_{y\ge1}\{ly-F_q(y)\}
          =l\theta(l)-F_q(\theta(l))=O(l^{1+1/q}),
\]
where \(\theta\) is as in \eqref{eq:cutcost}. Since \(p > 1/q\), we obtain
a uniform bound on \(l\) and hence on \(u, v\) in \(C^2(\mathbb{R})\).

We claim that the lengths of the components of \(\{|v| > 1\}\) are
uniformly bounded. Otherwise, by Lemma~\ref{lm:peak}, one of the two
intervals of monotonicity on such a component has length tending to
infinity along a subsequence. By translation and a choice of sign and
direction, we obtain in the limit a monotone function \(v \ge 1\) on
\([0, \infty)\). Let \(x = \lim_{t \to +\infty}v(t)\). By convolution and
the first integral,
\(u(t) \to y = f_p(x), \,x = f_q(y), \,F_q(y) + F_p(x) = xy\).
In particular \(y > 1\), a contradiction to \eqref{eq:primitive}.

It follows that, for bounded \(n\), \(u, v\) tend to zero uniformly as
the distance to \(\{|v| > 1\}\) tends to infinity. Indeed, translating
to points where this fails and passing to a subsequence would give
a nonzero bounded trajectory on \(\mathbb{R}\) with \(|v| \le 1\), which
we have just excluded. The decay is exponential by \eqref{eq:smalltail}.
In particular, every sequence of normalized solutions has a subsequence
converging in \(H^1(\mathbb{R})^2\). By Lemma~\ref{lm:peak} the limit
is still normalized, since \(v(0) > 1\) by \eqref{eq:high} and the zeros
of \(|v|-1\) are simple.

Fix \(p, q\) and suppose \(J \le M\). By \eqref{eq:cutcost},
\eqref{eq:lossinside} and \eqref{eq:energycost}, \(\int_{|v| > b_q}(v')^2\)
is bounded. On every component \(I\) of \(\{|v| > 1\}\), we have
\(f_p(\max_I|v|) > 1\) by \eqref{eq:high}. Hence
\[
   c n\le\sum_I\frac{(\max_I|v|-1)^2}{|I|}
       \le\sum_I\int_I(v')^2\le\int_{|v|>b_q}(v')^2
\]
by the uniform bound on \(|I|\) and the Cauchy--Schwarz inequality.
This gives a uniform bound on \(n\).

Let \((u_i, v_i)\) be a minimizing sequence. Passing to a subsequence,
we group the intervals which stay at bounded distance from one another.
If there are \(m\) groups, the distance between any two of them tends
to infinity. Translating to each group we obtain a nonzero solution
\((u^j, v^j)\), \(1 \le j \le m\). By the exponential decay just proved,
\[
 \mathcal{J}_1(p,q)=\lim_{i\to\infty}J(u_i,v_i)
     =\sum_{j=1}^m J(u^j,v^j)\ge m\mathcal{J}_1(p,q).
\]
Since \(\mathcal{J}_1(p, q) > 0\) by \eqref{eq:energycost}, we have \(m = 1\)
and the infimum is attained.

\subsubsection{Existence by degree theory}\label{sec:existoff}
We now prove the existence of an even normalized solution for
\((p, q) \in \mathcal{A} \setminus (\mathcal{K}_1 \cup \mathcal{K}_2)\).
Let \(Kh = (e^{-| \cdot |}/2)*h\). For \(\lambda > 0\) denote by \(E_\lambda\) the space
of \(v \in C^1(\mathbb{R})\) with
\[
        \|v\|_{E_\lambda} = \sup_{t \in \mathbb{R}}e^{\lambda|t|}(|v| + |v'|) < \infty.
\]
By \eqref{eq:leading}, it suffices to find an even \(v \in E_1\) with \(n = 1\) and
\(v(0) > 1\) such that \(v = \mathcal{T}_{p, q}(v)\), where
\begin{equation}\label{eq:degree}
             \mathcal{T}_{p, q}(v) = Kf_q(u),\qquad u = Kf_p(v).
\end{equation}
Choose \(1/q < \mu < \min(1, p)\), \(\mu < \sigma < p\) and \(1 < \nu < q\mu\).
On bounded sets of \(E_1\),
\[
       f_p(v) = O(e^{-\sigma|t|}),\qquad
       \|u\|_{E_\mu} \le C,\qquad f_q(u) = O(e^{-\nu|t|})
\]
locally uniformly in \(p, q\). Thus \(\mathcal{T}_{p, q}\) is continuous and compact
in \(E_1\), since the remainder in \eqref{eq:leading} for \(Kf_q(u)\) is
\(O(e^{-\nu|t|})\). When \(\inf e^{|t|}v > 0\) the same estimates hold for derivatives
with respect to \(p, q, v\) applied to unit vectors.
Hence \(\mathcal{T}_{p, q}\) is \(C^1\) there with \(D_v\mathcal{T}_{p, q}\) compact.

To compute the degree, we join \((p, q)\) to \((2, 2)\) in
\(\mathcal{A} \setminus (\mathcal{K}_1 \cup \mathcal{K}_2)\).
If \(p \ge 1\) we increase \(p\) to \(q\) with \(q\) fixed and then follow
the diagonal, since \(q_{\mathrm{c}}\) is decreasing. If \(p < 1\),
we first increase \(p\) to \(1\), keeping \(q\) at a fixed vertical
distance above the boundary of \(\mathcal{B}\) in Figure~\ref{fig:exponents}.
This is possible by the continuity of \(q_{\mathrm{c}}\) and
\(q_{\mathrm{f}}(p) \to q_{\mathrm{c}}(\mathbf{c}_3)\) as
\(p \to \mathbf{c}_3^{-}\), proved in Section~\ref{sec:last}.

In \(E_1^{\rm ev} = \{v \in E_1:v(t) = v(-t)\}\) we take the open set
\[
     \|v\|_{E_1} < R,\qquad v(0) > 1,\qquad
           |v| = 1\ \text{at exactly two points, both simple}.
\]
For \(R\) large enough no fixed point lies on its boundary.
In fact, a fixed point in its closure has \(n = 1\) and \(v(0) = \max v > 1\) by
Lemma~\ref{lm:peak} and evenness. Such fixed points form a compact set in \(E_1\)
along the path by Section~\ref{sec:twice} and the uniform remainder in
\eqref{eq:leading}.

At \((2, 2)\) we have \(f_2' \ge - 4e^{-3/2} > -1\), so testing the difference
of the equations with \(u - v\) gives \(\|u - v\|_{H^1}^2 \le 4e^{-3/2}\|u - v\|_2^2\).
Thus \(u = v\) and the only fixed point in the set is the even function
\(V\) given by
\begin{equation}\label{eq:diag-return}
 t = \int_{V(t)}^A\frac{dz}{\sqrt{z^2 - 2F_j(z)}}\quad(t > 0),\qquad
 2F_j(A) = A^2,
\end{equation}
with \(j = 2\). Indeed, for any \(j > 1\), \(2F_j(z)/z^2\) increases from zero to
infinity for \(z > h_j\), and the integral diverges at zero.
Also \(\inf e^{|t|}V > 0\) by \eqref{eq:diag-return}, since
\(F_2(z) = O(z^3(1 + |\log z|))\) at zero.

To compute the local degree, let \(w = D_v\mathcal{T}_{2, 2}(V)w\) be even.
For \(z = K(f_2'(V)w)\) we have \(-w'' + w = f_2'(V)z\) and \(-z'' + z = f_2'(V)w\).
The same subtraction gives \(w = z\). The Wronskian of \(w\) and \(V'\) is constant and
tends to zero at infinity, so \(w\) is a multiple of \(V'\).
Thus \(w = 0\) by evenness. By the Fredholm alternative
\(I - D_v\mathcal{T}_{2, 2}(V)\) is invertible on \(E_1^{\rm ev}\).
The Leray--Schauder degree is therefore \(1\) or \(-1\).
By homotopy invariance \cite[Theorem~2.2.4]{OCC} we obtain an even fixed point in
the set at \((p, q)\). The compactness proved in Section~\ref{sec:twice} now gives a
ground state.

\subsubsection{The signs in \texorpdfstring{$\mathcal A_2$}{A2}}\label{sec:zerop}
Let \((p, q) \in \mathcal{A}_2\), including \(\mathcal{K}_2\).
We have \(p < 1\) and \(q \ge q_{\mathrm{c}}(p) > q_{\mathrm{c}}(1) > 3\).
Suppose neither component of a solution of \eqref{eq:main} changes sign.
Without loss of generality, we assume \(v \ge 0\).
If \(u \le 0\), then \(-v'' + v = g_q(-u) \le b_q\) and hence \(\|v\|_\infty \le b_q < 1\),
contradicting \eqref{eq:smallmax}. Thus \(u \ge 0\).

Let \(t_0\) be the first point at which \(v = 1\).
Since \(0 \le v \le 1\) on \((-\infty, t_0]\), we have
\[
 (e^t(u' - u))' = e^tg_p(v) \ge 0,\qquad
 (e^{-t}(u' + u))' = e^{-t}g_p(v) \ge 0.
\]
The first inequality gives \(u' \ge u \ge 0\).
Integrating the second one and using \(u' + u \ge 0\), we get
\(e^{-t}g_p(v) \in L^1(-\infty, t_0)\). Since \(g_p(s) \ge s\) for \(s > 0\) small, the
coefficient \(A\) in \eqref{eq:leading} with \(r = -t\) must be zero.
Thus, putting \(a = u(t_0)\) and integrating \(v'' - v = g_q(u)\), we obtain
\[
 1 = \int_{-\infty}^{t_0}\sinh(t_0 - s)g_q(u(s))\,ds
  \le a\int_0^{\min\{a, 1\}}z^{q - 2}(-\log z)\,dz
  \le \frac{a}{(q - 1)^2}.
\]
Indeed, \(g_q(u(s)) \le 0\) unless \(0 < z = u(s) < 1\), in which case
\(2\sinh(t_0 - s) \le e^{t_0 - s} \le \frac{a}{z}\) and \(ds \le \frac{dz}{z}\).
Thus \(a \ge (q - 1)^2 > 4\), whereas \(v'(t_0) \ge 0\) and \eqref{eq:first} give
\[
 0 \le u'(t_0)v'(t_0) = a - F_q(a) + \frac{2}{(1 + p)^2} \le a - F_3(a) + 2 < 0.
\]
This proves Theorem~\ref{thm:exist}\,\textup{(i)} in \(\mathcal{A}_2\).

\subsubsection{Normalized solutions in \texorpdfstring{$\mathcal A_1$}{A1}}\label{sec:order}
We turn to \(\mathcal{A}_1\). In the proof of compactness in Section~\ref{sec:twice}
it was essential that the constant limit be zero.
On \(\mathcal{K}_1\) we have also \(W(-a, b) = 0\) for the nonzero constant solution
in \eqref{eq:constant}. To exclude this limit for normalized solutions we use the
following result, where \(r\) denotes the distance from the origin on either side.

\begin{proposition}\label{prop:order}
Every normalized solution \((U, V)\) satisfies
\begin{equation}\label{eq:ord}
 V > 0,\qquad V \ge U > -b_p,\qquad xV'(x) < 0\quad(x \ne 0).
\end{equation}
Moreover, \(V > U\) if \(q > p\) and \(V = U\) if \(q = p\).
On each side of the origin, after \(U\) decreases to \(1\), either \(U\) decreases to
zero or it has a simple zero followed by a unique minimum point and then increases
to zero. On these intervals \(U_r\) vanishes only at the minimum point, where
\(U_{rr} > 0\).
\end{proposition}

We postpone the proof of Proposition~\ref{prop:order} to
Section~\ref{sec:components}. The following lemma will be used both in its proof
and in the compactness argument.

\begin{lemma}\label{lm:turnsign}
We have \(b_p < T_q\) and \(b_q < T_p\). For \(0 < x \le T_q\), \(D(x, g_q(x)) \le 0\),
and for \(0 < y \le T_p\), \(D(g_p(y), y) \le 0\).
Equality requires \eqref{eq:constant}.
\end{lemma}
\begin{proof}
By Lemma~\ref{lm:qcurve} and \eqref{eq:Tpositive}, \(\widehat{H} \le 0\)
and \(b_q < T_p\). Taking \(y = g_q(x)\) in \eqref{eq:ctr}, we get
\[
 D(x,g_q(x))=\widehat{H}(g_p(y))-
      \int_x^{g_p(y)}(\bar{g}_q(s)-\bar{g}_q(x))\,ds\le0,
                   \qquad 0<x\le T_q,
\]
since \(\bar{g}_q\) is nondecreasing. If \(b_p \ge T_q\), this contradicts
\(D(T_q, b_q) > 0\) in Lemma~\ref{lem:cap}. Hence \(b_p < T_q\), and equality
in the above inequality requires \(x = g_p(y)\).
For \(0 < y \le T_p\) we have \(D(g_p(y), y) = H(g_p(y)) \le 0\)
by \eqref{eq:minpot}. Since \(H'(b_p) < 0\), equality implies \(g_p(y) < b_p\)
and \(H'(g_p(y)) = 0\), i.e., \(g_q(g_p(y)) = y\).
\end{proof}

Consider a sequence of normalized solutions \((U_i, V_i)\) with
\((p_i, q_i) \in \mathcal{A}_1\), \((p_i, q_i) \to (p, q) \in \mathcal{K}_1\).
Denote the pair \((a, b)\) in \eqref{eq:constant} by \((\eta, \xi)\).
Since \(\|V_i\|_\infty < 3\) by Lemma~\ref{lm:peak}, we have a uniform \(C^2\) bound
by convolution and the equations. Let \((U, V)\) be a local limit.

By \eqref{eq:ord}, on either side of \(0\), \(V\) is nonincreasing in \(r\).
Let \(x = \lim_{r \to \infty}V \ge 0\). From \(U = Kf_p(V)\) we deduce that
\(U \to y = f_p(x)\), \(x = f_q(y)\) and \(W(y, x) = 0\).
If \(x > 0\), then \(y < 0\) by \eqref{eq:primitive}.
Since \(x = g_q(-y) \le b_q < T_p\), we must have \((y, x) = (-\eta, \xi)\) by
Lemma~\ref{lm:qcurve}. To exclude this possibility it suffices to prove
\begin{equation}\label{eq:tight}
             \limsup_{i \to \infty}\ \sup_{\mathbb{R}}(-U_i) < \eta.
\end{equation}
This is a consequence of Lemma~\ref{lem:depth} in Section~\ref{sec:depth}, where
the negative minimum of \(U_i\) is estimated directly from the equations for
\(U_i, V_i\), independently of the linearized system.

Thus \(x = 0\) at both ends. By monotonicity, \(V_i \to 0\) at infinity uniformly in
\(i\), and the same holds for \(U_i = K f_{p_i}(V_i)\).
By \eqref{eq:exp} we obtain convergence in \(H^1(\mathbb{R})^2\) and by
Lemma~\ref{lm:peak} the limit is normalized.
Together with Section~\ref{sec:twice} this proves compactness of normalized
solutions as the exponents converge in \(\mathcal{A}_1\).
In particular, along a subsequence \(V_i \to V\) in \(E_1\) by the uniform remainder
in \eqref{eq:leading}.

Letting \(q \to q_{\mathrm{c}}(p)^{+}\) in Section~\ref{sec:existoff}, we obtain an
even normalized solution on \(\mathcal{K}_1\) as well.
The estimates in Sections~\ref{sec:gap} and~\ref{sec:upper} give, for any even
normalized solution \((U, V)\),
\begin{equation}\label{eq:gap}
           J(u, v) > J(U, V)\qquad\text{whenever } n(u, v) \ge 2.
\end{equation}
By compactness and \eqref{eq:first}, \(J\) attains its minimum among
normalized solutions. Every solution with \(n = 1\) can be normalized by
translation and a simultaneous change of sign. Hence by \eqref{eq:gap} this
minimum is \(\mathcal{J}_1(p, q)\) and every ground state has \(n = 1\).

In particular, for a ground state \((U, V)\) we may take \(V > 0\) by
Proposition~\ref{prop:order}. The sign of \(U\) will be determined in
Section~\ref{sec:threshold} after we have proved uniqueness and hence evenness.

\section{Nonexistence of ground states for \texorpdfstring{$N\ge2$}{N at least two}}\label{sec:minimax}
Let \(N \ge 2\) and \((p, q) \in \widetilde{\mathcal{B}}\).
To prove Theorem~\ref{thm:higher} we shall find radial solutions
with \(J(-X, Y) \to -\infty\). We first truncate the nonlinearities and
obtain a sequence of critical values for the functional corresponding
to \(-J\). The main difficulty in removing the truncation is to bound
the last radius at which \(|X|+|Y|\) takes a fixed small value. For
this we shall use the one-dimensional estimate \eqref{eq:localpositive}.

\subsection{Truncation}
We first replace \(g_p, g_q\) by bounded odd functions \(h, g\) agreeing with them on
\([-b_q, b_q]\), \([-b_p, b_p]\), respectively.
We take \(0 \le h \le b_p\) on \([0, \infty)\) and multiply \(g_q\) by an even Lipschitz
cut-off vanishing for \(|x| \ge b_p + 1\).
If \((X, Y)\) is a bounded radial solution of \(-\Delta X + X = h(Y)\),
\(-\Delta Y + Y = g(X)\), then \(|X| \le b_p\). Thus \(g(X) = g_q(X)\) and
\(|Y| \le b_q\) by Lemma~\ref{lm:radmax}.
The same argument applies to any bounded solution on \(\mathbb{R}\).

Denote by \(H_h, G_g\) the primitives of \(h, g\) vanishing at zero.
To obtain negative boundary values in the minimax argument, we choose \(h\) so that
for some \(w_* > 0\) and all \(\kappa > 0\) small enough,
\begin{equation}\label{eq:outermin}
 \inf_{x + \kappa y = 2w_*}\big(H_h(y) + G_g(x) - xy\big) > 0.
\end{equation}
If \(b_q \le T_p\), take \(h(y) = g_p(\min(y, T_p))\) for \(y \ge 0\).
By Lemma~\ref{lm:qcurve} there exists \(x_* \in (0, b_p)\) with \(H(x_*) > 0\).
Then \(\inf_y(H_h(y) + G_g(x_*) - x_*y) = H(x_*)\).

If \(b_q > T_p\), let \(x_* = T_q < b_p\) by \eqref{eq:Tpositive}.
We have \(D(x_*, y) > 0\) on \([0, T_p]\) by \eqref{eq:Tpositive} and on \([T_p, b_q]\)
by Lemma~\ref{lem:cap}. Extending \(h\) linearly from \(g_p(b_q)\) to \(b_p\) on a short
enough interval to the right of \(b_q\) and then setting \(h = b_p\), we again obtain
a positive infimum. In either case we take \(2w_* = x_*\).
Replacing \(x_*\) by \(x_*-\kappa y\) preserves positivity for \(\kappa\) small, since
\(G_g\) is bounded and \(H_h(y) - x_*y \to +\infty\) as \(|y| \to \infty\).

Let \(h_\epsilon\) be obtained by replacing \(h(y)\) by
\(\frac{h(\epsilon)}{\epsilon}y\) on \([-\epsilon, \epsilon]\).
Both \(h_\epsilon\) and \(g\) are Lipschitz.
Since \(\|H_\epsilon - H_h\|_\infty \le 2b_p\epsilon\), where
\(H_\epsilon(y) = \int_0^y h_\epsilon(s)\,ds\), the infimum in \eqref{eq:outermin}
with \(H_h\) replaced by \(H_\epsilon\) is bounded away from zero.
Also, uniformly in \(\epsilon\),
\begin{equation}\label{eq:regbounds}
 |h_\epsilon(y)| \le C|y|^\alpha,\qquad
 |g(x)| \le C\min(|x|, |x|^\beta)
\end{equation}
with \(\alpha, \beta\) as in \eqref{eq:alphabeta}.

\subsection{Critical values}
Let \(E = H^1_{\rm rad}(\mathbb{R}^N)\) with its usual scalar product and norm.
To use \eqref{eq:outermin}, write \(X = w + z\), \(\kappa Y = w - z\), so that
\(X + \kappa Y = 2w\) and \(\kappa\langle X, Y\rangle_E = \|w\|^2 - \|z\|^2\).
We consider on \(E^2\) the functionals
\[
 \Phi_\lambda(w,z)=\lambda\|w\|^2-\|z\|^2
       -\kappa\int_{\mathbb{R}^N}\big(G_g(X)+H_\epsilon(Y)\big),\qquad
 \Phi=\Phi_1 .
\]
For fixed \(\epsilon\) the nonlinear terms have Lipschitz gradients.

\begin{lemma}\label{lm:minimax}
For each integer \(j\) large enough and each sufficiently small \(\epsilon > 0\),
there are critical points of \(\Phi_\lambda\) with \(\lambda \ge 1\) arbitrarily close
to one such that
\begin{equation}\label{eq:minimax}
 c_j \le \Phi_\lambda \le C_j,\qquad c_j \longrightarrow \infty.
\end{equation}
Here \(c_j, C_j\) are independent of \(\epsilon\).
\end{lemma}

\begin{proof}
To obtain a lower bound independent of \(\epsilon\), we choose \(Y\)
in \(V = E \cap L^{1 + \alpha}\). Indeed, \(h_\epsilon'(0)\) may be unbounded
as \(\epsilon \to 0^+\), but \(H_\epsilon(Y) \le C|Y|^{1 + \alpha}\) by
\eqref{eq:regbounds}. Put
\[
 \|Y\|_V^2=\|Y\|^2+\|Y\|_{1+\alpha}^2,\quad
 \nu(w)=\sup_{\|Y\|_V\le1}\langle w,Y\rangle_E,\quad
 M(t)=\min\{t^2,|t|^{1+\beta}\}.
\]
Substituting \(z = w - \kappa Y\) and using \(|G_g(2w - \kappa Y)|\le C(M(w) + Y^2)\),
we obtain
\[
 \frac{1}{\kappa}\Phi(w,w-\kappa Y)
 \ge 2\langle w,Y\rangle_E-C\|Y\|_V^2-C\Big(1+\int M(w)\Big).
\]
By the direct method the right hand side attains its maximum at a unique
\(Y_w \in V\). Subtracting
the equations for \(Y_w, Y_v\) and testing with \(Y_w - Y_v\) gives
\(\|Y_w - Y_v\|\le C\|w - v\|\). Thus \(Z(w) = w - \kappa Y_w\) is odd, continuous
and satisfies
\[
              \Phi(w,Z(w))\ge c\nu(w)^2-C\Big(1+\int M(w)\Big).
\]

To estimate \(\int M(w)\), let \(k = 1 + 1/\alpha\) and choose
\(2 < r < \min(2^*, 1 + \beta), \,k < s < \min(k^*, 1 + \beta)\),
where \(l^*\) is the Sobolev exponent for \(W^{1, l}\), with \(l^* = \infty\)
if \(l \ge N\). By the Hahn--Banach theorem applied to
\(Y \mapsto \langle w, Y\rangle_E\) on \(V\), we can write
\[
       w=w_1+(-\Delta+1)^{-1}h,\qquad \|w_1\|+\|h\|_k\le 2\nu(w)
\]
with \(w_1, h\) radial. For \(\nu(w) \le 1\) the two terms are bounded in
\(H^1\) and \(W^{1, k}\), respectively. By local compactness and the radial
estimate \(|v(x)|^l \le C|x|^{1 - N}\|v\|_{W^{1, l}}^l\), \(l = 2, k\), they are
relatively compact in \(L^r\) and \(L^s\), respectively.

Let \(E_n \subset V\) be increasing subspaces of dimension \(n\) with dense
union in \(V\), and \(P_n\) the orthogonal projections in \(E\). We claim that
\[
     \|w\|_{L^r+L^s}\le\delta_j\nu(w)\quad\text{if }P_{j-1}w=0,
                \qquad\delta_j\to0.
\]
Indeed, if \(P_{j - 1}w_j = 0\) and \(\nu(w_j) = 1\), then
\(\langle w_j, Y\rangle_E \to 0\) for every \(Y \in V\) by density.
For any radial \(\varphi \in C_c^\infty(\mathbb{R}^N)\), taking
\(Y = (-\Delta + 1)^{-1}\varphi \in V\) gives \(\int w_j\varphi \to 0\).
The compactness proved above now gives \(w_j \to 0\) in \(L^r + L^s\).
Thus on the kernel of \(P_{j - 1}\) we have
\(\int M(w) \le C((\delta_j\nu(w))^r + (\delta_j\nu(w))^s)\).
Choosing \(\rho_j \to \infty\) with \(\delta_j\rho_j \to 0\), we obtain
\[
 \Phi(w,Z(w))\ge c\rho_j^2\qquad
        \text{if }\nu(w)=\rho_j,\quad P_{j-1}w=0.
\]

For the upper bound we use \eqref{eq:outermin}. Given \(a \in S^{j - 1}\),
divide \([0, l]\)
into consecutive intervals \(I_i\) of lengths \(la_i^2\), omitting those
of length zero. Define
\[
 v_a(r)=w_*\operatorname{sgn}(a_i)\min\{1,\operatorname{dist}(r,\partial I_i)\}
 \quad\text{on }I_i,\qquad v_a=0\quad\text{outside }[0,l].
\]
The map \(a \mapsto v_a\) is odd and continuous into \(E\). In the ball of
radius \(l\), \(|v_a| = w_*\) except on a set of measure at most \(C_jl^{N - 1}\).
Where \(|v_a| = w_*\), we have \(X + \kappa Y = \pm 2w_*\) and
\(v_a^2 - z^2 = \kappa XY\). Elsewhere we use \(H_\epsilon \ge 0\) and
\(G_g(t) \ge - Ct^2\). Thus by \eqref{eq:outermin},
\[
 \sup_z\Phi(v_a,z)\le -cl^N+C_jl^{N-1}<0,\qquad
 \nu(v_a)\ge\frac{\|v_a\|^2}{\|v_a\|_V}\ge cl^{N\alpha/(1+\alpha)}>\rho_j
\]
for \(l\) large enough. Here we fix \(\kappa > 0\) so small that
\begin{equation}\label{eq:gapz}
 \Phi_\lambda(w,z)\le C\|w\|^2-\tfrac{1}{2}\|z\|^2,\qquad 1\le\lambda\le2.
\end{equation}

Fix \(\epsilon\) and extend \(v_a\) to \(|a| \le 1\) by homogeneity of degree
one. Put \(v(a) = P_nv_a\). By uniform convergence on \(S^{j - 1}\) and
\eqref{eq:gapz}, for all large \(n\) we still have
\(\sup_z\Phi(v(a), z) < 0\) and \(\nu(v(a)) > \rho_j\) on \(|a| = 1\).
For each such \(n\), take \(m = m(n) \ge n\) large enough that
\[
 \Phi(w,P_mZ(w))\ge\tfrac{1}{2}c\rho_j^2,\qquad
 w\in E_n,\quad \nu(w)=\rho_j,\quad P_{j-1}w=0,
\]
which is possible by compactness in \(E_n\).

On \(Q = \{(a, b) \in \mathbb{R}^j\times E_m: |a| \le 1, \,\|b\|\le B\}\)
consider the continuous odd maps \(\gamma = (w, z):Q \to E_n\times E_m\)
equal to \((v(a), b)\) on \(\partial Q\). By \eqref{eq:gapz} we may choose
\(B > \rho_j + \sup_{|a| \le 1}\|Z(v(a))\|\) large and then \(\delta > 0\) small,
independently of \(n\), so that \(\Phi_\lambda(v(a), b) < 0\) on \(\partial Q\)
for \(1 \le \lambda \le 1 + 2\delta\). We claim that
\[
 c\rho_j^2\le d_n(\lambda):=\inf_\gamma\max_{\gamma(Q)}\Phi_\lambda\le C_j.
\]
The upper bound follows by taking \(\gamma(a, b) = (v(a), b)\).
For the lower bound, consider the open symmetric subset of \(Q\) where
\(\nu(w)^2 + \|z - P_mZ(w)\|^2 < \rho_j^2\). It contains the origin and its
closure lies in the interior of \(Q\). On its boundary the odd map
\((a, b) \mapsto (P_{j - 1}w, 0, z - P_mZ(w))\)
has a zero. Otherwise its degree at zero would be odd by
\cite[Theorem~1.2.11]{OCC}. But a small perturbation of the zero coordinate
gives degree zero, a contradiction.
At such a zero \(\nu(w) = \rho_j\), which gives the lower bound since
\(\Phi_\lambda \ge \Phi\).

For the choice of \(\lambda\) we follow the monotonicity argument in
\cite[Proposition~2.3 and Remarks~2.4(2)]{AR}.
Since \(d_n\) is nondecreasing, choose \(1 + \delta < \lambda_n < 1 + 2\delta\)
with \(d_n'(\lambda_n) \le 2C_j/\delta\). Write \(d = d_n(\lambda_n)\) and
\(F = \Phi_{\lambda_n}|_{E_n\times E_m}\). For small \(h > 0\) choose
\(\gamma_h\) such that
\[
 \max_{\gamma_h(Q)}\Phi_{\lambda_n+h}
        \le d_n(\lambda_n+h)+h^2\le d+(1+2C_j/\delta)h.
\]
By the Lipschitz continuity of \(\nabla F\), for small \(\tau > 0\) the odd map
\(S(\xi) = \xi - \tau\min\{1, F(\xi)^+/d\}\nabla F(\xi)\)
satisfies \(F(S(\xi)) \le F(\xi)\) and
\(F(S(\xi)) \le F(\xi) - \frac{\tau}{2}\|\nabla F(\xi)\|^2\) if \(F(\xi) \ge d\).
As \(S \circ \gamma_h = \gamma_h\) on \(\partial Q\), there exists
\(\xi_h = (w_h, z_h) \in \gamma_h(Q)\) with \(F(S(\xi_h)) \ge d\). Hence
\[
 d\le F(\xi_h)\le d+(1+2C_j/\delta)h,\qquad
 h\|w_h\|^2+\tfrac{\tau}{2}\|\nabla F(\xi_h)\|^2\le (1+2C_j/\delta)h .
\]
Thus \(\|w_h\|\) and, by \eqref{eq:gapz}, \(\|z_h\|\) are bounded independently of \(n, h\).
Letting \(h \to 0^{+}\) and using compactness in \(E_n\times E_m\), we obtain
a critical point \((w_n, z_n)\) of \(F\) at level \(d\) with
\(\|w_n\|+\|z_n\|\le C(j, \delta)\).

Keeping \(\epsilon, \delta\) fixed, we may assume that \(\lambda_n \to \lambda\)
and \((w_n, Y_n)\rightharpoonup(w, Y)\) in \(E^2\), with convergence almost
everywhere, where \(\kappa Y_n = w_n - z_n\). By \eqref{eq:regbounds} and
radial compactness, \(g(X_n) \to g(2w - \kappa Y)\) in \(L^2\).
Since \(E_n \subset E_m\), we may vary \(w, Y\) independently.
We test the two equations with \(w_n - P_nw\) and \(P_mY - Y_n\), respectively,
to cancel the terms in \(\langle w_n, Y_n\rangle_E\). Adding, we obtain
\[
 \frac{2(\lambda_n-1)}{\kappa}\|w_n-w\|^2+2\kappa\|Y_n-Y\|^2
       +\int h_\epsilon(Y_n)(Y_n-Y)=o(1).
\]
Since \(yh_\epsilon(y) \ge 0\) and \(h_\epsilon(Y_n)\rightharpoonup h_\epsilon(Y)\)
in \(L^2\), we have \(\liminf_n\int h_\epsilon(Y_n)(Y_n - Y) \ge 0\)
by Fatou's lemma.
As \(\lambda_n - 1 \ge \delta\), the convergence is strong in \(E^2\).
By density, \((w, w - \kappa Y)\) is a critical point of \(\Phi_\lambda\)
with value in \([c\rho_j^2, C_j]\). Since \(\delta\) is arbitrarily small,
this proves \eqref{eq:minimax}.
\end{proof}

\subsection{Compactness at a fixed level}\label{sec:radcompact}
We now pass from the critical points of \(\Phi_\lambda\) to solutions
of \eqref{eq:main}. Fix \(j\) and take \(\epsilon_i \to 0^{+}\),
\(\epsilon_{i + 1} \le \epsilon_i\), and \(\lambda_i \to 1\) as in
Lemma~\ref{lm:minimax}. Writing \(\eta = (\lambda - 1)/(2\lambda)\) and
omitting the index \(i\), we obtain the equations
\begin{equation}\label{eq:radpert}
 \begin{cases}
 -\Delta X + X = (1 - \eta)h_\epsilon(Y) - \kappa\eta g(X),\\
 -\Delta Y + Y = (1 - \eta)g(X) - \eta h_\epsilon(Y)/\kappa.
 \end{cases}
\end{equation}
Indeed, one may average the test functions over rotations. By the
uniform bounds on the right hand sides, \(X, Y\) and their first
derivatives are uniformly bounded, and we have compactness in
\(C^1_{\rm loc}\). Any local limit solves \(-\Delta X + X = h(Y)\),
\(-\Delta Y + Y = g(X)\). Hence \(|X|\le b_p\), \(|Y|\le b_q\)
and the truncation has no effect on the limit. If we first translate
to radii tending to infinity, the limiting equations are on \(\mathbb{R}\)
and the same bounds hold.

To obtain convergence on \(\mathbb{R}^N\), we need uniform decay at infinity.
Since \(yh_\epsilon(y) \ge 0\), the proof of \eqref{eq:smalltail} applies
to \eqref{eq:radpert} with \(\delta\) independent of \(i\), by
\eqref{eq:regbounds}. Each solution tends to zero by radial symmetry.
There is a last radius \(R_i\)
at which \(|X_i|+|Y_i| = \delta\), since otherwise \eqref{eq:smalltail} would imply
\(X_i = Y_i = 0\), contrary to \eqref{eq:minimax}. Beyond \(R_i\),
\eqref{eq:smalltail} gives exponential decay.

It remains to bound \(R_i\) independently of \(i\).
Put
\[
 T = \lambda(w')^2 - (z')^2,\qquad
 \mathcal{H} = T - \lambda w^2 + z^2 + \kappa(G_g(X) + H_\epsilon(Y)).
\]
By differentiation and integration by parts, we have
\begin{equation}\label{eq:hflow}
 \mathcal{H}' = -2(N - 1)T/r,\qquad
 \int_{\mathbb{R}^N}\mathcal{H}\,dx = (N - 1)\Phi_\lambda.
\end{equation}
The first equality does not give monotonicity of \(\mathcal{H}\), since
even at \(\lambda = 1\), \(T = \kappa X'Y'\) may change sign. In the
one-dimensional limit, however, \eqref{eq:localpositive} bounds the
integral of \(T\) from below by a boundary term. We therefore put
\[
 B = \kappa X'(Z_p(X) - Y),\qquad
 \mathcal{E} = \mathcal{H} - 2(N - 1)B/r,
\]
extending \(Z_p\) by its endpoint values beyond \([-b_p, b_p]\).

Let \(s_i \to \infty\) with
\(\mathcal{H}_i(s_i) \to 0\) and take a local limit of
\((X_i, Y_i)(s_i + \cdot)\). By \eqref{eq:hflow} the limit satisfies
\(X'Y' = -D(X, Y)\) on \(\mathbb{R}\). Since \(|Y|\le b_q\), the proof
of \eqref{eq:seven} gives \(\sup|Y| < T_p\), hence \(\sup|X| < b_p\).
Integrating \eqref{eq:hflow} from \(s_i + a\) to \(s_i + b\) and using
\eqref{eq:localpositive}, we get for \(a < b\)
\begin{equation}\label{eq:edrop}
 s_i(\mathcal{E}_i(s_i + a) - \mathcal{E}_i(s_i + b)) \longrightarrow
             2(N - 1)\left(\int_a^b T\,dt+[B]_a^b\right) \ge 0.
\end{equation}

Here \(T = \kappa X'Y'\) and \(B\) are evaluated on the limiting solution.
Equality would imply that this solution is constant by
\eqref{eq:localpositive} and hence zero by Lemma~\ref{lm:qcurve},
since \(q < q_{\mathrm{c}}(p)\).

Suppose by contradiction that \(R_i \to \infty\).
Then \(\mathcal{H}_i(R_i) = O(1/R_i)\) by \eqref{eq:hflow} and the uniform
exponential decay for \(r \ge R_i\). Since the limit at \(R_i\) is nonzero, taking
\(a = 0\), \(b = \infty\) in \eqref{eq:edrop} we get
\(\lim R_i\mathcal{E}_i(R_i) > 2c > 0\) along a subsequence.

We claim that \(\mathcal{E}_i \ge c/R_i\) from a bounded radius up to \(R_i\).
Otherwise let \(r_i\) be the last radius before \(R_i\) with
\(\mathcal{E}_i(r_i) = c/R_i\), where \(r_i \to \infty\).
By \eqref{eq:edrop} at \(R_i\) we must have \(R_i - r_i \to \infty\).
The limit at \(r_i\) is zero, since otherwise \eqref{eq:edrop} gives
\(\mathcal{E}_i(r_i + 1) < \mathcal{E}_i(r_i)\), contrary to the choice of \(r_i\).

Let \(s_i\) be the first radius after \(r_i\) at which \(|X_i| + |Y_i| = \delta\).
Then \(s_i - r_i \to \infty\) and we have exponential decay from both endpoints of
\([r_i, s_i]\). If \(s_i \le 2r_i\), take \(a_i = r_i\).
Otherwise take \(a_i = (r_i + s_i)/2\), so that \(s_i\mathcal{E}_i(a_i) \to 0\).
In either case \(\mathcal{H}_i(s_i) \to 0\) by \eqref{eq:hflow}.
Since \(s_i/r \le 2\) on \([a_i, s_i]\), integrating as in \eqref{eq:edrop} and
passing to the nonzero limit at \(s_i\), we obtain
\[
 s_i(\mathcal{E}_i(a_i) - \mathcal{E}_i(s_i))
    \longrightarrow 2(N - 1)\left(\int_{-\infty}^0 T\,dt + B(0)\right) > 0.
\]
Indeed the integral near \(r_i\) tends to zero by local convergence and the integral
in the middle is estimated by exponential decay.
Since \(\mathcal{E}_i(a_i) = c/R_i\) in the first case and
\(s_i\mathcal{E}_i(a_i) \to 0\) in the second, this contradicts
\(\mathcal{E}_i(s_i) \ge c/R_i\) and proves the claim.

It remains to estimate \(\mathcal{H}_i\). We show that for fixed \(0 < \rho < 1/2\)
the set of \(r \in [\rho R_i, R_i]\) with \(\mathcal{H}_i(r) < c/(2R_i)\) has length
\(o(R_i)\). Put \(F_i = \min(M, R_i\mathcal{E}_i)\), where
\(M > c + 2(N - 1)\sup_i\|B_i\|_\infty/\rho\).
By \eqref{eq:edrop} we have \(F_i(r) - F_i(r + 1) \ge -o(1)\) uniformly on
\([\rho R_i, R_i - 1]\). In fact we need only consider \(F_i(r) < M\), in which case
\(\mathcal{H}_i(r) \to 0\).

If \(\mathcal{H}_i(r) < c/(2R_i)\), then \(F_i(r) < M - c/2\) and
\(|B_i(r)| \ge c\rho/(4(N - 1))\). Hence any limit at such radii is nonzero,
and \eqref{eq:edrop} on \([0, 1]\) gives \(F_i(r) - F_i(r + 1) \ge c_1 > 0\).
Integrating the difference on \([\rho R_i, R_i - 1]\) gives the assertion,
since the two integrals cancel except on intervals of length one.

Finally \(\mathcal{H}_i \ge -C/r\) from a bounded radius up to \(R_i\).
Outside \(R_i\) the integral of \(\mathcal{H}_i\) is \(O(R_i^{N - 2})\) by
\eqref{eq:hflow} and exponential decay. Consequently,
\[
 \int_{\mathbb{R}^N}\mathcal{H}_i\,dx \ge
 (c_1 - C\rho^{N - 1} - o(1))R_i^{N - 1}
\]
where \(c_1 > 0\) is independent of \(\rho\).
Taking \(\rho > 0\) small enough we get a contradiction to \eqref{eq:minimax} and
\eqref{eq:hflow}.

Thus \(R_i\) is bounded. By exponential decay, passing to a subsequence we obtain
strong convergence in \(H^1\) and convergence of the integrals of the primitives.
For the limiting solution, \(|Y| \le b_q\) and
\[
                 J(-X, Y) = -\kappa^{-1}\lim_i\Phi_{\lambda_i}
                                   \le -c_j/\kappa.
\]
Letting \(j \to \infty\) proves Theorem~\ref{thm:higher}.

\section{Normalized solutions and the least action in \texorpdfstring{$\mathcal A_1$}{A1}}\label{sec:orderproof}
Throughout this section and Section~\ref{sec:comparison}, \(N = 1\) and
\((p, q) \in \mathcal{A}_1\). To prove that \(\{|v| > 1\}\) is an interval for every
ground state, we compare \(J(u, v)\) for \(n = n(u, v) \ge 2\) with the action of an
even normalized solution \((U, V)\). We first prove Proposition~\ref{prop:order} for
all normalized solutions, without assuming evenness.

\subsection{Comparison of the components}\label{sec:components}
Let \((U, V)\) be a normalized solution. By Lemma~\ref{lm:peak}, \(U, V > 0\) near the
origin. To prove \(U \le V\) as long as both components are positive, we have to
exclude a finite endpoint where \(V = 0 < U\).
We first estimate the derivatives there from the side where \(UV < 0\).

\subsubsection{Intervals on which the signs differ}\label{sec:intervals}
Let \((u, v)\) be any solution. By Lemma~\ref{lm:peak}, both
\(\Omega = \{\max(|v|, |u|) > 1\}\) and \(\{uv > 0\}\) have \(n\) components.
On a component \(I\) of \(\{uv < 0\}\) put \(x = |v|\), \(y = |u|\).
By \eqref{eq:main} and \eqref{eq:first},
\begin{equation}\label{eq:outerflow}
    x'' = x - g_q(y),\qquad y'' = y - g_p(x),\qquad x'y' = -D(y, x).
\end{equation}
We may interchange the components and the exponents in these equations and in
Lemma~\ref{lm:turnsign}.

\begin{lemma}\label{lm:halforder}
Let \(I\) be a half-line with \(x > 0\), \(y = 0\) at the finite endpoint and
\(x, y \to 0\) at infinity. In the direction from infinity to the finite endpoint,
\(0 < x' < x\) and \(y\) increases to a unique maximum and then decreases to zero.
At the maximum
\begin{equation}\label{eq:outerturn}
                    x > g_q(y),\qquad y < g_p(x).
\end{equation}
\end{lemma}
\begin{proof}
Take \(I = (-\infty, 0)\). Since \(-y'' + y = g_p(x) \le b_p\) and
\(y(0) = y(-\infty) = 0\), we have \(y < b_p < T_q\). Near \(-\infty\),
\(x', y' > 0\) by \eqref{eq:leading}--\eqref{eq:resonance} and the positivity
of \(g_q(y), g_p(x)\). A common zero of \(x', y'\) would give a zero of
\(y\) in \(I\) by reflection.

Consider the first zero of \(x'y'\). If \(x < T_p\) there, then
\(D(y, x) = 0, \,D(y, g_q(y)) \le 0, \,g_q(y) \le b_q < T_p\)
by \eqref{eq:outerflow} and Lemma~\ref{lm:turnsign}.
Equality \(x = g_q(y)\) would imply \(y = g_p(x)\) by the same lemma.
Then \(x'' = y'' = 0\), and either \(x' = 0\), \(x''' = -g_q'(y)y' < 0\), or
\(y' = 0\), \(y''' = -g_p'(x)x' < 0\), both impossible. Thus strict convexity
of \(D(y, \cdot)\) gives
\(x''y'' = (g_q(y) - x)(g_p(x) - y) < 0\).
If \(x'\) vanished first, we would have \(x \le g_q(y) < T_p\) and
\(x'' < 0 < y''\). These inequalities persist as \(x\) decreases and \(y\)
increases, contrary to \(y(0) = 0\).

Thus \(y'\) vanishes first. If \(x < T_p\) at this point, then \(x'' > 0 > y''\),
and these signs persist as long as \(x \le T_p\). Once \(x \ge T_p\),
\(x'' \ge T_p - b_q > 0\), so \(x\) keeps increasing. At any zero of \(y'\)
with \(x \ge T_p\) we must have \(y'' < 0\). Otherwise
\((e^t(y'' - y'))' = -e^t g_p'(x)x' > 0\) after this zero would give
\(y' > 0\) up to \(t = 0\), again impossible.
It follows that \(y'\) vanishes only once and \eqref{eq:outerturn} holds.
Finally \(x - x' = \int_{-\infty}^t e^{s - t}g_q(y(s))\,ds > 0\).
\end{proof}

The following bounds will be used also for solutions with \(n \ge 2\).

\begin{lemma}\label{lem:axis}
At a zero of one component the absolute value of the other is less than \(1\).
If the zero is an endpoint of a component of \(\{uv < 0\}\) and the same function
vanishes at the other endpoint, possibly at infinity, the bound improves to \(3/4\).
\end{lemma}
\begin{proof}
Suppose one of the assertions fails. Denote the components on the side where both
are positive by \(z, w\), taking \(z(0) = x \ge \frac{3}{4}\), \(w(0) = 0\).
Write \(-w'' + w = f_j(z)\), \(-z'' + z = f_k(w)\), where
\((j, k) = (p, q)\) or \((q, p)\).
By \eqref{eq:first} and the proof of Lemma~\ref{lm:peak}, \(P = z'(0) > 0\),
\(Q = w'(0) > 0\) and \(PQ = G_j(x)\). On the other side, measuring distance from the
same point, the absolute values satisfy
\[
 Y'' = Y - g_k(X),\quad X'' = X - g_j(Y),\quad
 (Y, X)(0) = (x, 0),\quad (Y', X')(0) = (-P, Q).
\]
Put \(b = 2/e\). If \(X\) vanishes at the other endpoint, comparison with
\(b_j(1 - e^{-t})\) gives \(Q \le b_j\). Otherwise we need only consider \(x \ge 1\).
Then \(Y\) vanishes at the other endpoint and \(Y'' \ge Y - b_k\) gives
\(P \ge x - b_k\). Since \(PQ \le G_j(1)\),
\[
       Q \le 2d^2/(1 - b_k) < b,\qquad d = 1/(1 + j).
\]
Indeed for \(h = 1/(1 + k)\) we have \(d + h < 37/50\) by \eqref{eq:tangent}.
The function \(2d^2/(1 - bh/(1 - h))\) is convex on \([0, 1/2]^2\) since \(d^2/t\) is
convex and decreasing in \(t > 0\) and the denominator is concave.
Hence it suffices to check the vertices of the polygon cut out by
\(d + h \le 37/50\) in this square.

Thus \(Q \le b\). For \(x < 1\) we also have \(P \ge Q - b/5\).
Indeed \(Q \le b_j = b/j\) in this case, so it suffices to prove \(P \ge 4Q/5\) for
\(1 \le j \le 5\). We have
\[
 \frac{G_j(x)}{b_j^2} \ge \frac{e^2}{2}\left(\frac{3}{4}\right)^{j + 1}
       \left(\frac{j}{j + 1}\right)^2(1 + (j + 1)\log(4/3)) > \frac{4}{5}.
\]
The logarithm of the middle expression is concave, so it suffices to take
\(j = 1, 5\). This gives \(P/Q = G_j(x)/Q^2 > 4/5\).

Returning to the interval where \(z, w > 0\), as long as \(w \le 1\) we have
\(z'' \ge z\), hence \(z(s) \ge x\cosh s + P\sinh s\).
Using \(f_j \ge f_1\) and the tangent to \(f_1\) at \(\cosh s\), we obtain
\[
 f_j(z(s)) \ge x(s^2 + s^4/3) - 2(1 - x)\cosh s + P(2s + 4s^3/3).
\]
Here \(f_1(\cosh s) \ge s^2 + s^4/3\) by applying \(\partial_s^2 - 1\) and using
\(4\cosh s - 2/\cosh s \ge 2 + 3s^2 - s^4/3\).
Also \((1 + s^2/3)\tanh s \ge s\) gives
\(2\log\cosh s \ge 3\log(1 + s^2/3) \ge s^2/(1 + s^2/6)\).
If \(x > 1\), replace it by \(1\) in the lower bound.
Since \(w'' - w = -f_j(z)\) and
\(0 \le \sinh s - s - \frac{s^3}{6} \le \frac{s^5}{100}\) on \([0, \frac{5}{2}]\),
integration gives
\[
 w(s) \le B(s) := (Q + (1 - x)s)(s + s^3/6 + s^5/100)
      -x(s^4/12 + s^6/72) - P(s^3/3 + s^5/12).
\]
To prove \(B < 1\) on \([0, \frac{5}{2}]\) and \(B(\frac{5}{2}) < 0\), we need only
consider the three cases
\[
 (x, P, Q) = (1, 0, b),\quad (3/4, 0, b/5),\quad (3/4, 4b/5, b).
\]
Indeed \(B\) increases in \(Q\) and decreases in \(x, P\).
For \(x < 1\) use \(P \ge \max(0, Q - b/5)\) and linearity on either side of
\(Q = b/5\). In each case \(B(5/2) < 0\) and \(B\) is concave in \(s^3\) since
\((B'/s^2)' < 0\). The maximum lies in \([5/4, 2]\) by the signs of \(B'\) at the
endpoints. On this interval the tangent lines in \(s^3\) at \(s = 3/2, 3/2, 4/3\),
respectively, lie below one by direct substitution.

Thus \(w\) returns to zero before reaching one.
This is impossible while \(z \le 1\) since \(w'' > 0\), and for \(z > 1\) since
\(z' > 0\), by Lemma~\ref{lm:peak}.
\end{proof}

\subsubsection{The endpoints of the interval of positivity}

We return to \((U, V)\). Let \(I\) be the largest open interval containing the origin
on which \(U, V > 0\) and let \(r\) be the distance from the origin on either side.
By Lemma~\ref{lm:peak} both maximum points belong to \(I\).
At a finite endpoint only one of \(U, V\) vanishes.
Otherwise the odd reflection would give another component of \(\Omega\).
From this endpoint to infinity we have \(UV < 0\), again by Lemma~\ref{lm:peak}.
Moreover, the nonzero value is less than \(\frac{3}{4}\) by Lemma~\ref{lem:axis}.
Thus \(U_r, V_r < 0\) at the endpoint by \eqref{eq:first}.

At an endpoint where \(V = 0\) we estimate \(\frac{U_r - V_r}{U - V}\) from above.

For \(j > 1\) put
\begin{equation}\label{eq:constants}
 \gamma_j = e^{-1/j - 1/(j - 1)},\quad
 M_j = g_j'(\gamma_j) = \frac{2j e^{-2 + 1/j}}{j - 1},\quad
 \eta_j = \max_{t > 0}\frac{g_j(t)}{t} = \frac{2}{e(j - 1)}.
\end{equation}
For \(j = 1\) we set \(\gamma_1 = 0\), \(M_1 = +\infty\).
Thus \(g_j'\) is increasing on \((0, \gamma_j)\) and decreasing on
\((\gamma_j, \infty)\).

Suppose \(V = 0\), \(U = x > 0\) at a finite endpoint of \(I\).
Put \(A = -V_r\), \(B = -U_r\) there. On the half-line outside \(I\) let \(t\) be the
distance from this endpoint and put \(Y = U\), \(X = -V\).
By Lemma~\ref{lm:halforder}, \(Y\) is strictly decreasing and \(X\) first increases
and then decreases. For \(t, s > 0\) we use the integral kernel
\(K_{\mathrm{D}}(t, s) = \frac{1}{2}(e^{-|t - s|} - e^{-t - s})\).
From \eqref{eq:outerflow} we obtain
\begin{equation}\label{eq:boundary}
 \begin{aligned}
 AB&= G_q(x), &
 Y&= x e^{-t} + K_{\mathrm{D}} g_p(X),\qquad X = K_{\mathrm{D}} g_q(Y),\\
 A&= \int_0^\infty e^{-t}g_q(Y(t))\,dt \le b_q, &
 x - B&= \int_0^\infty e^{-t}g_p(X(t))\,dt.
 \end{aligned}
\end{equation}
Thus \(0 < X(t) \le b_q(1 - e^{-t}) < T_p\) for \(t > 0\), and
\(A \le g_q(\min(x, T_q))\). These bounds hold with the components and the exponents
interchanged as well.

\begin{lemma}\label{lem:edge}
At an endpoint where \(V = 0\), \(U = x > 0\), we have
\[
 \frac{A - B}{x} <
 \begin{cases}
 \sqrt{1 - M_2}, &q \ge 2,\\
 \min(4x/3, 1/3), &q \le 2.
 \end{cases}
\]
If \(q \le 2\), then \(A + B \ge x\) at either type of endpoint, where \(x\) denotes the
nonzero value.
\end{lemma}
\begin{proof}
Let \(q \ge 2\). We may assume \(A > B\). Since \(A - B = A - G_q(x)/A\) is increasing
in \(A\) and \(G_q\) increases up to \(1\), we may replace \(A\) by \(g_q(\min(x, T_q))\)
and then \(x\) by \(\min(x, T_q)\) for an upper bound on \((A - B)/x\).
Setting \(t = -\log(\min(x, T_q))\), \(s = (q - 1)t\) and \(d = 1/(q + 1)\), we get
\[
 \frac{A - B}{x} \le
 d\left[\frac{2se^{-s}}{1 - 2d} - 1 - \frac{1 - 2d}{s}\right]
  \le 2se^{-s} - \tfrac{1}{3} - \tfrac{1}{9s} < \sqrt{1 - M_2}.
\]
Indeed the term in brackets increases in \(d\).
For the last inequality put \(c = 1/3 + \sqrt{1 - M_2}\).
By direct calculation \(2s^2e^{-s}/(cs + 1/9) < 1\) at its maximum, the positive
root of \(9cs^2 + (1 - 9c)s - 2 = 0\).

Let \(\mathbf{c}_2 \le q \le 2\). Then \(p > 1\) by \eqref{eq:tangent}.
For \(j > 1\) set \(C_j(x) = G_j(x)/x^2\) and
\(\kappa_j = \max_{x > 0}C_j(x) = 2e^{-2/(j + 1)}/(j^2 - 1)\).
Since \(g_p\) increases up to \(b_q < T_p\), by \eqref{eq:boundary},
\[
     x - B \le \int_0^\infty e^{-t}g_p(b_q(1 - e^{-t}))\,dt
                 = G_p(b_q)/b_q \le \kappa_p b_q.
\]
For \(x \le T_q\) we may replace \(b_q\) by \(A\).
Indeed, \(X' + X = \int_0^\infty e^{-s}g_q(Y(t + s))\,ds\) decreases from
\(A < g_q(x)\), so \(X(t) \le A(1 - e^{-t})\).
Thus
\begin{equation}\label{eq:edge}
       A < g_q(x),\qquad B \ge x - G_p(A)/A \ge x - \kappa_p A,\qquad D(x, A) \ge 0.
\end{equation}
Here we used \(AB = G_q(x)\). We claim that
\begin{equation}\label{eq:edgepar}
 \kappa_p \le q - 6/5,\qquad
 \frac{c(1 + \kappa_p)}{2(q - 1) - 3c^2/(4(p - 1))} < 4/3,\qquad c = 2/e.
\end{equation}
By \eqref{eq:tangent} it suffices to take \(p = Q\), where
\(h = \frac{1}{Q + 1} = \frac{2}{1 + \mathbf{c}_2} - \frac{1}{q + 1}\).
Then \((Q - 1)\kappa_Q = 2he^{-2h}\) is concave in \(q\), since \(h\) is increasing and
concave and \(h < \frac{1}{2}\). Its tangent at \(\mathbf{c}_2\) lies below
\((q - \frac{6}{5})(Q - 1)\) at \(\mathbf{c}_2\) and \(2\) and hence throughout the
interval, by concavity of the latter function.
This gives the first inequality. For the second we replace \(\kappa_p\) by
\(q - \frac{6}{5}\) and again use the two endpoints, since the denominator is
concave.

For \(x \ge T_q\) we now have
\(\frac{A - B}{x} \le (1 + \kappa_p)\frac{b_q}{T_q} - 1 < \frac{1}{3}\).
If \(x \le T_q\), by \eqref{eq:boundary}, \(X(t) \le A(1 - e^{-t})\) and
\(K_{\mathrm{D}}(e^{-t}) = \frac{1}{2}te^{-t}\), we get
\[
 A \le \eta_q\int_0^\infty e^{-t}Y(t)\,dt
    \le \eta_q\left(\frac{x}{2} + \frac{3}{8}\eta_p A\right).
\]
Thus \((1 + \kappa_p)A < \frac{4}{3} x\) by \eqref{eq:edgepar}, and
\(A - B < \frac{1}{3} x\) by \eqref{eq:edge}.

It remains to prove \(A - B < \frac{4}{3} x^2\) for \(x \le \frac{1}{4}\).
With \(\theta = \frac{4}{3} x\), we first prove
\begin{equation}\label{eq:edir}
 C_q(x)(1 + \kappa_p)^2 < (1 + \theta)(1 - \kappa_p\theta).
\end{equation}
Replace \(\kappa_p\) by \(q - 6/5\). The quotient of the left-hand side by the
right-hand side decreases in \(q\), since
\[
 -\partial_q\log C_q(x) \ge \log4 + 1/3 + 1/(9\log4 + 3)
              > 7/4 > 2/(q - 1/5) + 1/(21/5 - q).
\]
For \(q = \mathbf{c}_2\), the difference between the right and left hand sides of
\eqref{eq:edir} is convex in \(x\), since
\(C_q''(x) \le -\frac{2(q - 1)}{q + 1}x^{q - 3}\).
At \(x = \frac{1}{4}\) its value is positive and its derivative negative.
This proves \eqref{eq:edir}.

Put \(y = \frac{x(1 + \theta)}{1 + \kappa_p}\).
By \eqref{eq:edir},
\[
        D(x, y) \le x^2 C_q(x) + \kappa_p y^2 - xy < 0.
\]
If \(y \le A\), then \(y \le A < g_q(x) \le b_q < T_p\).
By convexity of \(D(x, \cdot)\) and \(D(x, g_q(x)) \le 0\) from
Lemma~\ref{lm:turnsign}, we get \(D(x, A) < 0\), contrary to \eqref{eq:edge}.
Thus \(A < y\) and \(A - B \le (1 + \kappa_p)A - x < \theta x\).

Finally, for \(x \le T_q\) we have \(A + B \ge x\) by \eqref{eq:edge} since
\(\kappa_p < 1\). For \(T_q < x < \frac{3}{4}\) use \(AB = G_q(x) \ge \frac{1}{4} x^2\),
as \(C_q(x) \ge C_2(x) \ge \frac{1}{4}\) on \([\frac{1}{2}, \frac{3}{4}]\).
The same argument applies at a zero of \(U\) since \(T_p > \frac{1}{2}\) and
\(\kappa_q < 1\).
\end{proof}

\subsubsection{Comparison on the interval of positivity}\label{sec:ordered}

\begin{proof}[Proof of Proposition~\ref{prop:order}]
We first prove that \(U \le V\) on \(I\). Put \(d = (U - V)_+\),
\(w = \frac{1}{2}(V + U)\). Wherever \(d > 0\), we have
\begin{equation}\label{eq:comp}
 d'' = d + f_q(U) - f_p(V) \ge a d.
\end{equation}
Since \(f_q(V) \ge f_p(V)\), we may take \(a = 1 - M_q\), and \(a = 3\) where
\(V \ge 1\). But \(1 - M_q\) may be negative and \(d\) need not vanish at
the endpoints. In view of Lemma~\ref{lem:edge} we choose on each side of
the origin a continuous, piecewise smooth function \(k \ge 0\) with
\begin{equation}\label{eq:k}
 k(0) = 0,\qquad k(|e|) \ge \frac{A - B}{U(e)}
       \quad\text{at a finite endpoint }e\text{ with }V(e) = 0,
\end{equation}
where \(A, B\) are as in \eqref{eq:boundary}.
On an interval where \(d > 0\), put \(E = d_r - kd\).
By \eqref{eq:comp},
\begin{equation}\label{eq:form}
 E_r + kE = d_{rr} - (k' + k^2)d \ge (a - k' - k^2)d.
\end{equation}
We shall have \(k' + k^2 \le 3\) near zero. If \(d(0) > 0\), choose the side
with \(d_r(0) \ge 0\). Then \(d_{rr} > 3d\) near zero, so \(E > 0\) there by
\eqref{eq:form}. If \(d\) increases from zero,
\((d\exp(-\int_0^r k))' = E\exp(-\int_0^r k)\) gives \(E > 0\) somewhere.

While \(E > 0\), \(d_r > kd \ge 0\). Since \(d \to 0\) at infinity and
\(d_r = A - B\) at a finite endpoint with \(d = U > 0\), \eqref{eq:k} implies
that \(E\) must vanish, possibly at the endpoint itself.
To exclude a first zero we use \eqref{eq:form} with \(k' + k^2 \le a\), or
show directly at such a zero that \(k'(r^{-}) + k^2 < a\), so \(E_r(r^{-}) > 0\).

Since \(U, V \ge -1\), both \(W = V + b_q\) and \(W = U + b_p\) satisfy
\(-W'' + W \ge 0\). Thus \(W(x + t) \ge W(x)e^{-|t|}\) by comparison.
Letting \(t \to 0^{+}\) and \(t \to 0^{-}\) gives
\begin{equation}\label{eq:gradient}
 |V'| \le V + b_q,\qquad |U'| \le U + b_p.
\end{equation}
For \(q \ge 2\) we have \(V(0) > e^{1/(q + 1)} \ge 1 + b_q\).
Indeed, \(V(0) \le A = e^{1/(q + 1)}\) would give \(U(0) < f_p(V(0)) \le f_q(A) < A\),
so both primitives in \eqref{eq:high} would be nonpositive.
For \(A \ge 1 + b_q\) use \(e^s \ge 1 + s + s^2/2\).
Thus \(V \ge e^{-r}\) up to \(r = \log2\) by \eqref{eq:gradient}.
Take
\[
                 k = \min\{\tfrac{2}{3}(1 - e^{-r}), \sqrt{1 - M_2}\}.
\]
Before \(k\) becomes constant we may take \(a = 1 - 2e^{r - 2}\) in \eqref{eq:comp},
since \(g_q'(s) \le 2e^{-2}/s\) by maximization in \(q\).
Thus
\[
   k' + k^2 + 2e^{r - 2} = \tfrac{2}{3} - k + k^2 + \frac{2e^{-2}}{1 - 3k/2} < 1
\]
by convexity in \(k\) on \([0, \frac{1}{3}]\).
Once \(k\) is constant we use \(1 - M_q \ge 1 - M_2\).
Since \(k\) is already constant at \(r = \log2\) and \(V\) cannot vanish before this
point, \eqref{eq:k} follows from Lemma~\ref{lem:edge}.

Suppose next that \(\mathbf{c}_2 \le q \le 2\).
We claim that \(w(0) > \frac{3}{2}\). In fact, \(F_2(x) + F_2(y) - xy\) is convex on
\(x, y \ge 1\) and negative at the three vertices of the triangle \(x, y \ge 1\),
\(x + y \le 3\). Since \(F_p, F_q \le F_2\), our claim follows from \eqref{eq:high}.

We can now take \(a = 3\) for \(w \ge 1\) and \(a = 1 - g_q'(w)\) for \(w < 1\).
Indeed \(f_q'\) is convex on \((0, 2)\) since
\[
 f_q'''(t) = 2t^{q - 3}
  \big(q(q - 1)(q - 2)\log t + 3(q - 1)^2 - 1\big) > 0
\]
by \(q > 17/10\) and \(q(q - 1)(2 - q) \le 1/2\).
For \(w < 1\) its mean on \([V, U]\) is at least \(f_q'(w)\).
For \(V < 1 \le w\) use the same argument on \([V, 2 - V]\) and \(f_q' \ge 2\) on
\([2 - V, U]\).

{\emergencystretch=1.5em
By \eqref{eq:tangent} we have \(b_q + b_p < 1\), so \eqref{eq:gradient} gives
\(w > 1\) up to \(r = \log(4/3)\). We take
\(k = \min\{\sqrt{3}\tanh(\sqrt{3} r), 7/9\}\) until \(w = 1/2\).
Indeed \(k' + k^2 = 3\) until \(k\) reaches \(7/9\), which occurs before
\(r = \log(4/3)\), and \(g_q'(w) \le g_2'(1/2) < 1 - (7/9)^2\) for \(1/2 \le w \le 1\).\par}

Once \(w\) reaches \(1/2\), both functions decrease up to the endpoint of \(I\) since
\(U, V \le 1\) and their derivatives have the same sign.
Thus \(w_{rr} \ge w\). By Lemma~\ref{lem:edge} at a finite endpoint and decay at
infinity, \((e^{-r}(w_r + w))' \ge 0\) gives \(w_r + w \le 0\) throughout this
interval. At a zero of \(V\) we have \(x = 2w\).
In view of Lemma~\ref{lem:edge} we take
\[
 k = K(w) :=
 \begin{cases}
  8w/3, &0 < w \le 1/8,\\
  1 + \kappa\log w, &1/8 \le w \le 1/2,
 \end{cases}
 \qquad \kappa = \frac{2}{9\log2} \in (8/25, 1/3).
\]
Then \eqref{eq:k} holds. Put \(D = -\frac{w_r}{w} \ge 1\).
At a first zero of \(E\) we have to prove \(k'(r^{-}) + k^2 < a\), i.e.,
\begin{equation}\label{eq:Kedge}
                 g_q'(w) + K^2 < 1 + D wK'(w).
\end{equation}
Since \(w_r < 0\), at \(w = 1/8\) we use the right derivative of \(K\).
For \(0 < w < 1/8\) we have \(g_q'(w) \le g_{17/10}'(w)\) since \(q\log(1/w) > 2\).
By concavity, \(g_{17/10}'\) lies below its tangent at \(e^{-12/5}\), which is less
than \(1 + 16w/9\) at \(0\) and \(1/8\). Thus \(g_q'(w) < 1 + 16w/9 \le 1 + K - K^2\),
proving \eqref{eq:Kedge} since \(wK' = K\).

For \(1/8 \le w \le 1/2\) we have \(wK' = \kappa\).
We need only consider \(g_q'(w) \ge A := 1 + \kappa - K^2\).
In this case we claim \(D > 5/4\). At a zero of \(E\) we have \(d_r = Kd\).
Putting \(u = d/2\) in \eqref{eq:first} and using \(G_p(V) \ge G_q(V)\) gives
\[
 w_r^2 \ge w^2 - (1 - K^2)u^2 + G_q(w + u) + G_q(w - u).
\]
The derivative in \(u\) is zero at \(u = 0\) and is concave since \(g_q''\) decreases.
Thus the minimum occurs at \(u = 0\) or \(u = w\), and
\[
                  D^2 \ge \min\{1 + 2C_q(w), K^2 + 4C_q(2w)\}.
\]
Put \(l = \log(1/w)\). Since \(1/3 \le K \le 7/9\), we have \(A \ge 4/9 + l/3\).
By \(g_q'(w) \ge A\),
\[
 C_q(w) \ge \frac{l + 1/3}{3(2l - 1)}A > \frac{9}{32},\qquad
 4C_q(2w) \ge \frac{8(l - \log2 + 1/3)}{3(2l - 1)}A > \frac{7}{5} A.
\]
Indeed both \(C_q(w)/g_q'(w)\) and \(C_q(2w)/g_q'(w)\) are decreasing in \(q\), so it
suffices to take \(q = 2\). For the first strict inequality use
\((l + 1/3)(4/9 + l/3) > 27(2l - 1)/32\). Thus \(D^2 > 25/16\).

It remains to show \(g_q'(w) + K^2 < 1 + 5\kappa/4\).
For fixed \(w^q\) the product \(wg_q'(w)\) is fixed and
\(w(1 + 5\kappa/4 - (1 + \kappa\log w)_+^2)\) increases for \(0 < w \le 1/2\).
Hence we can replace \(q, w\) by \(j = 17/10\), \(v = w^{q/j}\).
Put \(s = (1 - (j - 1)\log(T_j/v))_+\). Then
\[
 g_j'(v) \le m(1 - s^2/2),\qquad
 (1 + \kappa\log v)_+ \le a + b s,\quad
 m = 6/5,\quad b = \frac{8}{25(j - 1)},\quad a = 1 - \frac{8}{25j} - b.
\]
Here we used \(M_j < m\) and \((1 - s)e^s \le 1 - s^2/2\).
Consequently
\[
 g_j'(v) + (1 + \kappa\log v)_+^2
      \le m + \frac{ma^2}{m - 2b^2} < \frac{7}{5} < 1 + 5\kappa/4.
\]
This proves \eqref{eq:Kedge} and excludes a first zero of \(E\). Thus \(U \le V\)
on \(I\) and only \(U\) can vanish at a finite endpoint. Since \(UV < 0\)
beyond it, \(V > 0\) and \(U \le V\) on \(\mathbb{R}\).
Also \(-U'' + U = f_p(V) \ge -b_p\) gives \(U > -b_p\).
For \(q > p\) we apply the strong maximum principle to
\[
 -(V - U)'' + \left(1 + \int_0^1 f_q'(U + t(V - U))\,dt\right)(V - U)
 = f_q(V) - f_p(V) \ge 0
\]
to obtain \(V > U\). For \(q = p\) the same proof with the components interchanged
gives \(U = V\). Here one takes the maximum point of \(U\) as the origin.

It remains to consider the derivatives. By Lemma~\ref{lm:peak} and
\eqref{eq:first}, \(V_r < 0\) for \(r > 0\) as long as \(U \ge 0\).
At a point where \(0 < U \le 1\) and \(U_r = 0\), \eqref{eq:first} gives
\(F_p(V) > VU\), hence \(U_{rr} < 0\). Thus once \(U\) has decreased to \(1\), \(U_r\)
remains negative until \(U\) vanishes. Beyond a zero of \(U\) the assertions follow
from Lemma~\ref{lm:halforder} with \(x = V\), \(y = -U\).
\end{proof}

We next estimate \(V + V_r\) for use in Section~\ref{sec:upper}.
Let \(V(r) \le 1\) and put \(M_-(r) = \sup_{s \ge r}(-U(s))_+\).
Since \(U(s) \le V(s) \le V(r)\) for \(s \ge r\) and \(M_-(r) \le b_p < T_q\) by
Lemma~\ref{lm:turnsign}, integration of the equation for \(V\) gives
\begin{equation}\label{eq:tail-speed}
 -g_q(\min\{V, T_q\}) \le V + V_r
  = \int_0^\infty e^{-t}f_q(U(r + t))\,dt \le g_q(M_-(r)).
\end{equation}
If \(U(r) \le 0\), the integral is positive.
Moreover, dividing the lower bound by \(V\) and using \eqref{eq:exp} and \(q > 1\), we
get \((\log(e^rV))_r \ge -Ce^{-cr}\) for \(r\) large enough.
Hence \(A > 0\) in \eqref{eq:leading}. Recalling \eqref{eq:resonance}, we have
proved
\begin{equation}\label{eq:posA}
 \lim_{r \to \infty} e^r V(r) > 0,\qquad
 p = 1\ \Longrightarrow \ \lim_{r \to \infty}\frac{U(r)}{r^2V(r)} = -\frac{1}{2}.
\end{equation}
For the coefficients of the linearized system it follows from \eqref{eq:exp},
\eqref{eq:posA} and \(q > 1\) that, for some \(c > 0\),
\begin{equation}\label{eq:coeff-decay}
 |f_q'(U)| \le C e^{-cr},\qquad |f_p'(V)| \le C(1 + r),\qquad
 |f_p'(V)| \le C e^{-cr}\ \text{if }p > 1.
\end{equation}

When \(U < 0\), the following estimate relates the decay of \(U\) to that of \(V\).
We use it in Sections~\ref{sec:upper} and~\ref{sec:qfirst}.

\begin{lemma}\label{lem:power}
For every solution as in Proposition~\ref{prop:order},
\begin{equation}\label{eq:root-tail}
       |U| \le C V^\delta\quad\text{where }V \le 1,\qquad
       \delta = \frac{p + 1}{q + 1},\quad C = \delta^{-2/(q + 1)}.
\end{equation}
\end{lemma}
\begin{proof}
For \(U \ge 0\) the assertion follows from \(U \le V\), since \(C \ge 1\) and
\(\delta \le 1\). Where \(U < 0\), put \(X = -U\), \(Y = V\) and \(W = CY^\delta\).
Then \(q > p\) and \(X < b_p < T_q\). On \(\{X > W\}\) we have \(g_q(X) > g_q(W)\), so
\(-Y'' + Y = g_q(X)\) gives
\[
 -W'' + W \ge (1 - \delta)W + \delta (W/Y)g_q(W)
        = (1 - \delta)W + g_p(Y) - 2\delta^{-1}(\log C) Y^p.
\]
Also
\[
 \frac{2\log C}{\delta(1 - \delta)C}Y^{p - \delta}
  \le \frac{4}{p + 1}\frac{\log(1/\delta)}{1 - \delta}
                \delta^{2p/(p + 1)}b_p^{p/\delta - 1}
  \le \frac{4}{p + 1}\sqrt{\delta}\,b_p^{p/\delta - 1} < 1.
\]
For the second inequality use \(\sqrt{\delta}\log(1/\delta) \le 1 - \delta\).
For the last one increase \(\delta\) to \(D = 37(p + 1)/50 - 1\) by
\eqref{eq:tangent}. The resulting bound is less than one at \(p = 1\) and decreases
with \(p\). Indeed, multiply its logarithmic derivative by \(p(p + 1)D^2\) and use
\(1 - \log 2 + \log p < 1/3 + p - 1\). By direct calculation all coefficients in
powers of \(p - 1\) are negative. Thus \(-W'' + W > g_p(Y) = -X'' + X\) on
\(\{X > W\}\) and \(X \le W\) by the maximum principle.
\end{proof}

\subsection{A lower bound for the action when \texorpdfstring{$n\ge2$}{n at least two}}\label{sec:gap}

By Lemma~\ref{lm:peak}, \(\{uv > 0\}\) has \(n\) components. On each of them
\(u'v'\) may be negative between the maximum points of \(|u|\) and \(|v|\).
We write \(u'v'\) as a difference of two squares and integrate the negative
term by parts.

We first choose the scales for \(v, u\). Let \(c = 2\) and take \(X, Y > 1\) such that
\begin{equation}\label{eq:scale}
 f_p(X) = cY,\qquad f_q(Y) = cX,\qquad G = XY,\qquad r = X/Y.
\end{equation}
Write \(X_p = X\), \(X_q = Y\), \(d_j = 1/(j + 1)\), \(\ell_j = \log X_j\) and
\(w_j = \ell_j - d_j\). The two subscripts refer to the components also when
\(q = p\). For existence and uniqueness of \(X, Y\) we use
\begin{equation}\label{eq:ell}
 \ell_j e^{\ell_j/d_j} = cG/2,\qquad \ell_q + \ell_p = \log G.
\end{equation}
For each \(G \ge 1\) the first equation determines \(\ell_j > 0\) and gives
\(G\,d\ell_j/dG < d_j\). Since \(d_p + d_q < 1\), \(\ell_q + \ell_p - \log G\) decreases
from a positive value at \(G = 1\) to \(-\infty\).
This gives existence and uniqueness. Increasing either exponent decreases \(G\) and
both \(X, Y\). Also \(r \ge 1\) and \(r\) increases in \(q\) and decreases in \(p\), by
\(f_p(X)/X = c/r\) and \(f_q(Y)/Y = cr\).

For fixed \(G\) put \(\omega = \ell_j/d_j\).
Then
\[
 \frac{d\ell_j}{d d_j} = \frac{\omega^2}{1 + \omega},\qquad
                     d_j\omega e^\omega = cG/2.
\]
Thus \(\ell_j\) is increasing and concave in \(d_j\), and the maximum of
\(\ell_j - d_j\) is attained at \(\omega = \varphi = (1 + \sqrt{5})/2\).
Its value is \(cG/(2\varphi^2e^\varphi) < cG/26\).
In particular, we have the bounds
\begin{equation}\label{eq:boundsXY}
             1 < G < 18/5,\qquad 1 \le r < 16/9,\qquad 0 < w_j < 2/7.
\end{equation}
Indeed, by concavity and \eqref{eq:tangent} it suffices to take
\(p = q = \mathbf{c}_2\) for the bound on \(G\).
Thus \(w_j < 2/7\), while \(\ell_j e^{j\ell_j} > 1 > d_j e^{jd_j}\) gives \(w_j > 0\).
For the upper bound on \(r\) take \(p = 1\) and let \(q \to \infty\).
Then \(Y \to 1\) and the limiting value of \(X\) satisfies \(X\log X = 1\).

\subsubsection{The values at the maximum points}

\begin{lemma}\label{lem:amplitude}
Let \(t_0\) be the maximum point of \(u\) on a component of \(\Omega\), with the sign
chosen as in Lemma~\ref{lm:peak}. For \(x = v(t_0)\), \(y = u(t_0)\) we have
\begin{equation}\label{eq:amplitude}
 \frac{1}{2}\left(\frac{x}{X} + \frac{y}{Y}\right) > 1.
\end{equation}
\end{lemma}
\begin{proof}
Suppose that \(\frac{x}{X} + \frac{y}{Y} \le 2\).
By Lemma~\ref{lm:peak}, \((x, y)\) satisfies \eqref{eq:high}.
Multiplying \(x, y\) by the same factor \( \ge 1\), we may assume
\(\frac{x}{X} + \frac{y}{Y} = 2\). We still have \(f_p(x) > y\), \(f_q(y) > x\) and now
\(F_p(x) + F_q(y) \ge xy\), since \(\frac{F_j(s)}{s^2}\) increases for \(s > 1\).
Denote the smaller and larger ratios by \(1 - h, 1 + h\) and the corresponding
exponents by \(j, k\). Using \eqref{eq:scale} for the smaller ratio we obtain
\[
 1 + h < 2(1 - h)^j\left(1 + \frac{\log(1 - h)}{\ell_j}\right)
               \le 2(1 - h)\left(1 + \frac{\log(1 - h)}{\ell_j}\right).
\]
In particular \(h < 3/16\), since at \(h = 3/16\) this inequality would give
\(\ell_j e^{2\ell_j} > 18/5\), contrary to \eqref{eq:ell}.
Now
\begin{equation}\label{eq:powerF}
        F_j(X_js)/G = c s^{j + 1}\frac{w_j + \log s}{1 + (j + 1)w_j}.
\end{equation}
For \(k \le 4\) the convex function
\[
 (F_j(X_j(1 - h)))_++(F_k(X_k(1 + h)))_+-G(1 - h^2)
\]
is negative at \(h = 0, 3/16\), a contradiction.
Indeed, in \eqref{eq:powerF} increase \(w_j, w_k\) to \(2/7\) and take \(j + 1 = 2\),
\(k + 1 = 2, 5\). This suffices since \(\log(19/16) < 1/5\) and the logarithm of the
second term is convex in \(k + 1\).

If \(j \ge k > 4\), the preceding bound on \(1 + h\) gives
\(1 \le t := (1 + h)^{k + 1} < 2\) since \((1 + h)^k(1 - h)^j \le 1\).
Thus \(\log(1 + h) < 1/(k + 1)\) and \((1 - h)^{j + 1} \le 1/t\).
By \eqref{eq:powerF} and \(w_j < 2/7\) we obtain
\[
  1 - h^2 \le \frac{F_j(X_j(1 - h)) + F_k(X_k(1 + h))}{G}
      \le \frac{4}{17t} + \frac{2t}{5} < 1 - (3/16)^2,
\]
where it suffices to take \(t = 1, 2\) in the last inequality.

There remains the case \(k = q > \max\{4, p\}\).
We return to \(x = v(t_0)\) and \(y = u(t_0)\) before multiplication.
Since \(\frac{x}{X} \le \frac{y}{Y}\) and \(x \le X\), we have
\(f_p(x) \le \frac{x}{X} f_p(X) \le 2y\). Thus by \eqref{eq:high} and
\(\frac{F_p(x)}{xf_p(x)} = d_p(1 - \frac{d_p}{\log x}) \le \frac{1}{4}\log x\) we
obtain
\[
              F_q(y) \ge xy(1 - \tfrac{1}{2}\log x).
\]
Also \(x < 21/10\) and \(y < 9/5\). Indeed \(x \le X\), \(y < 19Y/16\), and
\eqref{eq:scale} at \(q = 4\), \(p = 1\) gives \(X < 21/10\), \(19Y/16 < 9/5\).

Take \(t_0 = 0\) and \(v'(0) \le 0\). We show that \(v\) drops below \(-1\) while \(u\) is
still nonnegative. Put \(Z(t) = y(2 - \cosh t)\) and \(\cosh T = 2\), \(T > 0\).
While \(v \le x\) and \(0 \le t \le T\), \(f_p(v) \le f_p(x) \le 2y\).
Integrating the two equations in turn gives
\begin{equation}\label{eq:TI}
 \begin{aligned}
 u(t)&\ge Z(t) \ge 0,\qquad
 v(t) \le x\cosh t + b_q(\cosh t - 1) - I(t),\\
 I(t)&= \int_0^t\sinh(t - s)(f_q(Z(s)))_+\,ds.
 \end{aligned}
\end{equation}
To estimate \(I(T)\) set \(w = \cosh s - 1\).
Since \(\sinh(T - s) = (\sqrt{3}\coth s - 2)\sinh s\),
\[
       I(T) = \int_0^1(\sqrt{3}\coth s - 2)(f_q(y(1 - w)))_+\,dw.
\]
The integral of \((f_q(y(1 - w)))_+\) is greater than \(F_q(y)/y\).
To estimate the mean of \(\coth s\) put \(H(w) = (1 - w)^3(4 - 9w)_+\).
Since \(y < 9/5\), \((f_q(y(1 - w)))_+ = 0\) for \(w \ge 4/9\).
On \((0, 4/9)\) the quotient \(K(w) = (f_q(y(1 - w)))_+/H(w)\) is nonincreasing.
Indeed where \(K > 0\), \(\log(y(1 - w)) < (4 - 9w)/5\), so
\[
 (1 - w)\frac{K'(w)}{K(w)}
    = 4 - q + \frac{5}{4 - 9w} - \frac{1}{\log(y(1 - w))} < 0.
\]
Since \(\coth s\) is also decreasing, its mean with weight \(KH\) is at least its mean
with weight \(H\). Using \(\coth s \ge \frac{1 + 3w/5}{\sqrt{2w}}\) and
\(\int_0^1 w^{-1/2}(1 + \frac{3}{5} w)H\,dw > 5\int_0^1 H\,dw\), we get
\[
 \frac{I(T)}{2x} >
      \left(5\sqrt{3/8} - 1\right)(1 - \tfrac{1}{2}\log x) > 1 + \frac{1 + b_q}{2x}.
\]
Here we used the lower bound for \(F_q(y)\) and \(b_q < 1/5\).
For the last inequality the difference is concave in \(\log x\).
At \(x = 1, 21/10\) use \(\log(21/10) < 3/4\).

Since \((f_q(Z(s)))_+\) is nonincreasing, so is \(I(t)/(\cosh t - 1)\).
This follows first for \(\mathbf{1}_{[0, b]}(s)\) by the increase of
\((\cosh(t - b) - 1)/(\cosh t - 1)\) for \(t > b\), then by integration.
Thus \(I(t) \ge I(T)(\cosh t - 1)\) for \(0 < t \le T\).
By \eqref{eq:TI}, \(v\) cannot return to \(x\), and \(v(T) < -1\), \(u(T) \ge 0\).
By Lemma~\ref{lm:peak} the component of \(\Omega\) containing \(T\) contains a point
where \(u < -1\). At a zero of \(u\) in this component we would have \(|v| > 1\),
contrary to Lemma~\ref{lem:axis}.
\end{proof}

\subsubsection{Intervals on which the components have the same sign}

In view of Lemma~\ref{lem:amplitude}, put
\[
 t = \frac{1}{2}\left(\frac{v}{X} + \frac{u}{Y}\right),\qquad
 z = \frac{1}{2}\left(\frac{v}{X} - \frac{u}{Y}\right),\qquad
 \pi(t) = \max(-1, \min(1, t)).
\]
Since \(u'v' = G((t')^2 - (z')^2)\), integration by parts in \(z\) and, where
\(|t| > 1\), in \(t\) gives
\begin{equation}\label{eq:newI}
 J(u, v) = \int_{\mathbb{R}}\mathcal{E}\,dx,\qquad
 \mathcal{E} = 2W + 2G\big[zz' - (t - \pi(t))t'\big]'.
\end{equation}
The integral of the derivative is zero by decay at infinity.
For \(0 < s \le 1\) set
\begin{equation}\label{eq:Hs}
 D_j(s) = \frac{(F_j(X_js))_+}{Gs^2}
  = \frac{2s^{j - 1}(w_j + \log s)_+}{1 + (j + 1)w_j},
 \qquad H(s) = 1 - \tfrac{2}{3}(D_p(s) + D_q(s)).
\end{equation}

\begin{lemma}\label{lem:density}
On \(\{uv > 0\}\) we have \(\mathcal{E} \ge 0\) and, almost everywhere where
\(|t| < 1\),
\[
                  \mathcal{E} \ge 2G |t t'| H(|t|).
\]
\end{lemma}
\begin{proof}
By symmetry we may assume \(u, v > 0\). If \(t \ge 1\), the equations give
\[
 \mathcal{E} = (v - X)(f_p(v) - u) + (u - Y)(f_q(u) - v).
\]
We subtract \(2G(c - 1)(t - 1) \ge 0\) from this expression.
By \eqref{eq:scale} the difference is
\[
 (v - X)(f_p(v) - f_p(X)) + (u - Y)(f_q(u) - f_q(Y)) - 2(v - X)(u - Y) \ge 0.
\]
In fact, if \(v \ge X\) and \(u \ge Y\), use \(f_j' \ge 2\) above \(1\).
Otherwise \((v - X)(u - Y) \le 0\) since \(t \ge 1\), and it suffices to note that
\(f_j(s) \le f_j(X_j)\) for \(0 < s \le X_j\).

For \(0 < t < 1\) we write \(2W = W + G((t')^2 - (z')^2)\) by \eqref{eq:first}.
We obtain
\begin{equation}\label{eq:Elow}
 \begin{aligned}
 \mathcal{E}/G&= (t')^2 + (z')^2 + \mathcal{V},\qquad
 \mathcal{V} = t^2 + z^2 + \{A_p(v, Xt) + A_q(u, Yt)\}/G,\\
 A_j(s, l)&= G_j(s) + (s - l)f_j(s),\qquad
             \partial_s A_j(s, l) = -(s - l)g_j'(s).
 \end{aligned}
\end{equation}
For \(0 < s \le 2l\) we have
\[
         A_j(s, l) \ge -(F_j(l))_+-2e^{-2}(s - l)^2.
\]
If \(s \le l\) and \(s \le 1\), both terms in the definition of \(A_j\) are nonnegative.
For \(s \ge 1\) the sign of \(\partial_s A_j\) gives
\(A_j(s, l) \ge \min\{0, G_j(l)\}\). There remains the case \(l < s < 1\).
Set \(h = \frac{s - l}{s} \le \frac{1}{2}\), \(d = d_j\), \(T = -\log s\).
We have \(-A_j(s, l) = 2s^{j + 1}((h - d)T - d^2)\).
Thus we may assume \(h > d\), in particular \(j > 1\).
Putting \(u = \frac{d}{h}\) and maximizing with respect to \(T\), we get
\[
 \frac{-A_j(s, l)}{(s - l)^2}
  \le \frac{2(h - d)}{(j - 1)h^2}e^{-1 - (j - 1)d^2/(h - d)}
  \le 2u e^{-1 - u} \le 2e^{-2},
\]
since \(1 - u \le 1 - 2d\).

Now \(v - Xt = Xz\), \(u - Yt = -Yz\) and \(2e^{-2}(r + r^{-1}) < 1\) by
\eqref{eq:boundsXY}. Using \(D_p(t) + D_q(t) \le 8/11 < 3/4\) in \eqref{eq:Hs}, we
have
\[
 \mathcal{V} \ge (1 - D_p(t) - D_q(t))t^2 + (1 - 2e^{-2}(r + r^{-1}))z^2
        \ge t^2 H(t)^2.
\]
The assertion follows from \eqref{eq:Elow}.
\end{proof}

Let \(I\) be a component of \(\{uv > 0\}\). At an endpoint \(e\) of \(I\) put
\(h_e = 2\sqrt{G}\,|t(e)| = \frac{|v(e)|}{\sqrt{r}} + \sqrt{r}|u(e)|\), with
\(h_e = 0\) at infinity. By Lemma~\ref{lem:axis}, \(|t(e)| < 1\), whereas \(|t| > 1\) at
the maximum point of \(|u|\) by Lemma~\ref{lem:amplitude}.
Integrating the inequality of Lemma~\ref{lem:density} from either endpoint up to
the first point where \(|t| = 1\), and using \(H \le 1\), we get
\begin{equation}\label{eq:Jlower}
 \int_I\mathcal{E} \ge GI_H - \sum_{e}h_e^2/4,\qquad
                 I_H = 4\int_0^1sH(s)\,ds.
\end{equation}

\subsubsection{The boundary terms}
When we sum \eqref{eq:Jlower} over the components of \(\{uv > 0\}\),
each nonzero term \(-h_e^2/4\) occurs at an endpoint of a component of
\(\{uv < 0\}\). We estimate these terms together with the integral of
\(\mathcal{E}\) on that component. As in \eqref{eq:outerflow}, put
\(x = |v|\), \(y = |u|\) on a component \(I\) of \(\{uv < 0\}\).

\begin{lemma}\label{lem:outer}
Suppose the endpoints of \(I\) are on the coordinate axes with \(x, y \le 1\),
including zero limits at infinite endpoints.
Then
\begin{equation}\label{eq:outerloss}
            2\int_I W = -2\int_I x'y'\,ds \ge -\frac{2}{e(q + 1)}.
\end{equation}
\end{lemma}
\begin{proof}
By \eqref{eq:outerflow}, \(x'' = x - g_q(y) \ge 0\) if \(x \ge b_q\).
The same inequality holds when \(x < b_q\) and \(y \ge \eta(x)\), where
\(\eta\) is the inverse of \(g_q\) on \([T_q, 1]\). We therefore set
\(Z = \min(y, \eta(x))\) on \(I_0 = \{s \in I:x(s) < b_q\}\) and \(Z = 0\)
elsewhere. Since \(Z = y\) at the endpoints, integration by parts gives
\[
       -2\int_I x'y'=-2\int_I x'\,dZ+2\int_I x''(y-Z)
                    \ge -2\int_I x'\,dZ.
\]
As \(\eta\) is decreasing, \(-x'\,dZ \ge 0\) where \(Z = \eta(x)\)
and also at the jumps of \(Z\). It remains to bound the integral of
\(2x'y'\) over
\(\{s \in I_0:y \le \eta(x), \,x'y' > 0\}\).
We show that this set lies in a single interval on which \(x, y\) are
both increasing or both decreasing.

By \(x'' \ge x - b_q\), \(I_0\) is an interval, and so is
\(I_1 = I_0 \cap \{y < T_q\}\) since \(y'' > 0\) for \(y \ge T_q\).
At a zero of \(x'y'\) in \(I_1\) we have \(D(y, x) = 0\).
Hence if \(x'' \ne 0\), by strict convexity of \(D(y, \cdot)\) and
Lemma~\ref{lm:turnsign},
\[
 x''y'' = (g_q(y) - x)(g_p(x) - y) < D(y, g_q(y)) - D(y, x) \le 0.
\]
If \(x'' = 0\), equality in Lemma~\ref{lm:turnsign} gives \(y'' = 0\).

Suppose \(x', y' > 0\) up to a point of \(I_1\) where \(x' = 0\).
If \(y' = 0\) there, then \(x'', y'' \le 0\), so both vanish and the
solution is constant. Thus \(y' > 0\) and \(x'' < 0\), since \(x'' = 0\)
would imply \(x''' = -g_q'(y)y' < 0\). By monotonicity of \(g_p, g_q\)
in \eqref{eq:outerflow}, \(x'' < 0 < y''\) persists as \(x\) decreases
and \(y\) increases. Arguing likewise when \(y'\) vanishes first and
reversing the direction, we see that \(x'y' > 0\) on at most one
interval in \(I_1\).

If \(T_q \le y \le \eta(x)\) and \(x'y' > 0\), take the direction in which
\(x, y\) decrease. Then \(x \le g_q(y)\) and \(x'' \le 0\) persist until
\(y\) reaches \(T_q\) or a minimum. Since \(y'' > 0\) for \(y \ge T_q\),
the interval of decrease extends into \(I_1\) if \(I_1 \ne \emptyset\).
Otherwise \(x, y\) cannot decrease towards the minimum of \(y\) from
both sides, as this would give opposite strict signs for \(x'\) there.

In the direction of increase, \(0 < x'y' \le xy\) gives
\(2x'y' \le 2\sqrt{xx'yy'} \le (xy)'\). Integrating up to the supremum of
the set where \(y \le \eta(x)\) and \(x'y' > 0\), and using
\[
     xy\le x\eta(x)\le\max_{0\le s\le1}s g_q(s)=\frac{2}{e(q+1)},
\]
we obtain \eqref{eq:outerloss}.
\end{proof}

Combining Lemmas~\ref{lem:axis} and~\ref{lem:outer}, we have
\(2\int_I W \ge - 2d_q/e\) on each component \(I\) of \(\{uv < 0\}\).
We now estimate \(\int_I(\mathcal{E} - 2W)\) in terms of the two endpoint
values \(h_e\) in \eqref{eq:Jlower}. Comparison with the constant \(1\)
in \eqref{eq:outerflow} gives \(x, y < 1\), hence \(|t| < 1\).
Putting \(H_0 = 2\sqrt G\,|z| = |v|/\sqrt r + \sqrt r|u|\) and
\(C = b_q/\sqrt r + b_p\sqrt r\), we obtain from \eqref{eq:newI}
\[
        H_0'' \ge H_0 - C,\qquad \mathcal{E} = 2W + (H_0H_0'/2)'.
\]
Let \(h, k\) be the endpoint values of \(H_0\) and set \(a = (h + k)/2\),
\(b = (h - k)/2\), \(\theta = \tanh(|I|/2)\). On a bounded interval, comparison
with the solution of \(Z'' = Z - C\) having the same endpoint values gives
outward derivatives of \(H_0\) at least \(\theta(a - C)\pm b/\theta\).
It follows that
\[
 \int_I(\mathcal{E}-2W)\ge
 \frac{h}{2}\left(\theta(a-C)+\frac b\theta\right)
 +\frac{k}{2}\left(\theta(a-C)-\frac b\theta\right)
 =\theta(a^2-Ca)+\frac{b^2}{\theta}.
\]
On a half-line the same bound holds with \(k = 0\), \(\theta = 1\), by
comparison with \(Z = C + (h - C)e^{-s}\), where \(s\) is the distance to
the finite endpoint. Subtracting the boundary terms in \eqref{eq:Jlower},
we obtain
\begin{equation}\label{eq:arc}
 \int_I(\mathcal{E} - 2W) - \frac{h^2 + k^2}{4}
  \ge
 \begin{cases}
  -\tfrac{1}{2}\max(C^2, hk), &|I| < \infty,\\
  -C^2/4, &|I| = \infty.
 \end{cases}
\end{equation}
Indeed, when \(I\) is bounded the lower bound after subtraction is at least
\[
 \theta\left(\tfrac{1}{2} a^2 - Ca\right) - \tfrac{1}{2}(1 - \theta)(a^2 - b^2)
  \ge -\tfrac{1}{2}\big(\theta C^2 + (1 - \theta)hk\big).
\]
On a half-line take \(k = 0\), \(\theta = 1\).

By Lemma~\ref{lem:axis}, \(hk \le 1\). In fact this is immediate when different
components vanish at the two endpoints, and otherwise \(hk \le \frac{9}{16}r < 1\).
Also \(C^2 \le r\) since \(b_q + b_p < 1\) by \eqref{eq:tangent} and convexity in
\(d_q, d_p\). By \eqref{eq:Hs}, \(H \ge \frac{1}{2}\) and \(H = 1\) up to \(e^{-2/7}\), so
\(I_H \ge \frac{5}{4}\). Hence \(GI_H > r + \frac{2d_q}{e}\), as \(r \le G\) and
\(\frac{G}{4} > \frac{1 + 2d_q}{4} > \frac{2d_q}{e}\).

By Lemma~\ref{lm:peak}, \(\{uv > 0\}\) has \(n\) components.
At a zero of just one component, \(u'v' > 0\) by Lemma~\ref{lem:axis} and
\eqref{eq:first}, so \(uv\) changes sign. At a common zero \(e\) we have \(uv > 0\) on
both sides by the proof of Lemma~\ref{lm:peak} and \(h_e = 0\).
Thus \(\{uv < 0\}\) has at most \(n - 1\) bounded components and at most two unbounded
ones. In \eqref{eq:newI} we now sum \eqref{eq:Jlower}, \eqref{eq:outerloss} and
\eqref{eq:arc} to obtain
\[
 J(u, v) \ge nGI_H - \frac{2(n + 1)d_q}{e}
             -\frac{C^2}{2} - \frac{n - 1}{2}\max\{C^2, 1\}.
\]
Since \(\max\{C^2, 1\} \le r\) and \(GI_H > r + 2d_q/e\), the right-hand side
increases with \(n\). Taking \(n = 2\) gives, for all \(n \ge 2\),
\begin{equation}\label{eq:Jn}
             J(u, v)/2 \ge GI_H - 3d_q/e - (C^2 + \max(C^2, 1))/4.
\end{equation}

\subsection{Comparison with an even normalized solution}\label{sec:upper}
Let \((U, V)\) be an even normalized solution.
To compare \(J(U, V)/2\) with \eqref{eq:Jn}, we use the strict decrease of \(V\) on
\((0, \infty)\) and integrate with respect to \(V\).
For \(j > 0\) put
\[
 I_j(z) = \int_0^z\frac{F_j(t)}{t}\,dt
        = 2d_j^2 z^{j + 1}(\log z - 2d_j)\qquad(z > 0).
\]

\begin{lemma}\label{lem:upper}
Let \(x = V(0)\), \(y = U(0)\) for an even normalized solution \((U, V)\).
Then
\begin{equation}\label{eq:upper}
 \begin{aligned}
 J(U, V)/2&< xy - I_p(x) - \tfrac{3}{5} I_q(y) + D_0,\\
 D_0&= \tfrac{18}{5}d_q^2(1 - d_q) + 4d_q d_p^2.
 \end{aligned}
\end{equation}
\end{lemma}
\begin{proof}
Write \(P = -V'\), \(Q = -U'\) on \((0, \infty)\).
To make use of the estimates for \(V - P\) in \eqref{eq:tail-speed}, we write
\(W = PQ\) in the form
\[
                2W = VQ + WP/V - (V - P)^2Q/V.
\]
Integrating \(VQ\) by parts gives \(xy - \int_0^\infty UP\,dr\).
The integral cancels with the one from \(WP/V\) since \(W = UV - F_p(V) + G_q(U)\).
By evenness,
\begin{equation}\label{eq:split-action}
 J(U, V)/2 = xy - I_p(x) + \int_0^\infty
            \left(G_q(U)P - (V - P)^2 Q\right)\frac{dr}{V}.
\end{equation}

By evenness and Lemma~\ref{lm:peak}, \(U\) attains its maximum at zero.
Hence \(Q < 0\) only after a negative minimum of \(U\) by
Proposition~\ref{prop:order}. There \(V < 1\) by Lemma~\ref{lem:axis} and
\(M_-(r) = -U(r)\). By \eqref{eq:tail-speed}, \(0 < V - P \le \min\{V, g_q(-U)\}\).
Thus
\[
      -\int_{\{Q < 0\}}\frac{(V - P)^2}{V} Q\,dr
       \le \int_{\{Q < 0\}}g_q(-U)U'\,dr
       \le G_q(b_p) = 2d_q^2(1 + t)e^{-t},
\]
where \(t = -(q + 1)\log b_p > 6/5\) since \(\log p \ge 2 - 4d_p\) and
\(d_q + d_p < 3/4\). By Lemma~\ref{lem:power}, with \(C, \delta\) as in
\eqref{eq:root-tail},
\[
 \int_{\{V \le 1\}} G_q(U)\frac{P}{V}\,dr
  \le \int_0^1G_q(\min(1, Ct^\delta))\frac{dt}{t}
  = \frac{2d_q^2\log C - I_q(1)}{\delta} \le 4d_q d_p^2,
\]
since \(I_q(1) = -4d_q^3\) and \(1 + \log(1/\delta) \le 1/\delta\).

On \(\{V > 1\}\) we have \(Q \ge 0\) and
\(G_q(U) \le 2d_q^2 - D\mathbf{1}_{\{U > 1\}}\), where \(D = F_q(U) + 2d_q^2\).
For \(U > 1\), \(Q > 0\) and
\[
 \frac{DP}{VQ} + \frac{(V - P)^2}{V} \ge \frac{VD}{W + D}
  = \frac{D}{U + (G_p(V) + 2d_q^2)/V} \ge \frac{3D}{5U}.
\]
The first inequality follows by minimizing \(\frac{DP^2}{W} + (V - P)^2\) with
respect to \(P\), and the last from \(V \ge U > 1\) and
\(2(d_q^2 + d_p^2) < \frac{2}{3}\) by \eqref{eq:tangent}.
Multiplying by \(Q\) and integrating, we see that the integral in
\eqref{eq:split-action} over \(\{V > 1\}\) is at most
\[
           2d_q^2\log x - \tfrac{3}{5}\big(I_q(y) - I_q(1) + 2d_q^2\log y\big).
\]
Finally \(\log y > d_q\), since \(f_q(y) > x \ge y\) and
\(\frac{f_q(e^{d_q})}{e^{d_q}} = 2d_q e^{1 - 2d_q} < 1\).
Combining the estimates and using \(x < 3\) from Lemma~\ref{lm:peak} and
\(2\log3 + \frac{22}{5} e^{-6/5} < \frac{18}{5}\) gives \eqref{eq:upper}.
\end{proof}

\smallskip\noindent\textit{Proof of \eqref{eq:gap}.}
To separate \(x\) and \(y\) in \eqref{eq:upper}, we add \((xy - F_p(x) - F_q(y))/4 = 0\)
to its right hand side and use \(2xy/G \le (x/X)^2 + (y/Y)^2\).
For \(j = q, p\) put \(d = d_j\), \(\omega = \ell_j/d\), \(\delta = \sigma_jd\), where
\(\sigma_q = 3/5\) and \(\sigma_p = 1\). Setting \(e^{ds} = y/Y\) for \(j = q\) and
\(e^{ds} = x/X\) for \(j = p\), we get by \eqref{eq:powerF}
\begin{equation}\label{eq:sep}
 \frac{J(U, V)}{2G} <
 \sum_{j = q, p}\sup_{s \in \mathbb{R}}\Phi_j(s)
                     +D_0/G,
\end{equation}
where
\[
 \Phi_j(s) = \frac{5}{8} e^{2ds}
       -cd e^s\left[\left(\tfrac{1}{4} + \delta\right)
                \left(1 + \frac{s - 1}{\omega}\right) - \frac{\delta}{\omega}\right].
\]

Put \(h = 1 - d\), \(m = \frac{1}{4} + \delta\).
By concavity we bound \((e^s)^{2d}\) using the tangent to \(z^{2d}\) at \(z = e^h\).
Maximizing the remaining expression \(e^s(A - Bs)\), \(B > 0\), gives
\begin{equation}\label{eq:S}
 \sup\Phi_j \le S_j :=
 \tfrac{5}{8}(1 - 2d)e^{2dh} + \frac{2dm}{\omega}e^{\nu\omega + \delta/m},
 \qquad \nu = \frac{5e^{(2d - 1)h}}{8m} - 1.
\end{equation}

Let \(a = d_q\), \(b = d_p\). Integrating \eqref{eq:Hs} gives
\[
 I_H = 2 - \tfrac{2}{3}(N_q + N_p),\qquad
 N_j = 4\int_0^1sD_j(s)\,ds = 8d^2(1 - 2/\omega + e^{1 - \omega}/\omega).
\]
We estimate \(S_j + \frac{2}{3} N_j\) in order to compare \eqref{eq:sep} with
\eqref{eq:Jn}. Denote the other exponent by \(i\).
By \eqref{eq:ell} and the tangent inequality for \(\log\) at \(\frac{1}{2}\),
\[
         \omega = \ell_j + \ell_i - \log\ell_j \ge 1 + \log2 + \ell_i - \ell_j.
\]
Solving these two inequalities for \(\ell_q, \ell_p\) and using
\(1 + \log2 > \frac{27}{16}\) and \(w_j < \frac{2}{7}\), we have
\begin{equation}\label{eq:Tgap}
 V_q = \frac{27(1 + 2b)}{16(1 + a + b)},\quad
 V_p = \frac{27(1 + 2a)}{16(1 + a + b)},\qquad
             V_j \le \omega \le 1 + \frac{2}{7d}.
\end{equation}

We have \(\nu \le \theta d\) for \((\sigma_j, \theta) = (3/5, 1/2), (1, -1/3)\).
Indeed \((1 - 2d)(1 - d) + \log(1 + 4\sigma_j d) + \log(1 + \theta d)\) is bounded
below by \(\log(5/2)\) on \([0, 1/2]\). Use the tangent at \(1/4, 1/2\), respectively.
It lies below the graph at zero and hence on the whole interval since the third
derivative is positive. Set \(x = 16/27\), \(w = (b - a)/(1 + 2a)\) and put
\[
 \lambda_q = \tfrac{7}{20} + \tfrac{6}{5}a^2,\qquad
 \lambda_p = \tfrac{2}{5} + \tfrac{3}{5}w + \tfrac{9}{10}w^2.
\]
We claim that
\begin{equation}\label{eq:resgap}
                       S_j + \tfrac{2}{3} N_j \le \tfrac{5}{8} + d\lambda_j.
\end{equation}
Indeed, by \eqref{eq:Tgap} we have
\(z := \frac{d}{d + 2/7} \le \frac{1}{\omega} \le R_j\), where \(R_q = x\),
\(R_p = x(1 + w)\). Using \eqref{eq:S}, the bound for \(\nu\) and
\(e^{\omega - 1} \ge \frac{1}{2}(1 + \omega^2)\), we find that
\(S_j + \frac{2}{3} N_j \le B_j(\frac{1}{\omega})\) with
\[
 B_j(r) = \tfrac{5}{8}(1 - 2d)e^{2d(1 - d)}
  +2dm e^t r + \tfrac{16}{3}d^2\frac{(1 - r)^2}{1 + r^2},\qquad
 t = \frac{\delta}{m}+
 \begin{cases}(d + 2/7)/2, &j = q,\\ -d/(3R_p), &j = p.\end{cases}
\]
As \(\frac{(1 - r)^2}{1 + r^2}\) is convex on \([0, 1]\), so is \(B_j\).
To prove \(B_j(R_j) \ge B_j(z)\), put \(r = R_j\) and suppose \(r > z\).
Dividing \(B_j(r) - B_j(z)\) by \(2d(r - z)\), we are led to
\[
 m e^t \ge \tfrac{1}{4} + \tfrac{3}{2}d
  \ge \frac{4d(1 - 9z/16)}{1 + z^2}
  \ge \frac{16d(1 - rz)}{3(1 + r^2)(1 + z^2)}.
\]
The first inequality follows from \(e^t \ge 1 + t\) and \(m = 1/4 + \delta\).
For the second, substitution of \(d = 2z/(7(1 - z))\) gives
\(7 - 27z + 25z^2 + 5z^3 \ge 7 - 113z/4 + 30z^2 > 0\).

To prove \(B_j(R_j) \le \frac{5}{8} + d\lambda_j\) we use
\[
        e^y \le E(y) := \frac{6 + 4y + y^2}{6 - 2y}\quad(y < 3),\qquad
        \frac{E'(y)}{E(y)} - 1 = \frac{2y^3}{(6 - 2y)(6 + 4y + y^2)}.
\]
Replace the exponentials in \(B_j(R_j)\) by these upper bounds and divide the
difference by \(d\). Substituting \(d = \frac{d_*u}{1 + u}\) with
\(d_* = \frac{3}{8}, \frac{1}{2}\) for \(j = q, p\), respectively, and
\(w = \frac{v}{2 + 2v}\) when it occurs, we obtain, after clearing denominators,
polynomials with positive coefficients of degree at most seven in \(u\) and six in
\(v\). This proves \eqref{eq:resgap}.

Put \(s = aV_q + bV_p\), \(G_0 = e^s \le G\) and
\(C_0 = b_qe^{-bV_p} + b_pe^{-aV_q} \ge C/\sqrt{G}\).
We have \(G_0C_0^2 + \max(G_0C_0^2, 1) \le 1 + 2(b - a) + 6ab\).
Indeed
\[
 \sqrt{G_0}C_0 = \frac{2}{e}\left(\frac{a}{1 - a}e^{-t} + \frac{b}{1 - b}e^t\right),
 \qquad t = \frac{27(b - a)}{32(1 + a + b)}.
\]
This is convex in \(b\), and along \(b = 1/2\) and \(a + b = 3/4\), by differentiation.
On \(a = b\) use \(G_0C_0^2 = 16a^2/(e^2(1 - a)^2) \le 6a^2 < 1\).
It remains to check \((0, 1/2)\) and \((1/4, 1/2)\), using \(1/e < 10/27\) and \(E\).

By \eqref{eq:Jn}, \eqref{eq:sep} and \eqref{eq:resgap} it suffices to prove
\(Re^s > L\) for \(0 \le a \le b \le 1/2\), \(a + b \le 3/4\), where
\[
 R = \tfrac{3}{4} - a\lambda_q - b\lambda_p,\qquad
 L = D_0 + \tfrac{10}{9}a + \tfrac{1}{4}(1 + 2(b - a) + 6ab).
\]
For fixed \(a\) the function \(Re^s - L\) is concave in \(b\).
Indeed, \(0 < R \le \frac{3}{4}\), \(R_b \le -\frac{2}{5}\), \(R_{bb} < 0\),
\(L_{bb} \ge 0\) and \(s_b = \frac{27(1 + 2a)^2}{16(1 + a + b)^2}\).
Hence
\[
   (Re^s - L)_{bb} \le e^s s_b\left[2R_b+
          \left(s_b - \frac{2}{1 + a + b}\right)R\right] < 0.
\]
It suffices to consider the segments \(a = b\), \(b = \frac{1}{2}\) and
\(a + b = \frac{3}{4}\). If \(Z_0, Z_1\) are the endpoints of such a segment, put
\((a, b) = \frac{Z_0 + uZ_1}{1 + u}\), \(u \ge 0\).
By direct calculation \(R - LE(-s/2)^2\) is a quotient of two polynomials with
positive coefficients. Since \(e^{-s/2} \le E(-s/2)\), we get \(Re^s > L\), as
desired.

By Section~\ref{sec:order} every ground state can therefore be normalized.
We used the evenness of \((U, V)\) only in estimating \(J(U, V)\) from above.

\section{Nondegeneracy and uniqueness for \texorpdfstring{$N=1$}{N=1}}\label{sec:comparison}
In view of Sections~\ref{sec:low} and~\ref{sec:negative}, it remains to prove
Theorems~\ref{thm:kernel} and~\ref{thm:unique} in \(\mathcal{A}_1\).
We fix \(q\) and continue the normalized solutions in \(p\) up to \(p = q\), where
uniqueness is known. We do not know a priori whether a ground state remains a
minimizer as \(p\) varies. We therefore prove nondegeneracy for all normalized
solutions.

\begin{proposition}\label{prop:norm}
Let \((p, q) \in \mathcal{A}_1\). For every normalized solution \((U, V)\) of
\eqref{eq:main},
\begin{equation}\label{eq:kernel}
                   \ker L_{U, V} = \mathbb{R}(U', V') \subset H^2(\mathbb{R})^2.
\end{equation}
If \(U > 0\) on \([0, \infty)\), then \(p > \frac{3}{2}\) and the linearized system has
a solution \((-z, w)\) on this half-line with \(w, z > 0\) and
\begin{equation}\label{eq:positive-test}
 w'(0) = z'(0) = 0,\quad
 \lim_{r \to \infty}e^{-r}(w, w', z, z') = (1, 1, \rho, \rho),\quad
 \rho = \lim_{r \to \infty}\frac{U(r)}{V(r)}.
\end{equation}
\end{proposition}

We use \eqref{eq:kernel} in Section~\ref{sec:kernel} to prove uniqueness and
\eqref{eq:positive-test} in Section~\ref{sec:threshold} to determine the sign of
\(U\).

\subsection{The comparison criterion}
Let \((U, V)\) be a normalized solution. On either half-line primes denote
derivatives with respect to the distance \(r\) from the origin.
Put
\[
 P = -V',\qquad Q = -U',\qquad a = f_q'(U),\qquad b = f_p'(V).
\]
By \eqref{eq:kdim}, \((U', V') \in \ker L_{U, V}\), and by \eqref{eq:exp} and
\eqref{eq:coeff-decay}, \((U', V') \in H^2(\mathbb{R})^2\).
Suppose \((-z, w) \in \ker L_{U, V}\) is linearly independent of \((U', V')\).
As \(P'(0), Q'(0) > 0\) by \eqref{eq:high}, we may subtract a multiple of
\((U', V')\) so that \(w'(0) = 0\). Then
\begin{equation}\label{eq:variation}
  w'' = w + az,\qquad z'' = z + bw,\qquad Pz' - Qw' - P'z + Q'w = 0
\end{equation}
and we may assume on one half-line that
\begin{equation}\label{eq:left-data}
 w'(0) = 0,\qquad w(0), z(0), z'(0) \ge 0,\qquad w(0) + z(0) + z'(0) > 0.
\end{equation}
Indeed the first two equations and \(P'' = P - aQ\), \(Q'' = Q - bP\) imply
that \(Pz' - Qw' - P'z + Q'w\) is constant, hence zero as it belongs to \(L^1\)
by the proof of \eqref{eq:kdim}. At zero, \(P(0) = w'(0) = 0\) gives
\(P'(0)z(0) = Q'(0)w(0)\).
We choose the sign so that \(w(0), z(0) \ge 0\) and the half-line so that
\(z'(0) \ge 0\). The strict inequality follows by uniqueness.

For \eqref{eq:positive-test} we take \((w, z)(0) = (P', Q')(0)\),
\(w'(0) = z'(0) = 0\). Then \eqref{eq:variation} and \eqref{eq:left-data}
hold without any condition at infinity.

Adding a multiple of \((P, -Q)\) to \((w, z)\) leaves the functions
\[
               H = Pw' - P'w,\qquad Z = (Pz + Qw)/P^2
\]
unchanged. Since \(P > 0\) for \(r > 0\) by Proposition~\ref{prop:order},
\eqref{eq:variation} gives
\begin{equation}\label{eq:normal}
      H' = aP^2Z,\qquad Z' = 2QH/P^3.
\end{equation}
By \eqref{eq:leading}--\eqref{eq:resonance} and \eqref{eq:posA},
\(\lim_{r \to \infty}e^rP > 0\) and \(\frac{Q}{P} = O(1 + r^2)\).
If \((-z, w)\) belongs to the kernel, then \(w'' \in L^2\) by \eqref{eq:coeff-decay}
and \eqref{eq:variation}. Hence \(w, w' \to 0\) and \(H(r) \to 0\).
To prove \eqref{eq:kernel} it therefore suffices to exclude this limit for the
data in \eqref{eq:left-data}. When \(U > 0\) we shall prove that
\(\lim_{r \to \infty}H(r) > 0\) and deduce \eqref{eq:positive-test} by integration.

Let \(U(R) = T_q\) and \(V(S) = T_p\). By Proposition~\ref{prop:order}, \(0 < R \le S\)
since \(U \le V\) and \(T_q \ge T_p\). The coefficients \(a, b\) change sign from
positive to negative at \(R, S\), respectively, since \(U > -b_p > -T_q\).
Write \(\alpha = -a\), so \(\alpha \ge 0\) on \([R, \infty)\), and
\(s_\pm = \max(0, \pm s)\).

As in \eqref{eq:opp}, write \(X = -U\) and \(Y = V\).
If \(U\) vanishes at \(r_0\), let \(r_m\) be the minimum point of \(U\) on this half-line.
Put
\begin{equation}\label{eq:AB}
 \begin{gathered}
 X_m = X(r_m),\qquad Y_m = Y(r_m),\qquad P_m = -Y'(r_m),\\
 A = Y_m - g_q(X_m),\qquad B = g_p(Y_m) - X_m.
 \end{gathered}
\end{equation}
If \(U\) stays positive, we put \(r_m = \infty\).

Suppose \(r_m < \infty\). By Lemmas~\ref{lm:halforder} and~\ref{lem:axis},
\eqref{eq:ord} and \eqref{eq:tail-speed} at \(r_m\),
\begin{equation}\label{eq:xy}
 \begin{gathered}
 V(r_0) < \tfrac{3}{4},\qquad 0 < X_m < b_p < T_q,\qquad D(X_m, Y_m) = 0,\\
 B > 0,\qquad 0 < A \le P_m \le Y_m.
 \end{gathered}
\end{equation}
For \(\tau_0 = r_m - r_0\), comparison in \(X'' \ge X - b_p\) and
\(Y'' \ge Y - g_q(X_m)\) gives
\begin{equation}\label{eq:time}
 \begin{gathered}
 \cosh \tau_0 \ge \frac{b_p}{b_p - X_m},\\
 V(r_0) \ge Y_m + A(\cosh \tau_0 - 1) + P_m\sinh \tau_0 \ge Y_m + A(e^{\tau_0} - 1).
 \end{gathered}
\end{equation}

The comparison at \(S\) requires \(Q(S) > 0\).
For this we show that
\begin{equation}\label{eq:before}
                       Y_m < T_p,\qquad S < r_m.
\end{equation}
Indeed \(b_q/T_p \le b_{\mathbf{c}_2}/T_{\mathbf{c}_2} < 4/5\) by
\eqref{eq:tangent}. For \(p \ge \mathbf{c}_2\) this follows by the monotonicity of
\(b_q\) and \(T_p\). For \(p < \mathbf{c}_2\) decrease \(q\) to give equality in the first
bound of \eqref{eq:tangent}. Along this curve the derivative of \(\log(b_q/T_p)\)
with respect to \(p\) is \((q + 1)^2/(q(p + 1)^2) - 1/p^2 \ge 0\).
If \(Y_m \ge T_p\), put \(\ell = p\log(1/Y_m) \in [1/4, 1]\).
Then
\[
 \frac{X_m}{b_p} \ge \frac{G_p(Y_m)}{Y_m b_p}
  = \frac{e^{1 - \ell}}{1 + p}\left(\ell + \frac{p}{1 + p}\right)
  \ge 1 - \frac{p^2}{(1 + p)^2},
\]
by evaluation at the endpoints. Hence \(\cosh \tau_0 \ge (1 + 1/p)^2\) and
\(e^{\tau_0} \ge 7\cosh \tau_0/4\) since \(1/p > \log(4/3)\).
Now \(A/Y_m > 1/5\) and \eqref{eq:time} give
\(V(r_0) \ge e^{-1/p}(4/5 + 7(1 + 1/p)^2/20) \ge 11/(5e) > 3/4\), a contradiction.

Thus \(S < r_m\). Since \(M_-(r) = X_m\) on \([S, r_m]\), we have \(f_q(U) \le g_q(X_m)\)
there. By the equation for \(Y\) and \eqref{eq:tail-speed},
\begin{equation}\label{eq:speeds}
         Y'' \ge Y - g_q(X_m),\qquad P \ge Y - g_q(X_m).
\end{equation}
If \(U\) stays positive, \(M_- = 0\) and the same estimate gives \(P \ge Y\) on
\([S, \infty)\).

An upper bound for \(\frac{P}{Y}\) holds on \([S, \infty)\) in both cases.
In fact, \(-b_p < U \le Y \le T_p \le T_q\) and \(b_p < T_q\), so
\(Y'' = Y + g_q(U) \le Y + g_q(Y)\). Multiplying by \(Y' < 0\) and integrating from
\(r\) to infinity, we obtain
\begin{equation}\label{eq:PY}
   P^2 \le Y^2 + 2G_q(Y)
    \le \left(1 + \frac{4e^{-2/(q + 1)}}{q^2 - 1}\right)Y^2 < \frac{9}{4}Y^2.
\end{equation}
Here we used \(q > \frac{5}{3}\) and the fact that \(\frac{G_q(Y)}{Y^2}\) attains its
maximum at \(e^{-2/(q^2 - 1)}\).

By Proposition~\ref{prop:order} and \eqref{eq:before}, \(Q > 0\) on \([S, r_m)\) and
\(Q < 0\) on \((r_m, \infty)\) if \(r_m < \infty\).
Thus by \eqref{eq:normal}, \(Z'\) has the sign of \(H\) before \(r_m\) and of \(-H\) after
\(r_m\). Where \(Z > 0\) put
\[
 h_1 = \frac{H}{P^2Z},\qquad h_0 = -\frac{P' + Qh_1}{P},\qquad
 h_2 = -\frac{Q' + Qh_0}{P}.
\]
Using \eqref{eq:normal} together with \(P'' = P - aQ\) and \(Q'' = Q - bP\), we obtain
\begin{equation}\label{eq:entries}
 h_0' = h_0^2 + h_1h_2 - 1,\qquad h_1' = 2h_0h_1 - \alpha,\qquad
 h_2' = 2h_0h_2 + b.
\end{equation}
To obtain a differential inequality from \eqref{eq:entries}, we multiply the last
two equations by \(\nu\) and \(1/\nu\), respectively, where \(\nu > 0\) is locally
Lipschitz. Writing \(\zeta = Q/P\), \(\mu = -P'/P\), we have \(h_0 = \mu - \zeta h_1\),
\(h_2 = \zeta^2h_1 - \zeta'\) and hence
\[
 d_\nu := -h_0 + \frac{1}{2}\left(\nu h_1 + \frac{h_2}{\nu}\right)
        = -\mu - \frac{\zeta'}{2\nu} + \frac{(\nu + \zeta)^2}{2\nu}h_1.
\]
With \(\ell = (\log\nu)'\), \eqref{eq:entries} gives a.e.
\begin{equation}\label{eq:dnu}
 d_\nu' + d_\nu^2 = 1 - W_\nu - \frac{\ell^2}{4}+
  \frac{1}{4}\left(\nu h_1 - \frac{h_2}{\nu} + \ell\right)^2,\qquad
 W_\nu = \frac{1}{2}\left(\nu\alpha - \frac{b}{\nu}\right).
\end{equation}

Let \(\nu > 0\) and \(\Phi\) be locally Lipschitz on \([S, r_m]\) if \(r_m < \infty\) and
on \([S, \infty)\) otherwise. Suppose \(Z(S) > 0\) and
\begin{equation}\label{eq:match}
  d_\nu(S) > \Phi(S),\qquad
  \Phi' + \Phi^2 + W_\nu + \tfrac{1}{4}\ell^2 \le 1\quad\text{a.e. on }(S, r_m).
\end{equation}
Then \(Z > 0\) and \(d_\nu > \Phi\) throughout \([S, r_m)\), including the endpoint
\(r_m\) if it is finite. Indeed, as long as \(Z > 0\) we have by \eqref{eq:dnu} and
\eqref{eq:match},
\[
       (d_\nu - \Phi)' + (d_\nu + \Phi)(d_\nu - \Phi) \ge 0,
\]
so \(d_\nu > \Phi\). Suppose \(Z\) has a first zero \(t \le r_m\).
Then \(H(t) \ne 0\) by uniqueness in \eqref{eq:normal}.
If \(H(t) > 0\), we would have \(Z' > 0\) immediately to the left of \(t\) since \(Q > 0\)
there. Thus \(H(t) < 0\), also when \(t = r_m\).
It follows that \(h_1 \to -\infty\) as \(r \to t^{-}\).
Since \(\nu + \zeta \ge \nu > 0\), we get \(d_\nu \to -\infty\), a contradiction.

\subsection{Proof of Proposition~\ref{prop:norm}}\label{sec:from-peak}
We first estimate \(d_\nu\) at \(S\). Recall from \eqref{eq:constants} that
\(M_j = \sup_{t > 0}g_j'(t)\) for \(j \ge 1\), with \(M_1 = +\infty\).
For constant \(\nu\) we claim that
\begin{equation}\label{eq:strong-left}
 Z(S) > 0,\qquad d_\nu(S) > \lambda_\nu := \sqrt{1 - \nu M_q/2}
                         \quad(0 < \nu M_q < 2).
\end{equation}
Put \(\vartheta = \tanh r\). Since \(a, b > 0\) on \((0, R)\), by \eqref{eq:left-data}
and the proof of \eqref{eq:growing} we have \(w, z > 0\), \(w' > \vartheta w\) and
\(z' > \vartheta z\) on \((0, R]\). On \([R, S]\) we still have \(z' > \vartheta z\) as
long as \(w > 0\), since \(b \ge 0\). At a first zero of \(w\) we would have \(z' > 0\)
and, by \eqref{eq:variation}, \(Pz' = Qw' + P'z < 0\) since \(Q > 0\) and
\(P' = f_q(U) - V \le b_q - T_p < 0\). Thus \(w, z > 0\) on \((0, S]\).

To estimate \(d_\nu(S)\) we integrate \eqref{eq:dnu} from a point \(s\) chosen as
follows. Set
\[
 A_\vartheta = V - f_q(U) + \vartheta P,\qquad B_\vartheta = U - f_p(V) + \vartheta Q.
\]
Let \(U\) attain its maximum on \([0, \infty)\) at \(r_1\) and let \(V(r_2) = 1\).
By Lemma~\ref{lm:peak} and Proposition~\ref{prop:order}, \(Q > 0\) on \((r_1, S]\).
We have \(B_\vartheta(r_1) < 0\) by \eqref{eq:high}, also when \(r_1 = 0\).
At \(\max(R, r_2)\) both \(A_\vartheta, B_\vartheta\) are positive, since \(U(r_2) > 0\)
by Lemma~\ref{lem:axis}. Let \(s > r_1\) be the first point where
\(A_\vartheta, B_\vartheta \ge 0\). Then \(Z > 0\) on \([s, S]\).

At \(s\) we claim that \(h_1 = (w' + \mu w)/(z + \zeta w) > A_\vartheta/Q\).
If \(A_\vartheta = 0\), then \(s < R\) and \(w' + \mu w = w' - \vartheta w > 0\).
If \(B_\vartheta = 0\), use \eqref{eq:variation} to obtain
\[
 Q(w' + \mu w) = P(z' - \vartheta z) + A_\vartheta(z + \zeta w) - B_\vartheta w > A_\vartheta(z + \zeta w).
\]
As \(\zeta' = (\zeta A_\vartheta - B_\vartheta)/P\), it follows that
\[
 d_\nu(s) > \vartheta(s) + \frac{1}{2}\left(\nu\frac{A_\vartheta(s)}{Q(s)}
                              +\frac{B_\vartheta(s)}{\nu P(s)}\right).
\]
Suppose now that \(d_\nu(S) \le \lambda_\nu\).
Since \(b \ge 0\) and \(a \ge -M_q\) on \([s, S]\), \eqref{eq:dnu} gives
\(d_\nu' + d_\nu^2 \ge \lambda_\nu^2\). As \(d_\nu(s) > 0\), it follows that
\(0 < d_\nu \le \lambda_\nu\) throughout this interval.
Using \eqref{eq:dnu} again we get \(2d_\nu' \ge \nu a_++b/\nu\).
Put \(u = U(s)\), \(v = V(s)\). By \eqref{eq:gradient},
\[
 \int_s^S a_+\,dr \ge \frac{f_q(u) + g_q(\min(u, T_q))}{u + b_p},
 \qquad
 \int_s^S b\,dr \ge \frac{f_p(v) + b_p}{v + b_q}.
\]
In fact \(a_+ = 0\) on \([R, S]\), and if \(s < R\) we use \(Q \le u + b_p\) on \([s, R]\).
For the second integral we use \(P \le v + b_q\) on \([s, S]\).
Using these same bounds for \(Q(s), P(s)\) in the estimate for \(d_\nu(s)\), we see
that the terms in \(f_q(u)\) and \(f_p(v)\) cancel.
Thus
\[
 d_\nu(S) > \vartheta(s) + \frac{\nu}{2}\frac{v + g_q(\min(u, T_q))}{u + b_p}
                     +\frac{1}{2\nu}\frac{u + b_p}{v + b_q}
  \ge \vartheta(s) + \sqrt{\frac{v + g_q(\min(u, T_q))}{v + b_q}}.
\]
For \(s \le R\) the square root is one. For \(s > R\) we have \(v > 1\) and
\(0 < u < T_q\). Since \(U(0) > 1\), \eqref{eq:gradient} gives
\[
 \vartheta(s) > 1 - e^{-R} > \frac{1 - T_q}{1 + b_p} >
 \frac{1}{2(q + 1)} > \frac{b_q}{2 + b_q} \ge 1 - \frac{1}{\sqrt{1 + b_q}},
\]
where \(q > 5/3\). In either case \(d_\nu(S) > 1\), a contradiction.

\smallskip\noindent\textit{The case \(U > 0\).}
Suppose \(U > 0\) on this half-line. We first show that \(p > \frac{3}{2}\).
Otherwise \(q \ge \frac{33}{17}\) by \eqref{eq:tangent}, so \eqref{eq:PY} gives
\(\frac{P}{Y} \le \frac{4}{3}\). Hence \(V(S + s) \ge T_p e^{-4s/3}\).
Since \(g_p\) increases on \([0, T_p]\), integration of \(U'' - U = g_p(V)\) gives
\[
  1 \ge \frac{U(S)}{T_p} \ge
   \frac{1}{T_p}\int_0^\infty\sinh s\,g_p(V(S + s))\,ds
    \ge 2e^{-1/3}\int_0^\infty\sinh s\,e^{-2s}(2/3 + 4s/3)\,ds > 1,
\]
a contradiction. Here we first integrate to a finite point, using \(U + U' \le 0\)
on \([S, \infty)\) by \((e^{-r}(U + U'))' = e^{-r}g_p(V) \ge 0\) and decay at
infinity.

We choose \(\nu = \sqrt{M_p/M_q}\) so that \(\nu M_q = M_p/\nu = \sqrt{M_pM_q}\).
As \(p > \frac{3}{2}\), we have by \eqref{eq:tangent},
\begin{equation}\label{eq:MpMq}
 M_pM_q \le M_{3/2}M_{33/17} = \frac{99}{4}e^{-31/11}
        < \left(1 + \frac{1}{\sqrt{21}}\right)^2.
\end{equation}
Indeed \(\log M_j\) is increasing and convex in \(1/(j + 1)\), and the two arguments
have sum at most \(37/50\) and are at most \(2/5\).

To estimate \(W_\nu\) in \eqref{eq:match} we use
\[
 \varphi(s) = \frac{2(1 - s)}{\sqrt{21 + 4(1 - s)^2}},\qquad
 se^{1 - s} \le -\frac{\sqrt{21}}{2}\varphi'(s) \le 1 - \varphi(s)^2
 \qquad(s \ge 0).
\]
For the first inequality, the derivative of \(se^{1 - s}(21 + 4(1 - s)^2)^{3/2}\) is
\(e^{1 - s}\sqrt{21 + 4(1 - s)^2}(1 - s)(2s - 5)^2\), so the maximum is attained at
\(s = 1\). The second inequality follows directly.
Put \(s_i(x) = (i - 1)\log\frac{T_i}{x}\) for \(i > 1\).

For \((j, u) = (p, V)\) or \((q, U)\) let \(s = s_j(u)\) on \([S, \infty)\).
Since \(u' + u \le 0\), we have \(s' \ge j - 1 > \frac{1}{2}\).
By the preceding inequalities,
\(\frac{d}{dr}\varphi(s) + \varphi(s)^2 \le 1 + (\frac{1}{2} + \frac{\sqrt{21}}{2})\varphi'(s)\).
Thus by \eqref{eq:MpMq},
\[
 \frac{d}{dr}\varphi(s) + \varphi(s)^2
  \le 1 - \sqrt{M_pM_q}\,s e^{1 - s}
  = 1 - \sqrt{M_pM_q}\,\frac{g_j'(u)}{M_j}.
\]
Taking the mean of the two inequalities, we obtain \(\Phi' + \Phi^2 \le 1 - W_\nu\)
for \(\Phi = \frac{1}{2}(\varphi(s_p(V)) + \varphi(s_q(U)))\) by convexity and the
choice of \(\nu\). By \eqref{eq:MpMq} and \eqref{eq:strong-left},
\(\Phi(S) \le \frac{2}{5} < \lambda_\nu < d_\nu(S)\).
Hence \eqref{eq:match} gives \(Z > 0\) and \(d_\nu > \Phi\) on \([S, \infty)\).

Since \(1 + \varphi(s) \ge c/(1 + s^2)\) for \(s \ge 0\) and \(s_p(V) = O(r)\)
by \eqref{eq:posA}, the first term in the average gives
\(1 + \Phi \ge c/(1 + r^2)\) even when \(\rho = 0\).
By \eqref{eq:leading}, \eqref{eq:posA} and the equations,
\(\mu = 1 + O(e^{-\delta r})\), \(\zeta = \rho + O(e^{-\delta r})\) and
\(\zeta' = O(e^{-\delta r})\) for some \(\delta > 0\).
Thus for \(r\) large enough,
\[
 \frac{(\nu + \zeta)^2}{2\nu}h_1
  = d_\nu + \mu + \frac{\zeta'}{2\nu} > \frac{c}{1 + r^2}.
\]
Thus \(h_1 \ge c/(1 + r^2)\) and \(H > 0\) near infinity, where
\(H'/H = a/h_1\) is integrable by \eqref{eq:coeff-decay}. Since \(H' \le 0\)
on \([S, \infty)\), we have \(H \ge H(\infty) > 0\) there. This excludes a
kernel element satisfying \eqref{eq:left-data} on this half-line.

To obtain \eqref{eq:positive-test}, we normalize the solution with \(z'(0) = 0\)
by \(H(\infty) = 2\lim_{r \to \infty}e^rP\). By \eqref{eq:variation},
\[
  (w/P)' = H/P^2,\qquad (z/P)' = (Qw' - Q'w)/P^2.
\]
Since \(w(S) > 0\) and \(H > 0\) on \([S, \infty)\), the first identity gives \(w > 0\)
there. Integrating and using the choice of \(H(\infty)\) we get
\(e^{-r}(w, w') \to (1, 1)\). As \(\frac{Q}{P} \to \rho\) and
\(\frac{Q'}{P} \to -\rho\), the second identity then gives
\(e^{-r}(z, z') \to (\rho, \rho)\). Finally \((e^{-r}(z + z'))' = e^{-r}bw < 0\) for
\(r > S\). Hence \(e^{-r}(z + z') > 2\rho \ge 0\), and \(z(S) > 0\) implies \(z > 0\) on
\([S, \infty)\). This proves \eqref{eq:positive-test}.

\smallskip\noindent\textit{The case where \(U\) changes sign.}
Suppose \(H(r) \to 0\). We first show that if \(Z(r_m) > 0\), then \(H, Z > 0\) on
\([r_m, \infty)\). In fact \(Q < 0\) on \((r_m, \infty)\).
At a first zero of \(Z\) we would have \(H > 0\) and thereafter \(Z < 0\), \(H' > 0\),
contrary to \(H(r) \to 0\). Thus \(H\) decreases to zero and \(Z\) is nonincreasing.
Integrating the first equation of \eqref{eq:normal} gives
\[
  0 < h_1(r) = \frac{\int_r^\infty \alpha P^2Z\,ds}{P(r)^2Z(r)}
      \le \frac{\int_r^\infty\alpha P^2\,ds}{P(r)^2} = O(e^{-\delta r})
\]
by \eqref{eq:leading}, \eqref{eq:posA} and \eqref{eq:coeff-decay}.
Hence \(h_0 \to 1\) and \(h_2 = O(1 + r^2)\), with \(h_2 \to 0\) if \(p > 1\).

If \(M_pM_q \le 1\), we may simply take \(\nu = \sqrt{M_p/M_q}\) and \(\Phi = 0\).
In fact \(W_\nu \le 1\), so \eqref{eq:match} follows from \eqref{eq:strong-left}.
We obtain \(Z(r_m) > 0\) and \(d_\nu(r_m) > 0\).
By the preceding observation \(Z\) remains positive, and so does \(d_\nu\) since
\(d_\nu' + d_\nu^2 \ge 0\) by \eqref{eq:dnu}.
But \(p > 1\) in this case and hence \(d_\nu \to -1\), a contradiction.

It remains to consider
\begin{equation}\label{eq:range}
              (p, q) \in \mathcal{A}_1,\qquad M_qM_p > 1.
\end{equation}
Then \(p < \frac{15}{8}\) since \(M_j\) is decreasing and \(M_{15/8} < 1\).
Since \(Y\) decreases from \(T_p\) to \(Y_m\) on \([S, r_m]\), we take \(\nu\) and \(\Phi\) as
functions of \(Y\). Thus \((\Phi(Y))' = -P\Phi_Y(Y)\), where the prime still denotes
differentiation with respect to \(r\).

\begin{lemma}\label{lem:comparison}
Suppose \eqref{eq:range} holds and \(r_m < \infty\).
There are Lipschitz functions \(\nu > 0\) and \(\Phi\) on \([Y_m, T_p]\) with
\(\nu(T_p)M_q \le 1\), \(\Phi(T_p) < 1/\sqrt{2}\) and
\begin{equation}\label{eq:quad}
 W_\nu + \Phi(Y)^2 + \tfrac{1}{4}((\log\nu)')^2
        \le 1 + P\Phi_Y(Y)\quad\text{a.e. on }(S, r_m).
\end{equation}
Moreover, every solution of \eqref{eq:normal} on \([r_m, \infty)\) with \(H(r) \to 0\)
and \(Z(r_m) > 0\) satisfies \(d_\nu(r_m) \le \Phi(Y_m)\).
\end{lemma}

Assuming Lemma~\ref{lem:comparison}, we apply \eqref{eq:strong-left} with the
constant \(\nu(T_p)\). As \(Y(S) = T_p\), we get \(Z(S) > 0\) and
\[
       d_\nu(S) = d_{\nu(T_p)}(S) > \lambda_{\nu(T_p)} \ge \frac{1}{\sqrt{2}} > \Phi(T_p).
\]
By \eqref{eq:quad} the second inequality in \eqref{eq:match} holds as well.
Comparing on \([S, r_m]\) we obtain
\[
             Z(r_m) > 0,\qquad d_\nu(r_m) > \Phi(Y_m).
\]
But \(H(r) \to 0\), so the last assertion of Lemma~\ref{lem:comparison} applied on
\([r_m, \infty)\) gives \(d_\nu(r_m) \le \Phi(Y_m)\), a contradiction.

\subsection{A bound on the negative minimum}\label{sec:depth}
Assume \eqref{eq:range} and \(r_m < \infty\).
To prove Lemma~\ref{lem:comparison} we need a lower bound for \(P/Y\) on \([S, r_m]\)
and an upper bound for \(B/A\). By \eqref{eq:AB} and \eqref{eq:speeds},
\(P_m \ge A = V''(r_m)\) and \(B = U''(r_m)\).
Both \(A\) and \(B\) vanish at the constant solution \((-a, b)\) in
\eqref{eq:constant}. We first show that \(X_m\) stays strictly below \(a\)
near \(\mathcal{K}_1\).

Let \(k = \min(p, \mathbf{c}_2)\) and \(j = q_{\mathrm{c}}(k)\).
Then \((k, j) \in \mathcal{K}_1\), \(k \le p\) and \(j \le q\).
If \(k < p\), then \(k = j = \mathbf{c}_2\).
By Lemma~\ref{lm:turnsign} applied to \((k, j)\), \(b_k < T_j\).
We write \(D_{p, q}(X, Y) = G_q(X) + G_p(Y) - XY\).
Let \((a, b) = (\eta, \xi)\) in \eqref{eq:constant} for \((k, j)\).
Thus
\begin{equation}\label{eq:zero-pair}
 \xi = g_j(\eta),\qquad \eta = g_k(\xi),\qquad D_{k, j}(\eta, \xi) = 0.
\end{equation}

We use the continuous functions \(X_c, Y_e, p_+\) of \(k\) and the constant \(q_+\) in
Lemma~\ref{lem:travel}. In particular, \(X_c < \eta\), \(\xi < Y_e < T_k\) and
\(p \le p_+\).

\begin{lemma}\label{lem:depth}
We have \(X_m < X_c < \eta\) and \(Y_m < Y_e < T_p\).
\end{lemma}

\smallskip\noindent\textit{Proof of \eqref{eq:tight}.}
We first check that \eqref{eq:range} holds in \(\mathcal{A}_1\) near
\(\mathcal{K}_1\). For \((p, q) \in \mathcal{K}_1\), by \eqref{eq:zero-pair} we have
\[
       M_q > \frac{1}{\eta}\int_0^\eta g_q'(s)\,ds = \frac{\xi}{\eta},\qquad
       M_p > \frac{1}{\xi}\int_0^\xi g_p'(s)\,ds = \frac{\eta}{\xi}.
\]
Thus \(M_pM_q > 1\) on \(\mathcal{K}_1\) and hence also near \(\mathcal{K}_1\) by
\eqref{eq:constants}.

For the sequence in Section~\ref{sec:order} take
\(k_i = \min\{p_i, \mathbf{c}_2\}\). By Lemma~\ref{lem:depth}, \(-U_i < X_c(k_i)\) for
\(i\) large on each half-line where \(U_i\) changes sign.
The inequality is immediate if \(U_i\) stays positive.
Since \(k_i \to p\), the continuity of \(X_c\) in Lemma~\ref{lem:travel} yields
\(\limsup_{i \to \infty}\sup_{\mathbb{R}}(-U_i) \le X_c(p) < \eta\).
\smallskip
\noindent\textit{Proof of Lemma~\ref{lem:depth}.}
Since \(A = Y_m - g_q(X_m)\) and \(V(r_0) < \frac{3}{4}\), the second inequality in
\eqref{eq:time} gives \(Y_m < g_q(X_m) + (\frac{3}{4} - g_q(X_m))e^{-\tau_0}\).
Since \(e^{-\tau_0} = 1/(\cosh\tau_0 + \sinh\tau_0)\), the lower bound for
\(\cosh\tau_0\) in \eqref{eq:time} gives
\begin{equation}\label{eq:travel}
 Y_m < \mathcal{T}\left(g_q(X_m), 1 - \frac{X_m}{b_p}\right),\qquad
 \mathcal{T}(a, v) = a + \left(\frac{3}{4} - a\right)\frac{v}{1 + \sqrt{1 - v^2}}.
\end{equation}
Here \(\mathcal{T}\) is nondecreasing in both variables for \(0 \le a \le 3/4\) and
\(0 \le v \le 1\).

We claim that
\begin{equation}\label{eq:alternatives}
 X_m < X_c\ \Longrightarrow \ Y_m < Y_e,\qquad
 X_m \ge X_c\ \Longrightarrow \ q < q_+.
\end{equation}
Indeed, if \(X_m < X_c\) and \(Y_m \ge Y_e\), then
\[
 \frac{X_m}{b_p} > \frac{G_p(Y_m)}{Y_m b_p} \ge \frac{G_p(Y_e)}{Y_e b_p}
                        \ge \frac{G_{p_+}(Y_e)}{Y_e b_{p_+}}.
\]
Here we used \(D(X_m, Y_m) = 0\) and the fact that \(g_p\) is increasing on \([0, Y_m]\)
by \eqref{eq:before}. For the last inequality note that
\(\partial_i\log(G_i(Y_e)/b_i) \le \frac{1}{i(i + 1)} + \log Y_e < 0\) for
\(i \ge k\). Since \(g_q(X_m) \le g_j(X_m) \le g_j(X_c)\), it follows from
\eqref{eq:travel} and \eqref{eq:travel-small} that \(Y_m < Y_e\), a contradiction.

For \(Y_m \le Y \le T_p\), \eqref{eq:xy} and \eqref{eq:before} give
\(X_m < g_p(Y_m) \le g_p(Y) \le g_k(Y)\). Since
\(\partial_YD_{p, q}(X_m, Y) = g_p(Y) - X_m > 0\) and \(D_{p, q}(X_m, Y_m) = 0\), we
have
\begin{equation}\label{eq:min-energy}
 X_m < g_k(Y),\qquad D_{k, i}(X_m, Y) \ge D_{p, q}(X_m, Y) \ge 0
           \quad(j \le i \le q).
\end{equation}
If \(X_m \ge X_c\) and \(q \ge q_+\), we have \(g_q(X_m) \le g_{q_+}(X_m)\) and
\(b_p \le b_k\). Thus \eqref{eq:travel} gives \(Y_m < Y_+(X_m) < T_k \le T_p\).
Taking \(Y = Y_+(X_m)\) and \(i = q_+\) in \eqref{eq:min-energy} contradicts
\eqref{eq:travel-large}. This proves \eqref{eq:alternatives}.

Suppose then that \(X_m \ge X_c\) and \(q < q_+\).
Let \(H_k\) be the polynomial defined before Lemma~\ref{lem:inside}.
We first use the equations where \(U < 0\) to prove
\begin{equation}\label{eq:highend}
 V(r_0) > H_k(0),\qquad P_0 > H_k'(0)Q_0,\qquad
 P_0 = -V'(r_0),\quad Q_0 = -U'(r_0).
\end{equation}
Thus \(V - H_k(U)\) is positive at \(r_0\) with negative outward derivative.
We shall exclude a positive maximum on the closure of \(\{U > 0\}\).

\subsubsection{The interval where the signs differ}
To compare \(X = -U\) and \(Y = V\) with \(\eta\) and \(\xi\), respectively, put
\[
 \phi(t) = 1 - \frac{g_j(\eta(1 - t))}{\xi},\qquad
 \psi(t) = 1 - \frac{g_k(\xi(1 - t))}{\eta},\qquad
 \chi(\rho) = -\psi(-\rho).
\]
Let \(d = \phi'(0)\) and \(c = \psi'(0)\). By Lemma~\ref{lm:qcurve}, \(c, d > 0\) and
\(cd = g_j'(\eta)g_k'(\xi) < 1\). We write \(L_s = -\log s\) for \(s > 0\), so
\(d = j - 1/L_\eta\) and \(c = k - 1/L_\xi\).
For \(f = \phi, \psi\) take \((i, d_i) = (j, d), (k, c)\), respectively.
Direct differentiation gives
\begin{equation}\label{eq:Fdouble}
 f''(t) = (1 - t)^{i - 2}
   \big((i - d_i)^2 + d_i(1 - d_i) + i(i - 1)(i - d_i)\log(1 - t)\big).
\end{equation}
Since \(0 < d_i < i/2\) by \eqref{eq:choice-bounds}, \(f'' > 0\) for \(t \le 0\).
Also \(\phi, \psi\) are increasing on \([0, 1]\) since \(\eta < T_j\) and \(\xi < T_k\).

With \(\tau = r_m - r\) for \(r \ge r_0\), the minimum and the zero of \(U\) correspond
to \(\tau = 0\) and \(\tau = \tau_0\), respectively.
Put
\[
 t = 1 - \frac{X}{\eta},\qquad \rho = \frac{Y}{\xi} - 1,\qquad
 u = t(0) = 1 - \frac{X_m}{\eta},\quad v = -\rho(0) = 1 - \frac{Y_m}{\xi}.
\]
Our assumption \(X_m \ge X_c\) means \(u \le u_* := 1 - X_c/\eta\).
By \eqref{eq:zero-pair},
\begin{equation}\label{eq:Hat}
 \widehat{D}(w, t) := \frac{D_{k, j}(\eta(1 - t), \xi(1 - w))}{\xi\eta}
             = \int_0^w\psi + \int_0^t\phi - wt.
\end{equation}
Primes on \(\rho, t\) denote derivatives in \(\tau\).
By \eqref{eq:opp}, \(g_q \le g_j\) and \(g_p \le g_k\) on \([0, 1]\), we have for
\(\tau \le \tau_0\)
\begin{equation}\label{eq:in}
 \begin{gathered}
 \rho'' \ge \rho + \phi(t),\qquad t'' \le t + \chi(\rho),\qquad
 \rho't' \le \widehat{D}(-\rho, t),\\
 (\rho, t)(0) = (-v, u),\qquad(\rho', t')(0) = (P_m/\xi, 0).
 \end{gathered}
\end{equation}
Here \(\rho\) is increasing and \(t\) decreases to \(u\) and then increases to \(1\) at
\(\tau = \tau_0\).

\smallskip\noindent\textit{From infinity to the minimum.}
Assume first that \(0 < u \le u_*\). We need a lower bound for
\(\rho'(0) = \frac{P_m}{\xi}\). For \(\tau \le 0\) and \(\rho \le 0\) put \(w = -\rho\).
Then \(0 \le w < 1\) and \(M_-(r) = X(r)\). It follows from \eqref{eq:tail-speed} that
\(\rho' \ge \phi(t) - w\). To improve this estimate for small \(t\) we compare \(\rho'\)
with
\[
 \Pi(t, w) = F(t) - \lambda w - Cw^2,\qquad F(0) = 0,\quad F' \ge 0,\quad C > 0.
\]
At a first equality with \(\rho' = \Pi\) we have \(\Pi > 0\) and, by \eqref{eq:in},
\begin{equation}\label{eq:outerpoly}
 \rho'(\rho' - \Pi)' \ge \mathcal{R}(t, w) :=
       \Pi(\phi(t) - w) + \Pi_w\Pi^2 - \Pi_t\widehat{D}(w, t).
\end{equation}
We choose \(\lambda \in (0, \frac{1}{\sqrt{2}})\) and \(F'(0)\) so that
\[
     4\lambda^2(1 - \lambda^2) = cd,\qquad 2\lambda F'(0) = d.
\]
Then the terms of degree two in \(\mathcal{R}\) cancel.
Indeed, to compute them we need only put \(\phi(t) = dt\), \(\psi(w) = cw\),
\(F(t) = F'(0)t\) and \(C = 0\).

Take \(F, C, t_d\) as in Lemma~\ref{lem:outside}.
For \(t \ge t_d\) we have \(\Pi(t, w) + w < \phi(t_d) \le \phi(t)\), so \(\rho' > \Pi\).
Since \((t, \rho) \to (1, -1)\) as \(\tau \to -\infty\), at a first equality we would
have \(0 < t < t_d\). This is impossible since \eqref{eq:outerpoly} and
Lemma~\ref{lem:outside} give \((\rho' - \Pi)' > 0\) even if \(w = 0\).

If \(\rho\) becomes positive before \(\tau = 0\), then \(\rho' > \Pi(t, 0) = F(t)\) at
\(\rho = 0\), and thereafter \((\rho' - F(t))' \ge \rho + \phi(t) - F'(t)t' > 0\)
since \(t \ge u > 0\) and \(t' \le 0\). In either case we obtain
\begin{equation}\label{eq:outer26}
                    \rho'(0) > \Pi(u, v_+).
\end{equation}

\smallskip\noindent\textit{From the minimum to the zero.}
At \(t = 1\) we have \(V(r_0) = \xi(1 + \rho)\) and \(P_0/Q_0 = \xi\rho'/(\eta t')\).
To prove \eqref{eq:highend} we need lower bounds for both \(\rho\) and \(\rho'/t'\).
Let \(J, \sigma\) be as in Lemma~\ref{lem:inside}.
Recall that \(J(0) = 0\), \(0 < cJ'(0) < 1\), \(J'' > 0\) and \(\sigma > 0\) is
nonincreasing. We claim that
\begin{equation}\label{eq:inge}
 \mathcal{Z} := \rho' - J'(t)t' - \sigma(t)(J(t) - \rho)_+ > 0
             \qquad(\tau \ge 0,\,\max(u, 0) \le t \le 1).
\end{equation}
The inequality \(\rho' > J'(t)t'\) gives the bound for \(\rho'/t'\).
The last term in \eqref{eq:inge} allows us to estimate how far \(\rho\) can lie
below \(J(t)\).

At \(\tau = 0\), \eqref{eq:xy} and \eqref{eq:in} give \(\widehat{D}(v, u) \ge 0\) and
\(u - \psi(v) \ge t''(0) = B/\eta > 0\). For \(0 < u \le u_*\), Lemma~\ref{lem:inside}
gives \(0 < v_*(u) \le \gamma u\) such that
\begin{equation}\label{eq:inside-init}
 \widehat{D}(v_*, u) < 0,\qquad
 \Pi(u, v_*) > \sigma(u)(J(u) + v_*).
\end{equation}
As \(\widehat{D}(0, u) = \int_0^u\phi > 0\) and \(\psi(0) = 0\), we have
\(\widehat{D}(v_+, u) \ge 0\) and \(\psi(v_+) < u\) also when \(v < 0\).
Now \(\partial_w\widehat{D}(w, u) = \psi(w) - u < 0\) on \([0, v_+]\).
Hence \(v_+ < v_*\), and by \(\Pi_w < 0\) on \(w \ge 0\), \eqref{eq:outer26} and
\eqref{eq:inside-init} give
\begin{equation}\label{eq:outclaim}
 \rho'(0) > \Pi(u, v_*) > \sigma(u)(J(u) + v)_+,\qquad v < \gamma u.
\end{equation}
This gives \eqref{eq:inge} at \(\tau = 0\) since \(t'(0) = 0\).

If \(u \le 0\), then \(\psi(v) < u\) implies \(v < 0\).
For \(\tau \ge 0\) with \(t \le 0\) we have \(\rho > 0\), \(\phi(t) \ge dt\) and
\(\chi(\rho) \le c\rho\) by \eqref{eq:Fdouble}.
Since \(cd < 1\), \eqref{eq:in} gives
\begin{equation}\label{eq:constantcomp}
             c\rho'' \ge c\rho + cd\,t \ge c\rho + t \ge t''.
\end{equation}
Hence \(c\rho' > t'\) since \(\rho'(0) > 0 = t'(0)\).
At \(t = 0\) this gives \eqref{eq:inge} by \(J(0) = 0 < \rho\) and \(cJ'(0) < 1\).

While \(\mathcal{Z} > 0\), \eqref{eq:inge} and the monotonicity of \(\sigma\) imply
\[
 \frac{d}{d\tau}(J(t) - \rho)_+
        \le -\sigma(1)(J(t) - \rho)_+\qquad\text{a.e.}
\]
If \(u \le 0\), the positive part is zero when \(t = 0\) and thus remains zero.
If \(u > 0\), its initial value is at most \(J(u) + \gamma u\) by \eqref{eq:outclaim}
and hence at most \(J(t) + \gamma t\) for \(u \le t \le u_*\).
For \(t \ge u_*\) we use also the time required to reach \(t\).
Since \(t'' \le t + \frac{b_k}{\eta} - 1\), \(t(0) = u \le u_*\) and \(t'(0) = 0\), we
have
\[
 t - u_* \le \frac{b_k - X_c}{\eta}(\cosh\tau - 1),\qquad
 \tau \ge \tau_*(t) := \operatorname{arcosh}\left(1 + \frac{\eta(t - u_*)}{b_k - X_c}\right).
\]
Integrating the differential inequality for \((J(t) - \rho)_+\), we obtain
\begin{equation}\label{eq:theta}
 \rho \ge \rho_-(t) :=
 \begin{cases}
  -\gamma t, &0 \le t \le u_*,\\
  J(t) - (J(u_*) + \gamma u_*)e^{-\sigma(1)\tau_*(t)}, &u_* \le t \le 1.
 \end{cases}
\end{equation}

Suppose now that \(\mathcal{Z}\) has a first zero.
At this point \(J'(t)(t')^2 \le \rho't' \le \widehat{D}(-\rho, t)\) by
\eqref{eq:in}. Moreover \((J(t) - \rho)' = -\sigma(t)(J(t) - \rho)_+\).
In particular, if \(J(t) = \rho\), the positive part is differentiable with
derivative zero. Differentiating from the left in \eqref{eq:inge} and using
\(J'' > 0\), \(t' \ge 0\) and the monotonicity of \(\sigma\), we get
\begin{equation}\label{eq:innerpoly}
 \begin{aligned}
 J'\mathcal{Z}'(\tau^{-}) \ge \mathcal{W}_t(\rho) := {}&
 J'\{\rho + \phi(t) + \sigma^2(J - \rho)\}\\
 &-(J')^2(t + \chi(\rho)) - J''\widehat{D}(-\rho, t).
 \end{aligned}
\end{equation}
Here \(J, J', J''\) and \(\sigma\) are evaluated at \(t\).

At this point \(t > 0\) and \(\rho \ge \rho_-(t)\) by \eqref{eq:theta}.
Hence \(\mathcal{W}_t(\rho) > 0\) by Lemma~\ref{lem:inside}, and
\eqref{eq:innerpoly} gives \(\mathcal{Z}'(\tau^{-}) > 0\), a contradiction.
At \(t = 1\), \eqref{eq:inge}, \eqref{eq:theta} and Lemma~\ref{lem:inside} give
\[
 V(r_0) \ge \xi(1 + \rho_-(1)) > H_k(0),\qquad
 P_0 > \frac{\xi}{\eta}J'(1)Q_0 > H_k'(0)Q_0.
\]
This proves \eqref{eq:highend}.

\subsubsection{Comparison where the first component is positive}

We have assumed \(X_m \ge X_c\) on only one half-line.
Since evenness is still to be proved, we show that at each finite endpoint of the
interval where \(U > 0\),
\begin{equation}\label{eq:at0}
 V(r_0) \ge H_k(0)\quad \Longrightarrow \quad P_0 > H_k'(0)Q_0.
\end{equation}
Here \(r_0, P_0, Q_0\) refer to the endpoint in question.
If \(X_m \ge X_c\) on this side, \eqref{eq:at0} follows from \eqref{eq:highend}.
Suppose \(X_m < X_c\) and put \(Q_c = \sqrt{X_c(2b_k - X_c)}\).
Multiplying \(X'' \ge X - b_k\) by \(X'\) on \([r_0, r_m]\) and integrating up to \(r_m\),
we obtain
\[
 (X')^2 \le (b_k - X)^2 - (b_k - X_c)^2 \le (Q_c - X)^2.
\]
Thus \(X(r_0 + s) \le \min(X_c, Q_c(1 - e^{-s}))\) for all \(s \ge 0\).
Integration in the formula for \(Y + Y'\) gives
\[
 P_0 \ge V(r_0) - \ell_c,\qquad
 \ell_c = \frac{G_j(X_c)}{Q_c} + \left(1 - \frac{X_c}{Q_c}\right)g_j(X_c),
\]
since \(b_k < T_j\) and \(g_q \le g_j\) on \([0, b_k]\).
Lemma~\ref{lem:contact} gives
\begin{equation}\label{eq:lossp}
 2(H_k(0) - \ell_c) > H_k'(0)b_k,\qquad (H_k(0) - \ell_c)^2 > H_k'(0)G_k(H_k(0)).
\end{equation}
Thus \((Y - \ell_c)^2 - H_k'(0)G_k(Y)\) is positive and increasing for
\(Y \ge H_k(0)\), since \(g_k \le b_k\). If \(V(r_0) \ge H_k(0)\), it follows that
\[
 P_0^2 \ge (V(r_0) - \ell_c)^2 > H_k'(0)G_k(V(r_0)) \ge H_k'(0)P_0Q_0,
\]
where \(P_0Q_0 = G_p(V(r_0))\). This proves \eqref{eq:at0}.

By \eqref{eq:highend}, \(V - H_k(U)\) has a positive maximum on the closure of the
interval where \(U > 0\). It cannot occur at a finite endpoint, since the outward
derivative there would be \(-P_0 + H_k'(0)Q_0 < 0\) by \eqref{eq:at0}.
By decay the maximum is attained at an interior point, where \(Y = V \ge H_k(U)\),
\(V' = H_k'(U)U'\) and \(V'' \le H_k'(U)U'' + H_k''(U)(U')^2\).
Multiplying the last inequality by \(H_k'(U) > 0\) and using \eqref{eq:first}, we
get
\begin{equation}\label{eq:axisbound}
 \begin{aligned}
 E_{p, q}(Y, U) := {}&H_k'(U)(Y + g_q(U)) - H_k'(U)^2(U + g_p(Y))\\
                 &-H_k''(U)(YU + G_p(Y) + G_q(U)) \le 0.
 \end{aligned}
\end{equation}

On the other hand \(Y < 3\) by Lemma~\ref{lm:peak} and \(q < q_+\) by
\eqref{eq:alternatives}, so Lemma~\ref{lem:contact} gives \(E_{p, q}(Y, U) > 0\), a
contradiction. Thus \(X_m < X_c\) and hence \(Y_m < Y_e\) by \eqref{eq:alternatives}.
\qed

\subsection{Proof of Lemma~\ref{lem:comparison}}\label{sec:qfirst}
By \eqref{eq:speeds} we have \(P \ge Y - g_q(X_m)\) on \([S, r_m]\).
If \(Y\) is small, replacing \(X_m\) by \(X_c\) gives no positive lower bound for \(P/Y\).
We use instead the bound \(\overline{X}(Y)\) of Lemma~\ref{lem:weight}.
For some \(0 < Y_c < \xi\) it satisfies
\begin{equation}\label{eq:cap}
 \begin{gathered}
 \overline{X}(Y) \le g_k(Y),\qquad
 D_{k, j}(\overline{X}(Y), Y) \le 0\qquad(0 < Y \le Y_c),\\
 \overline{X}(Y) = X_c\quad(Y \ge Y_c),\qquad
 \theta(Y) := 1 - \frac{g_j(\overline{X}(Y))}{Y} > 0\quad(Y > 0).
 \end{gathered}
\end{equation}
We claim that \(X_m \le \overline{X}(Y)\) for \(Y \ge Y_m\).
For \(Y \ge Y_c\) this follows from Lemma~\ref{lem:depth}.
For \(Y_m \le Y \le Y_c\), \eqref{eq:min-energy} gives \(X_m < g_k(Y)\) and
\(D_{k, j}(X_m, Y) \ge 0\), whereas \(D_{k, j}(g_k(Y), Y) \le 0\) by
Lemma~\ref{lm:turnsign}. Since \(g_k(Y) \le b_k < T_j\), \(D_{k, j}(\cdot, Y)\) is
strictly convex on \([0, g_k(Y)]\). If \(\overline{X}(Y) < X_m\), this and
\eqref{eq:cap} give \(D_{k, j}(X_m, Y) < 0\), a contradiction.
On \([S, r_m]\) we now have
\begin{equation}\label{eq:bounds26}
 \theta(Y) \le \frac{P}{Y} \le \frac{3}{2},\qquad
 \alpha \le a_* := \max\{a(Y), a(\overline{X})\},
\end{equation}
where \(\overline{X} = \overline{X}(Y)\) and
\(a(s) = \max_{[0, s]}g_j' = g_j'(\min\{s, \gamma_j\})\).
Indeed \(P \ge Y - g_q(X_m) \ge Y - g_j(\overline{X})\) and \(P \le \frac{3}{2}Y\) by
\eqref{eq:PY}. For the estimate of \(\alpha = g_q'(|U|)\), note that
\(\partial_i g_i'(s) = 2L_s(2 - iL_s)e^{-(i - 1)L_s} \le 0\) if \(iL_s \ge 2\).
Since \(jL_{\gamma_j} > 2\), we have \(g_q' \le g_j'\) on \([0, \gamma_j]\).
For \(s \ge \gamma_j\) use \(g_q'(s) \le M_q \le M_j\).
Thus \(g_q'(s) \le a(s)\) in both cases, and \(|U| \le \max\{\overline{X}, Y\}\) gives
\eqref{eq:bounds26}.

Let \(m = B/A\). For \(0 < Y \le Y_e\) put
\begin{equation}\label{eq:ratiop}
 m_* = \max\left\{\frac{Yg_k(Y) - G_k(Y) - G_j(\overline{X})}{Y(Y - g_j(\overline{X}))},
                   \frac{g_j(\overline{X})}{Yg_j'(\overline{X})}\right\}.
\end{equation}
We claim that \(m \le m_*(Y_m)\). Take \(Y = Y_m\).
Since \(D(X_m, Y) = 0\),
\[
 B = g_p(Y) - \frac{G_p(Y)}{Y} - \frac{G_q(X_m)}{Y}
  \le g_k(Y) - \frac{G_k(Y)}{Y} - \frac{G_q(X_m)}{Y}.
\]
Put \(c_i = \frac{1}{i + 1}\). If \(k < p\), the inequality follows from
\[
 \partial_i\left(g_i(Y) - \frac{G_i(Y)}{Y}\right)
  = -2c_iY^i(iL_Y^2 - 2c_iL_Y - 2c_i^2) < 0
\]
for \(i \ge k = \mathbf{c}_2 > 3/2\), since \(L_Y > -\log Y_e > 2c_i\) by
Lemma~\ref{lem:travel}. For \(0 < s \le \overline{X}\) and \(i \ge j\),
\[
 \frac{\partial_i G_i(s)}{\partial_i g_i(s)}
  = c_i s(1 + 2b + 2b^2) \le \frac{g_j(s)}{g_j'(s)}
  \le \frac{g_j(\overline{X})}{g_j'(\overline{X})} \le m_*Y,\qquad b = \frac{c_i}{L_s}.
\]
For the first inequality decrease \(i\) to \(j\) and use
\[
 \left(\frac{j}{j + 1} - b\right)(1 + 2b + 2b^2) < 1
                  \qquad(j \le q_{\mathrm{c}}(1) < 4,\,b \ge 0).
\]
Indeed, for \(j = 4\) the inequality follows from \(3b - 10b^3 \le 2/\sqrt{10} < 1\).
It follows that \(m_*Yg_i(s) - G_i(s)\) decreases with \(i\) since
\(\partial_i g_i(s) < 0\). It increases with \(s\) since
\(\frac{g_i(s)}{g_i'(s)} = \frac{s}{i - 1/L_s} \le m_*Y\).
Decreasing \(i\) from \(q\) to \(j\) and increasing \(s\) from \(X_m\) to \(\overline{X}\), we
get
\[
 \begin{aligned}
 Y(B - m_*A)
 &\le Yg_k(Y) - G_k(Y) - m_*Y^2 + m_*Yg_j(\overline{X}) - G_j(\overline{X})
  \le 0
 \end{aligned}
\]
by the first term in \eqref{eq:ratiop}. This proves the claim.

\smallskip\noindent\textit{The differential inequality.}
Let \(\nu > 0\) and \(\Phi\) be locally Lipschitz on \((0, \infty)\).
Put \(v = P/Y\). By \eqref{eq:bounds26}, \(\theta \le v \le 3/2\) and
\(2W_\nu \le \nu a_*+g_p'(Y)/\nu\). Since \((\log\nu)' = -vY\nu_Y/\nu\), to obtain
\eqref{eq:quad} it suffices to prove
\begin{equation}\label{eq:W1}
 \frac{\nu a_*+g_p'(Y)/\nu}{2} + \Phi^2+
 \max_{v \in \{\theta,\,3/2\}}\left\{
    \frac{v^2}{4}\left(\frac{Y\nu_Y}{\nu}\right)^2 - vY\Phi_Y\right\} \le 1
\end{equation}
for a.e. \(Y \in (0, T_p)\). The expression in braces is convex in \(v\), so we need
only consider \(v = \theta, 3/2\). Since \(Y' = -P < 0\) on \([S, r_m]\), the inequality
holds for a.e. \(r \in (S, r_m)\).

\smallskip\noindent\textit{The estimate at the minimum.}
If \(Z(r_m) > 0\), then \(h_0(r_m) = A/P_m\) and \(h_2(r_m) = B/P_m\) since
\(Q(r_m) = 0\). To bound \(d_\nu(r_m)\) from above it remains to estimate \(h_1(r_m)\)
using \eqref{eq:normal} on \([r_m, \infty)\).

\begin{lemma}\label{lem:ex}
Let \((H, Z)\) solve \eqref{eq:normal} on \([r_m, \infty)\) with \(H(r) \to 0\) and
\(Z(r_m) > 0\). Put \(\kappa_m = A/P_m\), \(M = M_j\) and
\(\sigma_m = \sqrt{g_k'(Y_m)/M} > 0\). Then
\begin{equation}\label{eq:pcomp}
                 -b \ge \sigma_m^2\alpha\quad(r \ge r_m)
\end{equation}
and, with \(a_m = \max_{[0, X_m]}g_q'\) and \(h_m = h_1(r_m)\),
\begin{equation}\label{eq:cross}
 \begin{aligned}
 d_\nu(r_m)&= -\kappa_m + \tfrac{1}{2}(\nu h_m + \kappa_m m/\nu),\\
 h_m&\le \min\left\{\frac{\kappa_m m}{\sigma_m^2},
       \frac{\sqrt{1 + \sigma_m M} - \kappa_m}{\sigma_m},
       \frac{a_m Y_m^2}{2P_m^2}\right\}.
 \end{aligned}
\end{equation}
\end{lemma}
\begin{proof}
By Section~\ref{sec:from-peak}, \(Z > 0\) on \([r_m, \infty)\), \(h_0 \to 1\),
\(h_1 \to 0\) and \(h_2 = O(1 + r^2)\). Here \(q > p\) by Proposition~\ref{prop:order}.
For \(i > 1\) recall that \(g_i'(x)/M_i = s_i(x)e^{1 - s_i(x)}\), where
\(s_i(x) = (i - 1)(L_x - 1/i)\).

For \(Y \ge \gamma_p\), \(-b \ge g_p'(Y_m)\) by the monotonicity of \(g_p'\).
If \(p = k\), in particular if \(p = 1\), use \(\alpha \le M\).
If \(p > k\), then \(j = k\) and \(0 < s_k(Y_m) \le s_p(Y_m) \le 1\) since
\(L_{Y_m} > 1/k\). Thus \(g_k'(Y_m)/M_k \le g_p'(Y_m)/M_p\), and we use
\(\alpha \le M_q \le M_p\).

If \(Y < \gamma_p\), then \(p > 1\). We claim that
\begin{equation}\label{eq:two-peaks}
                   s_q(X) \ge s_p(Y) \ge 1,\qquad X = |U|.
\end{equation}
Indeed \(L_Y \ge 1/p + 1/(p - 1)\), while \(L_X > \log p\) by \(X \le X_m < b_p\).
If \(s_q(X) < s_p(Y)\), then \((q - 1)L_X - (p - 1)L_Y < (q - p)/(pq)\).
On the other hand, \eqref{eq:root-tail} gives
\[
 (p + 1)L_Y - (q + 1)L_X \le 2\log\frac{q + 1}{p + 1} \le \frac{2(q - p)}{p + 1}.
\]
Combining these inequalities we find
\[
 L_Y < \frac{q - 1}{p + 1} + \frac{q + 1}{2pq},\qquad
 L_X < \frac{p - 1}{p + 1} + \frac{p + 1}{2pq}.
\]
The first inequality gives \(q - 1 > (p + 1)/(p - 1)\), so the second gives
\(L_X < 2(p - 1)/(p + 1) \le \log p\), a contradiction.
Since \(s e^{1 - s}\) is decreasing for \(s \ge 1\), \eqref{eq:two-peaks} gives
\(\alpha/M_q \le -b/M_p\). Thus \eqref{eq:pcomp} follows from
\(\sigma_m^2 \le M_p/M_q\) both for \(p = k\) and for \(j = k\).

By \eqref{eq:pcomp} and \eqref{eq:entries},
\((h_2 - \sigma_m^2h_1)\exp(-2\int_{r_m}^r h_0)\) is nonincreasing.
It tends to zero since \(h_0 \to 1\), \(h_1 \to 0\) and \(h_2 = O(1 + r^2)\).
Thus \(h_2 \ge \sigma_m^2h_1\). Consequently,
\[
       (h_0 + \sigma_m h_1)' \ge (h_0 + \sigma_m h_1)^2 - 1 - \sigma_m M,
\]
so \(h_0 + \sigma_m h_1 \le \sqrt{1 + \sigma_m M}\) since
\(h_0 + \sigma_m h_1 \to 1\). At \(r_m\) we have \(h_0 = \kappa_m\) and
\(h_2 = m\kappa_m\). This gives the first two bounds on \(h_m\) in \eqref{eq:cross}.
For the third, recall that \(Z\) is nonincreasing on \([r_m, \infty)\).
Integrating \(H' = -\alpha P^2 Z\) and using \(0 < P = -Y' \le Y\) we obtain
\[
 P_m^2 h_m \le \int_{r_m}^\infty\alpha P^2\,dr \le a_m Y_m^2/2.
\]
This proves \eqref{eq:cross}.
\end{proof}

For \(0 < Y \le Y_e\) put \(N = g_k'(Y) > 0\) and set
\[
 C_* = \min\left\{\frac{M m_*}{N}, \frac{a(\overline{X})}{2\theta^2}\right\},
 \qquad \Lambda = \sqrt{1 + \sqrt{MN}}.
\]
At \(Y = Y_m\) we have \(\theta \le \frac{A}{Y_m} \le \kappa_m = \frac{A}{P_m} \le 1\)
by \eqref{eq:xy} and \eqref{eq:cap}. Also \(m \le m_*\), \(\sigma_m^2 = \frac{N}{M}\)
and \(a_m \le a(\overline{X})\) by the proof of \eqref{eq:bounds26}.
Since
\(\frac{Y_m^2}{P_m^2} \le \frac{\kappa_m^2}{\theta^2} \le \frac{\kappa_m}{\theta^2}\),
the first and third estimates in \eqref{eq:cross} give \(h_m \le C_*\kappa_m\).
The second gives \(h_m \le \sqrt{\frac{M}{N}}(\Lambda - \kappa_m)\).

Thus by \eqref{eq:cross}, to obtain \(d_\nu(r_m) \le \Phi(Y_m)\) it suffices to
prove that for \(0 < Y \le Y_e\),
\begin{equation}\label{eq:E1}
 \left(\frac{m_*}{\nu} - 2\right)\kappa+
 \nu\min\left\{C_*\kappa, \sqrt{\frac{M}{N}}(\Lambda - \kappa)\right\}
        \le 2\Phi(Y)\qquad(\theta \le \kappa \le 1).
\end{equation}

By Lemma~\ref{lem:weight} we can choose \(\overline{X}, \nu, \Phi\) satisfying
\eqref{eq:cap}, \eqref{eq:W1} and \eqref{eq:E1}, with \(\nu(T_p)M_q \le 1\) and
\(\Phi(T_p) < 1/\sqrt{2}\). Since \(Y_m < Y_e\) by Lemma~\ref{lem:depth} and
\(\theta(Y_m) \le \kappa_m \le 1\), we may take \(Y = Y_m\) and \(\kappa = \kappa_m\) in
\eqref{eq:E1}. This proves Lemma~\ref{lem:comparison} and completes the proof of
Proposition~\ref{prop:norm}. As every ground state in \(\mathcal{A}_1\) can be
normalized, \eqref{eq:kernel} proves Theorem~\ref{thm:kernel}.

\subsection{Uniqueness in \texorpdfstring{$\mathcal A_1$}{A1}}\label{sec:kernel}
Let \((U, V)\) be a normalized solution at \((p, q) \in \mathcal{A}_1\).
Since \(\ker L_{U, V} = \mathbb{R}(U', V')\) by \eqref{eq:kernel} and \(V''(0) < 0\),
we impose \(v'(0) = 0\) to prove local uniqueness.

For the continuation of positive solutions of the pure power system see
\cite[Theorem~1.2]{CR} and \cite[Sections~5.2--5.3]{GP}.
As in \cite{GP}, we work with the second component.
We use the whole space \(E_1\) of Section~\ref{sec:existoff} since evenness is still
to be proved. In fact, by \eqref{eq:ord} and \eqref{eq:posA},
\(\inf_{\mathbb{R}} e^{|x|}V(x) > 0\), so \(\|v - V\|_{E_1}\) small implies \(v > 0\).
For \((s, t)\) near \((p, q)\) write \eqref{eq:degree} as \(B(s, t, v) = 0\), where
\[
 u = Kf_s(v),\qquad B(s, t, v) = v - \mathcal{T}_{s, t}(v) = v - Kf_t(u).
\]
Since \(t > 1\) and \(st > 1\) near \((p, q)\), the estimates of
Section~\ref{sec:existoff} show that \(B\) is \(C^1\) near \((p, q, V)\) and
\(D_v\mathcal{T}_{p, q}(V)\) is compact on \(E_1\).
By translation, \(V' \in E_1\) belongs to \(\ker D_vB(p, q, V)\).
Conversely, if \(w\) belongs to this kernel, then
\((K(f_p'(V)w), w) \in \ker L_{U, V}\) by \eqref{eq:coeff-decay}.
Hence \eqref{eq:kernel} gives \(\ker D_vB(p, q, V) = \mathbb{R} V'\).

To determine the range we use the identity
\begin{equation}\label{eq:augment}
 \ell_{s, v}(B(s, t, v)) = 0,\qquad
 \ell_{s, v}(h) = \int_{\mathbb{R}} f_s'(v)v'h\,dx.
\end{equation}
Indeed, by the symmetry of \(K\) and \(K(f_s'(v)v') = u'\), the left hand side is the
integral of \((vf_s(v) - F_s(v) - F_t(u))'\) and vanishes by decay at infinity.
Since \(B(p, q, V) = 0\), taking difference quotients in \eqref{eq:augment} gives
\(\ell_{p, V}(D_vB(p, q, V)h) = 0\) for all \(h \in E_1\).
Since \(V > 1\) and \(V' < 0\) immediately to the right of zero, \(\ell_{p, V} \ne 0\).
The range has codimension one by the Fredholm alternative and hence equals
\(\ker\ell_{p, V}\). As \(V''(0) < 0\), the restriction of \(D_vB(p, q, V)\) to
\(\{h \in E_1:h'(0) = 0\}\) is an isomorphism onto \(\ker\ell_{p, V}\).

Choose \(\psi \in E_1\) with \(\ell_{p, V}(\psi) = 1\).
By the implicit function theorem the equations
\[
      B(s, t, v) - \ell_{p, V}(B(s, t, v))\psi = 0,\qquad v'(0) = 0
\]
have a unique solution \(v\) near \(V\) for \((s, t)\) near \((p, q)\), and
\((s, t) \mapsto v\) is \(C^1\). Applying \(\ell_{s, v}\) and using \eqref{eq:augment}
and \(\ell_{s, v}(\psi) \ne 0\), we obtain \(B(s, t, v) = 0\).
Since the zeros of \(|V| - 1\) are simple, we still have \(n = 1\) for
\((s, t) \in \mathcal{A}_1\), and \(v(0) = \max v > 1\) by Lemma~\ref{lm:peak}.

For fixed \(q\), \(\{(s, q):p \le s \le q\} \subset \mathcal A_1\) since
\(q_{\mathrm c}\) is decreasing. By the compactness in Section~\ref{sec:order}
and local uniqueness, there are only finitely many normalized solutions
at each \(s\). Each continues uniquely to nearby exponents, and by the
same compactness any other solutions at \(s_i \to s\) would converge,
up to a subsequence, to one of these in \(E_1\). Hence the number of
normalized solutions is constant on \([p, q]\). At \(s = q\),
Proposition~\ref{prop:order} gives \(U = V\) and \eqref{eq:diag-return}
gives exactly one solution.

Every ground state can be normalized. This proves Theorem~\ref{thm:unique}.
Since \((U(-x), V(-x))\) is also normalized, \(U, V\) are even.

\subsection{The sign of the first component in \texorpdfstring{$\mathcal A_1$}{A1}}\label{sec:threshold}
By Proposition~\ref{prop:order} it suffices to determine the sign of
\(U\) near infinity. For \(p = 1\), \(U\) changes sign by \eqref{eq:posA}.
Let \(p > 1\). By \eqref{eq:leading} and \eqref{eq:posA} the limits
\[
 A=\lim_{r\to\infty}e^r V(r)>0,\qquad
 \rho(p,q)=\lim_{r\to\infty}\frac{U(r)}{V(r)}
\]
exist. Since \(U = Kf_p(V)\) and
\(f_p(V(r)) = (-2A^p r + O(1))e^{-pr}\), we have, locally uniformly in \(p, q\),
\begin{equation}\label{eq:sign-tail}
 U(r) = A\rho e^{-r} - \int_r^\infty\sinh(t - r)f_p(V(t))\,dt
   = A\rho e^{-r} + \left(\frac{2A^p r}{p^2 - 1} + O(1)\right)e^{-pr}.
\end{equation}
In particular, \(U > 0\) near infinity even if \(\rho = 0\).
Thus \(U > 0\) on \(\mathbb R\) if and only if \(\rho \ge 0\).

To differentiate \(\rho\), recall that by reflection and local uniqueness
the \(C^1\)
extension of \(V\) in Section~\ref{sec:kernel} is even in \(x\) also
across the boundary of \(\mathcal{A}_1\). As in Section~\ref{sec:existoff},
\(f_p(V)\) and its first derivatives in \(p, q\) are \(O(e^{-(1 + \delta)r})\)
for some \(\delta > 0\), locally uniformly in \(p, q\). Hence \((p, q) \mapsto U = Kf_p(V)\)
is \(C^1\) with values in \(E_1\), and the same estimates
hold for \(f_q(U)\) and its derivatives. By evenness and \eqref{eq:degree},
\[
 (A, A\rho) = \int_0^\infty\cosh t\,(f_q(U(t)), f_p(V(t)))\,dt.
\]
It follows that \(A, \rho\) are \(C^1\). Denote by a dot the derivative
in the direction \((\dot p, \dot q)\). Differentiating the convolution
formulas gives \eqref{eq:leading} for \(\dot U, \dot V\) with coefficients
\(\dot A\rho + A\dot\rho\) and \(\dot A\), respectively.

If \(\rho \ge 0\), then \(U > 0\), so Proposition~\ref{prop:norm} gives
\(p > \frac{3}{2}\) and the positive functions \(w, z\) in \eqref{eq:positive-test}.
Differentiating \eqref{eq:main}, testing with \((w, -z)\) on \((0, R)\)
and integrating by parts, we obtain from \eqref{eq:variation} as \(R \to \infty\)
\[
 \begin{aligned}
 \int_0^\infty(\dot p\,wV^p\log^2 V - \dot q\,zU^q\log^2 U)\,dr
 &= \frac{1}{2}[w'\dot U - w\dot U' - z'\dot V + z\dot V']_0^\infty\\
 &= \dot A\rho + A\dot\rho - \rho\dot A = A\dot\rho.
 \end{aligned}
\]
The boundary terms at zero vanish by evenness, and the integrals
converge since \(q \ge p > 1\). The positivity of \(w, z\) gives
\[
          \partial_p\rho>0>\partial_q\rho\qquad\text{wherever }\rho\ge0.
\]

On \(\mathcal{K}_1\), \(\rho(p, q_{\mathrm{c}}(p))\) is negative at
\(p = \frac32\) by Proposition~\ref{prop:norm} and equals one at
\(p = \mathbf c_2\) by Proposition~\ref{prop:order}. Its derivative
\(\partial_p\rho + q_{\mathrm c}'\partial_q\rho\) is positive wherever
\(\rho \ge 0\), since \(q_{\mathrm c}' < 0\) by Lemma~\ref{lm:qcurve}.
Thus \(\rho(p, q_{\mathrm c}(p))\) has a unique zero
\(p_0 \in (\frac32, \mathbf c_2)\). Put \(q_0 = q_{\mathrm c}(p_0)\).

For \(q \ge q_0\) we have \(\rho(p_0, q) \le 0\) by the sign of \(\partial_q\rho\)
and \(\rho(q, q) = 1\). Hence there is exactly one \(p_*(q) \in [p_0, q)\)
such that \(\rho(p_*(q), q) = 0\). By the sign of \(\partial_p\rho\),
\(\rho(p, q)\) has the sign of \(p - p_*(q)\) for \(p > 1\) in \(\mathcal A_1\).
If \(q < q_0\), every \((p, q) \in \mathcal A_1\) satisfies \(p > p_0\), so
\(\rho(p, q) > \rho(p, q_0) > 0\) by the sign of \(\partial_q\rho\).
Finally \(p_*(q_0) = p_0\), and the implicit function theorem gives
\(p_*\in C^1([q_0, \infty))\) and \(p_*' = -\partial_q\rho/\partial_p\rho > 0\),
with the right derivative at \(q_0\). This proves
Theorem~\ref{thm:exist}\,\textup{(i)}.

Fix \(q > q_0\) and write \(p_* = p_*(q)\). As \(p \to p_*^{-}\) the zero \(r_0 > 0\) of
\(U\) tends to infinity by continuity in \(E_1\) since \(U > 0\) at \(p = p_*\).
Put \(L_0 = -\log(p_*-p)\) and \(c = \frac{2A^{p_*-1}}{(p_*^2 - 1)\partial_p\rho}\),
with \(A, \partial_p\rho\) evaluated at \((p_*, q)\).
Substituting \(r = r_0\) and \(\rho = (p - p_*)\partial_p\rho(p_*, q) + o(p_*-p)\) in
\eqref{eq:sign-tail} gives \((p - 1)r_0 = L_0 + \log r_0 + \log c + o(1)\).
Thus \(r_0 \sim \frac{L_0}{p_*-1}\), \((p_*-p)r_0 \to 0\) and
\[
 (p_*-1)r_0 = L_0 + \log L_0 + \log\frac{c}{p_*-1} + o(1).
\]

\appendix
\section{Verification of the comparison inequalities}\label{sec:arith}
We use the notation of Section~\ref{sec:comparison} and assume \eqref{eq:range}.
The inequalities verified by Mathematica are given at the end of each proof,
and the error estimates in Section~\ref{sec:app-errors}.

\hypersetup{bookmarksnumbered=true}
\subsection{Estimates for \texorpdfstring{\(X_m\) and \(Y_m\)}{Xm and Ym}}\label{sec:app-depth}

In the proof of Lemma~\ref{lem:depth} we use the following estimates to deduce
\eqref{eq:alternatives} from \eqref{eq:travel} and \eqref{eq:min-energy}.

\begin{lemma}\label{lem:travel}
For \((k, j) \in \mathcal{K}_1\) there are positive continuous functions
\(X_c, Y_e, p_+\) of \(k\) and a constant \(q_+ > q_{\mathrm{c}}(1)\), with \(p \le p_+\)
under \eqref{eq:range}, such that
\begin{equation}\label{eq:choice-bounds}
 X_c < \eta,\qquad \xi < Y_e < e^{-2/(k + 1)} \le T_k,\qquad
 kL_\xi < 2,\quad jL_\eta < 2.
\end{equation}
We have
\begin{equation}\label{eq:travel-small}
 \mathcal{T}\left(g_j(X_c), 1 - \frac{G_{p_+}(Y_e)}{Y_e b_{p_+}}\right) < Y_e.
\end{equation}
For \(X_c \le X \le b_k\) we have
\begin{equation}\label{eq:travel-large}
 Y_+(X) := \mathcal{T}\left(g_{q_+}(X), 1 - \frac{X}{b_k}\right) < T_k,\qquad
 D_{k, q_+}(X, Y_+(X)) < 0.
\end{equation}
\end{lemma}
\begin{proof}
We parametrize \(\mathcal{K}_1\) by \(L_\xi\), where \(L_s = -\log s\).
With \(\ell = L_\xi + L_\eta\), the first two equations in \eqref{eq:zero-pair} give
\begin{equation}\label{eq:ls}
 k = \frac{L_\eta + \log(2L_\xi)}{L_\xi},\qquad
 j = \frac{L_\xi + \log(2L_\eta)}{L_\eta}.
\end{equation}
Write \(w_\xi = \ell + \log(2L_\xi) = (k + 1)L_\xi\) and
\(w_\eta = \ell + \log(2L_\eta) = (j + 1)L_\eta\).
Dividing the last equation in \eqref{eq:zero-pair} by \(\xi\eta\) gives
\begin{equation}\label{eq:curveH}
 \mathcal{H}(L_\xi, \ell) :=
 \frac{L_\xi(w_\xi + 1)}{w_\xi^2}+
 \frac{L_\eta(w_\eta + 1)}{w_\eta^2}
  = 1 + \frac{D_{k, j}(\eta, \xi)}{\xi\eta} = 1.
\end{equation}
Here \(L_\eta = \ell - L_\xi\). For \(1 \le L_\xi \le 13/8\) we claim that
\eqref{eq:curveH} has a unique solution \(\ell = \ell_*(L_\xi)\) with
\begin{equation}\label{eq:Dint}
                    2 < \ell_* < 21/10,\qquad |\ell_*'| < 1.
\end{equation}
Indeed, for \((L_\xi, \ell) \in [1, 13/8] \times [2, 21/10]\) we verify
\[
 \mathcal{H}(L_\xi, 2) > 1 > \mathcal{H}(L_\xi, 21/10),\qquad
 |\partial_{L_\xi}\mathcal{H}| < \frac{1}{7} < -\partial_\ell\mathcal{H}.
\]
For the derivatives we use \(\varphi(w) = 1/w - 2/w^3\) and
\[
 \partial_{L_\xi}\mathcal{H} = \varphi(w_\xi) - \varphi(w_\eta),\qquad
 \partial_\ell\mathcal{H} = \varphi(w_\eta)
 -\frac{L_\xi(w_\xi + 2)}{w_\xi^3} - \frac{L_\eta(w_\eta + 2)}{w_\eta^3}.
\]
This gives existence and uniqueness. Differentiating \eqref{eq:curveH} gives
\eqref{eq:Dint}. We also verify \(c = k - 1/L_\xi > 0\) and \(d = j - 1/L_\eta > 0\)
using \eqref{eq:ls}. Differentiating with respect to \(L_\xi\) gives
\[
 L_\xi k' = -1 - c + \ell_*' < 0,\qquad
 L_\eta j' = 1 + d - d\ell_*' > 0.
\]
Thus the interval from \(L_\xi = L_\eta\) to \(k = 1\) parametrizes \(\mathcal{K}_1\) by
Lemma~\ref{lm:qcurve}. At these endpoints \(\ell = 2L_\xi\) and
\(\ell = 2L_\xi - \log(2L_\xi)\), respectively.
Thus we can locate both endpoints by bisection after substitution in
\(\mathcal{H} - 1\). For intermediate values of \(L_\xi\), a polynomial approximation
\(P\) to \(\ell_*\) is sufficient. Once \(2 < P < 21/10\), the mean value theorem gives
the error bound
\[
              |P - \ell_*| \le 7|\mathcal{H}(L_\xi, P) - 1|.
\]

Let \(z\) be affine in \(L_\xi\), with \(z = 0\) at \(k = j\) and \(z = 1\) at \(k = 1\).
We use this parameter throughout the appendix.
Take
\begin{equation}\label{eq:depthpar}
 \begin{gathered}
 u_* = \frac{4}{25} + \frac{1 - z}{20} + \frac{(1 - z)^2}{3},\qquad
 X_c = (1 - u_*)\eta,\qquad Y_e = \tfrac{3}{4}T_k,\\
 p_+ = k + (k - 1)/4,\qquad q_+ = \tfrac{18}{5}.
 \end{gathered}
\end{equation}
We have \(p = k\) unless \(k = \mathbf{c}_2 > 17/10\), in which case
\(p < 15/8 \le p_+\) by \eqref{eq:range}. Also \(q_+ > q_{\mathrm{c}}(1)\) by
Lemma~\ref{lm:qcurve}. Now \(kL_\xi, jL_\eta \le \ell_*-1 + \log 2 < 2\) and
\(Y_e < e^{-2/(k + 1)}\) since \(\log(4/3) > (k - 1)/(k(k + 1))\).

\smallskip\noindent\WLlink{A12}{\textit{Verification.}}
We first verify the bounds for \(\mathcal{H}\), its derivatives and
\(c, d\) above. After substituting \(\ell = 2L_\xi\) on \([1, 21/20]\) and
\(\ell = 2L_\xi - \log(2L_\xi)\) on \([8/5, 13/8]\), we verify that \(\mathcal{H} - 1\)
is positive at the left endpoint and negative at the right endpoint of each
interval. Bisection and the residual estimate then give bounds for \(\ell_*\) on the
whole arc. For \(0 \le z \le 1\), we verify \(L_\xi > 1/k + \log(4/3)\),
i.e., \(\xi < Y_e\), and \eqref{eq:travel-small}.
Finally, with \(X = X_c + s(b_k - X_c)\), we verify \(Y_+(X) < 1/3\) and
\(D_{k, q_+}(X, Y_+(X)) < 0\) for \(0 \le z, s \le 1\).
Since \(1/3 < T_k\), this proves \eqref{eq:travel-large} for every
\(X \in [X_c, b_k]\).
\end{proof}

It remains to rule out \(X_m \ge X_c\) with \(q < q_+\).
For \(0 < u = 1 - X_m/\eta \le u_*\) we use the following estimates for
\(\Pi\) and \(\mathcal{R}\) in \eqref{eq:outerpoly} to obtain the lower bound
\eqref{eq:outer26} for \(\rho'(0)\).

\begin{lemma}\label{lem:outside}
There are \(C > 0\), \(0 < t_d < 1\) and a nondecreasing \(F \in C^1([0, 1])\) with
\(F(0) = 0\), \(2\lambda F'(0) = d\) such that
\[
 \begin{aligned}
 \Pi(t, w) + w&< \phi(t_d) &&(0 \le t \le 1,\,w \in \mathbb{R}),\\
 \mathcal{R}(t, w)&> 0 &&(0 < t \le t_d,\,0 \le w < 1,\,\Pi(t, w) \ge 0).
 \end{aligned}
\]
\end{lemma}
\begin{proof}
For \(\lambda\) as in Section~\ref{sec:depth}, take
\begin{equation}\label{eq:Pi-choice}
 F(t) = \frac{d}{2\lambda}\frac{t}{1 + (\tfrac{1}{4} + \tfrac{1}{2}z(1 - z))t + \tfrac{1}{2}(1 + z)t^2},
 \qquad C = \frac{3}{7},\quad t_d = \frac{3}{4}.
\end{equation}
We have \(F(0) = 0\), \(2\lambda F'(0) = d\) and \(F' \ge 0\), since
\(1 - \frac{1}{2}(1 + z)t^2 \ge 0\) on \([0, 1]\).
Maximizing \(\Pi(t, w) + w\) with respect to \(w\), we get
\(\Pi(t, w) + w \le F(1) + \frac{(1 - \lambda)^2}{4C}\).
Thus the first assertion follows from the estimate of \(\phi(t_d)\) below.

In \eqref{eq:outerpoly} the coefficients of \(\phi\) and \(\widehat{D}\) are
\(\Pi \ge 0\) and \(-\Pi_t \le 0\). Thus by \eqref{eq:Hat} we need a lower bound for
\(\phi\) and upper bounds for \(\int_0^t\phi\) and \(\int_0^w\psi\).
With \(f, i, d_i\) as in \eqref{eq:Fdouble} and \(c_i = \frac{1}{i + 1}\) we have
\[
 \begin{aligned}
 f(T)&= 1 - (1 - T)^i\{1 - (i - d_i)\log(1 - T)\},\\
 \int_0^T f&= T - c_i - (i - d_i)c_i^2
     +c_i(1 - T)^{i + 1}\{1 + (i - d_i)(c_i - \log(1 - T))\}.
 \end{aligned}
\]
For \(0 \le T \le 1\), with the values at \(1\) taken by continuity,
\[
 \begin{aligned}
 (1 - T)^{i - 1}&\le
     \left(\sum_{h = 0}^5\binom{(i - 1)/3}{h}(-T)^h\right)^3,\\
 (1 - T)\{1 - (i - d_i)\log(1 - T)\}
   &\le 1 + (i - d_i - 1)T - (i - d_i)\sum_{h = 2}^5\frac{T^h}{h(h - 1)}.
 \end{aligned}
\]
In fact \(0 \le \frac{i - 1}{3} \le 1\) and \(i > d_i\), so all the omitted terms in
the two series are nonpositive. Substituting these upper bounds for the two
nonnegative factors, we obtain a lower bound for \(f(T)\) and an upper bound for
\(\int_0^T f\).

For \(\int_0^w\psi\) we write the resulting polynomial as
\(\frac{1}{2} cw^2 + \frac{1}{6}\psi''(0)w^3 + w^4B(z, w)\).
In \eqref{eq:outerpoly} we use \(\frac{z}{19}\) in place of \(B(z, w)\), since
\(B(z, w) < \frac{z}{19}\) on \([0, 1]^2\) as verified below.

Since \(\Pi(t, 1) + 1 < \phi(t_d) < 1\), for \(0 < t \le t_d\) and \(w \ge 0\) we have
\(\Pi(t, w) \ge 0\) if and only if \(0 \le w \le w_+(t)\), where
\[
 w_+(t) = \frac{2F(t)}{\lambda + \sqrt{\lambda^2 + 4CF(t)}} < 1.
\]
With these bounds in \eqref{eq:outerpoly} we obtain
\(\mathcal{R} \ge \underline{\mathcal{R}}\), where for fixed \(z, t\)
\[
 F'(0)\left(\frac{t}{F(t)}\right)^2\underline{\mathcal{R}}(t, w)
         = t^3 P(w/t),\qquad \deg P \le 5.
\]
Indeed \(\Pi_w\Pi^2\) has degree five in \(w\) and the bound for \(\int_0^w\psi\) has
degree four. With \(w/t\) fixed, \((t/F(t))^2\) clears the denominators in
\eqref{eq:Pi-choice}. The constant and linear terms vanish, and the terms of
degree two still cancel since our bounds preserve them.
Thus we may divide by \(t^3\). We now put \(w = s w_+(t)\), \(0 \le s \le 1\).
As \(\frac{w_+(t)}{t} \to \frac{F'(0)}{\lambda}\) for \(t \to 0^{+}\), the
coefficients of \(P(s w_+(t)/t)\) extend continuously to \(t = 0\).

\smallskip\noindent\WLlink{A12}{\textit{Verification.}}
We verify the bound for \(B\) on \([0, 1]^2\) and
\(\phi(t_d) > F(1) + (1 - \lambda)^2/(4C)\) for \(0 \le z \le 1\).
We verify the above identity in \WLlink{A12}{\texttt{outsideIdentity}}.
For \((z, t) \in [0, 1] \times [0, 3/4]\) we apply \eqref{eq:bern} to
\(P(s w_+(t)/t)\) and bisect \([0, 1]\) in \(s\) until all six coefficients
are positive on each subinterval, also at \(t = 0\).
Thus \(\mathcal{R} > 0\) as required.
\end{proof}

To prove \eqref{eq:highend} at the zero \(r_0\) of \(U\), we need lower bounds for
\(\rho\) and \(\rho'/t'\) at \(t = 1\). Here we take
\[
 H_k(U) = \frac{5}{9} - \frac{7}{40}(k - 1) + \frac{9}{13}U+
       \frac{U^2}{200}\left(14 + 5(4 - k)U + (9 - 5k)U^2\right).
\]

\begin{lemma}\label{lem:inside}
Let
\begin{equation}\label{eq:inside-choice}
 \begin{aligned}
 J(t)&= \left(\frac{8}{9}(1 - z)^2 + \frac{23}{15}z\right)t
     +\frac{1 + 9z}{16}t^2\left(1 - \frac{2}{5}t + \frac{9}{100}t^2\right),\\
 \sigma(t)&= \frac{1}{5} + \frac{11}{40}z + \frac{11}{20}(u_*-t)_+,\qquad
 \gamma = \frac{13}{20} + \frac{5}{32}z.
 \end{aligned}
\end{equation}
Then \(J(0) = 0\), \(0 < cJ'(0) < 1\), \(0 < J'' \le J''(0)\) and \(\sigma\) is positive
and nonincreasing on \([0, 1]\). For \(0 < u \le u_*\),
\(v_* = u(\gamma - \frac{u_*-u}{3})\) satisfies \(0 < v_* \le \gamma u\) and
\eqref{eq:inside-init} with \(\Pi\) from Lemma~\ref{lem:outside}.
For \(0 < t \le 1\) the function in \eqref{eq:innerpoly} satisfies
\(\mathcal{W}_t(\rho) > 0\) whenever \(\rho \ge \rho_-(t)\).
Finally,
\[
             \xi(1 + \rho_-(1)) > H_k(0),\qquad \xi J'(1) > \eta H_k'(0).
\]
\end{lemma}
\begin{proof}
By \eqref{eq:inside-choice}, \(J'(0) > \frac{1}{2}\),
\(0 < J'' \le J''(0) \le \frac{5}{4}\) and
\(0 < v_* \le \gamma u \le \gamma u_* < 1\).
To verify \eqref{eq:inside-init} also for arbitrarily small \(u > 0\), we estimate
\[
 -\frac{\widehat{D}(v_*, u)}{u^2},\qquad
 \frac{\Pi(u, v_*) - \sigma(u)(J(u) + v_*)}{u}
\]
from below. In \eqref{eq:Hat} we use the upper bounds for the two integrals
obtained in the proof of Lemma~\ref{lem:outside}, and for \(\Pi\) we use
\eqref{eq:Pi-choice}. Both quotients extend continuously to \(u = 0\), since
\(\frac{v_*}{u} = \gamma - \frac{u_*-u}{3}\) and
\(\phi(0) = \psi(0) = F(0) = J(0) = 0\).

To prove \(\mathcal{W}_t > 0\) for \(\rho \ge \rho_-(t)\), we first show that
\(\mathcal{W}_t\) is convex there. Put \(v = 1 + \rho\) and \(D_0 = \frac{k}{L_\xi}\).
By \eqref{eq:choice-bounds} and \eqref{eq:theta}, \(c < D_0\) and
\(v \ge 1 - \gamma u_* > 0\). Thus by \eqref{eq:Fdouble},
\[
 \begin{aligned}
 v^{2 - k}\chi'(\rho)&= v(c - D_0\log v) \le D_0v(1 - \log v) \le D_0,\\
 -v^{2 - k}\chi''(\rho)&= \psi''(0) + (k - 1)D_0\log v
           \ge \psi''(0) + (k - 1)D_0\log(1 - \gamma u_*).
 \end{aligned}
\]
Since \(\mathcal{W}_t'' = -(J')^2\chi'' - J''\chi'\), it suffices to verify
\begin{equation}\label{eq:curv}
 J'(0)^2\bigl(\psi''(0) + (k - 1)D_0\log(1 - \gamma u_*)\bigr) > J''(0)D_0.
\end{equation}
It follows that \(\mathcal{W}_t\) lies above its tangent at any point
\(\rho_c \ge \rho_- = \rho_-(t)\). To ensure that this tangent is positive for all
\(\rho \ge \rho_-\), it suffices to prove
\begin{equation}\label{eq:inside-tangent}
 \mathcal{W}_t'(\rho_c) > 0,\qquad
 \mathcal{W}_t(\rho_c) - (\rho_c - \rho_-)\mathcal{W}_t'(\rho_c) > 0.
\end{equation}
We take
\[
 \rho_c - \rho_- =
 \begin{cases}
   \frac{t}{9u_*}, &0 < t \le u_*,\\[3pt]
   \frac{1}{9}e^{-2\tau_*(t)}, &u_* \le t \le 1.
 \end{cases}
\]
The two expressions agree at \(u_*\). To estimate the slope and the value of the
tangent at \(\rho_-\) we use \eqref{eq:innerpoly} and
\[
 \mathcal{W}_t'(\rho) = J'(1 - \sigma^2) - (J')^2\chi'(\rho) - J''(t + \chi(\rho)).
\]
For \(0 < t \le u_*\) we have \(\frac{\rho_c}{t} = \frac{1}{9u_*} - \gamma < 0\) as
verified below. The coefficients of \(\chi(\rho_c)\) in the two expressions in
\eqref{eq:inside-tangent} are \(-J''\) and \(-(J')^2 + J''(\rho_c - \rho_-)\),
respectively. They are negative since
\(J''(\rho_c - \rho_-) \le \frac{5}{36} < (J')^2\).
Thus we use the lower bound for \(\psi(-\rho_c) = -\chi(\rho_c)\) and the upper
bound for \(\int_0^{-\rho_c}\psi\) from the proof of Lemma~\ref{lem:outside}.
The value of the tangent at \(\rho_-\) vanishes at \(t = 0\), so we divide this
value by \(t\).

For \(u_* \le t \le 1\) we put \(t = u_*+(1 - u_*)s^2\), \(0 \le s \le 1\), to remove
the square root at \(u_*\) in \(\tau_*(t)\).
We evaluate \(\chi(\rho_c)\) and \(\int_0^{-\rho_c}\psi\) directly.
On both intervals we use \(\chi'(\rho_c) = \psi'(-\rho_c)\), the lower bound for
\(\phi\) and the upper bound for its integral.

\smallskip\noindent\WLlink{A34}{\textit{Verification.}}
For \(0 \le z \le 1\) we verify \eqref{eq:curv}, \(1/(9u_*) < \gamma\) and the
inequalities at \(t = 1\). On \(0 \le z, s \le 1\) we verify that the quotients above
are positive for \(u = s u_*\) and that \eqref{eq:inside-tangent} holds for
\(t = s u_*\) and \(t = u_*+(1 - u_*)s^2\). For \(t = s u_*\) we divide only the
left-hand side of the second inequality by \(t\).
At \(u = 0\) and \(t = 0\) we use the limits.
Thus \(\mathcal{W}_t > 0\) on \([\rho_-(t), \infty)\) for \(0 < t \le 1\).
Finally, as \(t \to 0^{+}\), \(\rho_c \to 0\) and
\(\mathcal{W}_t'(\rho_c) \to J'(0)(1 - \sigma(0)^2 - cJ'(0)) \ge 0\).
Hence \(cJ'(0) < 1\).
\end{proof}

If \eqref{eq:highend} holds, \(V - H_k(U)\) has a positive maximum on the
closure of \(\{U > 0\}\). To rule out the endpoints we use \eqref{eq:at0},
whose proof for \(X_m < X_c\) requires \eqref{eq:lossp}. At an interior
maximum point, \eqref{eq:axisbound} gives \(E_{p, q}(V, U) \le 0\).

\begin{lemma}\label{lem:contact}
We have \(H_k', H_k'' > 0\) on \([0, \infty)\) and \eqref{eq:lossp} holds.
For \(E_{p, q}\) defined in \eqref{eq:axisbound}, we have \(E_{p, q}(Y, U) > 0\) if
\(q \le q_+\), \(U > 0\) and \(H_k(U) \le Y \le 3\).
\end{lemma}
\begin{proof}
For \(1 \le k \le 12/7\) the coefficients of \(H_k\) are positive and nonincreasing in
\(k\). Taking \(k = 12/7\) gives \(H_k(0) > 2/5\) and \(H_k(9/4) > 3\).

To prove that \(\partial_Y E_{p, q} > 0\), we verify \(Y(2 + g_p'(Y)) < 4/3\) on
\([1, 15/8] \times [2/5, 3]\) in \((p, Y)\).
Since \(g_p \le b_p < 3/4\), for \(H_k(U) \le Y \le 3\) this gives
\begin{equation}\label{eq:contact-y}
 \begin{aligned}
 \partial_Y E_{p, q}
 &= H_k' - (H_k')^2 g_p'(Y) - \bigl(U + g_p(Y)\bigr)H_k''\\
 &\ge H_k' + (H_k')^2\left(2 - \frac{4}{3H_k}\right) - (U + 3/4)H_k'' > 0,
 \end{aligned}
\end{equation}
where \(H_k, H_k', H_k''\) are evaluated at \(U\).
Multiplying by \(H_k\) in the last inequality, we obtain a polynomial of degrees at
most \(3\) in \(k\) and \(10\) in \(U\). We apply \eqref{eq:bern} on
\([1, 12/7] \times [0, 9/4]\).

Since \(g_i, G_i\) are nonincreasing in \(i\), we have
\(E_{p, q}(H_k(U), U) \ge E_{k, q}(H_k(U), U)\).
Moreover,
\[
 \frac{\partial_q E_{k, q}(H_k(U), U)}{2U^q}
  = -H_k'\log^2 U + H_k''U\int_0^1 t^q\log^2(Ut)\,dt
\]
is nonincreasing in \(q\). By \eqref{eq:tangent}, \(k + j \ge 2\mathbf{c}_2 > 17/5\),
so \(q_- := 17/5 - k \le j \le q \le q_+\).
Thus \(E_{k, q}(H_k(U), U)\) takes its minimum at \(q_-\) or \(q_+\), and it suffices to
verify
\begin{equation}\label{eq:contact-q}
 E_{k, q_-}(H_k(U), U) > 0,\qquad E_{k, q_+}(H_k(U), U) > 0.
\end{equation}
For \eqref{eq:contact-q} we use a lower bound independent of \(q\) near the origin.
Since \(q_\pm \ge 3/2\), we have \(T_{q_\pm} \ge e^{-2/3}\).
For \(0 < U \le 1/2 < T_{q_\pm}\), \(g_{q_\pm}\) is increasing and
\(G_{q_\pm}(U) \le U g_{q_\pm}(U)\). Since
\(H_k' - UH_k'' \ge 9/13 - 9/40 - 4/25 > 0\) there, we have
\[
 H_k'(U)g_{q_\pm}(U) - H_k''(U)G_{q_\pm}(U)
        \ge (H_k'(U) - UH_k''(U))g_{q_\pm}(U) \ge 0.
\]

\smallskip\noindent\WLlink{A34}{\textit{Verification.}}
We verify \eqref{eq:lossp} for \(0 \le z \le 1\), the two bounds on \(H_k\) at
\(k = 12/7\), the bound for \(Y(2 + g_p'(Y))\), positivity of the \(44\) coefficients in
\eqref{eq:bern} for \eqref{eq:contact-y} and \(e^{-2/3} > 1/2\).
On each subinterval in \(U\) beginning at zero we verify that the terms of
\(E_{k, q}(H_k(U), U)\) independent of \(q\) have positive sum.
These subintervals lie in \([0, 1/2]\). On all other subintervals up to \(9/4\) we
verify \eqref{eq:contact-q} directly at both \(q_-\) and \(q_+\), always for
\(1 \le k \le 12/7\). This proves the lemma.
\end{proof}

\subsection{Construction of \texorpdfstring{\(\overline{X}, \nu, \Phi\)}{X bar, nu, Phi}}\label{sec:app-weight}

\begin{lemma}\label{lem:weight}
There exist \(0 < Y_c < \xi\) and functions \(\overline{X} > 0\), \(\nu > 0\) and \(\Phi\)
on \((0, \infty)\) satisfying \eqref{eq:cap}, \eqref{eq:W1} for a.e.
\(Y \in (0, T_p)\) and \eqref{eq:E1} for \(0 < Y \le Y_e\).
Moreover \(\nu, \Phi\) are locally Lipschitz, \(\nu(T_p)M_q \le 1\) and
\(\Phi(T_p) < 1/\sqrt{2}\).
\end{lemma}
\begin{proof}
With \(u_*, X_c, \gamma\) as in \eqref{eq:depthpar} and \eqref{eq:inside-choice},
set
\begin{equation}\label{eq:choice-cap}
 \begin{gathered}
 Y_c = (1 - \gamma u_*)\xi,\qquad Y_0 = Y_ce^{-8},\qquad
 \omega(Y) = \left(1 - \frac{G_k(Y_c)}{Y_cX_c}\right)
                   \left(\frac{Y}{Y_c}\right)^{1 + 2z^3/9},\\
 \overline{X}(Y) =
 \begin{cases}
 g_k(Y), &0 < Y < Y_0,\\
 G_k(Y)/(Y(1 - \omega(Y))), &Y_0 \le Y \le Y_c,\\
 X_c, &Y > Y_c.
 \end{cases}
 \end{gathered}
\end{equation}
Then \(\overline{X}(Y_c) = X_c\) and on \([Y_0, Y_c]\)
\[
 -\frac{D_{k, j}(\overline{X}, Y)}{\overline{X} Y}
        = \omega(Y) - \frac{G_j(\overline{X})}{\overline{X} Y}.
\]
Since \eqref{eq:cap} is used pointwise, \(\overline{X}\) need not be continuous at
\(Y_0\).

Since \(g_1'(Y) = 2(L_Y - 1)\), we use a power of \(Y\) in \(\nu\) near zero to bound
\(g_p'(Y)/\nu\) in \eqref{eq:W1}. Take
\begin{equation}\label{eq:power-weight}
 \nu(Y) = \frac{1 - z/6}{M}
    \max\left\{1, \left(\frac{Y_c}{Y}\right)^\delta\right\},\qquad
 \delta = \frac{j - 1}{6}.
\end{equation}
Then \(\nu(T_p)M_q \le 1\) since \(Y_c < \xi < T_p\) and \(M_q \le M\).
To estimate \(-vY\Phi_Y\) in \eqref{eq:W1}, we choose \(\Phi\) so that the maximum of
\(Y\Phi_Y\) is attained at \(Y_c\). Put \(\Phi(Y_c) = (3 + 6z - 2z^2)/15\) and set
\begin{equation}\label{eq:phi-choice}
 \Phi(sY_c) - \Phi(Y_c) =
 \begin{cases}
  \displaystyle\frac{5}{8}(s - 1) + \frac{13z^2}{400}(s^{10} - 1),
        &e^{-2} \le s \le 1,\\[5pt]
  \displaystyle\frac{(5/8 + 13z^2/40)(s - 1)(3 - s)}
       {2 + (1 + z)(s - 1)(3 - s)}, &1 \le s \le 2.
 \end{cases}
\end{equation}
We extend \(\Phi\) by constants for \(Y \le Y_ce^{-2}\) and \(Y \ge 2Y_c\).
For \(e^{-2} < s < 1\), \(Y\Phi_Y = \frac{5}{8}s + \frac{13}{40}z^2s^{10}\) increases
to \(\frac{5}{8} + \frac{13}{40}z^2\). For \(1 < s < 2\) the numerator of \(Y\Phi_Y\) is
proportional to \(s(2 - s)\) and its denominator is increasing.
Thus \(Y\Phi_Y\) decreases from the same value to zero.
Since \(e^{-2} < \frac{1}{4}\),
\[
 -\frac{3}{7} < \frac{1}{5} - \frac{5}{8} \le \Phi(Y_0) \le \frac{7}{15} - \frac{15}{32} < 0.
\]
Also \(\sup\Phi = \Phi(Y_c) + \frac{25 + 13z^2}{40(3 + z)}
 \le \frac{169}{240} < \frac{1}{\sqrt{2}}\), since the sum is increasing in \(z\).

Fix \(Y \in [Y_0, Y_e]\). It suffices to prove \eqref{eq:E1} with some \(C \ge C_*\)
in place of \(C_*\). We take \(C\) to be \(\frac{M m_*}{N}\) or an upper bound for
\(\frac{a(\overline{X})}{2\theta^2}\). The left-hand side is then the minimum of two
affine functions of \(\kappa\). We bound one of them at \(\theta\) and \(1\), or the
first at \(\theta\), the second at \(1\) and both at their intersection
\(\kappa = \frac{\Lambda}{1 + C\sqrt{N/M}}\). In the latter case we verify
\[
       \left(\frac{m_*}{\nu} - 2 + \nu C\right)\Lambda
                     < 2\Phi\left(1 + C\sqrt{N/M}\right).
\]

In \eqref{eq:W1} we take \(v = \theta, 3/2\).
We estimate \(a(Y)\) and \(a(\overline{X})\) separately on \([Y_0, Y_c]\) and use
\(a_* \le M\) for \(Y \ge Y_c\). If \(p > k\), then \(k = j = \mathbf{c}_2\) and \(z = 0\).
We verify \(kL_{Y_c} > 2\) below. Thus \(g_p'(Y) \le g_k'(Y)\) for \(Y \le Y_c\) as in
the proof of \eqref{eq:bounds26}. For \(Y \ge Y_c\) we verify \eqref{eq:W1} directly
in \((p, Y)\).

For \(0 < Y \le Y_0\) put \(x = g_k(Y)\). We verify at \(Y = Y_0\) that
\begin{equation}\label{eq:weight-tail}
 L_Y > 9,\quad L_x > 6,\quad
 \frac{g_j(x)}{Y} < \frac{1}{8},\quad \frac{kx}{Y\nu} < \frac{2}{3},\quad
 \nu\max\{g_j'(Y), g_j'(x)\} < \frac{1}{4}.
\end{equation}
To extend these bounds to \(0 < Y < Y_0\), put \(\mathcal{D} = Y\frac{d}{dY}\) and
\(d_s = \mathcal{D}\log s\) for \(s = Y, x\).
Then \(d_Y = 1\) and \(d_x = k - \frac{1}{L_Y} > \frac{8}{9}\) since \(L_Y > 9\).
Thus \(L_x\) increases as \(Y\) decreases. Applying \(\mathcal{D}\) to the logarithms of
\(\frac{g_j(x)}{Y}\), \(\frac{kx}{Y\nu}\) and \(\nu g_j'(s)\) gives, respectively,
\[
 \left(j - \frac{1}{L_x}\right)d_x - 1,\qquad
 k - 1 + \delta - \frac{1}{L_Y},\qquad
 \left(j - 1 - \frac{1}{L_s - 1/j}\right)d_s - \delta.
\]
All three are positive since \(j > 5/3\) and \(k \ge 1\).
Thus \eqref{eq:weight-tail} holds for \(0 < Y \le Y_0\).

For \(0 < Y < Y_0\), \eqref{eq:cap} now follows from Lemma~\ref{lm:turnsign} and
\(\theta > 7/8\). Since \(Y, x < \gamma_j\), we have \(\nu a_* < 1/4\).
In \eqref{eq:ratiop} the first term is at most \(x/(Y\theta)\) and the second is
\(x/(Y(j - 1/L_x)) \le x/Y\). Thus
\[
 \frac{m_*}{\nu} + \nu C_* \le \frac{16}{21} + \frac{8}{49} < 1.
\]
The left-hand side of \eqref{eq:E1} is at most \(-\kappa < -7/8 < 2\Phi\).
As \(g_p'(Y) \le g_k'(Y) \le kx/Y\), \(\Phi_Y = 0\) and \(\delta < 5/12\), the left-hand
side of \eqref{eq:W1} is at most
\(\frac{1}{2}(\frac{1}{4} + \frac{2}{3}) + \frac{9}{49} + \frac{25}{256} < 1\).

\smallskip\noindent\WLlink{A5}{\textit{Verification.}}
For \(0 \le z \le 1\) we verify \(0 < \omega(Y_c) < 1\), \(Y_c < Y_e < 2Y_c < T_k\),
\(\theta(Y_c) > 0\) and \eqref{eq:weight-tail}.
On \([Y_0, Y_c]\) we verify \(\overline{X} < g_k(Y)\),
\(G_j(\overline{X})/(Y\overline{X}) < \omega(Y)\) and \(\theta > 0\).
This proves \eqref{eq:cap} since \(\overline{X} = X_c\) above \(Y_c\).
We verify \eqref{eq:E1} on \([Y_0, Y_e]\) with each term in \eqref{eq:ratiop} in
place of \(m_*\).

For \eqref{eq:W1} we take \(p = k\) on \([Y_0, T_k]\).
If \(p > k\), then \(17/10 < \mathbf{c}_2 < p < 15/8\) by \eqref{eq:range}.
At \(z = 0\) we verify \(kL_{Y_c} > 2\), \(2Y_c < T_{15/8}\) and \eqref{eq:W1} for
\((p, Y) \in [17/10, 15/8] \times [Y_c, T_{15/8}]\).
We use the formulas on both sides of \(Y_ce^{-2}, Y_c\) and \(2Y_c\) up to the
endpoints. On \([Y_0, Y_c]\) we take \(\log(Y_c/Y)\) in \([0, 2]\) and \([2, 8]\)
separately. On \([Y_c, 2Y_c]\) we use \(Y/Y_c - 1\) and above \(2Y_c\) we use \(L_Y\).
In each case we need the inequality only up to \(T_p\).
\end{proof}

\subsection{Polynomial bounds and error estimates}\label{sec:app-errors}
\hypersetup{bookmarksnumbered=false}
All computations use integers and rational numbers. After rescaling to
\([-1, 1]^2\) we represent \(f\) by a polynomial \(P\) and an error
\(\varepsilon \ge |f - P|\). Write \(|P|_1\) for the sum of the absolute
values of the coefficients.
We add the errors for a sum. For a product, \(|P| \le |P|_1\) gives
\[
 (P, \varepsilon)(Q, \delta)
        = (PQ, |P|_1\delta + |Q|_1\varepsilon + \varepsilon\delta).
\]
We truncate \(P\) at degree \(12\) in each variable and round the coefficients
to multiples of \(10^{-20}\). For the resulting \(\widetilde{P}\) we round
\(\varepsilon + |P - \widetilde{P}|_1\) up to a multiple of \(10^{-20}\).
To prove \(f > 0\) we first test whether
\(P(0, 0) > |P - P(0, 0)|_1 + \varepsilon\).
If this fails, we use \eqref{eq:bern-sign} below after a change of variables to
\([0, 1]^2\).

Let \(P\) be a polynomial of degree at most \(n\) and denote by \([t^a]P\) the
coefficient of \(t^a\). Then
\begin{equation}\label{eq:bern}
 {}[P]_{i, n} = \sum_{a = 0}^i\frac{\binom{i}{a}}{\binom{n}{a}}[t^a]P,\qquad
 P(t) = \sum_{i = 0}^n[P]_{i, n}\binom{n}{i} t^i(1 - t)^{n - i}.
\end{equation}
Indeed, multiply each \(t^a\) by \((t + (1 - t))^{n - a}\) and collect terms.
The weights \(\binom{n}{i} t^i(1 - t)^{n - i}\) are nonnegative and have sum one on
\([0, 1]\). Thus if \(|f - P| \le \varepsilon\) on this interval,
\begin{equation}\label{eq:bern-sign}
              \min_i[P]_{i, n} > \varepsilon\quad \Longrightarrow \quad f > 0.
\end{equation}
On a rectangle we apply \eqref{eq:bern} in each variable separately.
If the resulting bound does not give the desired sign, we bisect the interval
and repeat the argument on both halves.

For the exponential write \(b = P(0, 0)\) and \(h = |P - b|_1 + \varepsilon\).
We expand \(e^{f - b}\) up to order \(16\) and add
\(\frac{3^{\lceil h\rceil}h^{17}}{17!}\) to the error before multiplying by \(e^b\).
For the reciprocal, logarithm and square root we expand in \(f/b - 1\),
with \(b \ne 0\) and \(b > 0\) in the last two cases. Now let \(h\) be the
coefficient norm plus the error for \(f/b - 1\). If \(h \ge 1\) we subdivide.
Otherwise the remainders after orders \(15, 16, 16\) are bounded respectively by
\[
 \frac{h^{16}}{|b|(1 - h)},\qquad
 \frac{h^{17}}{17(1 - h)},\qquad
 \sqrt{b}\left|\binom{1/2}{16}\right|\frac{h^{17}}{1 - h}.
\]
Here the polynomial operations are performed on pairs as above.
For constants, we bound square roots by squaring.
To bound the exponential, we halve the argument until \(|x| \le 1\), use
\(\sum_{i = 0}^{28}\frac{x^i}{i!}\) with error at most \(\frac{3|x|^{29}}{29!}\) and
square the two bounds successively. For the logarithm we divide or multiply by
powers of two to obtain \(1 \le x \le 2\) and use, with \(u = \frac{x - 1}{x + 1}\),
\[
 0 \le \log x - 2\sum_{i = 0}^{27}\frac{u^{2i + 1}}{2i + 1}
           \le \frac{2u^{57}}{57(1 - u^2)}.
\]

For \eqref{eq:curveH} we bisect each interval for the endpoints of the arc \(40\)
times, keeping opposite signs. To approximate \(\ell_*\), we start with \(P = 41/20\)
and take the polynomial part of \(P + 5(\mathcal{H}(L_\xi, P) - 1)\) at each of \(17\)
steps. We then check \(2 < P < 21/10\) and use the bound
\(7|\mathcal{H}(L_\xi, P) - 1|\) from Lemma~\ref{lem:travel} for the final
polynomial. For Lemmas~\ref{lem:travel}--\ref{lem:contact} we take
\(z \in [i/4, (i + 1)/4]\), \(0 \le i < 4\).
For Lemma~\ref{lem:weight} we use \([i/8, (i + 1)/8]\) for \(0 \le i < 7\) and
\([i/32, (i + 1)/32]\) for \(28 \le i < 32\).

\smallskip\noindent
The Mathematica program for Lemmas~\ref{lem:travel}--\ref{lem:weight}
is listed after the references.
To verify the inequalities, run
\texttt{wolframscript -file \WLlink{code}{AppendixA.wl}}.

\clearpage
\section*{Acknowledgements}
\addcontentsline{toc}{section}{Acknowledgements}
This work was supported by the National Natural Science Foundation of China
[grant number 12271539 to Q.G.].

\section*{Declaration of AI-assisted tools}
\addcontentsline{toc}{section}{Declaration of AI-assisted tools}
This paper was written by the authors and was not generated by artificial intelligence. During
its preparation, the authors used AI tools as auxiliary aids for exploratory discussions, literature
searches, and language editing. The authors take full responsibility for the mathematical
validation, the final proof choices, and the final text.

\newgeometry{hmargin=18.5mm,top=18.5mm,bottom=21mm,footskip=23pt}
\pdfbookmark[1]{Mathematica program for Appendix A}{wolfram}
\section*{Mathematica program for Appendix~\ref{sec:arith}}\label{wl:code}
\begingroup
\renewcommand{\textasciigrave}{{\fontencoding{TS1}\selectfont\char96 }}
\newcommand{\WLsize}{\fontfamily{zi4}\fontsize{10}{11.1}\selectfont}
\renewcommand{\theFancyVerbLine}{\color[gray]{.45}\scriptsize\arabic{FancyVerbLine}}
\fvset{fontfamily=zi4,fontsize=\WLsize,numbers=left,stepnumber=5,numbersep=8pt,
  xleftmargin=13pt,listparameters={\setlength{\topsep}{4pt}\setlength{\partopsep}{0pt}}}
\ExplSyntaxOn
\cs_set_protected:Npn \FancyVerbFormatLine #1
  { {\tl_if_in:nnT {#1} {(*} {\bfseries\color[gray]{.18}} #1} }
\ExplSyntaxOff
\newcommand{\WLlines}[2]{\VerbatimInput[firstline=#1,lastline=#2,firstnumber=#1]{AppendixA.wl}}
\newcommand{\WLpage}[4]{%
  \clearpage\pdfbookmark[2]{#2}{wlpage:#1}\phantomsection\label{wl:#1}%
  \noindent{\large\bfseries #2}\hfill\texttt{AppendixA.wl}\par
  \smallskip\hrule\smallskip
  \WLlines{#3}{#4}}
\WLlines{1}{63}
\WLpage{arc}{The critical arc \texorpdfstring{\(\mathcal K_1\)}{K1} and the polynomial bounds}{65}{124}
\WLpage{A12}{Lemmas~\ref{lem:travel} and~\ref{lem:outside}}{126}{186}
\WLpage{A34}{Lemmas~\ref{lem:inside} and~\ref{lem:contact}}{188}{250}
\WLpage{A5}{Lemma~\ref{lem:weight}. The two comparison inequalities}{252}{313}
\endgroup

\begin{thebibliography}{99}
\bibitem{AR}
A.~Ambrosetti and D.~Ruiz,
\href{https://doi.org/10.1142/S021919970800282X}{Multiple bound states for the Schr\"odinger--Poisson problem},
\emph{Commun. Contemp. Math.} \textbf{10} (2008), 391--404.

\bibitem{ACS}
Y.~An, J.-L.~Chern and J.~Shi,
\href{https://doi.org/10.1090/tran/7207}{Uniqueness of positive solutions to some coupled cooperative variational elliptic systems},
\emph{Trans. Amer. Math. Soc.} \textbf{370} (2018), 5209--5243.

\bibitem{BL}
H.~Berestycki and P.-L.~Lions,
\href{https://doi.org/10.1007/BF00250555}{Nonlinear scalar field equations, I. Existence of a ground state},
\emph{Arch. Rational Mech. Anal.} \textbf{82} (1983), 313--345.

\bibitem{BM76}
I.~Bia{\l}ynicki-Birula and J.~Mycielski,
\href{https://doi.org/10.1016/0003-4916(76)90057-9}{Nonlinear wave mechanics},
\emph{Ann. Physics} \textbf{100} (1976), 62--93.

\bibitem{BM}
I.~Bia{\l}ynicki-Birula and J.~Mycielski,
\href{https://doi.org/10.1088/0031-8949/20/3-4/033}{Gaussons: solitons of the logarithmic Schr\"odinger equation},
\emph{Phys. Scr.} \textbf{20} (1979), 539--544.

\bibitem{BMT}
D.~Bonheure, E.~Moreira dos Santos and H.~Tavares,
\href{https://doi.org/10.4171/PM/1954}{Hamiltonian elliptic systems: a guide to variational frameworks},
\emph{Portugaliae Math.} \textbf{71} (2014), 301--395.

\bibitem{CR}
D.~Cassani and G.~Romani,
Normalised Hamiltonian elliptic systems: a Gagliardo--Nirenberg inequality for bilinear mass,
\href{https://arxiv.org/pdf/2610.08774v3}{arXiv:2610.08774v3} (2026).

\bibitem{CGNT}
S.-M.~Chang, S.~Gustafson, K.~Nakanishi and T.-P.~Tsai,
\href{https://doi.org/10.1137/050648389}{Spectra of linearized operators for NLS solitary waves},
\emph{SIAM J. Math. Anal.} \textbf{39} (2007), 1070--1111.

\bibitem{DMS}
P.~d'Avenia, E.~Montefusco and M.~Squassina,
\href{https://doi.org/10.1142/S0219199713500326}{On the logarithmic Schr\"odinger equation},
\emph{Commun. Contemp. Math.} \textbf{16} (2014), 1350032.

\bibitem{GNN}
B.~Gidas, W.-M.~Ni and L.~Nirenberg,
\href{https://mathscinet.ams.org/mathscinet-getitem?mr=0634248}{Symmetry of positive solutions of nonlinear elliptic equations in $\mathbb{R}^n$},
in \emph{Mathematical Analysis and Applications}, Part A,
Adv. in Math. Suppl. Stud. \textbf{7a}, Academic Press, New York, 1981, 369--402.

\bibitem{GP}
Q.~Guo and Y.~Pu,
Nondegeneracy and uniqueness of positive finite-energy solutions of the Lane--Emden system with positive mass,
\href{https://arxiv.org/abs/2612.27695}{arXiv:2612.27695} (2026).

\bibitem{K}
M.~K.~Kwong,
\href{https://doi.org/10.1007/BF00251502}{Uniqueness of positive solutions of $\Delta u-u+u^p=0$ in $\mathbb{R}^n$},
\emph{Arch. Rational Mech. Anal.} \textbf{105} (1989), 243--266.

\bibitem{Marusic}
M.~Maru\v{s}i\'c,
\href{https://hrcak.srce.hr/en/clanak/2874}{Mathematical models of tumor growth},
\emph{Math. Commun.} \textbf{1} (1996), 175--188.

\bibitem{MB}
M.~Maru\v{s}i\'c and \v{Z}.~Bajzer,
\href{https://doi.org/10.1006/jmaa.1993.1361}{Generalized two-parameter equation of growth},
\emph{J. Math. Anal. Appl.} \textbf{179} (1993), 446--462.

\bibitem{OCC}
D.~O'Regan, Y.~J.~Cho and Y.-Q.~Chen,
\emph{Topological Degree Theory and Applications}, Chapman \& Hall/CRC,
Boca Raton, 2006.

\bibitem{PA}
D.~S.~Petrov and G.~E.~Astrakharchik,
\href{https://doi.org/10.1103/PhysRevLett.117.100401}{Ultradilute low-dimensional liquids},
\emph{Phys. Rev. Lett.} \textbf{117} (2016), 100401.

\bibitem{W}
M.~I.~Weinstein,
\href{https://doi.org/10.1007/BF01208265}{Nonlinear Schr\"odinger equations and sharp interpolation estimates},
\emph{Comm. Math. Phys.} \textbf{87} (1983), 567--576.
\end{thebibliography}
\end{document}